\documentclass[11pt,letterpaper]{article}
\usepackage[T1]{fontenc}
\usepackage{lmodern}
\usepackage[margin=1in]{geometry}
\usepackage{microtype}
\usepackage[numbers,sort&compress]{natbib}

\usepackage{amsmath,amssymb,amsthm,bm,booktabs,xcolor}
\usepackage{mathtools}
\usepackage{graphicx,tabularx,placeins,needspace}
\usepackage{tikz}
\definecolor{focus}{RGB}{17,86,171}
\definecolor{accent}{RGB}{198,58,23}
\definecolor{route}{RGB}{0,123,116}
\tikzset{
  paper diagram/.style={>=stealth,every node/.style={font=\small}},
  base arc/.style={->,draw=black!80,line width=.65pt},
  marked arc/.style={->,draw=focus,line width=.96pt,densely dashed},
  network dot/.style={circle,fill=black,inner sep=0pt,minimum size=4.3pt}}

\usepackage[hidelinks,bookmarksnumbered,bookmarksdepth=2]{hyperref}
\newtheorem{theorem}{Theorem}[section]
\newtheorem{proposition}[theorem]{Proposition}
\newtheorem{lemma}[theorem]{Lemma}
\newtheorem{corollary}[theorem]{Corollary}
\newcommand{\EE}{\mathbb E}
\newcommand{\PP}{\mathbb P}
\newcommand{\Ftwo}{\mathbb F_2}
\newcommand{\im}{\operatorname{im}}
\newcommand{\TV}{d_{\mathrm{TV}}}
\newcommand{\reg}{\mathcal L}
\newcolumntype{Y}{>{\raggedright\arraybackslash}X}
\newcolumntype{Q}[1]{>{\raggedright\arraybackslash}p{#1}}
\numberwithin{equation}{section}
\allowdisplaybreaks[2]
\hypersetup{
  pdftitle={Statistical inference for directed network topology: Witness selection and independent verification},
  pdfauthor={Shen Zhang, Shing-Tung Yau, Rongling Wu}
}
\title{Statistical inference for directed network topology:\\
Witness selection and independent verification}
\author{Shen Zhang$^{1}$ \qquad Shing-Tung Yau$^{1,2,3}$ \qquad Rongling Wu$^{2,3}$\\[.7em]
\small $^{1}$Qiuzhen College, Tsinghua University, Beijing, China\\
\small $^{2}$Yau Mathematical Sciences Center, Tsinghua University, Beijing, China\\
\small $^{3}$Beijing Key Laboratory of Topological Statistics and Applications for Complex Systems,\\
\small Beijing Institute of Mathematical Sciences and Applications, Beijing, China}
\date{}
\begin{document}
\maketitle

\begin{abstract}
Directed networks arise naturally in the study of biological and other
complex systems. When the underlying network is estimated from noisy
observations, a fundamental statistical problem is to determine whether
a specified pattern represents a nontrivial homology class and whether
that class persists across network scales. We give lower confidence bounds for the number of independent surviving classes and study the cost of independent verification. Path homology determines where each filling or separating cochain is valid. Witnesses for the same conclusion can differ in verification cost. For a fixed finite witness validity table, we
characterize exactly when independent verification increases the minimax
sample size over same-sample reporting by at most a constant factor,
uniformly over feasible i.i.d. observation models. In a Gaussian network
model with \(d\) scores per record and fixed separation, selecting and
independently verifying a witness can require order \(\log^3 d\) times
as many records as independently verifying the conclusion alone. On the
same network, patterns with isomorphic persistent images at two levels
can have different sample complexity orders. We determine the tradeoff between
discovery and verification budgets on a directed ladder and illustrate
witness selection in biological networks.
\end{abstract}

\section{Introduction}\label{sec:intro}

Directed networks describe how components of biological and other complex
systems interact. In gene regulation and neuronal signaling, for example,
a small pattern of interactions can have a role that depends on paths
extending far beyond its constituent nodes. The organization of these
interactions is a source of information and a central theme of graph
statistics~\cite{wu-yau-graph}. We study patterns represented by cycles,
including bi-fans formed when two sources share two targets. As weaker
interactions enter a weighted network, new paths can make two cycles
equivalent even when all their edges remain. When the network is estimated
from noisy observations, both cycle formation and the persistence of its
homology class become questions of statistical inference.

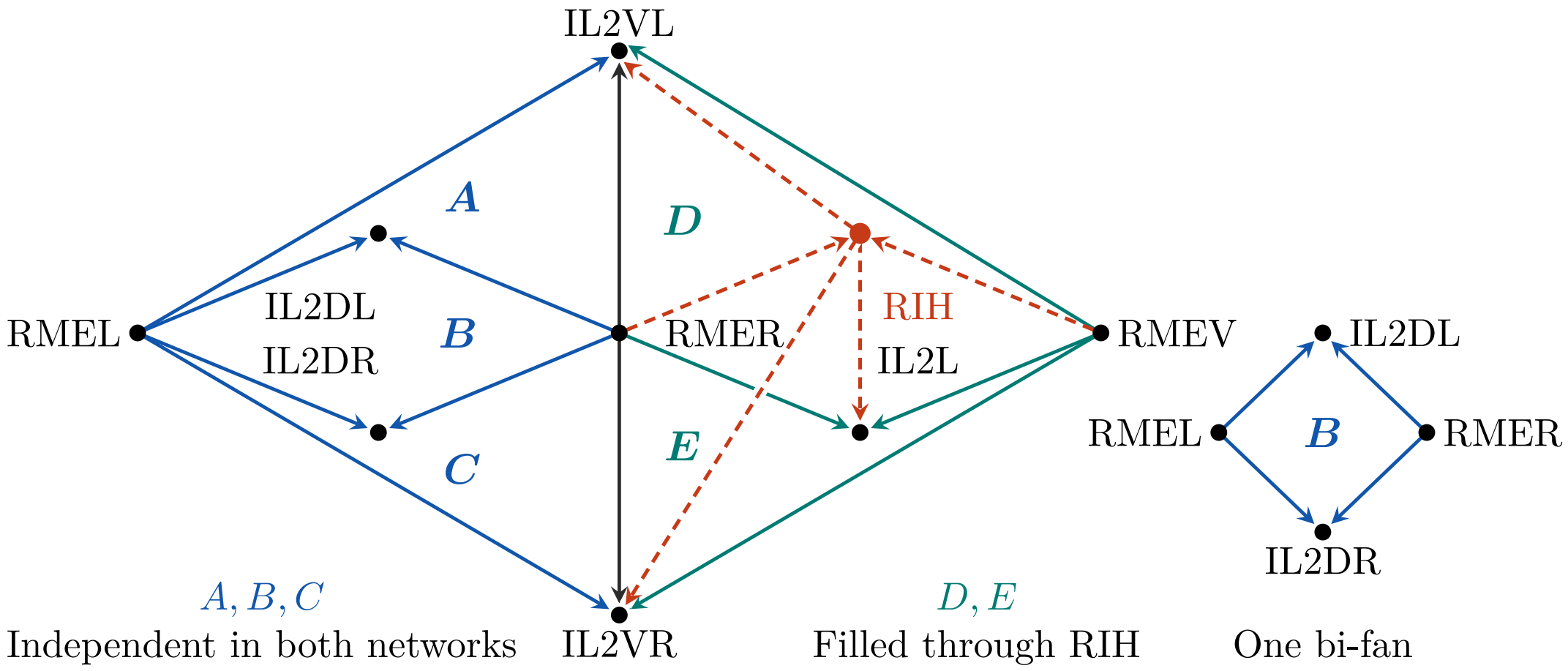
\begin{figure}[!htbp]
\centering
\begin{tikzpicture}[paper diagram,
 first/.style={base arc,draw=focus,line width=.9pt,shorten >=3pt,shorten <=2pt},
 second/.style={first,draw=route},
 via/.style={marked arc,draw=accent,shorten >=3pt,shorten <=2pt}]
\begin{scope}[xscale=.772]
\coordinate (l) at (-5.64,0);
\coordinate (m) at (0,0);
\coordinate (r) at (5.64,0);
\coordinate (t) at (0,2.55);
\coordinate (b) at (0,-2.55);
\def\halfspan{2.82}
\def\halfheight{.90}
\def\namex{3.50}
\def\namey{.245}
\coordinate (p) at (-\halfspan,\halfheight);
\coordinate (q) at (-\halfspan,-\halfheight);
\coordinate (h) at (\halfspan,\halfheight);
\coordinate (y) at (\halfspan,-\halfheight);
\foreach \a in {t,b}{
  \draw[first] (l)--(\a);
  \draw[first,draw=black!83] (m)--(\a);
  }
\draw[second,shorten >=0pt] (r)--([xshift=2.9pt,yshift=1.44pt]t);
\draw[second] (r)--(b);
\foreach \a in {l,m}\foreach \d in {p,q}\draw[first] (\a)--(\d);
\draw[second] (m) --(y);
\draw[second] (r)--(y);
\draw[via] (m) --(h);
\draw[via] (r)--(h);
\draw[via,shorten >=0pt] (h)--([xshift=1.45pt,yshift=-2.85pt]t);
\draw[via] (h)--(y);
\draw[via,preaction={draw=white,line width=3.4pt,solid,-}] (h) --(b);
\foreach \a in {l,m,r,t,p,q,b,y} \node[network dot] at (\a) {};
\node[network dot,fill=accent,minimum size=5.4pt] at (h) {};
\node[left,inner sep=4pt] at (l) {RMEL};
\node at (1.23,0) {RMER};
\node[right,inner sep=4pt] at (r) {RMEV};
\node[above] at (t) {IL2VL};
\node[below] at (b) {IL2VR};
\node at (-\namex,\namey) {IL2DL};
\node at (-\namex,-\namey) {IL2DR};
\node[text=accent] at (\namex,\namey) {RIH};
\node at (\namex,-\namey) {IL2L};
\foreach \a/\x/\y in {A/-1.84/1.23,B/-1.89/0,C/-1.84/-1.23}
  \node[font=\normalsize,text=focus] at (\x,\y) {\(\bm{\a}\)};
\foreach \a/\x/\y in {D/.74/1.02,E/.74/-1.02}
  \node[font=\normalsize,text=route] at (\x,\y) {\(\bm{\a}\)};
\end{scope}
\begin{scope}[xshift=6.36cm,yshift=-.90cm]
\coordinate (RMEL) at (-.94,0);
\coordinate (RMER) at (.94,0);
\coordinate (IL2DL) at (0,.90);
\coordinate (IL2DR) at (0,-.90);
\foreach \k in {IL2DL,IL2DR}{
  \draw[first] (RMEL)--(\k);
  \draw[first] (RMER)--(\k);}
\foreach \a in {RMEL,RMER,IL2DL,IL2DR}\node[network dot] at (\a) {};
\node[left,inner sep=4pt] at (RMEL) {RMEL};
\node[right,inner sep=4pt] at (RMER) {RMER};
\node[right,inner sep=6.6pt,yshift=.09pt] at (IL2DL) {IL2DL};
\node[below] at (IL2DR) {IL2DR};
\node[font=\normalsize,text=focus] at (0,0) {\(\bm{B}\)};
\end{scope}
\foreach \x/\col/\titletext/\explanation in {
  -3.23/focus/{\(A,B,C\)}/{Independent in both networks},
   3.23/route/{\(D,E\)}/{Filled through RIH},
   6.36/focus/{}/{One bi-fan}}{
  \node[anchor=base,text=\col] at (\x,-2.50) {\titletext};
  \node[anchor=base] at (\x,-2.93) {\explanation};}
\end{tikzpicture}
\caption{Five bi-fans in the frontal network of \emph{C.~elegans}.
Each letter marks the four solid edges of a bi-fan. The inset shows \(B\) on its own.
Both RMEL and RMER connect to IL2DL and IL2DR.
The dashed paths through RIH fill \(D\) and \(E\).
Removing RIH leaves all 12 solid edges intact. The classes of \(A,B,C\)
form a basis for the image of the RIH-avoiding cycles in the full
network. After deletion the classes of \(D,E\) extend this basis from
3 to 5 dimensions (Section \ref{sec:rih}).}
\label{fig:rih}
\end{figure}

The frontal network of \emph{C.~elegans} illustrates how paths can change
the interpretation of a motif. In the 20-neuron cluster studied by Benson,
Gleich and Leskovec~\cite{benson-motifs}, Ring Interneuron H (RIH)
participates in 12 of the 50 bi-fans. The 50 bi-fans generate three
independent homology classes in the full network, all representable
without RIH. Among combinations of bi-fans that avoid RIH, however, the
number of independent classes rises from three to five when RIH is
deleted. The two additional directions in Figure~\ref{fig:rih} use no edge
incident to RIH, yet every filling of either cycle in the full network
passes through RIH. The same paths also relate different motifs: over the
binary field, the difference between the bi-fans \(A+B+C\) and
\(A+B+C+D+E\) is \(D+E\), which is filled by paths through RIH. Thus, the
two bi-fans represent the same nonzero class in the full network but
independent classes after deletion (Section~\ref{sec:rih}). Counting
motifs that contain a neuron can therefore miss its role in filling other
motifs.

When edges are inferred from noisy observations, establishing a
topological conclusion and verifying particular evidence for it can
require different information. Suppose a cycle has two possible fillings,
each through a different intermediary. To establish that the cycle bounds,
it suffices to exclude the state in which neither route is available; to
verify the first filling, one must also exclude the state in which only
the second route is available. A particular filling is a \emph{witness}
that the cycle bounds. A witness for survival is a separating cochain: a
linear functional that vanishes on all boundaries and takes value one on
the cycle. For either witness, the verification null consists of all
states where that witness fails. A verifier using fresh records must
control false acceptance throughout this null, including states where the
underlying conclusion is true but a different witness is needed.

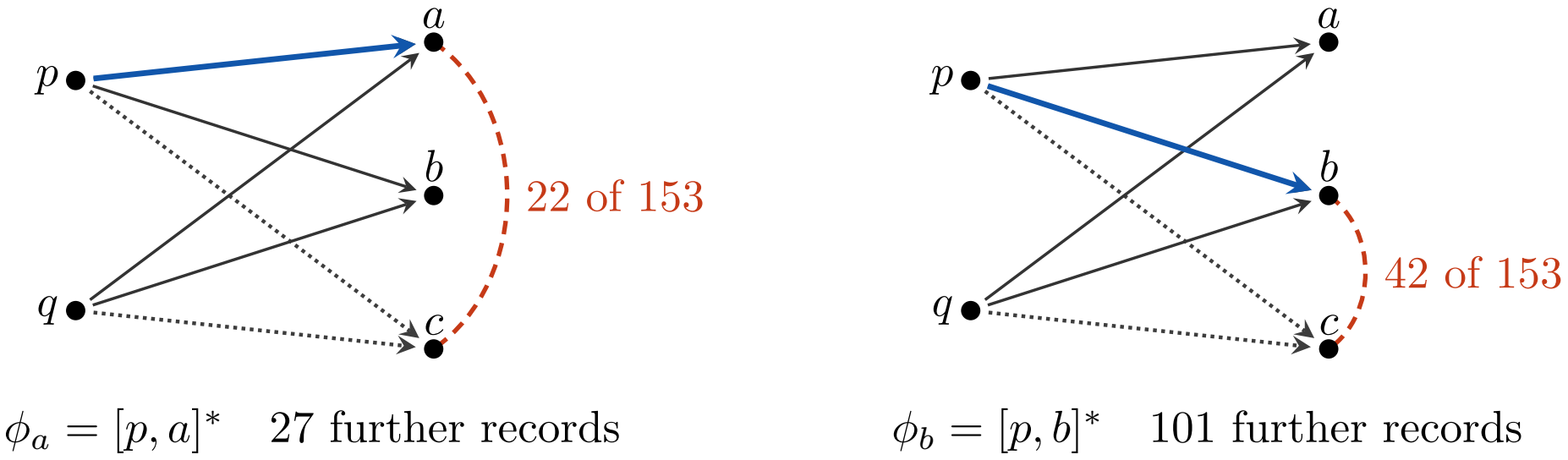
\begin{figure}[!htbp]
\centering
\begin{tikzpicture}[paper diagram]
\foreach \x/\lab/\pick/\extra/\nn in {0/a/a/a/27,7/b/b/b/101}{
\begin{scope}[xshift=\x cm]
\coordinate (p) at (0,1.8);
\coordinate (q) at (0,0);
\coordinate (a) at (2.8,2.1);
\coordinate (b) at (2.8,0.9);
\coordinate (c) at (2.8,-.3);
\foreach \i in {p,q}{
  \foreach \j in {a,b}{\draw[base arc,shorten >=4pt,shorten <=4pt] (\i)--(\j);}
  \draw[->,black!76,line width=.84pt,densely dotted,shorten >=4pt,shorten <=4pt] (\i)--(c);
}
\draw[->,focus,line width=1.28pt,shorten >=4pt,shorten <=4pt] (p)--(\pick);
\ifnum\x=0
\draw[accent,densely dashed,line width=1pt] (a) to[bend left=55] node[right,font=\small] {22 of 153} (c);
\else
\draw[accent,densely dashed,line width=1pt] (b) to[bend left=55] node[right,font=\small] {42 of 153} (c);
\fi
\foreach \i in {p,q}{\fill (\i) circle (2.15pt) node[left] {\(\i\)};}
\foreach \j in {a,b,c}{\fill (\j) circle (2.15pt) node[above,inner sep=3pt] {\(\j\)};}
\node at (1.85,-.94) {\(\phi_{\lab}=[p,\lab]^*\)\quad \(\nn\) further records};
\end{scope}}
\end{tikzpicture}
\caption{Two ways to certify survival of the cycle formed by the
four solid edges. The dotted edges and the two edges to \(a\) form
the second cycle. Both reports require all six edges and exclude
\(pq\) and \(ab\). The heavy edge identifies the cochain
\([p,j]^*\) that reads the coefficient of \(p\to j\).
The dashed curve marks the additional pair that must be absent
and gives its count among 153 participants. Budgets condition on the
52 discovery records and use the retrospective test class in Section~\ref{sec:brain}.}
\label{fig:lemon}
\end{figure}

The choice of witness can have a substantial statistical cost. In a
five-region network constructed from the MPI-LEMON brain imaging study,
two separating cochains certify the same claim but require different
numbers of additional records. For each of 153 younger adults, we mark a
pair of regions if its correlation is at least \(0.15\); an edge at
\(28\%\) prevalence requires 43 marks, and a fixed ordering supplies the
directions. Both reports in Figure~\ref{fig:lemon} require two cycles to
form and one to survive. The first cochain additionally requires \(ac\) to
be absent, a pair with 22 marks; the second requires \(bc\) to be absent,
a pair with 42 marks. We fix 52 discovery records and sample without
replacement from the remaining 101. Among anonymous monotone randomized
tests with level \(1/40\) on every invalid residual population and power
at least \(0.8\) at the released population, the retrospective minimum
verification budgets are 27 and 101 records, respectively. At \(40\%\)
prevalence the graph is unchanged, but both witnesses require 50 records
(Section~\ref{sec:brain}).

\Needspace{5\baselineskip}
To separate the sources of statistical difficulty, we compare four tasks
on the same observations. Detection requires a decision between filling
and survival on two separated sets of states. Honest confirmation allows
abstention but controls false claims throughout the parameter space.
Same-sample witness reporting additionally requires a specific witness,
selected and reported using the same records. Independent verification
requires the selected witness to pass a test on fresh records. Success is
required on the same two sets in each task. Comparing the last two
measures the cost of a fresh check; comparing independent verification
with a verifier that knows the true state when choosing its witness and
test measures the cost of selection. For a fixed finite table of report
validity and states requiring power, Theorem~\ref{thm:uniform}
characterizes when the first comparison is bounded by a constant uniformly
over feasible i.i.d.\ observation models. Its criterion is determined by
the inclusion-minimal sets of states that contain a powered state but
share no report. For network witnesses, the boundary map identifies these
conflicts (Corollary~\ref{cor:conflicts}).

Requiring a specific witness can change the order of the sample size. For
a binary conclusion alone, an independent check increases the cost of
honest confirmation by at most a constant factor under i.i.d.\ sampling at
fixed risks. In contrast, for a single cycle in a four-layer network with
\(d\) independent Gaussian scores per record and fixed separation, the
ratio of the minimax sample size for each task to that for the preceding
task diverges as \(d\) grows. In particular, selecting and independently
verifying a witness can require a factor of order \(\log^3 d\) more
records than independently verifying the conclusion alone
(Theorem~\ref{thm:four-rates}). The persistent image also does not
determine the cost of the evidence. In Theorem~\ref{thm:ladder}, two
cycles on the same graph have isomorphic persistent images at two
filtration levels. One has a common filling whenever it bounds, so a
constant number of records suffices. A filling of the other requires a
choice between two routes on each of \(d\) squares. In every filling state
exactly one of the \(2d\) routes is closed. Selecting the route with the
larger average score on each square succeeds with high probability using
\(o(\log d)\) records, but independently verifying the chosen filling
costs order \(\log d\). A state-informed investigator could instead choose
a test of a single score at constant cost.

A useful search rule must therefore account for the cost of checking the
witness it selects. In degree one, a cochain's failure to vanish on all
boundaries can be detected on at most four edges of any finite loopless
digraph (Corollary~\ref{cor:fourarcs}). For the three-layer networks of
Section~\ref{sec:prices}, these local conditions lead to a weighted
minimum cut. The precision of variance calibration can determine whether
it is preferable to verify a common cut or search for a cheaper one
(Theorem~\ref{thm:growing}). For two-terminal networks, under the stated
Gaussian and separation assumptions, we also give a data-driven selection
and verification procedure whose minimax sample size has the same order as
the worst-case verification benchmark available to an investigator who
knows the state when choosing a witness and test
(Theorem~\ref{th:absorb}).

Our work connects topological inference with statistical selection and
verification. Image persistence~\cite{image-persistence} tracks the part
of a reference space visible in a filtration, while marked persistent
homology~\cite{marked} records relations among prescribed cycles. To
verify a particular relation in a directed network, we retain the
coefficients of the paths that establish it; the full path boundary then
determines the null for each witness. Selective inference permits the data
to determine the hypothesis under study~\cite{fithian}, and sample
splitting provides one way to test it on fresh data. In Gaussian graphical
models, Neykov, Lu and Liu~\cite{neykov} select a witness to a graph
property on one subsample and test its edges on another. We study the cost
of requiring that independent check relative to same-sample reporting. For
a fixed report, separation of mixtures determines whether a test can
distinguish a family of alternatives from the null~\cite{testability}.
Pure exploration with multiple correct answers~\cite{degenne-koolen} also
associates each answer with invalidating models, but samples individual
arms; each record in our four-layer Gaussian experiment supplies the full
score vector. Allowing the investigator to choose both the witness and
when to stop searching, we bound power using the predictive law of the
remaining records and mixtures of laws under which the selected witness
fails (Theorem~\ref{thm:main-predict}). Section~\ref{sec:related} of the
\hyperref[supplement]{supplement} compares the observation units and error
guarantees in related problems.

\section{Network patterns and their witnesses}\label{sec:targets}
Two cycles can represent distinct classes at one threshold and
the same class at another. To identify which classes merge, we
track the cycles in their original coordinates. To certify the
merger, we seek a chain whose boundary is their difference.

\subsection{Registered patterns across filtration levels}
Let \(C_\bullet(u)\) be nested subcomplexes of a common chain complex
over a field \(\Bbbk\), with differential \(d\). Prescribed \(q\)-chains
span a finite-dimensional \emph{reference subspace} \(\reg\). A
\emph{named direction} specifies \(0\ne z\in\reg\), or its line
when only survival matters. Write \(A_u=\reg\cap Z_q(C_\bullet(u))\)
and \(B_u=d_{q+1}C_{q+1}(u)\). A direction \emph{forms} at \(s\)
if \(z\in A_s\) and \emph{survives} to \(t\ge s\) if also \(z\notin B_t\).
Two formed cycles represent the same class at \(t\) exactly when
their difference lies in \(B_t\). The \emph{registered image} and
its rank are
\[
  \im(A_s\longrightarrow H_q(C_\bullet(t)))\simeq A_s/(A_s\cap B_t),
  \qquad r_{\reg}(s,t)=\dim A_s-\dim(A_s\cap B_t).
\]
Taking the span before checking formation matters. Over \(\Ftwo\),
two cycles missing the same edge can sum to a cycle supported at
\(s\) (Section \ref{sec:data}). Its coefficients identify what to verify.

For a morphism \(j:R\to M\) of persistence modules the analogous
rank is that of \(j_sR_s\to j_tR_t\)~\cite{image-persistence,rank-invariant}.
Here \(R_u=A_u\) and \(j_u\) sends each cycle to its class. Compatible
interleavings induce interleavings of images (Section \ref{decision:physical})%
~\cite{diagram-stability,isometry}. Identifying a filling also
requires the boundary in the original coordinates.

\subsection{Full boundaries and physical support}\label{sec:physical}
On a finite directed graph with named vertices take
\(F_u=\{e:w_e\le u\}\) at finite \(u\), with weight \(+\infty\)
for absence and a decreasing transform for strengths. To find
which paths jointly fill a cycle we use the path homology of
Grigor'yan, Lin, Muranov and Yau (GLMY)~\cite{glmy}.
A regular \(q\)-path has \(q+1\) vertices, consecutive ones
distinct. Those following edges of \(F\) span \(\mathcal A_q(F)\).
On all regular paths \(\partial\) deletes successive vertices with
alternating signs, setting nonregular terms and \(\partial_0\) to zero.

Deleting an interior vertex may create a missing edge. In
\(\partial[a,b,c]=[b,c]-[a,c]+[a,b]\), simply dropping a missing
\([a,c]\) would leave second boundary \([c]-[a]\).
Yet it cancels in the boundary of \([a,b,c]-[a,d,c]\).
Requiring cancellation on the entire combination gives the
\emph{\(\partial\)-invariant \(q\)-paths}%
~\cite[Definition 3.10 of the preprint]{glmy},
\[
 \Omega_q(F)=\{x\in\mathcal A_q(F):\partial x\in\mathcal A_{q-1}(F)\},
 \qquad \mathcal A_{-1}=0.
\]
Since \(\partial^2=0\), these spaces form a complex.
At \(F_u\), \(Z_q=\mathcal A_q\cap\ker\partial\) and
\(B_u=\mathcal A_q\cap\partial\mathcal A_{q+1}\)%
~\cite[Proposition 3.13 of the preprint]{glmy}.
To find a filling, retain all rows of the boundary matrix, including
those for missing faces whose coefficients must cancel.
\paragraph*{From path homology to persistence.}
Path homology at successive levels, with the maps induced by
inclusion, gives persistent path homology~\cite{chowdhurymemoli}.
The same construction applies when the records specify paths of
several lengths directly. Nested families of regular paths closed
under removal of the first or last vertex form a filtered path
complex~\cite[Definition~3.1 of the preprint]{glmy}.

This framework includes ordinary simplicial persistence. For a
simplicial filtration, order the vertices once and take the
increasing vertex sequences of the simplices as allowed
paths~\cite[Example~3.2 of the preprint]{glmy}. Every face is allowed, so \(\Omega_q=\mathcal A_q\)
is the simplicial chain space with its usual boundary. This
identification respects inclusions and preserves registered images. Section \ref{decision:physical}
gives the equivalent construction using a face digraph~\cite{gmy-face}.

\paragraph*{Two kinds of witness.}
For a cycle \(z\) formed at \(s\), a \emph{filling} at \(t\)
is a chain \(x\in\mathcal A_{q+1}(F_t)\) with \(\partial x=z\).
A \emph{separating cochain} is a linear form \(c\) certifying
survival at \(t\) by \(c(z)=1\) and \(c(B_t)=0\). For two formed cycles,
apply the same criteria to their difference to certify equality
or inequality of their classes. An ambient cochain may use all
coordinates. A report requiring physical support may use only
coordinates present at the specified level.

\begin{figure}[!htbp]
\centering
\begin{tikzpicture}[paper diagram,scale=.89,
  vertex/.style={network dot},
  fixedarc/.style={base arc,draw=black!73,shorten >=1pt},
  viae/.style={marked arc,draw=accent,shorten >=1pt},
  viaf/.style={marked arc,draw=route,shorten >=1pt}]
\foreach \k/\dx in {0/0,1/5.15,2/10.30} {
  \begin{scope}[xshift=\dx cm]
    \node[vertex] (u) at (0,1.10) {}; \node[left] at (u) {\(u\)};
    \node[vertex] (v) at (0,-1.10) {}; \node[left] at (v) {\(v\)};
    \node[vertex] (c) at (3.64,1.10) {}; \node[right] at (c) {\(c\)};
    \node[vertex] (d) at (3.64,-1.10) {}; \node[right] at (d) {\(d\)};
    \draw[fixedarc] (u) --(c);
    \draw[fixedarc] (u) --(d);
    \draw[fixedarc] (v) --(c);
    \draw[fixedarc] (v)--(d);
    \ifcase\k
      \node[font=\small,align=center] at (1.82,-1.91)
        {\(\theta_0\) \quad Neither route\\[-1pt]\([z]\ne0\)};
    \or
      \node[vertex,fill=accent,minimum size=5.4pt] (w) at (1.82,.45) {};
      \node[text=accent] at (1.82,.79) {\(e\)};
      \draw[viae] (u)--(w); \draw[viae] (v)--(w);
      \draw[viae] (w)--(c); \draw[viae] (w)--(d);
      \node[font=\small,align=center] at (1.82,-1.91)
        {\(\theta_e\) \quad Route through \(e\)\\[-1pt]\(\partial C_e=z\)};
    \or
      \node[vertex,fill=route,minimum size=5.4pt] (w) at (1.82,-.45) {};
      \node[text=route] at (1.82,-.79) {\(f\)};
      \draw[viaf] (u)--(w); \draw[viaf] (v)--(w);
      \draw[viaf] (w)--(c); \draw[viaf] (w)--(d);
      \node[font=\small,align=center] at (1.82,-1.91)
        {\(\theta_f\) \quad Route through \(f\)\\[-1pt]\(\partial C_f=z\)};
    \fi
  \end{scope}
}
\end{tikzpicture}
\caption{Three possible networks with the same early cycle \(z\).
An intermediary \(w\in\{e,f\}\) gives the filling
\(C_w=\sum_{x\in\{u,v\},\,y\in\{c,d\}}[x,w,y]\) over \(\Ftwo\).
The middle panel illustrates the paths through RIH. The right
panel shows a hypothetical alternative.}
\label{fig:bifan}
\end{figure}
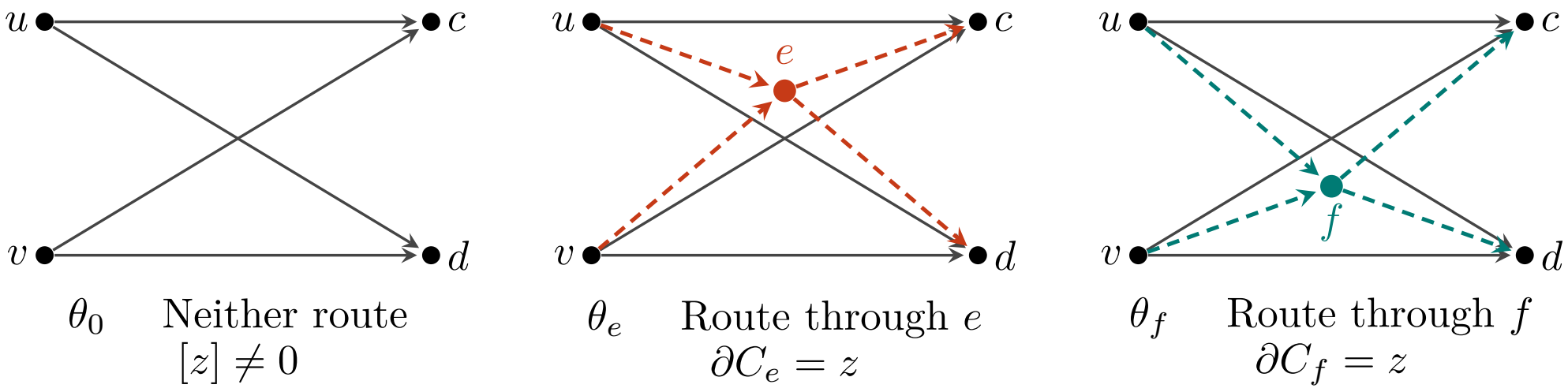

Figure~\ref{fig:bifan} illustrates the two alternative fillings
from the introduction. Each uses a different intermediary and
has the same four edges as its boundary.

\Needspace{6\baselineskip}
\paragraph*{The role of RIH.}
For \(D\) in Figure~\ref{fig:rih} substitute RMER, RMEV, IL2VL,
IL2L and RIH for \(u,v,c,d,e\) in Figure~\ref{fig:bifan}.
Over \(\Ftwo\) the four endpoints occur twice each. Summing the
four path boundaries cancels the legs incident to RIH. After deletion,
the cochain supported on RMER to IL2VL and URAVL evaluates to
one on \(D\) and vanishes on every boundary (Section \ref{sec:rih}).

The 50 bi-fans span 24 dimensions. The 18-dimensional subspace
avoiding RIH already realizes all 3 image dimensions. On this
same subspace deletion gives rank 5. Restoring RIH kills exactly
the span of the classes of \(D,E\), so every filling of any
nonzero combination uses RIH. Eight of the 38 individual bi-fans
avoiding it lose all fillings.
\subsection{A common witness across states}
A population law \(Q_\theta\) determines a target network
\(G_\theta^*=\Gamma(Q_\theta)\) with weights \(w_e^*(\theta)\)
as in Section~\ref{sec:physical}. A \emph{report} \(o\) specifies
a claim and any required witness. Its \emph{validity domain}
\(\mathcal V_o\) consists of states satisfying all requirements,
including formation and declared support. Its complement defines
the composite null \(H_{0,o}:\theta\in I_o=\Theta\setminus\mathcal V_o\).

In Figure~\ref{fig:bifan}, \(I_{\rm bounds}=\{\theta_0\}\) but
\(I_{C_e}=\{\theta_0,\theta_f\}\). A state with both routes lies in
neither null. For a formed cycle and \(x\in\mathcal W\),
\(I_{\rm bounds}\subseteq\bigcap_{y\in\mathcal W}I_y\subseteq I_x\).
The first inclusion is an equality exactly when the menu
\(\mathcal W\) supplies a filling wherever the cycle bounds.

To test for a common witness, fix a nonzero cycle \(z\) formed
in all states under consideration and use common coordinates. At state \(i\), let \(P_i^{\rm ch}\)
be the allowed filling space before imposing \(\partial x=z\),
\(B_i\) the full late boundary space and \(D_i\) the permitted
linear space of cochains. Write \(D_i^\perp\) for the chains on
which every cochain in \(D_i\) vanishes.

\Needspace{6\baselineskip}
\noindent For a nonempty set \(C\) of states, the criteria for a
common witness are
\begin{align}
 \text{filling:}\quad &z\in\partial\Big(\bigcap_{i\in C}P_i^{\rm ch}\Big),
 \label{eq:fill}\\*
 \text{survival:}\quad &z\notin\sum_{i\in C}(B_i+D_i^\perp).
 \label{eq:surv}
\end{align}
In \eqref{eq:fill} we intersect the chain spaces before taking
the boundary, so the same coefficients must work in every
state. In \eqref{eq:surv} the common admissible cochains that
vanish on all boundaries form the annihilator of the displayed
sum. Such a form can be normalized at \(z\) exactly when \(z\) lies
outside that sum. For example, if \(y,z\) are independent, \(z\)
survives separately for boundary lines spanned by \(y\) and by
\(y-z\). A cochain vanishing on both lines must vanish on \(z\).
Section \ref{decision:physical} extends the criteria to subspaces and support constraints.

\Needspace{9\baselineskip}
\subsection{Records, decisions and error control}\label{sec:risk}
\paragraph*{What does one record reveal?}
The population network \(G_\theta^*\) determines report validity.
The law \(P_\theta\) of one record determines how well we can distinguish
a valid state from an invalid one. It can be \(Q_\theta\) itself or
the law of a noisy or partial observation. One participant can
supply many dependent coordinates. We usually observe independent
and identically distributed (i.i.d.) records \(X_1,\ldots,X_N\)
with law \(P_\theta\). Section~\ref{sec:studies} also considers a
finite population sampled without replacement.

We can test \(H_{0,o}\) directly or fit
\(\widehat G_N=\mathcal T_N(X_{1:N};\xi)\), where \(\xi\) is independent
auxiliary randomness with a known, parameter-free law. A deterministic
rule ignores it. Repeating a known fit adds no independent records
(Section \ref{decision:split}).
\paragraph*{A lower confidence bound for the rank.}
At fixed \(s\le t\), suppose inclusion of features from a finite
list enlarges the complex. Record early presence and late absence
as separate favorable facts in \(D_0\). Compute
\(f(D_0)=\dim A_s-\dim(A_s\cap B_t)\) from the two masks separately,
even for estimates that are not nested. This function increases
as facts are added. A cut for \(f\ge j\) is a set of facts whose
joint absence forces \(f<j\). Let \(b_j\) be the largest size of an
inclusion-minimal cut, zero for constant events. If each false
fact enters \(\widehat D_0\) with probability at most \(a\), then
\[
 \Pr\{f(\widehat D_0)>r\}\le a b_{r+1},\qquad r=f(D_0).
\]
Indeed, the false facts contain a fixed minimal cut for \(f\ge r+1\)
unless that event is impossible. Overestimation requires at least
one error on this cut. Thus \(a\max_j b_j\le\alpha\) suffices for
a lower confidence bound, even with dependent errors. Section~\ref{sec:studies}
gives a simultaneous interval for a fixed panel.

\paragraph*{Four sampling tasks.}
For a binary label \(b:\Theta\to\{0,1\}\), any report of label \(j\)
must have \(\mathcal V_o\subseteq b^{-1}(j)\). In filling versus
survival the cycle forms throughout the model. For a selected cycle,
certify formation too. Write \(K_j\subseteq b^{-1}(j)\) and
\(K=K_0\cup K_1\). Minimize the cap on total records on every run,
including search. Detection bounds the sum of the two worst error
probabilities by \(0<\epsilon<1\). The other tasks require success
probability at least \(p=1-\beta\) throughout \(K\), where
\(0<\alpha<p<1\).
\begin{center}
\small
\setlength{\tabcolsep}{3pt}
\begin{tabularx}{\linewidth}{@{}Q{.16\linewidth}Q{.14\linewidth}Q{.21\linewidth}Y Q{.09\linewidth}@{}}
\toprule
Task & Records & Success & Error control & Abstain\\
\midrule
Detection \(D\) & One sample & Correct label & Error sum on \(K_0,K_1\) \(\le\epsilon\) & No\\
Confirmation \(A\) & One sample & Correct label & Wrong label \(\le\alpha\) on \(\Theta\) & Yes\\
Reporting \(n\) & One sample & Valid witness & Invalid witness \(\le\alpha\) on \(\Theta\) & Yes\\
Verification \(S\) & Two samples & Valid witness accepted & Level \(\alpha\) for each frozen test & Yes\\
\bottomrule
\end{tabularx}
\end{center}

\Needspace{7\baselineskip}
We allow randomization and stopping within the cap. For \(S\)
the investigator fixes a report \(o(h)\) and a verification test
\(\phi_h\) at the end of discovery. The history \(h\) includes
the discovery records, stopping time and randomization used to
make these choices. Let \(v(h)\) be the remaining number of
records, padding unused rows if necessary. The \emph{full-null}
requirement is that for every nonabstaining choice,
\[
 \sup_{\theta\in I_{o(h)}} E_\theta^{v(h)}\phi_h\le\alpha ,
\]
with the constraint vacuous for an empty invalidity set.
Here the expectation is over fresh records and test randomization.
The guarantee applies even at an invalid state that could never
have generated \(h\). A second investigator can therefore check
the report without reconstructing how it was selected.
The first team may use all of \(h\) to design the test. The second
needs the frozen report, test and observation model. Its guarantee
concerns new records from that model.

Under \emph{reachable-history} control, the bound for each
\(\theta\) need hold only almost surely under its discovery law
on histories proposing a report invalid at \(\theta\).
With one discovery and one verification record, the two-state
experiment in Section \ref{decision:split} has optimal powers \(33/80\) under full-null
and \(51/80\) under reachable-history control.
With equivalent discovery laws and finitely many measurable validity
patterns in the dominated setting of Section \ref{decision:split}, the two caps agree.
In particular the Gaussian separation in Theorem~\ref{thm:four-rates}
holds under either requirement.

The \emph{oracle verification cost} \(V\) takes the worst case over
\(\theta\in K\) of the least fresh cap when that state is supplied for
choosing a valid report and a test with power \(p\) there. Each choice
must still have level \(\alpha\) on its entire null. We have
\(\max\{n,V\}\le S\). A single team can simulate the split rule.
At each powered state some valid nomination attains conditional
power at least \(p\), by averaging. Write \(V_{\rm lab}\) for the
label version and \(V_{\rm wit}=V\) for witnesses.

\section{The relative cost of independent verification}\label{sec:independent}
Suppose each record in Figure~\ref{fig:bifan} reveals only whether
a mediator is present. The label is known, but \(\theta_e,\theta_f\)
give identical records and share no filling. At \(0<\alpha\le1/2\)
and cap at least two, the optimal worst-case probability of correct
issuance is \(\alpha\) on one sample and \(\alpha/2\) with a fresh
check (Section \ref{decision:contamination}). Recording the identity permits perfect
verification with two records. Which states must the data distinguish
for a report to be valid?
\subsection{Compatibility of reports across states}\label{sec:contracts}
We measure incompatibility by the least probability mass that must
be set aside for the remaining states to share a report. Consider a
binary label and i.i.d.\ observations on a standard Borel space
with laws dominated by a common probability measure. Assume
finitely many validity patterns on the full parameter space,
with measurable assignment of reports to patterns. Each witness
report includes its label.

For a finite list of states with nonnegative weights \(w_i\), write
\[
 T_{\mathcal A}(w)=\min_{J\in\mathcal A}\sum_{i\notin J}w_i .
\]
Here \(\mathcal A\) is a family of subsets of the list. A retained
subset \(J\) must share a label for \(\mathcal A_{\rm lab}\)
or one valid physical report for \(\mathcal A_{\rm wit}\). Thus deletion must meet every minimal incompatible
set. The complete boundary determines \(\mathcal A_{\rm wit}\), through the
common-witness criteria \eqref{eq:fill} and \eqref{eq:surv} for
fillings and separating cochains.

Even a fixed report can require different tests at different states.
Suppose a required edge is present at
\(t e_j\), \(1\le j\le m\), and absent at zero. Observe independent
\(N_m(\theta,I)\) rows on this parameter space, with \(0<t<1/2\). A verifier
given \(j\) needs order \(t^{-2}\) rows. A verifier for the whole
list needs order \(t^{-2}\log(em)\). Indeed the uniform mixture of
the \(N\)-row alternatives has chi-squared divergence
\((\exp(Nt^2)-1)/m\) from the null. A test of the largest sample
mean attains the resulting bound. The distinction also applies
to a filling with one variable edge.

Here the mixture combines valid states against one invalid state.
In general both sides can contain many states. Let
\(\mathcal P_v(E)=\operatorname{co}\{P_i^{\otimes v}:i\in E\}\),
where each mixture component fixes one state for all \(v\) records.
Write \(\TV(P,Q)=\sup_A|P(A)-Q(A)|\) for total variation (TV) distance.
Fix \(0<\alpha<p<1\). Include \(J\) in \(\mathcal A_v\) if
some common report \(o\) satisfies
\[
 \inf_{P\in\mathcal P_v(J),\,Q\in\mathcal P_v(I_o)}
       \TV(P,Q)\ge (p-\alpha)/2 .
\]
An empty invalidity set qualifies, and the empty list is always
admissible. Let \(f_i\) denote the \(d\)-row density relative to
a common product probability, implicit in the integrals below.
Require correct issuance with probability at least \(p\) on
\(K=K_0\cup K_1\) and false issuance at most \(\alpha\) on the full parameter space. Each frozen verification test must
have level \(\alpha\) on its report's entire null.

Call a report and such a test on at most \(v\) fresh rows a
\emph{plan}. It covers a state if its power there is at least
\(\rho\), for fixed \(p<\rho<1\). A pilot using \(b\) rows
may return a finite list of plans with nonnegative weights of
total at most \(W\ge1\). Require that at each state in \(K\),
with probability at least \(1/2\), the plans covering that state
receive total weight at least one. Write \(\mathfrak P\) for the
feasible triples \((b,v,W)\), allowing \(b=0\).

Under a prior \(\pi\), normalizing \(\pi_i f_i\) gives posterior
weights. The loss on these weights is the least posterior mass
outside a set served by one report and one score with the required
gap. Integrating the loss on the original weights gives its average
over discovery. Alternatively, a pilot can retain several plans
and use more discovery records to choose among them.

\begin{theorem}[Costs of compatible reports]\label{thm:law}
Assume both power regions are nonempty.
The full-null total cap satisfies
\[
 S\asymp_{\alpha,p}\inf_{d,v\ge0}\left\{d+v:
          \sup_{\pi}\int T_{\mathcal A_v}((\pi_i f_i)_i)\le1/4\right\},
\]
where \(d,v\) are integers and \(\pi\) ranges over finitely supported probabilities on \(K\).
Equivalently, in terms of the pilot and the plans it retains,
\[
 S\asymp_{\alpha,p,\rho}
 \inf_{(b,v,W)\in\mathfrak P}\{b+v\log(eW)\}.
\]
\end{theorem}

\begin{proof}
The exact single-sample formulas in Section \ref{decision:split} use the same
deletion loss with a common label or a common witness, respectively.
For independent verification, convex-mixture testing~\cite{testability} makes
compatibility equivalent to one bounded score with a common gap
above its worst invalid expectation. The integrated deletion loss
is the minimax probability of missing such a nomination.
A successful split gives a larger gap with constant probability.
Repeat discovery a fixed number of times and estimate the listed
scores on additional blocks to identify a good one. Conversely
amplify a good nomination this way, then threshold its score on
untouched records. All screening blocks count toward discovery.
For the second formula, a successful split yields a list of one
after amplification. Conversely draw order \(W\) plans in proportion
to their weights. With constant probability one covers the truth.
Each block of \(v\) rows scores all sampled plans. The deviation
probability for one plan decreases exponentially in the number of
blocks. A union bound therefore costs only order \(\log(eW)\)
blocks, even when the scores on each block are dependent.
The selected plan receives its own fresh sample.
Section \ref{decision:split} proves both formulas, including bounded stopping.
\end{proof}

With no pilot, let \(M_\rho^*(v)\) be the infimum total weight
of a fixed finite list giving unit coverage throughout \(K\).
Thus \(S\lesssim_{\alpha,p,\rho} v\log(eM_\rho^*(v))\)
whenever the cover is finite. In the Gaussian example, take only
the \(m\) alternatives as power states. At a sufficiently large
fixed multiple of \(t^{-2}\) rows each can be verified separately,
yet \(M_\rho^*(v)\asymp m\) for that same budget (Section \ref{decision:split}).

In the degree-two example of Section \ref{decision:integer}, one cochain certifies
survival when the open switches are \(\{1\}\) or \(\{2,3\}\).
No switch is closed in both states.
The exact budgets are \((D,A,n,V,S)=(1,2,5,4,8)\)
for \(\epsilon=1/5\), \(\alpha=0.05\) and \(p=0.80\) at all states.
Fixing the split in advance, even at random, raises \(S\) to nine.

\subsection{Predictive separation for a verification sample}\label{sec:next}
On a finite state space, suppose every state in \(K\ne\varnothing\)
admits a report and any valid issuance counts. After discovery, the posterior
\(\lambda\) predicts the remaining \(v\) records jointly. How far is this law
from mixtures of laws under which a proposed report fails? Write
\[
 \mathcal D(\lambda,v)=\max_o\,\inf_{Q\in\mathcal P_v(I_o)}
 \TV\left(\sum_i\lambda_iP_i^{\otimes v},Q\right).
\]
with distance one to the empty set. The prediction includes invalid states.
The exact stopping reward in Section \ref{decision:predict} instead maximizes
\(\sum_{i\in\mathcal V_o}\lambda_i E_i^v\phi\) over reports and their
level-\(\alpha\) tests, crediting only valid issuances.
For a bound using just the distance, optimize over discovery stopping
times \(\tau\) under each prior \(\pi\) on \(K\), with posterior \(\pi_{X_{1:\tau}}\):
\[
 x_T=\inf_{\pi\ {\rm on}\ K}\ \sup_{\tau\le T}
 \EE_\pi \mathcal D(\pi_{X_{1:\tau}},T-\tau).
\]

\begin{theorem}[Predictive separation]\label{thm:main-predict}
For i.i.d.\ standard Borel rows let \(F\) be the optimal worst correct
issuance probability under the full-null requirement at level
\(\alpha\). At the same cap, \(f_\alpha(x_T)\le F\le\min(1,\alpha+x_T)\),
where \(f_\alpha(x)=x\) if \(\alpha\ge1/4\), and otherwise
\[
 f_\alpha(x)=
 \begin{cases}
 4\alpha x & x\le1/2,\\
 \alpha/(1-x)&1/2<x\le1-2\alpha,\\
 1-(1-x)/(4\alpha)&x>1-2\alpha.
 \end{cases}
\]
Both envelopes are sharp in closure at every \(x\), even for one
registered cycle on a connected acyclic graph of height two.
The power bounds also hold when \(\tau\) is prescribed in both
definitions. Their sharpness then ranges over experiments and
prescribed splits. For the optimal total cap and any fixed \(0<c<1\),
\(S\asymp_{\alpha,p,c}\inf\{T:x_T\ge c\}\).
\end{theorem}

\begin{proof}
For one posterior let \(x=\mathcal D(\lambda,v)\). Any verifier has predictive
acceptance at most \(\alpha+x\). A separating score in \([0,1]\)
achieves gap \(x\) over its largest invalid expectation \(s\).
If the chosen report has valid posterior mass \(b\), the valid part
of the score expectation is at least \(x+bs\), hence
\(b\ge x/(1-s)\) for \(s<1\). Thinning the score to level \(\alpha\)
gives at least \(x\min(1,\alpha/s)/(1-s)\) for \(x>0\), taking the factor as one at zero size.
Minimizing over \(0\le s\le1-x\) and taking the lower convex envelope
gives \(f_\alpha\). Jensen's inequality, optimal stopping and minimax
give the bounds. Repeated nominations, independent screening and a
verification test turn any fixed positive separation into the required
power. The supplementary proofs extend the
rate criterion to dominated experiments with nonclosed report sets.
\end{proof}

At level \(0.05\) and distance \(0.90\), different experiments
can approach powers \(0.50\) and \(0.95\), the two extremes allowed
by the distance alone. For \(80\%\) power, \(0.75\) is
necessary and \(0.96\) sufficient. Supplying the truth for nomination
lowers the sufficient threshold to \(0.9375\).

A separate two-gate experiment in Section \ref{decision:integer} isolates the value of
choosing when to stop discovery. The minimum total budget is nine
records for a fixed split, eight for a split randomized in advance
and seven for a data-dependent split.

\subsection{A uniform bound across observation laws}
We now fix the validity table and vary the observation laws.
The conflict criterion below decides whether the relative cost stays
bounded. The VC dimension quantifies the cost as tables grow.

Two states have the same \emph{profile} if their label, membership
in \(K\) and validity of every report agree. Their row laws may differ.
Assume there are \(m<\infty\) profiles, with power required for both labels and
a valid report at every state requiring power. For the task of producing
any one valid answer, keep one report for each inclusion-maximal
validity domain meeting \(K\). Replacing a report by one with a
larger domain preserves correct issuance and relaxes its test.
Call a profile \emph{powered} if it meets \(K\). Let \(d_{\rm VC}\) be the Vapnik--Chervonenkis dimension of the sets of retained reports
valid at a state. Thus \(d_{\rm VC}\) is the largest number of retained reports
on which the states can realize every pattern of validity.

A \emph{minimal conflict} \(C\) meets \(K\) and admits no common
report, but every proper subset still meeting \(K\) admits one.
Write \(r_C=|C|\), let \(k_C\) count powered profiles in \(C\), and put
\[
 h(C)=k_C\min(\alpha,1-p)+(r_C-k_C)\alpha,\qquad
 s_*=\min(1,p+\alpha).
\]

\begin{theorem}[Uniform cost of an independent check]\label{thm:uniform}
Fix the validity table and the powered profiles. The ratio \(S/n\)
is bounded over all i.i.d.\ observation designs with \(0<n<\infty\)
and \(S<\infty\) if and only if every minimal conflict satisfies
\(h(C)<s_*\). In that case
\[
  \max\{n,V\}\le S\le C_{\alpha,p}(1+d_{\rm VC})n
                     \le C'_{\alpha,p}\log(em)n .
\]
Both upper orders are attained relative to \(\max\{n,V\}\) in degree
one on connected directed graphs. If the criterion fails, independent
unit-variance Gaussian coordinates in fixed dimension for the given
table can give \(n=O(\log(1/t))\) and \(V\asymp S\asymp t^{-2}\)
as \(t\downarrow0\).
\end{theorem}

\begin{proof}[Proof outline]
A fixed lottery issuing with probability \(s\ge p\)
fails somewhere in \(C\) on each issuance. Failure mass is at most
\(\alpha\) per profile and at most \(s-p\) on powered profiles. Hence
\(s\le k_C\min(\alpha,s-p)+(r_C-k_C)\alpha\), with greatest slack
at \(s_*\). For \(k_C\ge2\), each deletion supplies a report failing only
there. Their capacities accommodate \(s_*\) exactly when \(h(C)\ge s_*\).
For \(k_C=1\) distribute \(p\) over the other deletions.

Strict exclusion persists under a small risk relaxation (only finitely
many sizes pass). On \(O_{\alpha,p}(1+d_{\rm VC})\) independent blocks,
retain profiles meeting the relaxed empirical risks. The empirical lottery
forces a common report if any retained profile is powered. Verify it against
a fresh panel with tighter tolerances. Uniform frequency bounds nest
the panels and retain the truth.

Conversely, encode conflict members by Gaussian means \(t e_i\) and
separate outsiders by an extra integer coordinate. Rounding after
\(O(\log(1/t))\) rows costs \(o(t)\) error. For the feasible lottery \(\nu\), let \(g_j\) score validity, invalidity
and abstention by \(1,-1,0\). Multiply each weight by
\[
 1+(4r)^{-1}\sum_{j=1}^r\operatorname{sign}(X_j)
              \{g_j(o)-E_\nu g_j\}
\]
on a fresh row. At profile \(i\) the expected tilt is proportional
to \((2\Phi(t)-1)(g_i-E_\nu g_i)\), so even a binding risk improves
by order \(t\). Each valid nomination still fails at a
neighbor of divergence \(t^2\) per row, forcing \(V\gtrsim t^{-2}\).
Section \ref{decision:conflict} gives the construction and sharpness proofs.

\end{proof}

\begin{corollary}[Conflicts from a boundary]\label{cor:conflicts}
Assume the common chain spaces are finite-dimensional.
For the full linear witness spaces of \eqref{eq:fill}--\eqref{eq:surv}
one can check the criterion by testing common feasibility and
single deletions that leave at least one powered profile. When \(k_C=1\), omit the deletion of the sole powered member.
For a same-label minimal conflict with a common formed cycle \(z\), let
\[
 U_i=B_i+D_i^\perp \quad\text{for survival},\qquad
 U_i=(P_i^{\rm ch}\cap X_z)^\perp\subset X_z^*
 \quad\text{for filling},\quad X_z=\partial^{-1}(\langle z\rangle).
\]
For any powered \(a\in C\), with \(U_+=\sum_{i\in C}U_i\) and
\(U_-=\bigcap_{i\in C}U_i\),
\[
 r_C\le\min\{\dim(U_+/U_-)+\mathbf1_{\{k_C=1\}},\
                       1+\dim(U_+/U_a)\}.
\]
\end{corollary}

\begin{proof}
In the survival case set \(\tau=z\). In the filling case define
\(\tau\in X_z^*\) by \(\partial x=\tau(x)z\). In both cases
a conflict means \(\tau\in U_+\). In any decomposition
\(\tau=\sum u_i\), \(u_i\in U_i\), each tested deletion \(j\)
requires \(u_j\notin\sum_{i\ne j}U_i\). Hence those terms are
independent modulo \(U_-\), and all except the anchor are
independent modulo \(U_a\). Mixed labels conflict in pairs.
The dimension bound uses the linear constraints on all admissible
chains or cochains. For a prescribed menu one can instead test
intersections of its validity sets directly (Section \ref{decision:conflict}).
\end{proof}

A single common-witness test is a linear system. Finding all
minimal conflicts can be much harder. With \(m\) explicit profiles
and \(J\) report columns, counting failures in each column for each
subset gives a direct \(O(mJ2^m)\) search, including the deletion checks
(Section \ref{decision:conflict}). The dimension bounds let us stop at smaller subsets
when the constraint spaces are small.

Add \(r\ge2\) common sinks to a bi-fan. State \(i\) omits only sink \(i\).
Every filling uses a sink and the cone through \(j\) works exactly
when \(i\ne j\). The \(r\) states form a minimal conflict. At
\((\alpha,p)=(0.05,0.80)\) with all states powered, \(0.05r<0.85\)
holds through 16. At 17, issuing each cone with probability \(0.05\)
and otherwise abstaining meets both risks on the conflict.

\begin{corollary}[Reachable histories]\label{cor:reach}
In Theorem~\ref{thm:uniform}, let \(S_{\rm reach}\) use reachable-history
control. Over i.i.d.\ designs with \(0<n<\infty\) and \(S_{\rm reach}<\infty\),
\(S_{\rm reach}/n\) is uniformly bounded exactly when every minimal
conflict satisfies \(h(C)<s_*\).
\end{corollary}
\begin{proof}
Under the strict inequalities the construction of
Theorem~\ref{thm:uniform} works for every finite \(n\), giving
\(S_{\rm reach}\le S\le C_{\alpha,p}(1+d_{\rm VC})n\).
In the Gaussian converse, equivalent history laws give
\(S_{\rm reach}=S\) (Section \ref{decision:conflict}).
\end{proof}

For \(M\) states with both labels powered under full-null control, let \(\Delta\) be the least
Hellinger diameter of a minimal conflict with \(h(C)\ge s_*\).
For \(0<\Delta\le1\), Section \ref{decision:conflict} bounds \(S\) by
\(C_{\alpha,p}\{(1+d_{\rm VC})n+\Delta^{-2}\log(eM)\}\).
Bounded local packing removes the logarithm. It can persist even
with a fixed number of profiles (Section \ref{experiment:ladder}).

\section{Topological information and statistical difficulty}\label{sec:four}

For a binary label alone, splitting i.i.d.\ records costs at most a
constant factor at fixed \(0<\alpha<p<1\):
\(A\le S_{\rm lab}\le C_{\alpha,p}A\).
On each of two independent panels of blocks, threshold the honest rule's
issuance frequencies at \((p+\alpha)/2\) for nomination and verification
(Section \ref{supp:contracts}). A single witness valid throughout each label would then give
\(n=A\) and \(S\asymp A\). As the table grows, even pairwise conflicts
can attain the VC bound of Theorem~\ref{thm:uniform}
(Theorem~\ref{thm:ladder}).

\begin{center}
\small
\begin{tabularx}{\linewidth}{@{}lYY@{}}
\toprule
Result & Held fixed & Varied\\ \midrule
\ref{thm:four-rates} & Network, laws and power regions & Reporting and risk requirements\\
\ref{thm:quota} & Directed host and Gaussian model & Filling quota and power regions\\
\ref{thm:ladder} & Network, laws and two-cut images & Cycle and admissible witnesses\\
\bottomrule
\end{tabularx}
\end{center}

\subsection{Distributed separation across weak coordinates}
\begin{figure}[htbp]
\centering
\begin{tikzpicture}[paper diagram,
  arc/.style={base arc,shorten >=1pt}, score/.style={marked arc,shorten >=1pt}]
  \node[network dot] (u1) at (0,.72) {}; \node[left] at (u1) {$u_1$};
  \node[network dot] (u2) at (0,-.72) {}; \node[left] at (u2) {$u_2$};
  \node[network dot] (a) at (2.0,.72) {}; \node[above left] at (a) {$a_i$};
  \node[network dot] (d) at (4.1,.72) {}; \node[above] at (d) {$d_j$};
  \node[network dot] (v1) at (6.2,-.72) {}; \node[right] at (v1) {$v_1$};
  \node[network dot] (v2) at (6.2,1.54) {}; \node[right] at (v2) {$v_2$};
  \draw[arc] (u1) -- (a);
  \draw[arc] (a) -- (d);
  \draw[arc] (d) -- (v1);
  \draw[arc] (d) -- (v2);
  \draw[arc] (a) to[out=39,in=169] (v2);
  \draw[score,preaction={draw=white,line width=2.2pt,solid,-}]
    (u2) to[out=0,in=221] node[pos=.26,below] {$f_j$} (d);
  \draw[score,preaction={draw=white,line width=2.2pt,solid,-}]
    (a) to[out=-49,in=180] node[pos=.70,below] {$e_i$} (v1);
\end{tikzpicture}
\caption{An adjacent middle pair in one representative component.
The dashed physical arcs are $e_i=a_i\to v_1$ and $f_j=u_2\to d_j$.
The solid arcs are fixed. Each middle vertex of the bipartite
component has one scored arc. A record contains the scores
from all \(m\) components.
No direct source-to-sink arc $u_\ell\to v_j$ is present, for
$\ell,j\in\{1,2\}$. All four absent shortcut rows enter the
complete boundary calculation.}
\label{fig:four-component}
\end{figure}
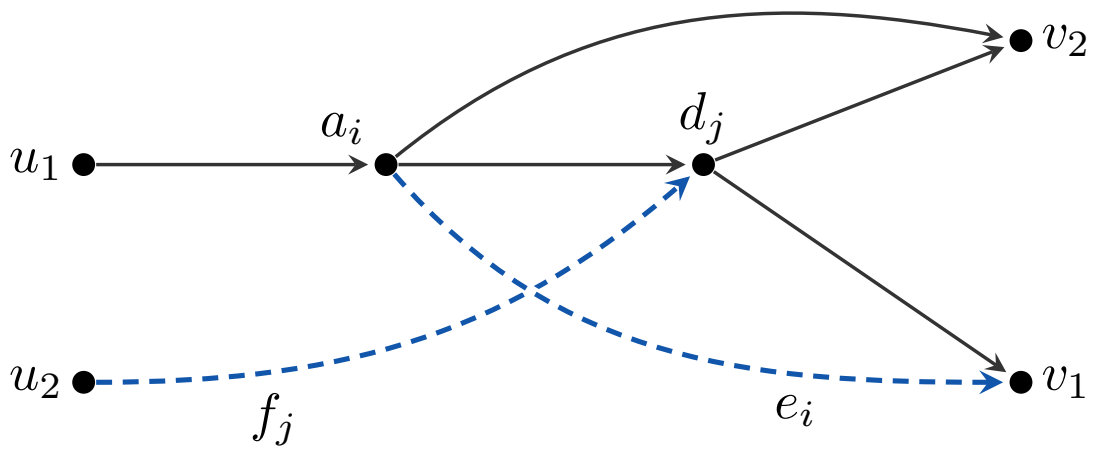

Take filling as positive and survival as negative. Fix \(0<\tau<t-s\).
Figure~\ref{fig:four-component} shows a pair of vertices in a middle component.
Write \(xy\) for \(x\to y\) and
let \(\mathcal E\) be the edge set of \(m\) disjoint complete
bipartite middle components, each with \(m\) vertices \(a_i\) on
one side and \(m\) vertices \(d_j\) on the other. Index the vertices
so that \((1,1)\in\mathcal E\). The four layers are
\(\{u_1,u_2\}\), \(\{a_0,b,a_i\}\), \(\{d_-,d_+,d_j\}\),
and \(\{v_1,v_2\}\). At the early cut use
\[
 \{u_1a_0,u_2a_0,u_2b,bd_+,d_-v_1,d_+v_2\}
 \ \cup\ \{u_1a_i,a_id_j,d_jv_1,d_jv_2:(i,j)\in\mathcal E\}.
\]
At the late cut add \(a_0v_1,bv_2,a_iv_2\). The scores of
\(e_i=a_iv_1\) and \(f_j=u_2d_j\) are observed with means in \((-\tau,\tau)\).
Include each such arc at the late cut if and only if its mean is
nonnegative. Indeed, assigning
birth time \(t-\theta_e\) to a scored arc places it strictly after
\(s\) since \(\tau<t-s\), and by \(t\) exactly when \(\theta_e\ge0\).
These are all the edges. The reference subspace over \(\Ftwo\)
is the line spanned by
\(\zeta=u_1a_0+u_2a_0+u_1a_1+u_2b+a_1d_1+bd_++d_1v_2+d_+v_2\).
It is nonzero at the early cut because no early boundary can
change its \(u_1a_0\) coefficient.

\Needspace{18\baselineskip}
\begin{theorem}[Four minimax sample sizes in one Gaussian experiment]
\label{thm:four-rates}
Use the four risk criteria of Section~\ref{sec:risk}.
There is a family of four-layer GLMY hosts over $\Ftwo$ with $m$
middle components and $m$ scored physical arcs per side of each
component. Independent records each contain
$d=2m^2$ independent unit-variance Gaussian scores
with the full mean box $(-\tau,\tau)^{d}$.
A scored arc opens precisely when \(\theta_e\ge0\).
On each side require power at all means at Euclidean distance at least
\(\lambda\) from the opposite label, with \(0<\lambda<\tau<t-s\). For fixed $\epsilon\in(0,1)$ and
$0<\alpha<1-\beta<1$, the four minimax budgets, in complete
records, have orders
\[
\begin{aligned}
 \text{Binary detection}\qquad &1+\lambda^{-2}\log(e d),\\
 \text{Honest label confirmation}\qquad &1+\lambda^{-2}d/\log^3(e d),\\
 \text{Same-sample witness}\qquad &1+\lambda^{-2}d/\log(e d),\\
 \text{Independent verification}\qquad &1+\lambda^{-2}d.
\end{aligned}
\]
The constants are uniform in the width, the score box and the
separation. All physical fillings and survival cochains of this host
are available. For fixed $\lambda$, each successive ratio diverges
as $m$ grows.
\end{theorem}

\paragraph*{Reading the three gaps.}
The comparison \(D\) to \(A\) changes the risk criterion.
Detection always returns a binary answer, but we assess its
errors only on the separated hypotheses. Confirmation permits abstention but controls wrong
issuance even arbitrarily close to a label change.
At fixed separation, the other comparisons hold the level, power
and observation law fixed. Since \(S_{\rm lab}\asymp A\asymp d/\log^3 d\),
\[
 \frac{S}{S_{\rm lab}}\asymp
 \underbrace{\mathmakebox[6.5em]{\frac{n}{A}}}_{\text{specifying a witness}}
 \;\cdot\;
 \underbrace{\mathmakebox[6.5em]{\frac{S}{n}}}_{\text{independent check}}
 \asymp \log^2 d\,\cdot\,\log d=\log^3 d .
\]
The last factor persists under reachable-history control by
equivalence of Gaussian history laws (Section \ref{decision:split}). All four orders
persist for known covariance with eigenvalues bounded above and
away from zero (Section \ref{experiment:four}).

\paragraph*{What every physical witness must satisfy.}
Write $A_C=\{e_i:a_i\in C\}$ and $D_C=\{f_j:d_j\in C\}$
for the two scored sides shown in Figure~\ref{fig:four-component}.
Eliminating the nonterminal rows leaves the same residual
$1+\sum_{ij}Y_{ij}$ in the four forbidden source-to-sink rows,
where $Y$ records coefficients of the two-paths $a_i d_j v_1$.
The row sums of $Y$ vanish wherever $e_i$ is closed, and the column
sums vanish wherever $f_j$ is closed. An open pair in one component
allows $Y$ to be the incidence array of a middle path between its
endpoints. Its total is one over $\Ftwo$, so the residuals cancel.
If each component has a closed side, each component total is zero
and the line survives. In the corresponding boundary quotient,
declaring one fully closed side per component gives a normalized
survival cochain. These relations use the complete boundary,
including the forbidden rows. In the fixed-block quotient, the
class \(\beta_C=[d_jv_1+d_jv_2+a_0v_1+u_2a_0+u_2b+bv_2]\) for any \(d_j\in C\) satisfies the additional relation
\([\zeta]+\beta_C=0\) for an open \(e_i\) in \(C\), and
\(\beta_C=0\) for an open \(f_j\) there. A surviving cochain evaluates
to one on \(\zeta\) and therefore obeys each such relation, regardless
of its other coefficients. Lemma \ref{lem:fourdecode} gives both decodings.

Put $x_+=\max(x,0)$ and $x_-=\max(-x,0)$. The squared distances
from a fill or a survivor to the full opposite label, respectively,
are
\begin{align*}
 d_F^2(\theta)&=\sum_C \min\{\|(\theta_{A_C})_+\|_2^2,
                                  \|(\theta_{D_C})_+\|_2^2\},\\
 d_S^2(\theta)&=\min_C\{(\max_{i\in A_C}\theta_i)_-^2+
                              (\max_{i\in D_C}\theta_i)_-^2\}.
\end{align*}
These are infima in the open mean box, with closure of a physical
arc requiring strict negativity. The power regions have
$d_F\ge\lambda$ and $d_S\ge\lambda$, respectively, since the
squared Hellinger distance between the one-record Gaussian laws
is $1-\exp(-\|\theta-\theta'\|_2^2/8)$. A Hellinger margin
$\kappa$ corresponds to $\lambda^2=-8\log(1-\kappa^2)$.

\paragraph*{Where the logarithms enter.}
Detection scans for negative margins. A mixture of single sign flips
gives the converse. Honest confirmation must also control errors arbitrarily
near the boundary. Fix one right mean at \(+\lambda\) per component
and the others at \(-\lambda\). On the \(P=d/2\) left scores, match
\(k\asymp\log(eP)\) moments against a strictly negative prior
as in the one-sided construction of Juditsky and Nemirovski~\cite{jn}
and the orthant lower bound of Blanchard, Carpentier and
Gutzeit~\cite[Theorem~3.6, preprint v2]{bcg}. On an interval of length \(\sqrt k\) in standard errors,
a degree-\(k\) Chebyshev polynomial changes by a constant within a
fraction \(k^{-2}\) of the endpoint. Squaring gives energy \(k^{-3}\)
per positive atom. The matching test screens large scores, uses Hermite
polynomials~\cite{cai-low} near zero and sums the smaller estimated energy
in each component (Sections \ref{experiment:priors} and \ref{experiment:four}--\ref{experiment:packing}).

Naming a filling requires an actual left step. Deleting unused scored
arcs preserves its boundary, so an open pair must remain. Take independent left signs with positive probability
\(\pi=p/16\) and magnitude \(b=\lambda\sqrt{2/(\pi P)}\).
Searching over coordinates yields a gain of order \(\sqrt{\log(eP)}\).
Below \(c_pP/\{\lambda^2\log(eP)\}\) rows, the Gaussian maximum bound
keeps every posterior probability of an open left step below \(4\pi\)
except with probability at most \(p/8\). Restricting to at least \(\pi P/2\)
positives places the prior in the power region and still gives mean
success below \(p\) for large \(P\). Sampling arcs
by squared excess above a Gaussian quantile attains this order.

Once the chain is fixed, the gain from the maximum disappears.
Set all left means to \(\lambda/\sqrt P\), giving \(d_F=\lambda\).
Moving a used mean to \(-\delta\) invalidates the chain. The Gaussian
second moment bounds conditional acceptance by
\(\alpha+\tfrac12\sqrt{\exp\{T(\lambda/\sqrt P+\delta)^2\}-1}\).
Average and take \(\delta\downarrow0\) along a sequence to obtain
\(T\ge(P/\lambda^2)\log\{1+4(p-\alpha)^2\}\).
Fresh one-sided tests check the selected pair or closed side.

\paragraph*{Two checks on the separation.}
The Euclidean distance condition allows a fixed amount of signal
to be spread across many weak coordinates. This is essential to the
separation. Requiring power only on \(|\theta_i|\ge\lambda\) for all \(i\)
gives order \(1+\lambda^{-2}\log(ed)\) throughout. Mix single openings
among \(m^2\) closed left scores with one open right arc per component
for the lower bound and recover all signs for the upper bound.
At \(\lambda=1\), adding independent Bernoulli marks of probability
\(t_+^2(1-t)_+^2\) at mean \(t\) gives orders
\(\log(em),\sqrt m,\sqrt m,m^2\). A mark certifies positivity, reducing
reachable-history verification to order \(\sqrt m\). Independent bit flips
of any probability \(0<\delta_m<1/2\) restore equivalent laws and order
\(m^2\) for both checks (Section \ref{sec:mark}).

\subsection{Fillings that require several open scores}
A \emph{quota} specifies how many scores must be open. This resembles
partial conjunction testing~\cite{partial} and estimating the number
of nonzero coordinates~\cite{cv}, but a filling must also identify usable
arrows. On one polynomial-size directed acyclic graph over \(\Ftwo\),
register any of \(d\) four-edge cycles. Cycle \(k\) fills at the late cut
exactly when at least \(k\) scores satisfy \(\theta_j\ge0\).
A score has one optional arrow with birth time \(-\theta_j\) and
the two inclusive thresholds are \(-2\lambda,0\). An arrow already present at the
first cut is isolated there. The late signs determine the label.

\begin{theorem}[Four costs for every quota]\label{thm:quota}
For this \(\Ftwo\) construction, observe i.i.d.\ \(N_d(\theta,I)\) rows on \(\mathbb R^d\)
or \((-4\lambda,4\lambda)^d\). Fix \(d\ge2\), \(1\le k\le d\)
and \(\lambda>0\). Use the risks in Theorem~\ref{thm:four-rates}
and both sets at Euclidean distance at least \(\lambda\) from the
opposite label for that registration. Set
\(a=\min(k,d-k+1)\), \(\ell_d=\log(ed)\), \(H=\log(ea)\),
\(J=\log(ed/a)\). Denote the four caps in order by \(D,A,n,S\).
Each has order \(1+B/\lambda^2\), with
\[
\setlength{\arraycolsep}{9pt}\renewcommand{\arraystretch}{1.22}
\begin{array}{c|cccc}
 &D&A&n&S\\ \hline
 B&aJ^2/\ell_d&d/(\ell_d J^2)&dH^2/\ell_d&dH .
\end{array}
\]
This covers all explicit fillings and separating cochains, including
randomized nomination and bounded stopping. For the whole unknown
covariance class \(0\preceq\Sigma\preceq C_{\Sigma}I\),
\(1\le\Sigma_{jj}\le1+w\), fixed \(C_{\Sigma}\ge2\) and \(0\le w\le1\),
keep the physical mean distances. Only the third entry changes, to
\(d\max\{H^2/\ell_d,H\min(w,\lambda/\sqrt d)\}\).
\end{theorem}

\begin{proof}[Proof outline]
Order the means from largest to smallest. To destroy a filling
one can leave the largest \(k-1\) scores open. To create a filling
one must clear the deficits among the largest \(k\). Thus the two
squared distances to the opposite label are
\[
 \sum_{i=k}^d(\theta_{[i]})_+^2
 \quad\text{at a filling},\qquad
 \sum_{i=1}^k(-\theta_{[i]})_+^2
 \quad\text{at survival}.
\]
The one-sided tests screen large scores and estimate the energy
remaining after the permitted exceptions. Their respective cost
factors for certifying at least \(a\) and at least \(d-a+1\)
signs of the required type are \(d/(\ell_d J^2)\) and \(aJ^2/\ell_d\).
Detection can test just the latter assertion and declare the other
label on failure. Moment-matched priors concentrated on opposite
power regions give the matching lower bound. Honest confirmation
needs both tests, since failure to confirm one label cannot justify
issuing the other near the boundary (Sections \ref{experiment:tests}--\ref{experiment:priors}).

A filling forces \(k\) particular scores open and a separator forces
\(d-k+1\) particular scores closed. Indeed, decode a path or cut
and set every unconstrained score adversely. Conversely either
list supplies a physical witness (Proposition \ref{pr:decoder}).
Orient the smaller quota \(a\) as favorable. The bottleneck is to
select \(a\) reliable signs when many have size \(h=\lambda/\sqrt d\).
Under a product prior on signs of magnitude proportional to \(h\),
the largest log likelihood ratio from \(N\) rows is of order at most
\(Nh^2+\sqrt{Nh^2\ell_d}\) with high probability. With independent posterior signs, odds of error much larger
than \(1/a\) on every coordinate preclude a reliable list as \(a\)
grows. Choosing the prior odds also covers bounded \(a\).
The maximum must therefore reach order \(H\). Hence \(Nh^2\gtrsim H^2/\ell_d\). Screening at several
thresholds attains this order. A variance change of size
\(\min(w,h)\) can cap the likelihood ratio even at an extreme score,
giving the second term in the selection bound (Lemma \ref{quota:calibration} and
Section \ref{experiment:choice}).

For verification, set every signed mean to
\(b=\lambda/\sqrt{d-a+1}\). For any frozen list, moving one of its
\(a\) required signs just across zero invalidates the witness. For \(N\) fresh rows the
uniform mixture of these changes has limiting chi-squared divergence
\((e^{Nb^2}-1)/a\) from the truth. Thus \(Nb^2\gtrsim H\).
Sampling signs by squared excess and checking them on fresh rows
attains the matching order (Section \ref{experiment:choice}).
\end{proof}

At fixed \(\lambda\) and identity covariance, \(n/A\asymp H^2J^2\)
and \(S/n\asymp\ell_d/H\). The two penalties are \(\ell_d^2\)
and \(\ell_d\) at quota one. At \(k=\lfloor\sqrt d\rfloor\),
specifying the witness costs a fourth power of a logarithm even
though independent verification adds only a constant factor.
Section \ref{experiment:corr} examines dependence at quota one.

\subsection{Isomorphic two-cut image diagrams, different evidence costs}
\label{sec:five}
Can the verification penalty grow when every minimal conflict
is a pair? On one ladder the answer depends on the registered
cycle, even with the observation law and two-cut images fixed.

Orient the edges of a connected ladder from black to white. The cycles are the
perimeters of four consecutive regions \(E,F,C,O\) containing
\(1,1,d,d\) squares, and the outer perimeter. Only the ladder is present at the early cut. At the late cut a gate joins its
square's two white corners to a private sink, one arrow switched.
Region \(E\) has one gate and \(F\) has \(2d\) gates.
Each square of \(C\) and \(O\) has two gates. In the survival state all gates are closed. In a filling
state the sole gate in \(E\) opens, \(F\) opens only gate
\((j,u)\in[d]\times\{0,1\}\), \(C\) opens all except \((j,1-u)\),
and each such index permits every configuration of \(O\)
with at most one gate closed. In \(C,O\)
gates \((i,0),(i,1)\) serve square \(i\).

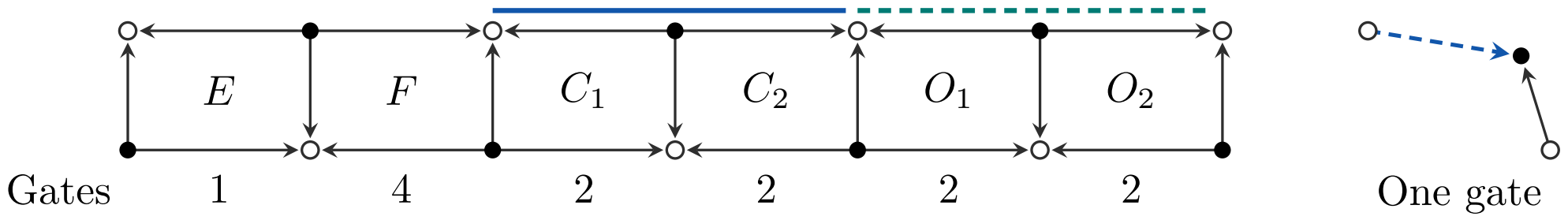
\begin{figure}[!htbp]
\centering
\begin{tikzpicture}[paper diagram,x=1.53cm,shorten >=2.8pt,line width=.62pt,draw=black!82]
\foreach \i in {0,...,6}{
 \pgfmathtruncatemacro{\j}{mod(\i,2)}
 \pgfmathtruncatemacro{\k}{1-\j}
 \draw[->] (\i,\j)--(\i,\k);
 \ifnum\i<6
 \draw[->] (\i,\j)--(\i+1,\j);
 \draw[->] (\i+1,\k)--(\i,\k);
 \fi
}
\foreach \i in {0,...,6}{
 \pgfmathtruncatemacro{\j}{mod(\i,2)}
 \pgfmathtruncatemacro{\k}{1-\j}
 \fill (\i,\j) circle (2pt);
 \draw[fill=white] (\i,\k) circle (2pt);
}
\foreach \i/\n/\g in {0/E/1,1/F/4,2/C_1/2,3/C_2/2,4/O_1/2,5/O_2/2}{
 \node at (\i+.5,.5) {\(\n\)};
 \node[below] at (\i+.5,-.08) {\(\g\)};
}
\draw[focus,very thick] (2,1.17)--(4,1.17);
\draw[route,very thick,densely dashed] (4,1.17)--(6,1.17);
\node[left,font=\small] at (0,-.33) {Gates};
\begin{scope}[xshift=10.4cm]
\draw[marked arc] (0,1)--(.84,.79);
\draw[->] (1,0)--(.84,.79);
\draw[fill=white] (0,1) circle (2pt);
\draw[fill=white] (1,0) circle (2pt);
\fill (.84,.79) circle (2pt);
\node[below,font=\small] at (.5,-.08) {One gate};
\end{scope}
\end{tikzpicture}
\caption{The ladder for \(d=2\). Bars group the squares of \(C\) and
\(O\). Numbers count gates, each with one switched arrow (dashed).
At \((j,u)=(1,0)\) only gate \((1,0)\) opens in \(F\), while all
except \((1,1)\) open in \(C\). The fifth cycle follows the outer perimeter.}
\label{fig:ladder}
\end{figure}
\Needspace{19\baselineskip}

\begin{theorem}[Five cycles on a directed ladder]\label{thm:ladder}
For each admissible switch configuration the five registered
lines have isomorphic two-cut image diagrams.
Observe i.i.d.\ \(N_{6d+1}(\mu,I)\) rows, with each mean \(+a\)
for an open gate and \(-a\) otherwise, \(a>0\) fixed.
Evaluate each cycle separately. For issuance use level \(\alpha\) and
power \(p\) at every state, \(0<\alpha<p<1\). Detection at fixed
positive errors summing to less than one and honest labeling
cost constant order. Put \(T_d=\log(d)/(4a^2)\). For all physical
witnesses over any field, use signed perimeters, with signs given
by traversal relative to the edge orientations. The entry \(1\)
denotes constant order and the other
entries are first-order equivalents as \(d\to\infty\).
\[
\begin{array}{@{}lccccc@{}}
\toprule
\text{Budget}\quad &\quad E\quad &\quad F\quad &\quad C\quad &\quad O\quad &\quad\text{Outer perimeter}\\ \midrule
 n &1 & T_d &1 &1 & T_d\\
 V &1 &1 &1 &2T_d &2T_d\\
 S &1 & T_d & T_d &2T_d &3T_d\\
\bottomrule
\end{array}
\]
For \(C\), let \(N_{\rm disc}(v)\) be the least discovery cap
when verification uses at most \(v\) fresh rows under full-null control.
If \(v_d\) exceeds a sufficiently large constant and
\(v_d/T_d\to\gamma\in[0,\infty)\), then
\[
 \frac{N_{\rm disc}(v_d)}{T_d}\ \longrightarrow\ (1-\gamma)_+,
 \qquad
 \frac{\log M_{\rho,C}^*(v_d)}{\log d}\ \longrightarrow\ (1-\gamma)_+ .
\]
Here \(M_{\rho,C}^*\) is the fractional plan cover cost on the filling states of \(C\) at fixed
\(p<\rho<1\), retaining the full null. The same limit holds for the
minimum number of plans without weights.
\end{theorem}

At a private sink, cancellation of the missing shortcuts and the
sink edges leaves a multiple of the square perimeter. Its top edge
belongs to no other square. Every filling therefore uses a gate
in each enclosed square (Section \ref{experiment:ladder}).
\paragraph*{Where the cost enters.}
Compare \(E\) and \(C\). Both \(n\) and \(V\) stay bounded, yet \(S\)
grows like \(T_d\) only in \(C\). The gate in \(E\) reveals every
label but fills only its own square.
A filling of \(F\) locates its unique open gate, so \(n\) already
pays for search. In \(C\) only one pair contains a closed gate.
Choosing the larger sample mean per pair takes a bounded number of rows,
yet every frozen choice is vulnerable. Although minimal conflicts
are pairs in all three cases, \(d_{\rm VC}=1\) for \(E,F\)
and \(1+\lfloor\log_2d\rfloor\) for \(C\), since \((j,u)\)
requires \(b_j=u\) (Section \ref{experiment:ladder}). Thus \(C\) attains the
\(1+d_{\rm VC}\) order in Theorem~\ref{thm:uniform} with bounded
\(n,V\).
\paragraph*{Why the two stages can each cost a logarithmic factor.}
Under \(Q\) only the \(F\) gates are closed. Each positive state with
\(O\) fully open shifts a disjoint pair by squared norm \(8a^2\).
Below \((1-\eta)T_d\), \(0<\eta<1\), mixing any \(d\) of the \(2d\)
shifts gives total variation \(o(1)\) from the reference experiment
(Section \ref{experiment:ladder}). Mix the \(d\) invalidators \((j,1-b_j)\) of a frozen
word for \(C\) to bound its fresh acceptance under \(Q\) by
\(\alpha+o(1)\). Mixing all states transfers this bound to average
issuance after padding to the cap, even with adaptive stopping.
Conversely, \(\lceil\sqrt{\log d}\rceil\) pilot rows select a valid
word with high probability and \((1+\eta)T_d\) fresh rows locate the exception.

The outer cycle also requires locating the open \(F\) gate before
nomination. Success by \((1-\eta/2)T_d\) is \(o(1)\). At cap
\((3-\eta)T_d\) later nominations leave less than \((2-\eta/2)T_d\).
Closing one chosen \(O\) gate at a time halves the shift energy,
doubling the threshold. Identification and verification attain the
two thresholds up to arbitrarily small relative slack.

\paragraph*{Dividing the budget.}
The lower bound follows from \(N_{\rm disc}(v)+v\ge S\).
With half the first-order budget at each stage, discovery need
only narrow the exceptional index to about \(\sqrt d\) possibilities.
Keep one candidate per square at most, so that one filling fits
the list. The verifier tests for a signal on that list.

Two fillings already cover all filling states of \(C\).
One uses gate zero throughout and the other gate one throughout. Yet at
a verification cap of \(T_d/2\) (rounded up) one test can cover at most
\(d^{1/2+o(1)}\) of the \(2d\) indices with \(O\) fully open.
On a larger list the signal mixture and a mixture of invalidators
both approach \(Q\). Thus \(d^{1/2+o(1)}\) plans are needed even
though two fillings suffice (Section \ref{experiment:ladder}).

\section{Selecting verifiable witnesses}\label{sec:prices}

A witness that is easy to verify can be costly to find. We use its
failure conditions to guide selection, starting with arbitrary
loopless digraphs and deriving additive cut costs in Section 5.4.
The Supplement opens with a proof guide and a table of model assumptions.

\subsection{Verification of a fixed report}

If \(I_o\) is empty, simply accept the report without using a row.
In Figure~\ref{fig:lemon} losing a required spoke or adding a forbidden chord
suffices for failure. In Section 5.4 both legs of a pair must open,
and several pairs can share a leg.

Suppose the complete rows are independent with law \(N_d(\theta,R)\) and known
correlation matrix \(R\) and mean space
\(\Theta=\prod_{i=1}^d\Theta_i\). The exact invalidity set
of a fixed report is a nonempty finite union of coordinate
clauses \(C_a\) with at most \(r\) one-sided requirements each.
Intersect the requirements
within each coordinate, retain the tightest wall in each
orientation, and discard clauses that are empty in \(\Theta\).
Keep the declared strict or weak physical inequalities when
determining validity. For a threshold inequality (a wall) \(\ell\), let \(i(\ell)\) be
its coordinate, \(s_\ell\) its outward sign and \(b_\ell\)
its physical threshold. Write the requirement as
\(s_\ell(\nu-b_\ell)\triangleleft_\ell0\), with
\(\triangleleft_\ell\) equal to \(<\) or \(\le\). Its
attainable endpoint in signed coordinates is
\[
 b_\ell^\Theta=\sup\{s_\ell\nu:\nu\in\Theta_{i(\ell)},
               \ s_\ell(\nu-b_\ell)\triangleleft_\ell0\}.
\]
Call a wall \emph{failed} if its inequality is false at the
true mean \(\theta\). Its effective gap is
\(h_\ell=s_\ell\theta_{i(\ell)}-b_\ell^\Theta\ge0\).
For interval factors this is the distance to the threshold.
A failed wall
can rule out a clause when it has the same coordinate and
outward sign as one of that clause's failed walls, and a
gap no greater than that of the clause wall. Let \(G_a(\theta)\)
collect these walls. Sum over failed walls only. For \(u\ge0\) put
\[
 H_\theta(u)=\min_{x\ge0}\left\{
    \sum_{\ell} e^{-u h_\ell^2}x_\ell:
    \sum_{\ell\in G_a(\theta)}x_\ell\ge1\ \text{for every }a
                        \right\}.
\]

\Needspace{6\baselineskip}
\begin{theorem}[Verification cost of a fixed report]\label{thm:weighted}
For \(0<\alpha<p<1\) and a nonempty set \(K\) of valid
means, define
\[
 z=\max\{0,\Phi^{-1}(1-\alpha/r)\},\quad
 \gamma=(1-p)e^{-z^2/2}/r.
\]
Set \(u_{\theta,p}(o)=\inf\{u\ge0:H_\theta(u)\le\gamma\}\),
with \(\inf\varnothing=+\infty\), and \(U=\sup_{\theta\in K}u_{\theta,p}(o)\).
The verification cap at level \(\alpha\) on the full null and power
\(p\) on \(K\) is at most \(\max\{1,\lceil4U\rceil\}\).
If \(R\succeq\kappa I\) for \(\kappa>0\), every level-\(\alpha\)
verifier with power \(p\) at \(\theta\) needs a cap of at least
\(\max\{1,c\kappa u_{\theta,p}(o)\}\), where
\(c=\min\{1/(2r),\gamma(p-\alpha)^2/(2r)\}\).
Taking the supremum gives the lower bound with \(U\) for uniform
power. This includes randomized verifiers with bounded stopping.
\end{theorem}

The verifier rejects a clause when the data contradict at least
one requirement and issues the report when every feasible clause
is rejected. It uses the known endpoints. The fractional cover
bounds its power at the true mean. For the lower bound, the product
structure lets us approach each strict endpoint while satisfying
the entire clause. Mixing these actual invalidating laws and using
the spectral bound gives the comparison with independent scores.

\begin{corollary}[Local failures on arbitrary directed graphs]\label{cor:fourarcs}
Consider regular path homology in degree one on any finite
loopless digraph. Each arrow is determined at a given level by
one coordinate threshold. Fix a cycle \(z\) in ambient coordinates
and a cochain \(c\) with \(c(z)=1\). Require formation at the first
level, \(c(B_t)=0\) at the second, and presence of any prescribed
support arrows. If each formation or support failure is the absence
of one required arrow, the exact invalidity set is a union of clauses
of width at most four. In the experiment of
Theorem~\ref{thm:weighted} one may therefore use \(r=4\).
Four is sharp for ambient cochains. Requiring the entire support
reduces the sharp width to three.

\end{corollary}
\begin{proof}
A nonzero evaluation on a boundary is detected on a backtrack,
a triangle or the difference of two length-two paths with the same
endpoints. For a missing shortcut the path coefficients at its
endpoints must sum to zero, so pairwise differences span the
admissible combinations. Recording the arrows of each generator
with nonzero evaluation gives the clauses.

With full support required, each such generator contains a support
arrow. Omit it from the clause since its absence already implies failure.
For sharpness, add two paths \(a\to b\to d,\ a\to c\to d\) without
a shortcut to a disjoint fixed bi-fan \(z\). Put weight one on
\([a,b]\) and on a single positive edge of \(z\). Failure requires all
four path edges for the ambient rule, or the three others if \([a,b]\)
is fixed present. No shorter clause forces either all-open mask.

\end{proof}

\paragraph*{Measuring one relationship at a time.}
The same failure clauses guide data collection when an investigator
can choose which coordinate to measure next. Suppose each independent
\(N(\theta_i,1)\) reading costs \(c_i>0\). At a valid mean, select
failed walls meeting every \(G_a(\theta)\), paying
\(c_{i(\ell)}\max\{1,h_\ell^{-2}\}\) per selected wall.
Let \(W_o\) be the supremum over \(K\) of this minimum cost.
Fix the clause width. If the positive gaps of each wall lie
in a known interval \([a_\ell,2a_\ell]\), \(a_\ell>0\), the
optimal adaptive budget has order \(W_o\).
For unknown scales the sharp worst-case
multiplier is \(1+\log(1+\log d)\).
For a single filling, adaptive and predetermined counts can then
cost orders \(d(1+\log(1+\log d))\) and \(d^2\), respectively
(Theorem \ref{th:active} in Section \ref{sec:active}).

\subsection{Finding a report within a verification budget}
Return to complete rows. Theorem~\ref{thm:law} groups states sharing a report and a test.
Here the same test works at all valid means where the verification
scale of the report is at most \(u\).

\Needspace{11\baselineskip}
\begin{proposition}[Nomination and verification budgets]\label{prop:nominate}
In the product-mean Gaussian experiment of Theorem~\ref{thm:weighted}
with \(R\succeq\kappa I\) for fixed \(\kappa>0\), take a countable report menu with nonempty
exact invalidity sets given by finite clause lists of width at most
\(r\). Fix \(0<\alpha<p<1\), a nonempty power region \(K\)
and \(q\in(0,1)\). Write \(u_\theta(o)=u_{\theta,(1+p)/2}(o)\)
for a valid report, and \(u_\theta(o)=+\infty\) otherwise.
Write \(N_{\rm nom}(u,q)\) for the least number of discovery
rows to nominate a report with \(u_\theta(o)\le u\) with probability
at least \(q\) uniformly on \(K\). The minimum deterministic
cap for conditional full-null level \(\alpha\) and correct issuance
probability at least \(p\) satisfies
\[
 S\asymp_{\alpha,p,q,r,\kappa}\inf_{u>0}\{1+u+N_{\rm nom}(u,q)\}.
\]
The lower bound allows randomized bounded stopping.
\end{proposition}

\begin{proof}[Argument for the two bounds]
With \(v\) rows left, success is at most \(p_0=(p+\alpha)/2\)
unless \(u_\theta(o)\le Cv\). Padding to the cap therefore gives
a nomination rule succeeding with probability at least
\((p-p_0)/(1-p_0)\). Conversely, repeat discovery at scale \(u\),
screen by acceptance frequencies on additional blocks and check the
winner independently. Section \ref{verification:menu} accounts for screening at any fixed \(q\).
\end{proof}

For certain networks every candidate cochain can be replaced by a cut without losing validity.
\subsection{From a separating cochain to a cut}\label{sec:incidence}
For two sources \(p_1,p_2\) and distinct middle terminals \(v_-,v_+\),
write \(d_x=[p_1,x]-[p_2,x]\). A cut contains \(v_-\) and excludes \(v_+\).

\begin{lemma}[Common sinks and terminal cuts]\label{lem:common}
In a three-layer digraph the early arrows are all arrows from
two sources \(p_1,p_2\) to the middle vertices. The remaining arrows, added at the late level, run from arbitrary subsets of the middle vertices to sinks. Register \(z=d_{v_-}-d_{v_+}\), and allow all physical cochains,
including those with late coefficients. A valid witness satisfies
\(c(z)=1\), annihilates the late boundary space and, if required,
has its support present. Join two middle vertices in an undirected
graph if they point to a common sink.
Then \(z\) survives exactly when the terminals are disconnected.
For every cochain \(c\) normalized by \(c(z)=1\), the cut
\[
 A(c)=\{x:c(d_x)=c(d_{v_-})\}
\]
gives a cochain \(c_{A(c)}\) with \(I_{c_{A(c)}}\subseteq I_c\).
Here \(c_A\) puts coefficient one on \([p_1,x]\) for \(x\in A\)
and zero elsewhere.
\end{lemma}
\begin{proof}
For two incoming arrows from \(x,y\) to \(w\), the chain
\[
 [p_1,x,w]-[p_2,x,w]-[p_1,y,w]+[p_2,y,w]
\]
has boundary \(d_x-d_y\). These boundaries telescope along
any path between the terminals. Conversely, when a cut has no
crossing pair, every sink receives arrows from just one side
if it receives any. At each source the missing shortcut to that
sink forces the two-path coefficients to sum to zero. Thus \(c_A\)
annihilates the whole boundary space and evaluates to one on \(z\).
For \(A(c)\), each crossing pair gives a boundary \(d_x-d_y\)
on which \(c\) is nonzero. This proves the inclusion.
\end{proof}

\subsection{Choosing a cochain by a weighted cut}
Section \ref{verification:cuts} gives a boundary criterion for the same reduction
and allows arbitrary arrows among receivers in a second family.
Additive cut costs arise from the following incidence structure.
Take a finite loopless undirected multigraph on the original middle
vertices with terminals \(v_-,v_+\). Label the ends of each
edge \(e\) as \(u_e,v_e\) in either order. In the digraph of
Lemma~\ref{lem:common} represent \(e\) by a shared entrance
arc (the gateway \(g_e\)) and a nonempty set \(P_e\) of private
arcs as follows.

For each \(i\in P_e\) add a middle vertex \(m_i\), with the
two early arrows, and a private sink receiving permanent late
arrows from \(v_e\) and \(m_i\). A separate sink \(w_e\) receives
\(u_e\to w_e\) and all \(m_i\to w_e\), the gateway and private
arcs respectively. These are all late arrows. Each variable arc
uses its own coordinate and opens at \(\mu_i\le0\).
The permanent pairs identify \(d_{m_i}\) with \(d_{v_e}\) modulo
boundaries. Thus \(e\) connects its endpoints precisely when the
gateway and at least one private arc are open.

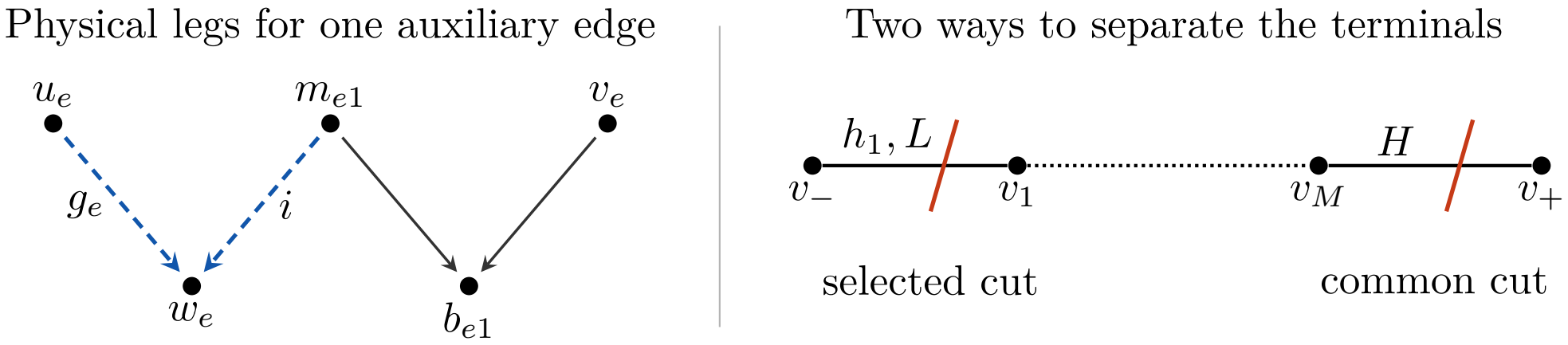
\begin{figure}[!htbp]
\centering
\begin{tikzpicture}[paper diagram,
 dot/.style={network dot},
 permanent/.style={base arc,shorten >=2pt,shorten <=2pt},
 scored/.style={marked arc,shorten >=2pt,shorten <=2pt}]
\node[font=\small] at (2.3,2.15) {Physical legs for one auxiliary edge};
\foreach \n/\x/\y/\lab in {u/0/1.35/u_e,v/4.6/1.35/v_e,m/2.3/1.35/m_{e1},w/1.15/0/w_e,b/3.45/0/b_{e1}}{
  \node[dot] (\n) at (\x,\y) {};
  \ifdim\y pt>0pt \node[above] at (\n) {\(\lab\)};
  \else \node[below] at (\n) {\(\lab\)};\fi}
\draw[scored] (u)--node[midway,left] {\(g_e\)}(w);
\draw[scored] (m)--node[midway,right] {\(i\)}(w);
\draw[permanent] (m)--(b);
\draw[permanent] (v)--(b);
\draw[black!30] (5.53,-.34)--(5.53,2.16);
\node[font=\small] at (9.3,2.15) {Two ways to separate the terminals};
\foreach \x/\n/\lab in {6.3/s/v_-,8/a/v_1,10.5/b/v_M,12.35/t/v_+}{
 \node[dot] (\n) at (\x,1) {};
 \node[below] at (\n) {\(\lab\)};}
\draw[thick] (s)--node[above,inner sep=2pt,pos=.35] {\(h_1,L\)}(a);
\draw[densely dotted,thick] (a)--(b);
\draw[thick] (b)--node[above,inner sep=2pt,pos=.33] {\(H\)}(t);
\draw[accent,line width=1pt] (7.28,.62)--(7.50,1.38);
\draw[accent,line width=1pt] (11.56,.62)--(11.78,1.38);
\node[font=\small] at (7.28,.05) {selected cut};
\node[font=\small] at (11.46,.05) {common cut};
\end{tikzpicture}
\caption{Left, one private leg \(i\). Each middle vertex also receives
both early arrows, omitted here. The dashed legs must open together
to connect the endpoints. Right, the series network of
Section~\ref{sec:budget}. The first \(M\) edges each have
one selector \(h_j\) and \(L\) protected legs. The last edge has
\(H\) protected legs and gives a common cut.}
\label{fig:cuts}
\end{figure}

For a cut of the original middle vertices put every \(m_i\) on
the side of \(v_e\). A crossing edge invalidates this cochain exactly
when it connects its endpoints. Lemma~\ref{lem:common} gives the
converse for every cochain valid at some state, since the permanent
pairs force this placement.
\Needspace{6\baselineskip}
\begin{theorem}[Optimal cut and independent verification]\label{thm:cut}
In the preceding construction assume the all-open multigraph
connects its terminals. Take independent complete Gaussian records
with product mean space, known covariance and correlation matrix
\(R\succeq\kappa I\), \(\kappa>0\). Each variable coordinate has \(\sigma_i>0\) and
admits an open value in its factor.
Put \(a_i=\sup(\Theta_i\cap(-\infty,0])\) on the unstandardized
scale. At a valid mean put \(h_i=(\mu_i-a_i)_+/\sigma_i\).
The procedure uses these known endpoints. For \(u\ge0\), define
\[
 C_e(\mu,u)=\min\!\left\{e^{-u h_{g_e}^2},
                              \sum_{i\in P_e}e^{-u h_i^2}\right\},
 \qquad
 H_\mu^*(u)=\min_A\sum_{e\in\partial A} C_e(\mu,u).
\]
At a mean where the cycle survives, the best independent verification
cap over all admissible cochains is of order \(1+\inf\{u:H_\mu^*(u)\le\gamma\}\),
with the threshold at width two. Each evaluation of \(H_\mu^*\)
is one weighted minimum cut. If a known \(U>0\) satisfies
\(H_\mu^*(U)\le\gamma/2\) uniformly on the power region at a
fixed verification power target \(p<p_V<1\), a conservative discovery
estimate followed by a minimum cut and independent verification uses
at most
\[
 \left\lceil\frac{32U}{\log(1/\gamma)}
                         \log\frac{2d}{\eta}\right\rceil+
      \max\{1,\lceil16U\rceil\}
\]
rows, where \(0<\eta\le 1-p/p_V\) and \(d\) is the full
record dimension. Here the threshold \(\gamma\) for the
split rule uses \(p_V\).
\end{theorem}

For one crossing edge, give its gateway fractional weight \(x\).
Each private leg then needs at least \(1-x\). The objective is affine
on \([0,1]\), so an endpoint suffices. Open coordinates cost one, so cuts below one use only closed coordinates. Disjoint coordinates let
us add these costs across edges. Section \ref{verification:cuts} gives the
corresponding covering bound for shared coordinates.
Section \ref{sec:inc} shows that two networks with the same counts of minimal
supports by size and the same field multiplicities can differ by a
logarithmic factor in total cost. What matters there is how many
long routes can remain intact after all short routes are cut.

\subsection{Discovery and verification of a low-cost cut}\label{sec:budget}
Theorem~\ref{thm:cut} prices a cut at a given mean and known
covariance. We now allow the mean and covariance to vary. A common
cut can avoid the cost of search.
Let \(B_L\) and \(B_H\) denote low and high verification scales.
Under the assumptions of Proposition~\ref{prop:nominate}, suppose a common witness costs \(O(B_H)\).
At each state requiring power, some witnesses cost \(\asymp B_L\) and all
others cost \(\gtrsim B_H\). If \(d_L(q)\) is the least cap for
finding one of the former with probability \(q\) uniformly, then
the proposition gives total cost
\(\asymp 1+\min\{B_H,B_L+d_L(q)\}\).

Each independent Gaussian record measures all scores in the construction of Theorem~\ref{thm:cut}.
Partition the private legs into selectors \(h_1,\ldots,h_M\),
two protected sets \(E_L,E_H\) and any remaining legs. A positive mean closes a leg, so a
positive selector can protect a cut. For fixed \(C_0\ge1\) and integers
\(L,H\ge2\) impose two conditions.

\emph{Condition I (available cuts).} For each \(j\) a cut crosses only \(h_j\)
and at most \(C_0L\) legs of \(E_L\) among private legs.
One common cut crosses at most \(C_0H\) private legs, all in \(E_H\).

\emph{Condition II (all cuts).} Every terminal cut crosses at least \(H\) legs of
\(E_H\), or a selector and at least \(L\) legs of \(E_L\).

In the full mean box \([-b,b]^d\), require power when all gateways
are open, \(\mu_i\ge\lambda\) on \(E_L\), \(\mu_i\ge\varepsilon\)
on \(E_H\), and all selector magnitudes are at least \(\rho\)
with at least \(k\) positive. Take \(0<\lambda,\varepsilon,\rho<b\)
and \(1\le k\le M\).

\Needspace{6\baselineskip}
\begin{theorem}[Matching discovery and verification on terminal hosts]
\label{thm:growing}
Under Conditions I and II and the preceding mean and power restrictions, set \(\ell=\log(eM)\), \(R_k=\log(M/k)\),
\(B_H=\varepsilon^{-2}\log(eH)\) and
\(B_L=\lambda^{-2}\log(eL)+\rho^{-2}\).
For independent verification under full-null conditional control,
fix \(0<\alpha<p<1\). At every mean allow all covariances
\(\kappa I\preceq\Sigma\preceq2I\) with selector variances in
\([1,1+w]\), for fixed \(0<\kappa\le1\) and \(0\le w\le1\).
Among rules satisfying the measurable cut condition of
Lemma~\ref{lem:cut}, the optimal total cap has order
\[
 1+\min\{B_H,B_L+B_{\rm sel}(w)\},\qquad
 B_{\rm sel}(w)=\rho^{-2}\max\{R_k^2/\ell,\ R_k\min(w,\rho)\}.
\]
For known selector variances and fixed positive
spectral bounds, use \(B_{\rm sel}(0)\) even with unknown correlations.
The lower bounds allow randomized discovery and bounded stopping
within this class.
\end{theorem}

\paragraph*{Why search costs enter.}
With all gateways open, moving a required score to zero invalidates
the cochain (Lemma~\ref{lem:common}). Below order \(B_H\), discovery
must find a cheap cut with order \(B_L\) rows left. This reduces search
to selecting a positive coordinate. Alternatively, verify the common cut
(Section \ref{verification:hosts}).

For \(k/M\le\gamma_0<q\), selection costs order \(1+B_{\rm sel}(w)\).
At known variance take the maximum. For \(0<w\le\rho\), screen at most
\(\lceil\exp(A R_k/w)\rceil\) random coordinates for large fixed \(A\)
to limit variance effects. Above \(\rho\) use column directions
(Section \ref{verification:selector}). Conversely, for \(\Delta=\min(w,\rho)>0\), the log
likelihood ratio of \(N(\rho,1)\) to \(N(-\rho,1+\Delta)\) is at most
\(5\rho^2/(2\Delta)\). Prior log odds of order \(R_k\) thus require
order \(R_k\Delta/\rho^2\) rows. At positive density, \(B_L\) covers
a bounded list.
\paragraph*{Two effects of variance calibration.}
In a series of \(M+1\) edges, each with its own gateway, give
edge \(j\le M\) selector \(h_j\) and \(L\) low legs, and the last
edge \(H\) high legs. Single-edge cuts and the need to cross
at least one edge give both conditions with \(C_0=1\).
Fix \(L,H,\lambda,\rho\). For
\(k=\lfloor M\exp(-\ell^{3/4})\rfloor\),
\(\varepsilon=\ell^{-5/16}\) in the covariance band above,
widths \(0,\ell^{-3/16},1\) give orders
\(\ell^{1/2},\ell^{9/16},\ell^{5/8}\).
A width of order \(\ell^{-1/4}\) first changes the leading
search cost. The preferred witness changes at a larger scale.
For the same class of rules and fixed \(c>0\), at \(w=c\ell^{-1/8}\),
\[
 S/\ell^{5/8}\longrightarrow \min\{c/(2\rho^2),2c_H^2\}.
\]
Here \(c_H\) is the least shift \(t\) permitting level \(\alpha\)
on \(\min_i\theta_i\le0\) and power \(p\) on \(\min_i\theta_i\ge t\)
from one \(N_H(\theta,I)\) draw. The two terms correspond to searching
for a cut and verifying the common cut, respectively (Section \ref{verification:switch}).

\subsection{When discovery fits within the verification budget}\label{sec:absorb}

In Theorem~\ref{thm:growing} few selectors can be useful.
We now change the graph family, use independent unit-variance scores
and require separation from the opposite label on both sides.
These conditions let us find a path or cut within the oracle order.

Consider any finite simple undirected graph \(\mathcal G\) with two distinct
terminals connected in \(\mathcal G\). A record supplies independent
\(N(\theta_e,1)\) scores on all edges, with
\(\theta\in(-\tau,\tau)^{E(\mathcal G)}\). An edge opens at \(\theta_e\ge0\).
A connection can be proved by an open path and a disconnection by
a closed cut. Both witnesses have explicit realizations in a directed
network. Orient the graph acyclically, representing each edge by
one optional arrow. Give each vertex two
fixed late arrows to the same pair of sinks. At each terminal add
a private source pointing to that terminal and both sinks at the
early cut. Register the sum of the four source-to-sink arrows over
\(\Ftwo\). Each open edge identifies the spoke sums at its ends
modulo boundaries. Conversely every filling contains a terminal
path among its used edges and every separator induces a closed
cut by evaluating the spoke sums (Section \ref{sec:route}).

Let \(b=+\) denote connection and \(b=-\) disconnection. Write
\(\mathcal W_+\) for simple terminal paths and \(\mathcal W_-\)
for inclusion-minimal terminal cuts. At a truth with label \(b\)
write \(g_e=(b\theta_e)_+\), interpreting signs as numbers.
Require power on both sides at distance at least
\(0<\lambda<\tau\) from the opposite label. Equivalently,
\[
 \min_{T\in\mathcal W_{-b}}\sum_{e\in T} g_e^2\ge\lambda^2.
\]
For a witness \(W\) order its margins increasingly as \(g_{W,(j)}\).
Let \(K_b\) contain the means of label \(b\) meeting this distance requirement. Define the worst-case oracle verification scale by
\[
 V_\lambda=\sup_{b,\,\theta\in K_b}
 \min_{W\in\mathcal W_b}\max_{1\le j\le |W|}
       \frac{\log(1+j)}{g_{W,(j)}^2},
\]
with zero denominators giving infinity.

\begin{theorem}[Discovery on two-terminal networks]\label{th:absorb}
For the simple undirected network, directed realization and two-sided power regions above, the optimal total cap
for discovery and independent full-null verification satisfies
\[
 S\asymp_{\alpha,p}1+V_\lambda.
\]
The lower order applies to the verification cap alone even with arbitrary
finite discovery. The constants are uniform over \(\mathcal G,\tau,\lambda\).
All explicit fillings and separators of the directed realization
are allowed.
\end{theorem}

\begin{proof}[Proof outline]
Take a state where even the best witness costs at least \(V_\lambda/2\).
After any valid nomination, mix changes of one sign among the
\(j\) weakest edges of the decoded path or cut. For \(N\) fresh rows
the limiting chi-squared divergence is at most
\((\exp(Ng_{W,(j)}^2)-1)/j\). Maximizing the resulting lower bound
over \(j\) gives the verification cost even if discovery knows the state.

The difficulty in the upper bound is to find a cheap witness without
estimating every sign accurately. Fix the true side \(b\) for the
moment. Give edge \(e\) capacity \(c_e=\min(1,g_e^2/\lambda^2)\).
Every opposing witness has capacity at least one. For \(q\) a large
constant times \(\lambda^2 V_\lambda\), fractional packing duality
then gives weights of total mass \(1/2\) on witnesses satisfying
\(\sum_{e\in W}\exp(-qc_e)\le1/4\). The mass using edge \(e\)
is at most \(c_e\exp(qc_e)\). This is an existence argument.
The procedure has access only to estimated margins.

Use \(\lceil h\rceil\) discovery rows, with \(h=C V_\lambda\).
For their means \(Y_e\), put
\[
 \widehat c_e=(bY_e)_+^2/\lambda^2,\qquad
 d_e=(h\lambda^2)^{-1}+\widehat c_e\exp(8q\widehat c_e).
\]
Use \(d_e\) as conductance for paths and resistance for cuts.
Retain for the proof those packed witnesses with
\(\widehat c_e\ge c_e/4\) on every edge. Gaussian tails give retained
mass \(B\ge1/4\) with high probability for large \(C\).
The retained loads \(b_e\) satisfy
\(\sum_e b_e^2/d_e\le4\sum_e b_e e^{-qc_e}\le B\).
Dividing the weights by \(B\) gives a unit flow along paths or a unit
voltage by averaging source-shore indicators. Either has energy at
most \(1/B\le4\). The rule abstains if the minimum energy exceeds four.

Sample a downhill path by current, or a cut at a uniform voltage
level. Write \(M\) for the maximum size of an opposing minimal
witness. The key estimate, with zero loss on abstention, is
\[
 E_\theta\sum_{e\in W}\exp(-h g_e^2)
       \ \lesssim\ M/(h\lambda^2),\qquad M\log 2\le\lambda^2 V_\lambda .
\]
Indeed, on passing the threshold the edge inclusion probabilities
are bounded by a constant times \(d_e Z_e\), where \(Z_e\) is the
absolute drop under unit voltage for paths or the current magnitude under unit flow
for cuts. Energy minimization makes \(Z_e\) nonincreasing in \(d_e\).
Conditioning on the other independent scores therefore gives
\(E(d_eZ_e)\le E(d_e)E(Z_e)\).
Now \(e^{-h g_e^2}E(d_e)\lesssim1/(h\lambda^2)\) by a Gaussian
moment bound. Summing uses \(\sum_e Z_e\le M\), since voltage
drops average over level cuts and unit currents over paths.

For large \(C\), with high probability the loss is below \(1/2\).
Then \(j\exp(-h g_{W,(j)}^2)\le1/2\) for every \(j\), precisely
the margin control needed for fresh one-sided tests. The same
discovery rows identify the side by empirical connectivity,
since a single oracle witness retains all its signs with high
probability. A union bound combines these events (Section \ref{sec:route}).
\end{proof}

\paragraph*{Choosing the budget from the graph.}
Supply an upper bound \(U\ge V_\lambda\). Discovery and verification
each use \(O_{\alpha,p}(1+U)\) rows. A constant-factor upper bound
therefore suffices to attain the minimax order. We can compute one
before seeing any scores. Write \(m_E=|E(\mathcal G)|\).
For each sign \(b\) assign a nonnegative integer \(k_e\) to each edge and put
\[
 H_b=\max_k\left\{\min_{T\in\mathcal W_{-b}}\sum_{e\in T}k_e:
        \min_{W\in\mathcal W_b}\sum_{e\in W}2^{-k_e}\ge\tfrac14\right\}.
\]
Large integers protect against an opposing witness but reduce the
weight available on each desired witness. The two minima are a
shortest path and a minimum cut, in opposite order for the two signs.

\begin{corollary}[Computing the verification scale]\label{cor:verification-scale}
In the definition of \(H_b\), one may restrict each \(k_e\) to
\(\{0,\ldots,2m_E\}\). The input
\[
 U_*=\lambda^{-2}(\log 2)\max\{H_+,H_-\}
 \quad\text{satisfies}\quad V_\lambda\le U_*\le 3V_\lambda .
\]
Given a two-terminal series--parallel decomposition, \(U_*\) requires
\(O(m_E^2)\) additions and comparisons of integers of \(O(m_E)\) bits,
apart from the final scaling.
\end{corollary}
\begin{proof}[Proof idea]
Rounding the normalized squared margins up to integers at the
appropriate scale leaves at least \(1/4\) in dyadic weight on each witness.
Conversely, scaling an integer assignment by its minimum opposing
sum produces feasible squared margins. The ordered margins of an
inexpensive witness then bound its dyadic sum. Section \ref{sec:route} proves
the inequalities and gives the recursion.
\end{proof}

\paragraph*{From scores to a report.}
Compute \(U_*\) once (Section \ref{sec:route}), or use \(2m_E(\log 2)/\lambda^2\).
Replace \(V_\lambda\) by this upper bound in \(q,h\).
Given the scores, nomination takes one linear solve and a traversal.
Dense elimination uses \(O(|V(\mathcal G)|^3)\) arithmetic operations
and sampling takes linear time in the graph size. These costs exclude
computing \(U_*\) and controlling numerical precision. Freeze the
resulting witness and require every one-sided test to pass on fresh rows.

For \(m\) internally disjoint routes of length \(L\ge2\) alone the order is
\(1+\lambda^{-2}\max\{m\log(1+L),L\log(1+m)\}\).
Some open path has squared margins at least \(\lambda^2/m\) on the
connection power region. On the opposite region each route supplies a
closed edge with squared margin at least \(\lambda^2/L\).
Equal spreads attain the worst costs. For \(m=L\),
\(m_E=L^2\) and \(V_\lambda=L\log(1+L)/\lambda^2\).
The ratio of \(2m_E(\log 2)/\lambda^2\) to \(V_\lambda\) is
\(2L\log 2/\log(1+L)\). At \(L=16\) it is about \(7.83\), whereas \(H_+=H_-=96\) gives \(U_*/V_\lambda\simeq1.47\).

\section{Evidence in observed networks}\label{sec:studies}

In Figure~\ref{fig:rih}, two fillings through RIH establish that
\(D,E\) bound. Two cochains after deletion, evaluating on
\(D,E\) as the rows of the identity matrix, certify that their
classes have become independent. How many records would we need
to verify all four witnesses on a network estimated from data?

\begin{corollary}[Joint verification]\label{cor:joint}
Fix \(k\ge1\) report menus in a common i.i.d.\ experiment with the
same parameter space, power region \(K\) and risks \((\alpha,p)\).
Use their full product with the product \(\sigma\)-algebra and
require every component to be valid. Order the individual full-null
split caps as \(S_{(1)}\ge\cdots\ge S_{(k)}\). For the lower bound
only, assume that at each parameter the set of valid reports in each
component is measurable in its report space. Then
\[
 S_{(1)}\le S_{\rm joint}\le
 C_{\alpha,p}\max_{1\le j\le k} S_{(j)}\log(ej).
\]
For any \(t_1\ge\cdots\ge t_k\ge1\), both orders occur with
\(S_{(j)}\asymp_{\alpha,p}t_j\) on bi-fans sharing one intermediary.
\end{corollary}

For the lower bound, project onto one component and keep the joint
test. For the upper bound, repetition and screening in \(O_{\alpha,p}(\log(ej))\)
blocks reduce the miss probability for component \(j\) to at most
\((1-p)/[j(j+1)]\). All components share two independent samples,
one per stage. A union bound controls misses. Any invalid component controls
the joint level. In Section~\ref{sec:jointcost} one Gaussian score
makes the hardest check sufficient, whereas independent scores force
the logarithm by mixing single failures among the first \(j\) checks.

The two applications below separate the roles of the data and the
graph. In the brain network we can hold the graph fixed and compute
how many records each witness needs. In the connectomes we can ask
which witnesses different graphs share before we specify a sampling law.

\subsection{A change of witness can force a census}\label{sec:brain}

The vertices \(p,q,a,b,c\) in Figure~\ref{fig:lemon} are Schaefer-200
parcels \(68,156,98,33,168\) (zero-based) in the released matrices
\cite{babayan-lemon,mondal-node,yadav-aging}. Placing \(p,q\) first
makes the budgets invariant to ordering within roles (Proposition \ref{pr:finite}
and Section \ref{sec:le}). This ordering sets the edge directions
for the analysis without implying a direction of neural signaling.
We take the roles, cycles and thresholds of \(20\%\) and \(40\%\)
as fixed inputs. We evaluate the survival report, nomination rule
and \(28\%\) budget comparison retrospectively. Power is conditional
on discovery and averages over draws from the residual frame.

Put \(d_u=[p,u]+[q,u]\) over \(\Ftwo\). Require both \(d_a+d_b\)
and \(d_a+d_c\) to form and certify survival of \(z_b=d_a+d_b\).
The six edges from \(p,q\) to \(a,b,c\) are the spokes.
The two maximal validity domains require the six spokes and forbid
\(pq,ab\). The cochain \([p,a]^*\) additionally forbids \(ac\),
and \([p,b]^*\) forbids \(bc\). Indeed \(pq\) or \(ab\) fills \(z_b\).
A receiver chord \(uv\) gives
\(\partial([p,u,v]+[q,u,v])=d_u+d_v\).
A common cochain for the two single-chord graphs would annihilate
both \(d_a+d_c\) and \(d_b+d_c\), hence also \(z_b\).

These are the two cuts separating \(a,b\) among three receivers
(Section \ref{verification:cuts}). Sample uniformly without replacement from the 101
remaining participants. Code presence on spokes and absence on
\(pq,ab,ac,bc\) as one. Each cochain constrains nine totals.
Allow randomized tests whose acceptance probability depends only
on the multiset of rows and is nondecreasing in all ten bits,
including the unused chord. At level \(1/40\) on every invalid
completion and power \(4/5\) at the released frame, the minimum caps
are 27 for \([p,a]^*\) and 101 for \([p,b]^*\).
\paragraph*{Why the last participant matters.}
The \(bc\) column has 71 residual absences against a null limit
of 70. Set all other columns to their most favorable values.
Monotonicity cannot decrease power and preserves this null. With 100
draws, anonymity reduces the comparison to counts 71 and 70.
The first occurs only at the power point, with probability \(30/101\).
The second has probabilities \(71/101\) and \(31/101\), respectively.
Thus power is at most
\[
 30/101+(71/101)\cdot101/(40\cdot31)<0.355.
\]
Uniform subsampling excludes every smaller cap. For \(ac\) the
totals are 86 and 65. The same bound gives power below \(0.786\)
at 26. At 27, requiring nine one-sided hypergeometric tests to
pass with a common randomizer at ties gives power above \(0.824\)
by summing their miss probabilities (Section \ref{sec:le}).

\paragraph*{The same graph at a second threshold.}
Choosing the cochain with fewer discovery marks on its extra forbidden chord gives \([p,a]^*\) because \(ac\) has seven discovery marks
against twelve for \(bc\). At \(40\%\) both lie well below threshold.
The limiting spoke \(pc\), with \(29+47=76\) marks, lies outside
\(z_b\) but both reports need it for \(d_a+d_c\).
\begin{center}
\begin{tabular}{@{}lccc@{}}
\toprule
Prevalence & Required count & \multicolumn{2}{c}{Minimum additional draws}\\
\cmidrule(l){3-4}
threshold & among 153 & \([p,a]^*\) & \([p,b]^*\)\\
\midrule
28\% &43&27&101\\
40\% &62&50&50\\
\bottomrule
\end{tabular}
\end{center}
Raising the threshold from \(28\%\) to \(40\%\) changes none of
the ten edge decisions. It changes which decision is hardest to
verify. At \(28\%\) the count for \(bc\) is one short of inclusion.
At \(40\%\) the two reports face the same constraint on \(pc\).
The \(40\%\) rules use observed joint counts of three marks
(Section~\ref{sec:le}). Both rows of the table evaluate power at
the released counts.

\paragraph*{Planning from the discovery sample.}
How many of the 101 remaining records should we reserve before
we know their totals? For the fixed panel, treat the 52 discovery
records as a simple random sample. Inverting ten hypergeometric
tails gives simultaneous \(95\%\) lower bounds on the favorable
counts among the remaining 101. At \(28\%\) the lower bound for
absences of \(ac\) is 67 against a null limit of 65. For \(bc\)
the corresponding numbers are 56 and 70. Only the first cochain
clears all nine limits.

For this cochain, achieving power \(0.8\) at the released totals
takes 27 draws. Requiring that power throughout the count region
supported by the discovery sample takes 100 in the same test class.
The released data contain 86 absences of \(ac\) among the last 101
participants. The planning rule must allow as few as 67.
At \(40\%\) neither report clears all the limits, so the rule defers.
The \(95\%\) guarantee concerns the planning region. Each verification
test controls its level at \(1/40\) even if the region misses the true
counts (Section~\ref{sec:le}). This retrospective exercise assesses a
sampling rule within the released cohort.

\paragraph*{From the released frame to a population.}
We now change both the target and the sampling assumption. Treat the
153 younger adults as i.i.d.\ draws from a population. An edge enters
the population graph if the probability that a participant carries
the mark is at least \(x\). We ask whether both cycles represent
independent classes in this graph. Rank two requires all six spokes
and all four chord absences, including both \(ac\) and \(bc\).
These conditions also suffice.

The estimated rank is two at both thresholds. The most frequent
chord, \(bc\), has proportion \(42/153\), just below \(28\%\).
One more mark would make the cycles homologous while leaving the
first cochain valid. At \(40\%\), even the least frequent spoke has
proportion \(76/153\), well above the threshold. For the fixed panel,
pointwise tests of population rank below two give nominal
\(p=0.48087\) at \(28\%\) and \(p=0.00961\) at \(40\%\).
At level \(0.05\), independence remains unresolved at \(28\%\)
and is confirmed at \(40\%\).

A separate simultaneous procedure certifies population rank two
throughout \((0.3525,0.4149]\) with \(95\%\) confidence. Before
rounding, this interval is \(4.47\) times as wide as the interval
from Bonferroni calibration (Section~\ref{sec:le}). These guarantees
treat the five regions as fixed. The pointwise tests make no
adjustment for searching over thresholds.

\subsection{Conflicts in a family of connectomes}\label{sec:flies}
We compared 16 four-edge cycles on 64 matched lateral-horn groups
in FlyWire~\cite{fw-wiring,fw-typing} and MaleCNS~\cite{fly}.
Let \(F_q,T_q\) retain arrows with at least \(q\) contacts.
In \(I=F_7\cap T_7\) six cycles form individually, spanning five
dimensions. Cancellation of missing arrows raises the dimension
to eight. Seven directions already bound in \(I\), so the common
class of cycles 7 and 16 determines the entire image rank in all
\(2^{210}\) late graphs \(I\subseteq G\subseteq F_6\cup T_6\).
It bounds in FlyWire at seven contacts and in MaleCNS only after
one more arrow enters at six.

Six arrows decide the outcome. The minimal filling supports are
\(f,h,g,lr,ls\), with juxtaposition requiring both arrows. Filling
states share a chain exactly when they share a support. One two-arrow
cochain covers every survival state (Section \ref{sec:neur}).
Each deletion from a minimal filling conflict reveals a distinct
support. Setting \(l=1\) realizes all 32 support patterns, including
five states each missing a different support. Thus the largest
conflict has size five and \(d_{\rm VC}=5\), since reports of
opposite labels cannot both be valid. With all states powered
at \(0.80\) and level \(0.05\), \(h(C)\le0.25<0.85=s_*\).
Theorem~\ref{thm:uniform} bounds \(S/n\) uniformly over feasible
i.i.d.\ designs using only these five supports and the survival report.

\section{Discussion}\label{study:discussion}

The statistical cost of establishing a topological conclusion depends on
the evidence that must accompany it. Different fillings or separating
cochains can support the same conclusion while failing in different
network states. Consequently, a verifier of a particular witness must
distinguish its invalidating states from the states where it is required
to pass, even when the conclusion itself remains true. For a fixed finite
table, the validity domains, powered states, and risk levels determine
whether the cost of independent verification remains within a constant
factor of same-sample reporting uniformly over feasible
i.i.d.\ observation laws. The absolute sample sizes depend on how well the
records distinguish the relevant states. The connectome example
illustrates what can be learned from the validity table before specifying
an observation law. Conversely, the brain-network example shows that
verification costs can change with the prevalence threshold even when the
resulting graph is unchanged.

These distinctions have consequences for the choice of evidence. A witness
that is inexpensive to verify at the true state may be difficult to find
from noisy records, while a common witness may avoid search at the price
of a larger verification sample. Theorem~\ref{thm:growing} makes this
trade-off explicit: depending on the precision of variance calibration, it
can be preferable either to verify a common cut or to search for a cheaper
one. Search need not increase the order of the total sample size. On the
two-terminal networks of Theorem~\ref{th:absorb}, independent Gaussian
scores and two-sided separation permit a data-driven procedure whose
minimax total sample size has the same order as the worst-case
verification benchmark available to an investigator who knows the state
when choosing the witness and test. This is a minimax comparison over the
specified power regions; it does not assert pointwise oracle performance
at every state. Section~\ref{sec:lists} further examines when a physical
witness can be replaced by a list of edge comparisons.

A second design choice concerns the information contained in each record.
Section~\ref{verification:binary} shows that, for a specified class of
bounded i.i.d.\ observations, randomized binarization preserves the
minimax guarantees at every sample-size cap when losses, power
requirements, and invalidity depend on the observation law only through
its mean. This is an equality of minimax guarantees for that class, rather
than a claim that binarization preserves all information in every
experiment. The same section shows that joint measurement can matter even
when marginal means are fixed: in one binary example, observing two marks
together yields a different sample-size order from observing only one mark
per participant. Thus, the choice of what to measure, and what to retain
together, can be as consequential as the choice of a topological summary.
These questions connect witness verification to comparisons of statistical
experiments~\cite{blackwell,mu} and to the information retained by
topological summaries~\cite{vishwanath}.

Several limitations suggest directions for further work. The uniform
criterion concerns a fixed finite validity table and i.i.d.\ observation
designs; it does not by itself give an efficient way to enumerate
conflicts or guarantee a constant bound as the table grows. The
constructive Gaussian results rely on the stated score, covariance, and
separation assumptions. Theorem~\ref{th:active} treats adaptive
measurement for a fixed report. Open problems include joint adaptation of
measurement and witness selection, conditional error control with
dependent records, and verification of shared witnesses across
populations. The empirical calculations should also be read in their
design context: the finite-population brain-network comparisons are
retrospective and conditional on the released frame. The population
analysis treats the younger participants as i.i.d.\ draws and the five
regions as fixed. In both analyses, edge directions are imposed by an
ordering rather than inferred from biological signaling. More generally, a
useful witness must satisfy demands of interpretability and computation as
well as statistical precision. Studying these demands together may help
determine when independently verifiable topological evidence is feasible
in larger and less controlled networks.

\paragraph*{Data and reproducibility.}
The \hyperref[supplement]{supplement} gives the graph and record
definitions, reconstruction rules, test inputs, calibration procedures
and computational checks for the network examples. It also gives
the inputs for the calculations on plan coverage and
Corollary~\ref{cor:verification-scale}. Finite-frame probabilities
condition on the released records and the specified sampling design.
The accompanying code is available as ancillary material to this preprint.

\paragraph*{Statement on AI use.}
AI tools were used under the authors' supervision to assist with language
editing, proof development and verification, and code development.
The authors take full responsibility for the content of the manuscript.

\pdfbookmark[1]{References}{mainreferences}
\setlength{\bibsep}{3pt}

\clearpage
\section*{Supplementary material}
\phantomsection\label{supplement}
\addcontentsline{toc}{section}{Supplementary material}
\noindent
We derive the validity domains of witnesses for specified patterns
and prove the power bounds for independent verification. We give
the minimax comparisons for four reporting requirements, then
establish the costs of witness selection and verification on the
network families in the article. The final sections provide the
network inputs, sampling rules and calculations for the examples.

\setcounter{section}{0}
\renewcommand{\thesection}{S\arabic{section}}
\renewcommand{\thetheorem}{\thesection.\arabic{theorem}}
\renewcommand{\theHsection}{supplement.\arabic{section}}
\renewcommand{\theHequation}{supplement.\arabic{section}.\arabic{equation}}

\paragraph*{Guide to the proofs.}
Each row gives the proof location, its key assumption and the step
that determines the bound. Sections S4--S6 reproduce the network calculations.
Section S7 compares experiments and report formats.

\begin{center}
\begin{tabularx}{\linewidth}{@{}llY@{}}
\toprule
Article & Proof & Decisive step and scope\\ \midrule
Sec. 2 & \ref{decision:physical}, \ref{decision:split}, \ref{sec:rih} & Use common chain coordinates before comparing witnesses.\\
3.1 & \ref{decision:split} & Cover finite validity patterns by tests under dominated i.i.d.\ sampling.\\
3.2 & \ref{decision:predict}--\ref{decision:sharp} & Stop on a predictive law. Two-row experiments give sharpness.\\
3.3--3.5 & \ref{decision:conflict} & On a fixed table, exclude lotteries and control the empirical risks uniformly.\\
Sec. 3 & \ref{decision:integer}, \ref{decision:contamination} & Compute integer budgets and check what a presence indicator retains.\\
\midrule
4.1 & \ref{experiment:boundary}--\ref{experiment:packing} & Decode physical fillings, then match Gaussian moments using Lemma~\ref{lem:mix}.\\
4.2 & \ref{experiment:host}--\ref{experiment:choice} & Realize quotas and test each side. See \ref{experiment:corr} for dependence and \ref{experiment:point} for oracle costs.\\
4.3 & \ref{experiment:ladder} & Five cycles over any field separate the cost of a plan from that of a witness.\\
Sec. 4 & \ref{sec:mark} & A mark changes the states reachable during discovery.\\
\bottomrule
\end{tabularx}
\end{center}
\begin{center}
\begin{tabularx}{\linewidth}{@{}llY@{}}
\toprule
Article & Proof & Decisive step and scope\\ \midrule
5.1--5.2 & \ref{verification:walls} & Product means allow adverse shifts. Width four drops to three with full support required.\\
Sec. 5.1 & \ref{sec:active} & Compare known and unknown scales for independent scalar readings.\\
5.3 & \ref{verification:menu} & Screen a countable menu with nonempty nulls and a spectral floor.\\
5.4--5.5 & \ref{verification:cuts} & Common sinks give cuts. Disjoint bundles give additive costs.\\
5.6 & \ref{verification:selector}--\ref{verification:switch} & Reserve rows for verification. Variance precision changes the search threshold.\\
5.7--5.8 & \ref{sec:route} & Round electrical flows under two-sided separation. Compute the scale on series--parallel graphs.\\
Discussion & \ref{verification:binary}, \ref{sec:inc} & Compare joint and separate measurements and shared scores.\\
\midrule
6.1 (corollary) & \ref{sec:jointcost} & Reuse rows across reports and attain both extremes.\\
Sec. 6.1 & \ref{sec:le} & Separate finite-frame budgets from i.i.d.\ rank inference.\\
Sec. 6.2 & \ref{sec:joint}, \ref{sec:neur} & Reduce the graph interval to six arrows.\\
\bottomrule
\end{tabularx}
\end{center}

\paragraph*{Notation.}
Write \(K=K_0\cup K_1\). A powered profile meets \(K\).
The caps \(D,A,n,S\) concern detection, honest confirmation,
same-sample reporting and split verification. \(S_{\rm lab}\)
freezes only a binary label. Oracles \(V=V_{\rm wit},V_{\rm lab}\)
know the state when choosing the report and its test. A report
\(o\) has validity domain \(\mathcal V_o\) and null
\(I_o=\Theta\setminus\mathcal V_o\). Each frozen test has level
\(\alpha\) on its full null unless stated otherwise.
A panel contains several rows (records), with i.i.d.\ law
\(P^v=P^{\otimes v}\) for \(v\) rows. Write
\(\TV(P,Q)=\sup_E|P(E)-Q(E)|=\tfrac12|P-Q|(\mathcal X)\).
\section{Validity and the cost of independent verification}\label{sec:dec}

\subsection{Common coordinates and physical masks}\label{decision:physical}
For a registration \(j:R\to M\), naturality restricts the structure
maps to images and kernels, giving \(\im j\simeq R/\ker j\).
In Section~2.1 of the article, \(\ker j_s=A_s\cap B_s\).
A class at \(s\) maps to zero at \(t\) precisely when its
representative belongs to \(B_t\). Hence
\(\ker(\im j_s\to\im j_t)=(A_s\cap B_t)/(A_s\cap B_s)\). Two \(\delta\)-interleavings
on sources and targets that commute with the registrations send
each image into the other shifted image. The composites restrict
to the \(2\delta\)-shifts. Thus on the real line, for \(s+\delta
\le t-\delta\), the image map from \(s\) to \(t\) factors through
the other image map from \(s+\delta\) to \(t-\delta\), bounding
the first rank by the second in either order. For pointwise
finite-dimensional images, algebraic stability gives bottleneck
distance at most \(\delta\) between their barcodes
\cite{supp-isometry}. The compatibility condition identifies the
reference maps throughout the interleaving.

\paragraph*{Subdivision and physical support.}
Section 2.2 of the article represents a simplex by an increasing
path. In the face digraph~\cite[Example~3.8 of the preprint]{supp-glmy},
arrows run from a nonempty face to each nonempty proper face.
All deletions from a strict flag are allowed. The resulting path
complex has the chains of the barycentric subdivision, with flags
ordered by decreasing inclusion.

Fix a vertex order on the ambient complex. For an oriented simplex
\(\sigma=[v_0,\ldots,v_q]\) put
\(F_i^\pi=\{v_{\pi(0)},\ldots,v_{\pi(i)}\}\) and set
\[
 D_q\sigma=(-1)^{q(q+1)/2}\sum_{\pi\in\mathfrak S_{q+1}}
 \operatorname{sgn}(\pi)[F_q^\pi,\ldots,F_0^\pi].
\]
Deleting \(F_i^\pi\) for \(i<q\) pairs permutations differing by
the transposition of positions \(i,i+1\). Deleting the first face
leaves the subdivision of the facet omitting \(v_{\pi(q)}\):
moving \(v_j\) to the last position contributes \((-1)^{q-j}\)
and the change of flag orientation contributes \((-1)^q\).
Thus \(\partial D_q=D_{q-1}\partial\).

Let \(R\) send a flag to the oriented list of largest vertices of
its faces, using zero for repetitions. This is the simplicial chain
map of the last-vertex map. For an increasing simplex only its
increasing insertion order contributes to \(RD\), and reversal
cancels the displayed sign. Hence \(RD=1\). On each flag both
\(DR\) and the identity are carried by the subdivided largest face,
a cone. Inductively, for a flag \(f\), cone the cycle
\(f-DRf-H\partial f\) to that face's barycenter to define \(Hf\)
(use the augmented complex in degree zero). This gives
\(1-DR=\partial H+H\partial\). All constructions respect inclusions.
Distinct simplices have disjoint sets of maximal flags. Consequently
\(Dx\) forms exactly when \(x\) forms, even for a linear combination
in a reference space \(L\), and \(L\) and \(DL\) give naturally
isomorphic registered images.

For a filling use \(x\mapsto Dx\), and for a separating cochain
use \(c\mapsto R^*c=c\circ R\). On each state these maps preserve
the equations \(\partial x=z\), \(c(z)=1\) and \(c(B)=0\), with
target \(Dz\) after subdivision. The reverse checks use \(R\) for
chains and \(D^*\) for cochains. For instance \(R\) maps subdivided
boundaries onto the original boundaries since \(RD=1\).

The support rule is part of the report. If allowed simplices are
specified by a subcomplex \(A\), use its subdivided flags as the
allowed support for fillings. Both \(D\) and \(R\) respect these
chain constraints. For a cochain supported on a set \(J\) of
\(q\)-simplices, allow flags \(f\) with \(Rf=\pm\sigma\) for
\(\sigma\in J\). This is the exact mask for the pullback of the
coordinate space. Conversely a maximal flag in \(D\sigma\) has
nonzero projection only to \(\pm\sigma\), so \(D^*\) respects the
reverse restriction. Any extra requirement that designated coordinates
be present must also be transported. For example, require the
projected simplex to be present when testing a lifted cochain
coordinate. Requiring every ambient flag extending that simplex to
be present could additionally require a larger face.

With these matched rules, paired reports have the same validity
domains. For unchanged observation laws, power sets and costs, the
same tests and stopping rules therefore give identical budgets on
paired menus. For larger menus the same argument works if fixed
translations in both directions take each valid report to a valid
one at every state. Counting individual flags changes the cost
unit: an oriented edge already has two terms under \(D_1\).

\paragraph*{Kernels in fixed coordinates.}

For ranks of all subspaces \(L\) in fixed coordinates, write
\(r_L(A,B)=\dim(L\cap A)-\dim(L\cap A\cap B)\) with formation and
boundary flags \(A,B\). A simultaneous band \([\ell,u]\) of
resolution \((\delta,k)\) must satisfy
\(u_L(s,t)\le\ell_L(s+\delta,t-\delta)+k\) throughout the preceding
range. A family fits if and only if these inequalities hold for the ranks of
every ordered pair of members, by taking pointwise extrema.
To check all \(L\) at once, compare \((A,B)\) to \((A',B')\).
Put \(K=A\cap B,\ C=A\cap A',\ D=C\cap B'\). Then
\[
 \max_L(r_L(A,B)-r_L(A',B'))=
 \min\{\dim(A/K),\ \dim(A/C)+\dim(D/(D\cap K))\}.
\]
Indeed replace \(L\) by a complement \(X\) of \(L\cap K\) in
\(L\cap A\). The first rank stays fixed and the second can only
decrease. The difference becomes
\(\dim X-\dim(X\cap C)+\dim(X\cap D)\), giving both bounds.
Quotient \(A\) by a complement of \(D\cap K\) in \(D\). Take \(X\)
to be the inverse image of a space disjoint from the images of both
\(C,K\), of dimension the smaller codimension. Obtain that space
by splitting off their intersection, pairing the remaining
basis vectors of the two spaces as far as possible, taking their
pairwise sums and adjoining a complement of the total sum. Then
\(X\cap K=0\) and \(X\cap C\subseteq D\), attaining the bound
over any field. In particular a positive discrepancy already
appears on a line in \(X\). With finitely many jumps this checks
the band condition on the cells of the original and shifted flags
meeting \(s+\delta\le t-\delta\), including the contracted diagonal.

For a formed space \(L\) surviving at \(t\), support \(S\) for
representatives at \(u\in[s,t]\) and \(T\) for equality chains work
iff \(L\subseteq Z_q(u;S)+\partial C_{q+1}(t;T)\). Decompose each
basis vector in the sum and extend linearly. A failed inclusion
has a separating linear form. Intersect the first summand with
the reference subspace if required. For a common witness across states,
intersect allowed chain spaces before taking boundaries and sum
actual boundaries before annihilation. For instance, with the
early square of two sources and two receivers, one entrance from
a receiver to a sink allows no nonzero two-boundary because each
shortcut is missing. Two states allowing opposite entrances share
a separator, although the union fills. Conversely two states
allowing both entrances at different private sinks each fill
without sharing a filling.

\paragraph*{A missing shortcut.}
The condition \(w\in\Omega_2\) in Section~2.2 of the main paper
requires the boundary of the entire allowed chain \(w\) to be
allowed. Let \(u,a,b,v\) be distinct vertices. Suppose \(u\to a\to v\) and \(u\to b\to v\) are present and
\(u\to v\) is absent. The forbidden row of
\(x[u,a,v]+y[u,b,v]\) has coefficient \(-(x+y)\). Only the
difference of the paths, up to scale, has an allowed boundary.
Over \(\Ftwo\) the four legs constitute that boundary. Erasing the
forbidden row before solving would allow each path separately.
For the bi-fan through RIH the shortcuts are present. There the
incident legs cancel instead, leaving those four shortcuts.

Here is a finite calculation including coupled masks. Use all
ambient rows in \([\partial_{q+1}\mid-I]\) with columns indexed
by potential paths of the two degrees. For each minimal column
dependence \((x,b)\) with \(b\ne0\), record the arcs in both
supports. Then the boundary space \(B_q(F)\), denoted by \(B_u\) at
\(F=F_u\) in the article, is spanned by the \(b\)'s with all
recorded arcs in \(F\). Indeed a dependence on allowed columns
means \(\partial x=b\) with both allowed, exactly the full
boundary condition \cite{supp-glmy}. Subtracting a multiple of a
minimal dependence in its support eliminates a coordinate and
proves generation by induction. This requires no arc for a
canceled face. After checking fixed identities, a report fails
exactly on the union of the following clauses, restricted to
attainable joint masks. A required support arc is absent, a
declared missing arc or path is present, or all recorded arcs
are present for a dependence pairing nontrivially with a
submitted form. Each clause is a conjunction of comparisons
with the original endpoint conventions.

Consider reports certifying exhaustion by individual path exclusions.
A complete witness supplies a formed basis, these exclusions, fillings
for a kernel basis and forms dual to a quotient basis annihilating the
kernel and late boundaries. Joint disjunctions would permit more reports:
a bi-fan can lose a different edge in each state and never form, even
without a common missing edge.
Use either true statuses or a subset certified at each state as
below, counting forced statuses as free and propagating presence
forward and absence backward between nested cuts. Let \(F_a\) be the common
certified present graph at cut \(a\), \(L_-\) its registered cycle
space at \(s\), and \(L_+\) the ambient registered cycles left
after setting to zero all paths excluded by common certified
declarations. A missing path may be certified by different missing
arcs at different states. Put \(B_-=B_q(F_t)\) and let \(B_+\)
span the dependence boundaries realizable in some admissible
completion at some state. All recorded arcs of a dependence must occur
together in that completion. Let \(D\) be
the common permitted dual space, restricted to paths of \(F_t\)
if physical presence is required. The exact conditions for one
witness of formed space \(L\) and kernel \(K'\) are
\[
 L_-=L_+=L,\qquad K'\subseteq L\cap B_-,\qquad
 L\cap(B_++D^\perp)=K'.
\]
The common basis and the exclusions give \(L\subseteq L_-\)
and \(L_+\subseteq L\), respectively. A common filling can use
only paths in \(F_t\), so \(K'\subseteq L\cap B_-\) is necessary.
Conversely, this inclusion lets us choose a single preimage in
\(\Omega_{q+1}(F_t)\) for each basis vector of \(K'\) and extend
linearly. The common forms \(D\cap B_+^\perp\) have precisely the displayed
common kernel on \(L\), hence supply all quotient evaluations.
Without exhaustion require just \(L\subseteq L_-\) in the first
test. For at least \(h\) independent surviving directions require
\(\dim L_- -\dim(L_-\cap(B_++D^\perp))\ge h\) by the same argument.
All tests take place on actual feasible activations.

\subsection{Shared linear measurements}\label{decision:shared}
For Gaussian rows of mean \(\mu\) and covariance \(\Sigma\), let
\(w_e=c_e+\sum_{j\in J_e}a_{ej}v_j^\top\mu\), with nonzero loadings,
\(1\le |J_e|\le b\) and \(\operatorname{Var}(v_j^\top X)\le1\)
throughout the model. At a valid anchor write
\(d_e=[\eta_e(u_e-w_e)]_+\) for each adverse comparison at cut
\(u_e\), with \(\eta_e=1\) for absence and \(-1\) for presence.
For each clause assign each positive deficit to one of its components
\(j\), entering \(d_e/|a_{ej}|\) on orientation
\(g=(j,\eta_e\operatorname{sign}a_{ej})\). Within an assignment
take coordinatewise maxima, default zero. Across all assignments
of all feasible clauses keep the minimal vectors \(a\). Set
\[
 U=\inf\{u>0:\ \exists\,t_g\in(0,\infty],\
 \textstyle\sum_{g:t_g<\infty} e^{-ut_g^2}\le\gamma,\
 \forall a\ \exists g:\ t_g\le a_g\},\qquad 0<\gamma<1 .
\]
Round each threshold up to the next positive entry or infinity.
Covering all vectors means each clause has one comparison with
\(d_e>0\) and \(t_g\le d_e/|a_{ej}|\) for every component in
its indicated orientation. Otherwise choose an uncovered component
in each positive deficit, producing an uncovered vector. Such a
comparison certifies its opposite status for the preceding calculation.
Thus one may enumerate thresholds separately by anchor before
solving for common coefficients.

An empty null costs zero. For a nonempty null the verification cost is
at most \(C(1+U)\), taking infeasible infima as infinity.
On \(N\) rows require one such selected comparison per clause
to satisfy
\(\eta_e(u_e-w_e(\bar X))>z_\alpha\sum_j|a_{ej}|/\sqrt N\),
\(z_\alpha=\max(0,\Phi^{-1}(1-\alpha))\).
A true failure clause bounds acceptance by \(\alpha\) by the
standard deviation bound. At a covered anchor \(ut_g^2\ge
\log(1/\gamma)\) for finite thresholds. Hence the cutoff is at
most \(d_e/3\) for \(N\ge C u\). If all corresponding signed
contrast errors are below \(t_g/(3b)\), each adverse error is
at most \(d_e/3\). The exception probability is bounded by
\(\sum_g e^{-Nt_g^2/(18b^2)}\le\gamma^{N/(18b^2u)}\)
for \(N\ge18b^2u\). This proves power for fixed risks and \(b\).
One test works for every anchor with \(U\le u\) when each clause
uses at most \(D_0\) distinct components. Allow any comparison
to pass in each clause, replacing \(\alpha\) by \(\alpha/(2D_0)\).
A pass under a true clause forces one of at most \(2D_0\) signed
errors above that cutoff on the standardized scale by convexity.
The power proof is unchanged with constants depending also on \(D_0\).

For a matching lower bound suppose each minimal vector has support
at most \(r\), and at the anchor covariance \(\Sigma>0\) there
are means \(\nu_a\) with \(N(\nu_a,\Sigma)\) in the TV closure of the null row laws and
\[
 \Sigma^{-1/2}(\nu_a-\mu)=\sum_g a_g z_{ag},\quad
 |\langle z_{ag},z_{a'h}\rangle|\le B_{gh},\qquad
 \|(B_{gh}^2)_{gh}\|_{\rm op}\le A^2 .
\]
This hypothesis concerns attainable repairs. For example, with
positive loadings, unrestricted means and a common adverse sign
per clause, suppose there exist directions \(y_j\) satisfying the Gram bound and \(v_i^\top y_j\ge
\mathbf1_{i=j}\). The displacements \(a_{(j,\xi)}\xi y_j\)
together meet every weak requirement, and a further vanishing
shift along all components in the same direction reaches strict
sides. Use the absolute whitened Gram matrix duplicated for
signs. With \(\Sigma=I,\ v_j=(e_0+e_j)/\sqrt2\), taking
\(y_j=\sqrt2 e_j\) gives a bounded \(A\) despite shared noise.
For signed loadings the same argument uses biorthogonal
directions satisfying the Gram bound if each component has consistent adverse orientation
within each clause. Restricted parameter spaces require separate
feasibility checks.

A zero vector precludes positive gap by continuity. Otherwise
fix \(0<u<U\) and fractionally cover the vectors by pairs \((g,t)\)
at their positive levels with costs \(e^{-ut^2}\), requiring
unit mass on \(t\le a_g\) summed over pairs. The minimum \(Z\)
exceeds \(\gamma/r\), since keeping the first level reaching
cumulative mass \(1/r\) on each orientation covers at cost at
most \(rZ\). Normalize the dual packing by \(Z\) to obtain a
law on \(a\) with \(\Pr(a_g\ge x)\le e^{-ux^2}/Z\) for \(x>0\).
Put \(p_g=\Pr(a_g>0)\), \(s=Nr^2 A\),
\(l_g=E[a_g^2e^{sa_g^2}]\). The likelihood cross moment for two
independent draws is the exponential of \(N\) times the whitened
inner product. Jensen over \(r^2\) terms padded by zeros gives
for the null mixture against the anchor
\[
 \chi^2\le r^{-2}\sum_{g,h}E(e^{Nr^2 B_{gh}a_g a'_h}-1)
 \le N\sum_{g,h}B_{gh}\sqrt{p_g l_g p_h l_h}
 \le NrA\|l\|_2 .
\]
Use \(e^x-1\le xe^x\) for \(x\ge0\), \(2xy\le x^2+y^2\),
Cauchy--Schwarz and \(\sum p_g\le r\). If \(s\le u/4\),
\(l_g^2\le p_g E[a_g^4 e^{2sa_g^2}]\le C p_g/(Zu^2)\)
by integrating the derivative of \(x^4e^{2sx^2}\) against the
tail bound. Thus \(N/u\) cannot be arbitrarily small at fixed
gap, \(r,A,\gamma\), since level extends to the limits. Let
\(u\uparrow U\) and note that zero rows cannot give a gap.

\Needspace{9\baselineskip}
\subsection{Risk separation and nomination}\label{decision:split}

\paragraph*{Information in repeated reconstructions.}
Given the records \(X=X_{1:N}\), suppose the joint output \(Y\)
of \(B\) reconstructions has a known state-independent kernel
\(K_B(dy\mid X)\). Simulation and projection make \(X\) and \((X,Y)\)
Blackwell equivalent~\cite{supp-blackwell}. Simulate separately at each stage,
freezing discovery randomness, to preserve conditional level.
For example, write \(Y_b=\mathcal T_N(X;\xi_b)\), where the
auxiliary variables are i.i.d.\ and independent of \(X\).
For a square-integrable statistic \(g(Y_b)\), the variance of
\(B^{-1}\sum_b g(Y_b)\) is
\[
 \operatorname{Var}_\theta\!\left\{\mathbb E_\theta[g(Y_1)\mid X]\right\}
 +B^{-1}\mathbb E_\theta\!\left\{\operatorname{Var}_\theta[g(Y_1)\mid X]\right\}.
\]
Only the second term scales inversely with \(B\). It vanishes for a
deterministic fit. If only \(Y\) is retained, the experiment is a
randomization of the original one and information can be lost.

\paragraph*{Exact single-sample criteria.}
Use the notation of Section 3.1 of the article. Let \(d\) count discovery
rows, with densities \(f_i\) relative to a common product probability.
In the single-sample problems all \(d\) rows are used for issuance.
Use finite-support weights throughout. Detection with sum of
worst errors at most \(\epsilon\) on the two nonempty sides costs
the least \(d\) such that
\(\sup_{\pi_0,\pi_1}\int T_{\mathcal A_{\rm lab}}(((\pi_{0i}+\pi_{1i})f_i)_i)
\le\epsilon\), with \(\pi_j\) probabilities on \(K_j\).
For honest labels and same-sample physical reports use
\(\mathcal A=\mathcal A_{\rm lab},\mathcal A_{\rm wit}\), respectively. Their costs
are the least \(d\) such that for every nonnegative \(a\) on \(K\)
and \(b\) on the full parameter space,
\[
 \int \min\left\{\sum_i a_i f_i,\ T_{\mathcal A}
                  (((a_i+b_i)f_i)_i)\right\}
 \le (1-p)\sum_i a_i+\alpha\sum_i b_i .
\]

At a data word, abstention incurs the total weight for failure to
issue correctly. Issuing a report incurs both weights at every
state where it fails. Minimizing the latter sum gives the deletion
functional. We give the risk separation argument below.

Use i.i.d.\ standard Borel rows dominated by a probability \(Q\).
Write \(P_i^v=P_i^{\otimes v}\), with expectation \(E_i^v\).
In Theorem 3.1 keep one report per measurable validity pattern
on the parameter space. A larger validity domain preserves every correct
issuance and shrinks the null, so maximal domains suffice.
Pad unused rows to the cap. By integration, conditional level
implies unconditional level, giving \(n\le S\). At a supplied
truth some frozen choice has conditional correct power at least
its average, so \(V\le S\). If discovery laws are equivalent
on a finite parameter space, the union of exceptional sets for all
invalidators over all lengths has probability zero under every
state, also with independent randomization. Abstaining there converts
almost-sure conditional validity to full-null validity. Without
equivalence, take two states with separate labels, each revealed
by one row with probability \(1/2\), otherwise erased. With one
row per panel and \(\alpha=1/20\), the best verification test accepts a
matching revelation and a tenth of erasures, giving power \(11/20\).
Under a uniform prior discovery identifies the truth with optimal
probability \(3/4\). Thus full-null correct power is \(33/80\),
while restricting level to reachable histories permits certain
acceptance after revelation, yielding \(1/2+(11/20)/4=51/80\).
Symmetric rules attain both prior bounds uniformly.

Two extensions settle the role of support. For a countable family
or a finite collection of measurable validity patterns in a
dominated experiment on a standard Borel space with equivalent
discovery laws, take a countable \(L^1\)-dense subset of each
null's verification densities for each possible remaining length.
Such sets exist by separability. Group all proposed objects with
the same invalidity set before taking this union. Independent randomization and
bounded stopping preserve equivalence by padding the records. Remove the exceptional histories for
these choices simultaneously. Expectation of any selected
test is Lipschitz in the density, so full-null level follows
with unchanged risks. In Theorem 4.1 there are finitely many
graphs at each dimension, each witness has a validity pattern on
those graphs and all finite Gaussian history laws are equivalent.
Consequently the optimal caps coincide there even though the
parameter box is uncountable. For finite alphabets with arbitrary support,
the reachable-history version of the recursion below simply
restricts \(I_o\) at word \(x\) to states with positive mass
at \(x\). Filter before taking any closure. In fact, conditional
on a possible word, the law of the auxiliary variables leading to the
given stop and nomination is common to all such states.
Averaging their verification tests preserves exactly the corresponding
linear inequalities. Conversely use the resulting conditional
kernel at each word. The tree of feasible flows is a compact
polytope (bounded arrays of realization probabilities with finitely
many words and reports) for finite parameter spaces, and a compact convex
intersection for arbitrary parameter spaces with finite validity patterns.
Thus the same prior reduction applies.

\paragraph*{Proof of the single-sample criteria.} For the single-sample formulas randomized rules form a compact convex
set of nonnegative \(L^\infty(Q^d)\) coordinates summing to one
in the weak-star topology. Every risk is continuous. For any
finite list, separating the target from the attainable risk set
plus the nonnegative orthant yields nonnegative weights. For
detection use coordinates indexed by opposite-label pairs in the power regions
and equal to the sum of their errors. Normalizing the weights
gives two marginals and conversely any marginals have a coupling.
For honest decisions weight missed correct reports on \(K\) and
false issuances on \(\Theta\) separately. Pointwise minimization
with a fixed tie order gives the two integrands at the start of
this subsection. Closedness and the finite intersection property give
one rule on the full parameter space.

\begin{lemma}[One test for a compatible set]\label{lem:gap}
For a report \(o\), let \(I_o\) be its full invalidity set. The largest
gap between the infimum of acceptance probabilities on a nonempty set
\(J\) and the supremum on \(I_o\) equals
\begin{equation}\label{eq:mixgap}
 \inf_{\pi,\nu}\TV\left(\sum_{i\in J}\pi_i P_i^v,
                       \sum_{j\in I_o}\nu_j P_j^v\right),
\end{equation}
where the two mixtures have finite support. The gap is attained by a
test. Use gap one for the empty null.
\end{lemma}
\begin{proof}
For independent checks use actions \((o,h,s)\) with \(0\le h\le1\)
on \(v\) rows, \(0\le s\le1\) and \(E_j^v h\le s\) throughout
\(I_o\). For fixed \(o\), the greatest common gap
\(\inf_{i\in J}(E_i^v h-s)\) over actions equals the TV infimum
in the definition of the compatible sets in Section 3.1. Indeed maximize the minimum expectation difference
over the two convex sets of mixture densities. Sion's theorem
\cite{supp-sion} interchanges the weak-star compact test interval
and the mixture pairs, giving TV. The minimum interpreted as an
infimum is upper semicontinuous, hence the gap is attained. Use
\(h=1,s=0\) for a universal report. The same calculation against
a single predictive law gives \(\mathcal D\) after maximizing over reports.
\end{proof}

\paragraph*{From finite priors to a single discovery rule.}
Here are details ensuring attainment for discovery and stopping.
Adjoin abstention. Each action space \(H\) above is compact
metrizable by separability of \(L^1\) and finiteness of patterns.
With \(s=\alpha\) it also encodes actual tests. At depth \(d\)
use a stopping subprobability kernel on the actions for \(T-d\)
rows and a continuation mass. Their sum in mass equals previous
continuation pulled back to the prefix, initially one and finally
with zero continuation. For prescribed nomination prohibit stops
elsewhere. These flows are compact convex. Indeed subkernels are
positive functionals on \(L^1(Q^d;C(H))\) with marginal dominated
by \(Q^d\), weak-star closed in the dual unit ball. To recover
a kernel take Radon--Nikodym derivatives against prefix indicators
for a countable dense rational subspace of \(C(H)\) containing
one. Outside a common null set they give positive functionals
bounded by the uniform norm, hence measures by extension and
representation. Density gives measurability. The mass equations
are closed since pullback is adjoint to integrating the next row.
Normalize by incoming mass, abstaining at zero mass and on
exceptional prefixes. A jointly measurable version of \(h\)
is the clipped limsup of its averages over successive refining
finite generating partitions of suffixes, using zero on null
cells. Martingale convergence supplies the correct version for
each action. Thus every frozen test is legal even on impossible
histories. Conversely measurable tests give measurable actions
by pairing with countably many \(L^1\) functions.

Correct power is continuous affine in these flows, integrating
\(\mathbf1_{i\in \mathcal V_o} E_i^v h\) against the prefix likelihood.
For nomination success use the indicator of \(E_i^v h-s\ge c\),
\(c=(p-\alpha)/2\). This is upper semicontinuous by approximation
of a closed-set indicator from above by continuous functions.
Thus in each case attainable lower bounds in a finite-dimensional
unit cube form a compact convex downward set. Separation and
finite intersection as above identify the optimum with the
infimum of finite-prior optima. For nomination the best retained
weight at each word is exactly that of a largest-weight compatible
subset. A fixed action for each of finitely many attainable
patterns on the prior support suffices. This proves the integrated
deletion identity for minimax miss probability.

\begin{lemma}[Screening with a separate verification sample]\label{lem:screen}
Suppose a rule based on \(d\) rows returns \((o,h,s)\) as above,
with \(h\) using \(v\) rows. At each state in the power region assume
\(E_i^v h-s\ge a>0\) with probability at least \(q>0\).
For fixed \(a,q,\alpha,p\) a split procedure attains power \(p\)
and conditional level \(\alpha\) at cost \(O(d+v)\).
Conversely, from such a split procedure of cap \(T\) one can
nominate a test of gap \(c=(p-\alpha)/2\) with any fixed success
probability below one, using \(O(T)\) rows in total.
\end{lemma}

\begin{proof}
Fix a law in the power region. Repeat nomination independently \(L\) times with
\((1-q)^L\le\eta\). Use a common independent panel of \(m\) blocks,
each of \(v\) rows, to estimate each gap by the average of \(h-s\).
Conditional on all nominations, each block score has range of length
one. The probability that any error exceeds \(a/8\) is at most
\(2L\exp(-ma^2/32)\). Make this at most \(\eta\).
On the joint good event a maximizer has gap at least \(3a/4\).
Its report must be valid, since an invalidator has nonpositive gap.

Use \(m'\) further independent blocks and accept if the average
exceeds \(a/2\). Even conditional on the entire screening step,
the error on an invalidator is at most \(\exp(-m'a^2/2)\).
On the good event the miss probability is at most \(\exp(-m'a^2/8)\).
Choose \(3\eta<1-p\), then make these two bounds at most \(\alpha\)
and \(\eta\), respectively. The cost is \(Ld+(m+m')v\).

For necessity, simulate the nomination on a padded prefix of \(T\)
rows. Retain its selected test on another \(T\) rows, ignoring the
excess over the actual remaining cap. Take \(s=\alpha\), scoring
abstention as zero acceptance. Write \(Z\) for conditional correct
issuance. Since \(0\le Z\le1\) and \(E_i Z\ge p\),
\begin{equation}\label{eq:screenprob}
 \Pr_i\{Z\ge\alpha+3c/2\}\ge
 \frac{p-\alpha-3c/2}{1-\alpha-3c/2}>0 .
\end{equation}
On this event the selected report is valid and has gap at least
\(3c/2\). Apply only the screening part with \(a=3c/2\).
The retained gap is at least \(9c/8>c\) with probability
\(1-2\eta\) or more. The padding uses independence of future rows
at a bounded stop.
\end{proof}

\paragraph*{Completion of Theorem 3.1.}
By Lemma~\ref{lem:gap}, the sets on which one action has gap at
least \(c\) give exactly the compatibility test for
\(\mathcal A_v\). The integrated deletion probability above is
at most \(1/4\) precisely when the minimax nomination success is
at least \(3/4\). Apply Lemma~\ref{lem:screen} in each direction.
For a given state the same argument uses singletons without
discovery. At zero rows a positive gap is possible only for an empty
invalidity set.

\paragraph*{Power regions of individual plans.}
Here and below, a plan fixes both the report and the test,
including any randomization law for the fresh sample. A plan covering a set places it in \(\mathcal A_v\), since
\(\rho-\alpha>c\). Conversely, given a common gap \(c\), threshold
the average score at gap \(c/2\) on a constant number of independent
blocks to attain level \(\alpha\) and power \(\rho\) on that set.

Take a split of total cap \(T\). The converse in
Lemma~\ref{lem:screen} and this last conversion give a single
plan of weight one with success probability at least \(1/2\)
and both caps \(O(T)\). Abstention gives an empty list.
Conversely, from a feasible pilot list draw
\(m=\lceil W\log 2\rceil\) entries independently with replacement
in proportion to weight, abstaining at zero total weight.
At each powered state the chance of drawing at least one covering
plan is at least \(\{1-(1-1/W)^m\}/2\ge1/4\).
On \(n\) new blocks of \(v\) rows run every selected test,
sharing each block and ignoring unused rows. Conditional on the
list, use fresh randomization in each trial. All empirical rates
are within \(g=(\rho-\alpha)/4\) of their means except with
probability at most \(2m e^{-2ng^2}\le1/8\) for \(n=O(\log(eW))\).
The empirical maximizer thus has gap at least \(2g\) over
\(\alpha\) with probability at least \(1/8\).
Apply Lemma~\ref{lem:screen} with discovery cost \(b+nv\).
An empty list can always be scored as abstention. This proves
the second assertion of Theorem 3.1, including the zero-cost case.

For finite \(K\), the reciprocal of \(M_\rho^*(v)\) is the
minimum over priors on \(K\) of the largest prior mass covered
by one plan. Indeed there are only finitely many distinct
coverage sets. Normalizing the weights gives a lottery over
plans and finite minimax gives the identity, allowing abstention
and interpreting \(1/\infty=0\). In particular the least number
of witnesses covering \(K\) need not estimate the number of
plans required at a given cap.

For integer costs infinite when invalid and zero exactly for
universal reports, suppose a gap \(c\) on \(v\) rows implies cost
at most \(Cv\), and one test per report on \(Cv\) rows gives
that gap everywhere its cost is at most \(v\). Then affordability
of one report throughout \(J\) at \(\lfloor v/C\rfloor\) implies
\(J\in\mathcal A_v\), which implies common affordability at \(Cv\).
Hence the same infimum up to constants uses nomination of an
affordable report with any fixed probability in \((0,1)\).
For finite menus the integral uses just the largest affordable
posterior mass per report. Retain distinct clause lists if costs
depend on them. A gap becomes any fixed pair of risks by averaging
at a midpoint, so the Gaussian bounds in Section~\ref{decision:shared} apply with cost
\(1+\lceil U\rceil\) on nonempty nulls under uniform repair and
width assumptions at the actual covariance. The same reasoning
applies to Theorem 5.1. For a countable menu one can directly
screen its common tests for the upper bound. For necessity in
Proposition 5.3 screen the padded tests of the successful split
as above before applying the pointwise lower bound, obtaining
any required fixed nomination probability.

\paragraph*{A common test for a common witness.} On the permanent
square \(ac,ad,bc,bd\) open \(ab\) precisely for
\(\max_j\theta_j>0\). The only filling of
\([a,c]-[a,d]-[b,c]+[b,d]\) is \([a,b,d]-[a,b,c]\), by the
two possible late paths. In the Gaussian example of Section 3.1
of the article, every successful split therefore gives a test
of zero against the entire list by positive issuance. The
mixture calculation applies at the original total cap \(T\).
Draw one array of \(T\) independent rows. Read the discovery
prefix up to its bounded stopping time \(\tau\), then use the
next \(v(h)\le T-\tau\) rows for the frozen test. Conditional on
the prefix and its auxiliary randomness, this suffix has the required product
law. At zero every positive report is invalid, so its conditional
acceptance probability is at most \(\alpha\). At each alternative,
positive issuance includes all correct issuances. Integrating out
the auxiliary variables gives the claimed test on the single array.

For the affirmative task alone, take the \(m\) alternatives as
the power set and keep zero in the null. A test of power \(\rho\)
on \(l\ge1\) alternatives has a gap of at least \(\rho-\alpha\)
against zero under their uniform mixture. By the same chi-squared
calculation and \(\TV\le\sqrt{\chi^2}/2\),
\(4l(\rho-\alpha)^2\le e^{vt^2}-1\). At
\(v=\lceil C_{\alpha,\rho}t^{-2}\rceil\) with a sufficiently
large fixed constant, each singleton is testable but no plan
covers more than a constant number of states. Summing the unit
coverage constraints gives \(M_\rho^*(v)\asymp m\). The lower
bound for the whole list therefore matches the logarithmic charge.

\subsection{Predictive bounds and arbitrary menus}\label{decision:predict}
Use measurable posterior and predictive kernels and measurable
action rewards. Under a finite prior, stopping supplies no further likelihood
given the prefix, even with independent randomization. With \(v\)
rows left and posterior \(\lambda\), the stop value for correct
issuance is the supremum of \(\sum_{i\in\mathcal V_o}\lambda_i E_i^v h\)
over admissible report--test pairs \((o,h)\) satisfying the full
null constraints. At the terminal time use this value. At each
earlier step take the maximum of the stop value and the conditional
expected continuation value.

For a fixed menu at each horizon, choose a countable dense subset
of the attainable reward vectors on the finite prior support and
retain one admissible action for each vector. Continuity of the
posterior pairing preserves the supremum. The first action in this
list within \(\varepsilon>0\) of the stop value is a measurable
choice. Following the maximizing stop or continue decision incurs
this loss only once, at stopping. Backward conditioning thus gives
the supremal prior value. For prefix-dependent menus this argument
requires implementable measurable near-maximizers. Any target strictly
below the supremum can be met at the same cap. Meeting the supremum
itself requires attainment. For the separation reward \(\mathcal D\), the same argument requires
measurable values and implementable measurable near-maximizers.
\paragraph*{Proof of the envelopes in Theorem 3.2.}
For a posterior \(\lambda\) put \(x=\mathcal D(\lambda,v)\). For any fixed
report its predictive acceptance under a level test is at most
\(\alpha+x\), by comparison with a null mixture. If \(x>0\),
choose the separating score \(h\) from Lemma~\ref{lem:gap}
with the positive mixture fixed at the prediction. Write \(s\)
for its largest invalid expectation and \(b\) for the posterior
mass of validity. Invalid states contribute at most \((1-b)s\)
to predictive acceptance. The contribution from valid states is
therefore at least \(x+bs\) and at most \(b\), giving
\(s\le1-x\). Scale \(h\) by \(\min(1,\alpha/s)\), using one at
\(s=0\). Correct power is at least
\begin{equation}\label{eq:thin}
     \frac{x}{1-s}\min(1,\alpha/s).
\end{equation}
For \(s\le\alpha\) this is at least \(x\). Otherwise use
\(s(1-s)\le1/4\), improved to \(s(1-s)\le x(1-x)\) for
\(x>1/2\). The case \(x=0\) follows by nonnegativity. For \(\alpha<1/4\) the two straight pieces of
\(f_\alpha\) are tangents to \(\alpha/(1-x)\) at \(1/2,1-2\alpha\)
and lie below the identity on their respective intervals. For
\(\alpha\ge1/4\) the identity suffices. Apply Jensen at a
separation-optimal stop for the lower bound and at any stop for
the concave upper bound. Taking infima over priors using the
flow argument proves Theorem 3.2, also when a split is prescribed by restricting the stopping set.
Sharpness in Section~\ref{decision:sharp} refers to the closure over
experiments and budgets. The constructions specify the split used
to approach each point. For instance, if one insists on zero verification
rows and every null is nonempty, the separation is necessarily zero.

At a given state, for \(s\le\alpha\) accept on score rejection
with additional conditional probability \((\alpha-s)/(1-s)\).
For \(s>\alpha\) thin as before. The resulting powers are
\(\alpha+(1-\alpha)x/(1-s)\) and \(\alpha(1+x/s)\),
respectively. Since \(s\le1-x\), the lower bound becomes
\(\min\{\alpha+(1-\alpha)x,\alpha/(1-x)\}\) with the second
term infinite at one, using a valid report and constant test at
zero. With finitely many domains and attained scores, the sufficient oracle cutoff is
\(\max\{(p-\alpha)/(1-\alpha),1-\alpha/p\}\). At
\((\alpha,p)=(0.05,0.8)\) this is \(0.9375\), compared with
\(1-4\alpha(1-p)=0.96\) on the last linear piece for discovery.

The rate comparison extends to arbitrary physical menus under
the domination above. Allow finite priors and mixtures, suprema
over reports, measurable decisions and countable randomization
over actual reports. Universal and empty menus give zero and infinite
costs respectively. Otherwise form the contrasts \(Z_v\) of
all \(h-\sup_{j\in I_o} E_j^v h\), including zero. Then \(\mathcal D\)
is the supremum of predictive expectations on \(Z_v\) by the
same TV calculation. An \(L^2(Q^v)\)-dense countable subset
with fixed supporting reports preserves this supremum for every
finite prior, since densities can be truncated and contrasts
are uniformly bounded. The upper power bound still applies.

For the same-cap lower bound on compact metric menus with closed
valid sets at each state, allow general Borel probability kernels
on the admissible report--test pairs. The graph of level actions
is closed since a violation at any state is open in the report
and the weak-star test. Correct payoff is upper semicontinuous,
so the flow compactness argument applies using continuous
majorants decreasing to each payoff. For prior optimization use
a countable dense subset of the attainable payoff vectors on
its finite support, fixing one action per vector. This gives
measurable near-maximizers, and the posterior and Jensen
arguments apply without any restriction on the full null.
Also for any \(\tau\le T\),
\[
 E_\pi \mathcal D(\pi_{X_{1:T}},T)\ge
 E_\pi \mathcal D(\pi_{X_{1:\tau}},T-\tau)
\]
by convexity, posterior conditioning and ignoring extra rows.
Thus the same lower bound on expected separation holds at fixed
lengths \(T,T\), with total cap \(2T\).

Suppose at fixed \(d,v\) the infimum of expected separations is
at least \(c>0\). Let \(A\) be the weak-star closed convex hull
of \(Z_v\). Bounded fields \(H(x,y)\) with sections \(H_x\in A\)
for almost every prefix form a weak-star compact convex subset
of the unit ball on \(Q^{d+v}\). Indeed impose all supporting
inequalities against a countable dense subset of \(L^1(Q^v)\),
integrated against every nonnegative \(L^1(Q^d)\) weight.
Density and separation give the converse. For each finite prior
the supremum of its averaged field expectation equals expected
separation, by selecting the first countable contrast within
any positive tolerance at each prefix. Hence separation and
finite intersection give a field with \(E_i^{d+v}H\ge c\)
throughout \(K\).

A field need not itself carry a name. Set \(\delta=c/2\), take
a bounded version with exceptional sections zero, and approximate
\(H_x\) within \(2^{-j}\) in \(L^2\) by the first rational convex
combination \(G_j(x,\cdot)\) from the countable contrasts.
This is measurable by integration and possible because an
\(L^2\) separator is weak-star continuous. Put
\(E_j(x)=\bigcup_{l\ge j}\{|G_l(x,\cdot)-H_x|>\delta/4\}\).
Summability implies \(P_i^v(E_j(x))\downarrow0\) by domination.
On an independent \(v\)-row pilot take the first \(J\) whose
set misses the pilot, abstaining if none. For analysis let
\(j_0\) be the first index of probability at most \(\delta/8\)
at the truth. Conditionally \(J\ge j_0\) with probability at
least \(\delta/8\) by nesting, and \(J<\infty\) almost surely.
Then the selected expectation differs from \(E_i^v H_x\) by at
most \(\delta/4+2\delta/8\). Since \(E_i^v H_x\ge\delta\)
with probability at least \(\delta\), drawing a single component
from the selected mixture gives gap at least \(\delta/4\) with
probability at least \(\delta^3/32\), using the upper bound one.
Screening proves sufficiency at any fixed threshold. Conversely
success forces separation \(p-\alpha\), and applying sufficiency
there with stricter risks gives any desired threshold below one
at constant cost. This proves both rate comparisons including
infinite costs. Countably supported randomization over reports
suffices for these rate comparisons. Point priors
give the oracle version directly.

\subsection{Attaining the predictive envelopes}\label{decision:sharp}
Use a square over \(\Ftwo\) with two poles pointing to two
receivers. Each late terminal has a permanent entrance from
the first receiver and a switchable one from the second.
The missing shortcut forces equal path coefficients through
both receivers for each pole and terminal, zero at a closed
gate. Cancellation on the entrances then equates the poles'
coefficients. Thus fillings of the early square are precisely
odd sets of open gates, dominated by their singleton reports.
At all-closed states the boundary space is zero and one early
edge cochain suffices. This accounts for every report in a
connected acyclic host of height two.

\paragraph*{Two-row examples.} In the following two-row constructions each positive row names
one of \(G\) groups, with only gates there eligible to open.
A separate negative state requiring power emits its own symbol, yielding
power and separation one by matching on the second row.
The intended split uses one row per panel. Under a uniform
positive group prior stopping at zero gives both objectives
at most \(1/G\), since each is bounded by posterior validity
mass (replace the valid part of the prediction by any invalid
law). At time two every report has a nonempty null, so the
bounds are zero separation and \(\alpha\) times posterior
validity. These comparisons suffice for adaptive stopping.

For the upper curve take one gate per group. Each group has a
state with the gate open in the power region and a closed state outside the power region revealing that
group on every row, with respective Bernoulli mark probabilities
\(s+x,s\), where \(s=\min(\alpha,1-x)\).
One row identifies the group and hence the gate to test. Matching
the group and testing success gives \((x,\min(1,\alpha+x))\)
by comparison to its own invalidator. Take \(G\to\infty\),
approaching zero distance by positive distances if needed.
For \(\alpha<1/4,\ 1/2\le x\le1-2\alpha\), use \(s=1-x\)
instead. Thinning matching successes gives exactly
\((x,\alpha/(1-x))\) for large \(G\), since every open-state
row is a success. With just one group and a given state, the
open state's distance is \(x\) because any weight on the separate
negative symbol can only decrease overlap. Taking the less
favorable of \(s=0,1-x\) also attains the oracle lower
bound by testing successes first.

For the first linear piece let \(1\le k<L,\ b=L-k,\ w=k/L\).
Each positive opens a \(k\)-set \(U\) among \(L+b\) gates and
reports a uniform \(L\)-superset \(H\) of \(U\). A closed gate
appears with probability \(1/2\). For the uniform positive prior,
\(U\mid H\) is uniform within \(H\). For every \(i\in H\) add
a closed state outside the power region with row law half the next-row law
given \(H,i\in U\) under this prior and half a distinct blank.
Inclusion in the verification sample of a uniformly nominated member of \(H\)
therefore has average gap at least \(w/2\) under every prior on the
power region and thinning by \(2\alpha\) gives correct power \(2\alpha w\).
Under the uniform prior each member has mass \(w\), and replacing
its valid predictive part by that closed law bounds distance
by \(w/2\) and correct power by \(2\alpha w\). After two sets
the posterior is uniform within their intersection of size
\(k+X\), where \(\Pr(X=j\mid H)=\binom bj^2/\binom{2b}b\).
By the binomial convolution after dividing by \(j+1\),
\(E[1/(1+X)\mid H]\le2/(b+1)\). Concavity of
\(y/(1+(k-1)y)\) gives \(E[k/(k+X)\mid H]\le
2k/(L+k-1)\le2w\). Thus waiting cannot improve power.
Large \(G\) and rational approximation give the closed segment.

\paragraph*{The upper end of the lower envelope.} For the last piece set \(r=2\alpha,\ \beta=1-(1-x)/r\).
Use two groups, each with gates \(A,B_1,\ldots,B_M\), and choose
\(2\le L<M\) with \(1/L+(L-1)/(M-1)\le1/2-\alpha\).
Power is required at every state. Within each group state \(P_j\) opens
all its gates, returning an unmarked singleton \(j\) with
probability \(\beta\), otherwise a uniform unmarked \(L\)-set
containing \(j\). State \(J_j\) closes only \(A\), drawing
from \(P_j\) with probability \(r\), otherwise emitting a marked
singleton \(j\). State \(H_{ij}\), \(i\ne j\), closes only \(B_i\)
and uses \(P_j\) conditioned on absence of \(i\).
Require group agreement in the verification sample. After a singleton nominate
\(B_j\) and require inclusion of \(j\), impossible under any
invalidator. After a large set nominate \(A\), require no mark
and thin by half, since unthinned size is \(r\).
At \(P_j,H_{ij}\) singleton probability \(b\ge\beta\) gives
mean unthinned gap \(1-r(1-b)\) and power \((1+b)/2\).
At \(J_j\) both quantities are \(1-r(1-\beta)\), since the
large-set branch contributes zero. Thus separation and power
are at least \(x,(1+\beta)/2\). Conversely under the uniform
prior on the \(P_j\)'s, after a large set \(j\) is uniform on it.
The corresponding mixture of \(J_j\)'s contains fraction \(r\)
of the prediction, bounding \(A\)'s distance and power by
\(1-r,1/2\). For \(B_i\), mix the \(H_{ij}\)'s, using an arbitrary
invalidator at \(i=j\). Distance is at most
\(1/L+(L-1)/(M-1)\) by the excluded probability, hence power
at most \(1/2\). Singleton rewards are at most one. To see that adaptive stopping
cannot improve either bound, take the uniform prior over both groups
and all \(P_j\)'s. Stopping before the first row gives at most
\(1/2\) for either objective, since a gate belongs to a single group.
Waiting for both rows leaves zero separation and power at most
\(\alpha\), since every report has a nonempty null. These bounds
are no larger than the one-row conditional bounds even on the
large-set branch, where \(1-r\ge1/2\). Averaging yields at most
\(\beta+(1-\beta)(1-r)=x\) and \((1+\beta)/2\), respectively.
Randomization preserves these inequalities.

Finally for the identity lower curve let the sole open gate be
\(i\in\Ftwo^{2T}\). Each positive row reveals the name with
probability \(1-(1-x)^{1/T}\), otherwise erasing it, and
independently gives uniform \(U\) and \(\langle i,U\rangle\).
Reserve \(t=\lceil\sqrt T\rceil\) verification rows, nominate a revealed
name and require all verification parities to agree on positive rows.
The reveal probability tends to \(x\), null size is at most
\(2^{-t}\), and both objectives have lower limit at least \(x\).
Under the uniform positive prior even using all rows can identify
the name with probability at most \(x+(1-x)2^{-T}\), since
without a reveal at most \(T\) linear constraints remain on
\(2T\) bits. This bounds both stopped objectives by validity
mass and proves sharpness in closure.

\subsection{Two experiments with exact integer budgets}\label{decision:integer}
The first experiment compares reporting requirements under one
observation law per state. The second fixes the reporting requirement
and compares three ways of scheduling the split under a different
family of laws.
\paragraph*{Three switches (Section 3.1).}
Only the full set \(123\) of open switches admits a filling.
The two maximal survival domains both contain every mask of size at
most one. One also contains \(23\), the other \(12,13\), where
\(23\) denotes \(\{2,3\}\) and similarly for the other masks.
Use a detection error sum of at most \(1/5\) and take
\(\alpha=1/20\), \(p=4/5\) for issuance.
Build the following incidence graph over \(\Ftwo\). Use two central triangles each with two
faces \(+,-\) on one rim. Attach peripheral triangles of the
same kind indexed by \(B=12,13\) to the first and \(B=23\)
to the second. Peripheral vertex \(i\) is shared vertex \(b_i\)
if \(i\in B\), otherwise private. Each attachment joins
corresponding vertices by uprights \(u_i\), has rectangular sides
\(H_i\) between positions \(i,i+1\) cyclically, and two prisms
\(P_\pm\) sharing these sides with end faces of their respective
sign. Apart from stated identifications all cells are private.
Direct arrows from cells to immediate cofaces. A source \(a\)
points to each private peripheral vertex and at the late cut
also to \(b_i\) for \(i\) in the mask \(s\). Register the sum
of the central cycles \(z_g\), each the twelve flags \([x,e,F]\)
of vertex, edge and face, with every deletion occurring twice.

The only three-paths are \([x,e,F,P]\) and \([a,x,e,F]\).
Forbidden inner deletions equate the coefficients around each
vertex link of a prism (a six-cycle of incident edges and faces)
and around each polygon in the second type. An inaccessible
vertex forces the latter coefficient to zero, leaving only cones
on peripheral faces with \(B\subseteq s\). The forbidden row
types are disjoint. In a filling, rows \([e,F,P]\) equate all
vertex coefficients within a prism. Side flags equate its two
signs, and peripheral flags equate both cones to that coefficient,
zero if unavailable. The two cones cancel on \([a,x,e]\).
Thus a complete attachment chain has boundary \(z_g\), and
the remaining equations are \(t_{12}+t_{13}=t_{23}=1\).
Only \(123\) fills.

For \(c_g\) select on central triangle \(g\) and each attached
peripheral triangle the positive flag at vertex one and rim
edge one, and add \([u_1,H_1,P_+]\) on each such attachment.
All paths are permanent. The latter flag cancels each end
evaluation in the respective vertex columns. Only a selected
positive cone pairs nontrivially. Hence with \(E\) the masks
of size at most one, the domains of \(c_1,c_2\) are
\(U=E\cup\{23\}\), \(W=E\cup\{12,13\}\). Every normalized
form evaluates to one on exactly one \(z_g\), so the complete
attachment chains force its domain inside the corresponding
one. This proves maximality under either support convention.

At \(12,13\) emit \(x,y\) respectively, at \(U\) a fair choice
of them, and at \(123\) emit \(f\) with probability \(5/6\)
otherwise a fair choice. Independently append the three signed
mask bits (\(+1\) for present) with probability \(10^{-3}\),
otherwise zeros, so positive means identify open switches.
Power is required at every state. Average correct issuance over the independent
design seed and the i.i.d.\ tagged rows. A scheduled depth depends
only on the seed. Unused padding is ignored and uncharged.
Ignore tags for upper bounds. For lower
bounds through eight rows force tags to zero. Coupling loses
at most \(0.008\) in power, while level even conditionally
increases at most by a factor \(1/0.992\) by the no-tag event.
It suffices to contradict power \(b=0.79\), level \(a=0.051\).

Declare filling if and only if \(f\) occurs. Error \(6^{-d}\) gives detection
at one row and honest labels at two. Zero rows have error sum
one, and one row forces false survival at \(123\) at least
\(b/6>a\) by comparison with \(23\). In four rows any issuance
valid at \(12\) or \(13\) is false at \(23\) and together costs
at least \(2b/16>a\) there. In five issue filling on \(f\),
\(c_2\) with probability \(4/5\) on either constant word
without \(f\), abstaining otherwise on those words, and \(c_1\)
on mixed words without \(f\). At \(23\) the error is \(1/20\)
and success \(15/16\), and all other risks follow immediately.

With \(t\ge4\) verification rows verify filling on \(f\), \(c_2\)
on a specified constant word with probability
\(\min(1,2^t\alpha)\), and \(c_1\) on mixed words without
\(f\), thinning constant \(x,y\) words to \(\alpha\).
These have level on their respective nulls and the last has
fair-state power \(h(t)=1-(1-\alpha)2^{1-t}\). This gives
\(V=4\) since three rows give power at most \(8a\) at \(12\)
by comparison to \(23\). With eight total rows stop at the
first \(f\), first mixed pair, or row four, in that priority,
nominating filling, \(c_1\), or \(c_2\) targeting the observed
letter. At a fair state the mixed branches give
\(\sum_{j=2}^4 2^{1-j}h(8-j)=1063/1280\). At \(123\) the
first-row branch gives \((5/6)(1-6^{-7})\). At either constant
state power is \(4/5\). Waiting until row four with five verification
rows gives at least \((7/8)h(5)\) at fair states and
\((1-6^{-4})(1-6^{-5})\) at \(123\).

For seven rows fix discovery coins and pair each constant state
with \(23\) conditional on its matching first letter. At depth
\(d\) along the constant stream the paired sum of powers is
at most one if the nomination is wrong there or \(d=0\).
Otherwise the same prefix at \(23\) forces an invalid nomination,
bounding the sum by
\(\min(1,2^{7-d}a)+1-2^{1-d}\le1.566<2b\).
Average over coins and letters. For eight scheduled rows weight
the constant member by \(1/4\) and the fair one by \(3/4\).
A report valid at \(23\) faces both constant nulls, so verification
power there is at most \(h_a(t)=1-(1-a)2^{1-t}\) for
\(t\ge1\), \(h_a(0)=a\). A wrong constant nomination or
\(d=0\) gives at most \(3/4\) in weighted average. Otherwise
with \(t=8-d\) the bound is
\(\min(1,2^t a)/4+3(1-2^{1-d})h_a(t)/4\),
maximized over \(1\le d\le8\) at four with value
\(40059/51200<b\). Mixing cannot improve this prior bound.

\paragraph*{Two gates (Section 3.2).}
Use the square in Section~\ref{decision:sharp} with two gates \(A,B\). Take
\(\alpha=1/20,\ p=4/5,\ q=7/10,\ (b_A,b_B)=(2/5,3/5)\).
At each state \(i=A,B\) in the power region only gate \(i\) opens, with row
probabilities \(b_i,q-b_i,1-q\) on a blank, private cue and
private mark. The closed state \(Q_i\), outside the power region, conditions this
law on no mark. Two further states \(D,N\) in the power region open both or neither
and have separate deterministic marks. Gate \(i\) opens iff
the probability of its mark or \(D\)'s is at least \(1/5\).
Verification power at \(i\) is at most \(u(t)=1-(1-\alpha)q^t\)
on \(t\) rows by conditioning on no mark. Accept on its mark
or \(D\)'s, otherwise with probability \(\alpha\), attaining
this bound. At \(D,N\) nominate \(A\) or survival respectively,
matching the negative mark for survival.

Fix discovery coins. On blanks let depth be \(d\) and fallback
\(o=A,B\), which dominates abstention and survival on the two
hard states. On \(\{A,B\}\) the first nonblank identifies the state. Thus the
scheduled and adaptive upper powers there, attained by waiting
until \(d\) or stopping immediately upon identification, are
\[
 R_i=u(T-d)(1-b_i^d\mathbf1_{o\ne i}),\qquad
 H_i=\sum_{k=1}^d(1-b_i)b_i^{k-1}u(T-k)
     +b_i^d u(T-d)\mathbf1_{o=i}.
\]
The following finite maxima use \(0\le d\le T\). For fixed depth
equalize misses by choosing \(A\) with probability
\(a/(a+b)\), \(a=b_A^d,b=b_B^d\). At \(T=8\) the maximum of
\(u(8-d)(1-ab/(a+b))\) is below \(0.799\) at \(d=3\).
At \(T=7\), \(\max_{d,o}(9R_A+4R_B)/13<0.748\) at depth two,
bounding advance mixtures. At \(T=6\),
\(\max_{d,o}(3H_A+2H_B)/5<0.759\) at \((4,B)\).
Conversely at nine rows take depth three and fallback \(A\)
with probability \(1/4\). At eight mix \((2,A),(3,B)\) in
ratio \(1:6\). At seven stop adaptively with \((3,B)\).
Substitution gives minima above \(0.840,0.801,0.808\)
respectively, and power one at \(D,N\).

\subsection{Uniform comparison and physical conflicts}\label{decision:conflict}
\paragraph*{Proof of Theorem 3.3.}
The test for a common witness has two uses. Under strict slack, a
lottery estimated on independent blocks rules out every incompatible
set, so a single report covers the plausible states. At equality a
lottery can succeed on a conflict. Perturbing its probabilities
then makes same-sample reporting inexpensive while a frozen report
must still distinguish nearby states. The last step varies the size
of the table to identify the cost of uniform convergence.

Compare validity rows, labels and power status to identify
profiles. For linear reports
compare affine solution sets \(A_i\) by elimination. A nonempty
domain \(J\) occurs exactly if \(\bigcap_{i\in J}A_i\) has a
point outside \(\bigcup_{i\notin J}A_i\). Count by inclusion--exclusion
over finite fields. Over infinite fields a nonempty intersection
suffices unless contained in one outside set, by multiplying
nonzero affine equations vanishing on the proper intersections.
Keep all observation laws within each profile. A maximal compatible
set meeting \(K\) is the full domain of any common solution on it,
since one further valid profile would extend the set. Reports valid
only outside \(K\) can be dropped. Each proper
subset meeting \(K\) lies in a tested deletion, justifying the
single-deletion test.

\begin{lemma}[The lottery at a minimal conflict]\label{lem:lottery}
With \(r_C,k_C,h(C),s_*\) as in Theorem 3.3, a lottery independent
of the observations satisfies all error and power inequalities
on a minimal conflict \(C\) if and only if \(h(C)\ge s_*\).
\end{lemma}
\begin{proof}
At total issuance mass \(s\), necessarily \(p\le s\le1\). Charge
each issued report to one profile where it fails. A powered profile
can take at most \(\min(\alpha,s-p)\), another at most \(\alpha\).
The excess of total capacity over \(s\) is piecewise linear with
slopes \(k_C-1\) and \(-1\), so its maximum is \(h(C)-s_*\).
For \(k_C\ge2\) each deletion supplies a report failing at exactly
the deleted profile within \(C\). Load these up to their capacities
at \(s_*\) and abstain on the remaining probability. For \(k_C=1\)
the inequality reduces to \((r_C-1)\alpha\ge p\). Use only the
unpowered deletions at total mass \(p\). This includes equality.
\end{proof}

\paragraph*{Sufficiency of the strict conflict inequalities.}
For the conversion in the article the passing pairs are finite
since \(h(C)\ge r_C\min(\alpha,1-p)\). By continuity choose
\(\eta>0\) depending only on risks so every passing pair still
passes at \((\alpha+3\eta,p-3\eta)\) with ordered risks.
Let \(d_{\rm VC}\) be the Vapnik--Chervonenkis (VC) dimension of the family of valid
report sets in Theorem~3.3. For \(B\) independent output letters estimate each validity
frequency and the nonabstention frequency to \(u=\eta/2\),
so false frequencies have error at most \(\eta\).
For \(Bu^2\ge2\) the chance of any validity deviation above \(u\) is at most
\(4e^{-Bu^2/8}\sum_{j=0}^{d_{\rm VC}}\binom{2B}j\). Indeed for a violating set a second sample is within
\(u/2\) of its mean with probability at least half by Chebyshev.
Randomly swap matched pairs and apply Hoeffding to each pattern
of membership on the pooled sample. The pattern count follows
by induction since projections admitting both last bits have
dimension at most \(d_{\rm VC}-1\). The sum is at most \((2eB/d_{\rm VC})^{d_{\rm VC}}\)
for \(1\le d_{\rm VC}\le2B\), one at zero. Thus \(B=O_{\alpha,p}(1+d_{\rm VC})\)
makes both types of deviation jointly rarer than
\(\min(\alpha,(1-p)/2)\) on each panel. Retain profiles with
estimated false probability at most \(\alpha+3\eta\) and, where
powered, estimated success at least \(p-3\eta\). If a powered
profile remains, the observed lottery satisfies these relaxed
constraints on the retained set. By Lemma~\ref{lem:lottery}
the set cannot contain a minimal conflict, so choose a common
report. Otherwise abstain. On independent blocks repeat
with tolerance \(\eta\), accepting only for a nonempty set on
which the report is valid. On both good events the verification set is
contained in the discovery set, and both include the truth. A
false acceptance requires failure of the verification event alone, even
given the full discovery history. A union bound controls misses. Also \(2^{d_{\rm VC}}\le m\).

For necessity use the feasible lottery \(\nu\) on a failing
conflict, necessarily one label since \(p>\alpha\). In independent
standard Gaussian noise assign its \(r\) members means
\((0,t e_i)\) and outside profiles distinct positive integer
first coordinates with remaining means zero. Classify the cluster
or outside profile by rounding the first sample mean with
\(O(\log(1/t))\) rows and error \(o(t)\), issuing correctly or
abstaining at outside profiles according to power status. On the
cluster use one independent row \(X\) of the last coordinates
and multiply each lottery weight by
\[
 1+(4r)^{-1}\sum_j\operatorname{sign}(X_j)
      (g_j(o)-E_\nu g_j),
\]
where \(g_j=1,-1,0\) for valid, invalid and abstention.
Weights stay nonnegative and normalized. At \(i\) an event's
probability changes by \((2\Phi(t)-1)/(4r)\) times its indicator's
covariance with \(g_i\). For validity this covariance dominates
its variance, for invalidity it is at most minus its variance.
Each tight constraint thus gains order \(t\), absorbing classification
error. Every valid nominee at a powered cluster member faces a
cluster invalidator at \(T\)-row Kullback--Leibler (KL) divergence \(Tt^2\), forcing
\(V\gtrsim t^{-2}\) by Pinsker. Two independent nearest-mean
classifications on \(O(t^{-2})\) rows each suffice, checking
validity at the second estimate. Requiring power for both labels excludes
zero same-sample cost.

To attain both upper orders use \(d\) adjacent squares in a
ladder oriented black to white, registering the outer perimeter
over \(\Ftwo\). Give each square two gates as in
Section~\ref{decision:sharp}. Only its black corners reach both
white corners, so the same cancellation applies. Reading top
edges forces one gate per square. Power all states, one all-closed
and positives \((j,u)\) closing only gate \(1-u\) at square \(j\).
A word \(b\) works if and only if \(b_j=u\). Conflicts are pairs and
\(d_{\rm VC}=1+\lfloor\log_2 d\rfloor\), since \(d_{\rm VC}\) words can list
all columns starting with zero, with their complements supplied
by opposite requirements, and \(2^{d_{\rm VC}}\le2d+1\).
Measure independent unit normals with means \(a,-a\) for open,
closed, \(a>0\) fixed. The first square decides label and
choosing the larger sample mean per square risks only square
\(j\). A supplied truth verifies its pattern there, different
at every invalidator. Thus \(n,V\) are bounded. Against the
all-open reference, any uniform mixture of at least \(d\)
positive \(T\)-row laws has chi-square at most
\((e^{4a^2T}-1)/d\) by independent likelihood ratios. For
\(T\le\log(d)/(8a^2)\) this vanishes. At each frozen word
compare its padded test with the mixture of its \(d\) invalidators,
bounding conditional acceptance at the reference by
\(\alpha+o(1)\). Integrate and compare the entire padded stream
to the mixture of all positives, bounding average correct power
by the same order.

\paragraph*{Proof of Corollary 3.4.}
In the survival problem a common linear form exists exactly when
\(z\) lies outside the sum of the subspaces to be annihilated.
For filling, restrict to \(X_z=\partial^{-1}(\langle z\rangle)\)
and write \(\partial x=\tau(x)z\). A common filling exists precisely
when \(\tau\) is nonzero on the intersection of the allowed spaces
inside \(X_z\), since a nonzero multiple can be rescaled. Thus in
either case a conflict gives \(\tau=\sum_{i\in C}u_i\), with
\(u_i\in U_i\) and \(\tau=z\) for survival. If deletion of \(j\)
must restore compatibility, \(u_j\) lies outside the sum of all
other \(U_i\). In a dependence modulo their common intersection,
solving for any such term contradicts this exclusion. All tested
terms are therefore independent modulo \(U_-\), and those other
than a powered anchor \(a\) are independent modulo \(U_a\).
Only a unique powered member can be exempt from deletion, giving
the two bounds. A mixed pair already conflicts by label.
\paragraph*{Proof of Corollary 3.5.}
The block argument gives \(S_{\rm reach}\le S\le
C_{\alpha,p}(1+d_{\rm VC})n\) whenever all conflicts pass and
\(0<n<\infty\), without assuming split feasibility. Integrating
under each truth gives \(n\le S_{\rm reach}\). Otherwise use the
Gaussian converse, including equality. Padded discovery laws with
auxiliary randomization are equivalent. For each of the finitely many
profiles remove its null set of histories violating level at that
profile. Abstaining on the union enforces full-null control without
affecting power. Thus \(S_{\rm reach}=S\asymp t^{-2}\) while
\(0<n=O(\log(1/t))\). For nonequivalent laws see Corollary~\ref{cor:marks}.

\paragraph*{Reading a finite table.}
For the cone example, take \(r\) optional sink vertices and no
other additions to the bi-fan. At state \(i\) omit just sink \(i\).
The \(r=3\) table of available cone fillings is
\[
\setlength{\arraycolsep}{5pt}
 \begin{array}{c|ccc}
 & W_1&W_2&W_3\\\hline
 1&0&1&1\\2&1&0&1\\3&1&1&0
 \end{array}
 \qquad
 W_j=\sum_{(u,v)\text{ in the bi-fan}}[u,v,j]\quad\text{over }\Ftwo .
\]
The four incident legs cancel in pairs. With no sink there are no
two-paths, so no filling works across all \(r\) states, including
fillings outside this menu. Add the no-sink state to power the
survival label. Mixed conflicts are pairs. At risks \(0.05,0.80\)
the size-three conflict passes, while at size 17 the lottery of
Lemma~\ref{lem:lottery} attains the boundary exactly.
For \(m\) explicit profiles and \(J\) reports, intersect the valid
columns on each subset meeting \(K\). An empty intersection is
minimal precisely when all tested single deletions have nonempty
intersection. Counting failed entries per column once per subset
allows the deletion tests in \(O(mJ2^m)\) total operations.
For unrestricted linear witnesses use the feasibility tests of
Corollary 3.4 instead. Pairwise checks alone suffice for the rank
bands of Section~\ref{decision:physical}. Section~\ref{decision:contamination}
treats common observation laws under contamination.
\paragraph*{Five minimal supports in Section 6.2.}
For the five independently realizable
supports in the FlyWire and MaleCNS interval, each tested deletion
requires its own support, missing only at that member. At most
one deletion is exempt, giving the sharp bounds five and six
as follows. For five states use one pattern omitting each support
in turn. For six, remove the power requirement on these five and
add one filling state in the power region with every support. Removing this
last state leaves no powered member. A survival state in the power region
outside the conflict supplies the other label. The reduced full-power
filling conflicts of sizes \(r=2,3,4,5\) number \(90,305,65,1\).
Indeed assign each support a nonempty absence subset of the \(r\)
ordered profiles. Each singleton must occur, guaranteeing distinct
nonempty rows. Inclusion--exclusion gives
\(\sum_{j=0}^r(-1)^j\binom rj(2^r-1-j)^5/r!\).
\paragraph*{Localizing a conflict in the observation model.}
A profile may represent many row laws. Keep all \(M\) states
under full-null control in Theorem~3.3, with standard Borel
i.i.d.\ records, both labels powered, measurable validity
indicators and reports available at every powered state.
Use \(H^2(P,Q)=1-\int\sqrt{dP\,dQ}\). Let \(\Delta\) be the
least Hellinger diameter of a minimal state conflict with
\(h(C)\ge s_*\). Minimality excludes repeated profiles,
so the lottery test still applies. For \(0<\Delta\le1\)
put \(t=\Delta/8\), let \(\mathcal P\) collect distinct row laws
and define
\[
 D_H(r)=\max_{P\in\mathcal P}\log\operatorname{pack}
  (\mathcal P\cap\overline B_H(P,r),r/2),\qquad
 G=\Delta^{-2}+\sup_{r\ge t/32}D_H(r)/r^2 .
\]
Packing uses strict separation. For \(n<\infty\),
\[
 V\ge (p-\alpha)^2/(2\Delta^2),\qquad
 \max(n,V)\le S\le C_{\alpha,p}\{(1+d_{\rm VC})n+G\}.
\]
In particular \(G\lesssim\Delta^{-2}\log(eM)\), and bounded local
packing gives \(G=O(\Delta^{-2})\).
For \(\Delta=0\), \(V=S=\infty\). For an empty minimum use
Theorem~3.3 directly.

\begin{proof}
At a powered member of a minimizing conflict every valid report
fails at some other member. Affinity tensorizes, so a test padded
to \(v\) fresh rows has power at most
\(\alpha+\sqrt{1-(1-\Delta^2)^{2v}}\le\alpha+\sqrt{2v}\Delta\)
by Cauchy--Schwarz. This proves the lower bound.

Estimate a center within \(t\) of truth with error \(\varepsilon\).
Take a maximal strictly \(t/16\)-separated net in \(\mathcal P\).
Compare centers \(P,Q\) at distance \(h\ge t/2\), with densities
\(a,b\) relative to the average law. Favor \(Q\) if the empirical
mean of \(Z=(\sqrt b-\sqrt a)/(\sqrt b+\sqrt a)\) exceeds the
midpoint of its expectations (set \(0/0=0\), break ties deterministically).
Integration gives \(E_QZ-E_PZ=2h^2\) and \(E_PZ^2\le2h^2\).
For \(H(R,P)\le h/8\), the triangle inequality for \(Z\sqrt{dR}\)
gives \(\|Z\|_{L^2(R)}\le9\sqrt2 h/8\). Factoring densities and
applying Cauchy--Schwarz gives
\[
 |E_R Z-E_PZ|\le\sqrt2 H(R,P)
  (\|Z\|_{L^2(R)}+\|Z\|_{L^2(P)})\le17h^2/32 .
\]
The gap to the midpoint is at least \(15h^2/32\). Bernstein's
inequality for the centered score bounded by 2 gives error at most
\(\exp(-a_0 h^2/32)\) on \(a_0\) rows, symmetrically at either end.

For \(s\ge t/2\) a ball about a net point of radius \(2s\)
contains at most \(\exp(16Gs^2/3)\) net points. Recursively cover
by half-radius balls centered on maximal half-radius packings,
stopping at radius \(\le t/32\) with at most one net point per ball.
Log counts sum to at most \(G(2s)^2\sum_{j\ge0}4^{-j}\).
Thus a center within \(t/16\) of truth loses any comparison
with probability at most
\[
 \sum_{j\ge0}\exp\{-(a_0/32-16G/3)(2^jt/2)^2\}\le\varepsilon
\]
for \(a_0=\lceil32(16/3+256\log(2/\varepsilon))G\rceil\),
since \(Gt^2/4\ge1/256\). Choose the first undefeated center
in fixed order, or a fixed fallback if none exists. When the
nearby center wins all its comparisons, every undefeated center
is within \(t/2\) of it.

On each of two independent panels use separate blocks for this
estimator and the empirical lottery above, taking
\(2\varepsilon\le\alpha,\ 4\varepsilon\le1-p\). With
\(O_{\alpha,p}(1+d_{\rm VC})\) blocks of \(n\) rows each, the
same frequency bound holds to tolerance \(\eta\) with error
\(\varepsilon\). Choose \(\eta\) so all strict conflict tests
remain strict at risks \(\alpha+3\eta,p-3\eta\). Write \(C_u\)
for states whose empirical invalid frequency is at most \(\alpha+u\)
and, if powered, valid frequency at least \(p-u\). Intersect discovery \(C_{3\eta}\) with the
closed \(3t\)-ball about estimated center \(P'\). Abstain unless
this meets \(K\), otherwise choose its first common report.
A minimal conflict there would have diameter
at most \(6t<\Delta\), precluding even the relaxed lottery.

Accept only when fresh center \(Q'\) is within \(2t\) of \(P'\)
and the report works on fresh \(C_\eta\) restricted to the closed
\(t\)-ball about \(Q'\). For any discovery instruction this set
contains truth except with probability \(2\varepsilon\), controlling
all invalidators. On all four good events it lies inside the
discovery set by \(2t+t=3t\) and both frequency bounds, ensuring correct issuance at powered states. All selections
are finite and measurable.
\end{proof}

\subsection{Contamination and binding lotteries}\label{decision:contamination}

Consider a finite two-label experiment with full-support clean
laws \(P_i\) on a common finite alphabet and finitely many report
validity patterns. Assume each state requiring power admits a
valid report. At state \(i\) the rows are i.i.d.\ from
\[
 Q_i=(1-e)P_i+eH_i,\qquad 0\le e<1.
\]
The contaminating distribution is fixed across rows at a given
state and may vary freely across states. Both labels occur among
the states requiring power. We require the guarantees uniformly over
these choices. The question is when a single observed law can
belong to the contamination neighborhoods of several states.

For clarity, first require power at every state. For a nonempty
set \(C\) define
\[
 M_C=\sum_x\max_{i\in C}P_i(x),\qquad
 c(C)=\max_{\pi}\min_{i\in C}\sum_{o:\ i\in \mathcal V_o}\pi_o .
\]
Here \(\pi\) is a probability on actual reports, excluding abstention.
The first quantity asks how much common mass would be needed to
cover the clean laws. The second asks how well a single lottery can
serve all states in \(C\).

\begin{theorem}[Two contamination thresholds]\label{study:break}
With level \(\alpha\) on the full parameter space and power \(p\), where \(0<\alpha<p<1\),
write \(s=\min(1,p+\alpha)\) and \(e_C=1-1/M_C\). The same-sample
and independent-verification caps satisfy
\[
 \begin{aligned}
 n_e<\infty&\quad\Longleftrightarrow\quad
      e<\min_{C:\,c(C)\le p/s} e_C,\\
 S_e<\infty&\quad\Longleftrightarrow\quad
      e<\min_{C:\,c(C)<1} e_C .
 \end{aligned}
\]
Both allow randomized discovery and bounded stopping.
The second requires conditional level on the entire invalidity
set of the selected report after every discovery history and randomization.
\end{theorem}

\paragraph*{Proof of Theorem~\ref{study:break}. Necessity at a common law.}
For a common observation law \(Q\) on a set \(C\), the inequalities
\(Q(x)\ge (1-e)\max_{i\in C}P_i(x)\) are necessary and sufficient.
For \(e>0\) take \(H_i=(Q-(1-e)P_i)/e\) separately at each state.
For \(e=0\) the laws must coincide. Requiring the same contaminant
at every state would instead force \(Q_i-Q_j=(1-e)(P_i-P_j)\).
The theorem uses the former model.

Allow power only on \(K\), both labels represented. For each
\(C\) meeting \(K\) maximize over lotteries including abstention
the minimum slack \(d(C)\) in success on \(C\cap K\) and error
on \(C\). Theorem~\ref{study:break} holds with same-sample forbidden sets
\(d(C)\le0\) and split forbidden sets lacking a common report.
Indeed at a common law mixed labels are impossible. For one
label, finite-cap full support forces positive opposite issuance
mass \(b\) by power elsewhere. Reassign half to abstention and
half uniformly to one valid report per powered member. All
errors drop by at least \(b/2\), required successes rise by at
least \(b/(2|C|)\). When every state requires power, a lottery of total issuance \(u\)
and minimum conditional coverage \(c\) has minimum success
\(uc\) and maximum error \(u(1-c)\). Strict feasibility requires
\(u>p/c\) and \(u(1-c)<\alpha\), with \(u\le1\).
Thus \(c>p\) and \(c>p/(p+\alpha)\), equivalently \(c>p/s\)
for \(s=\min(1,p+\alpha)\). Conversely these strict inequalities
leave room to choose such a \(u\), also at \(c=1\).
Taking the optimal coverage proves the claimed condition.
For the split each nomination faces the common law itself.

\paragraph*{Sufficiency below the threshold.}
For either positive critical radius \(e_*\), put \(g=e_*-e>0\). The
required masses of every forbidden set sum to at least \(1+g\).
No probability vector can therefore lie within TV distance
\(3\delta\) of every neighborhood there if
\(3\delta|\mathcal X|<g\) on alphabet \(\mathcal X\).
Retain neighborhoods within \(3\delta\) of the empirical law,
abstaining without powered candidates. Empirical error at most
\(\delta\) retains truth, and the minimum positive lottery
slack absorbs a small fixed exception probability. For the
split use tolerance \(\delta\) on verification data. When both empirical
errors are at most \(\delta\), the verification set contains truth and
lies inside discovery's set by triangle inequality. Check the
chosen report throughout the nonempty verification set. Exclusion of the truth on the verification sample
suffices to bound conditional error. Cellwise Hoeffding thus gives
\(O(g^{-2})\) rows for fixed risks and experiment.

\paragraph*{Rates near the threshold and the binding case.}
Let \(e\uparrow e_*\). At a critical set put \(W=(1-e_*)\max_{i\in C}P_i\) cellwise.
Keeping its realizing contaminants fixed as \(e\) decreases gives
laws within \(O(g)\) per cell, hence within \(D=O(\sqrt N g)\)
in \(N\)-row TV by positivity, quadratic KL and Pinsker.
For a split transfer each conditional test from an invalidator
to \(W\), then the whole procedure to a powered member, giving
\(p\le\alpha+2D\). For one panel \(d(C)\ge-D\), proving the
quadratic lower order if negative. At equality the reassignment
above gives \(b\le2|C|D\), while \(W\ge cP_j\) for an opposite
powered \(j\) and fixed \(0<c<1\) implies \(b\ge pc^N\).
Thus \(N\gtrsim\log(1/g)\).

\paragraph*{What a presence indicator retains.}
As a separate experiment, take the three states in Figure~3 of
the article, require power at all three and observe only mediator
presence in each row. Let the total cap be at least two. The two filled states give
identical observations. Their common arrows form the early bi-fan,
which admits no two-path, so their sets of valid fillings are
disjoint. On one sample, a correct issuance at either filled state
is false at the other and hence has probability at most \(\alpha\).
When a mediator is present, issue each filling with probability
\(\alpha\) and otherwise abstain, attaining this bound for
\(0<\alpha\le1/2\).

For a split, the nomination law is common to the two filled states.
In at least one of them the probability of nominating a valid
filling is at most \(1/2\). Each such nomination faces the same
verification law at the other state, where it is invalid. Its
conditional acceptance probability is thus at most \(\alpha\).
Upon observing presence, choose between the two fillings with
equal probabilities. Accept with probability \(\alpha\) on a fresh
indication of presence, attaining \(\alpha/2\).
On absence, nominate the separator and accept it if the next
row also records absence.
With identities retained, matching the two records verifies the
appropriate witness exactly. For each frozen report the verifier
checks the required identity or absence on its own row.

\paragraph*{One square, three sample sizes.}
Let \(r\ge2\). The early graph has two sources pointing to two receivers.
An active terminal receives arrows from all four vertices. Appending
it to the four arcs fills the perimeter over \(\Ftwo\).
At positive state \(i\), all but terminal \(i\) are active. At a
negative state none is active. Every filling uses some terminal,
so a uniform terminal is optimal on the positive cluster, with
coverage \(1-1/r\). A single edge separates in the negative state.

Take \((\alpha,p)=(0.05,0.80)\). The critical multiplicity is
\(r=17\), since \(p/s=16/17\). Here is one explicit observation
model. With probability \(1/4\) the clean row is uniform on
\(\{0,1,\ldots,r,-\}\). Otherwise it equals \(-\) in the negative
state, and in state \(i\) it reveals \(i\) with probability
\(1/[2(r-1)]\), returning \(0\) otherwise. Power is required at every state.
The positive envelope has mass \(11/8\) and each mixed pair
has mass \(7/4\). For \(g=3/11-e\downarrow0\) and fixed \(r\),
we obtain
\[
\setlength{\arraycolsep}{6pt}
\begin{array}{lccc}
\toprule
  &2\le r<17&r=17&r>17\\
\midrule
 \text{Label alone} &1&1&1\\
 \text{Same-sample witness} &g^{-2}&\log(1/g)&1\\
 \text{Independent verification, including search} &g^{-2}&g^{-2}&g^{-2}\\
\bottomrule
\end{array}
\]
Entries are orders. With 18 terminals and contamination \(0.30\),
233 rows suffice for same-sample reporting. No finite number
suffices for independent verification.
\paragraph*{Proof of the three rates for the square.} In the terminal example every filling uses a terminal, so the
uniform lottery is optimal by averaging. The full positive
cluster and mixed pairs have masses \(11/8,7/4\), respectively,
and proper positive subsets share a terminal. Hence the split
threshold is \(3/11\), the label threshold \(3/7\), and the
same-sample threshold \(3/11\) for \(r\le17\), \(3/7\) otherwise.
The excess mass of the positive envelope is
\(h=(1-e)11/8-1=11g/8\).
At \(r=17\) classify labels to error \(o(g)\) in \(O(\log(1/g))\)
rows using the minus-symbol frequency, whose worst means remain
separated. Issue survival on a negative classification. Otherwise
partition symbols into \(D_i\) by a maximizing positive law and
put \(b_i=(1-e)P_i(D_i)\), \(h=\sum b_i-1=11g/8\).
On one independent letter \(X\) give terminal \(i\) mass
\(1/20+\gamma(b_i-h/17-\mathbf1_{X\in D_i})\) for small fixed
\(\gamma>0\). Masses are nonnegative and sum to \(17/20\).
At \(i\) every contaminated law gives \(D_i\) probability at
least \(b_i\), so the sole false mass averages
at most \(1/20-\gamma h/17\),
absorbing classification error. Finally at \(r=18,e=0.30\)
the minus-frequency gap is at least \(9/40\). Midpoint error
on 233 rows is at most \(\exp[-233(9/40)^2/2]<1/360\).
Issue survival or, on positive classification, a uniform terminal
with probability \(17/20\). Positive success and error before
classification losses are \(289/360,17/360\). Allowing \(1/360\)
for misclassification gives success at least \(4/5\) and error at most \(1/20\).

\paragraph*{Why support matters at the endpoint.}
Keep the 17 terminals and risks just used, but take clean laws
\(P_i=(1-q)\delta_0+q\delta_i\), \(P_-=\delta_-\),
\(0<q<1/16\). Mix every clean law, including \(P_-\), with weight \(\zeta\) of the same
strictly positive law on the full alphabet before contamination, \(0\le\zeta<1\).
Write \(a=(1-\zeta)16q\), \(e_0=a/(1+a)\).
The total cap is finite exactly below \(e_0\). The same-sample
cap is finite there and also at equality precisely when
\(\zeta=0\). Indeed the positive envelope has mass \(1+a\),
a mixed pair has mass \(2-\zeta>1+a\), and proper positive
subsets share a terminal. At a common positive law the average
success constraint forces positive issuance at least \(17/20\).
The average error constraint then rules out negative issuance,
impossible with full support. Such a common law exists above
threshold and at equality after smoothing.

At equality without smoothing, vote negative on at least half
negative markers in \(N\) rows. On a negative vote issue survival.
Otherwise issue with probability \(s=17/20\) and select a
uniform terminal, excluding \(j\) if one extra letter is \(j\).
At a positive state \(i\), the observed law \(Q\) has
\(u=Q(-)\le e_0<1/2\) and
\(16Q(i)-\sum_{j\ne i,\,1\le j\le17}Q(j)\ge u\)
by the contamination budget. Thus conditional on issuance
after a positive vote the missing terminal has probability
at most \(1/17-u/272\). The slack \(su/272\) in both risks
covers the vote error for large \(N\), since for marker count \(K\)
\[
 \Pr(K\ge N/2)\le (2/N)E[K\mathbf1_{K\ge N/2}]
 =2u\Pr\{\operatorname{Bin}(N-1,u)\ge N/2-1\}.
\]
The negative state's marker probability is at least \(1-e_0\).

For uniform smoothing \(0<\zeta\le1/2\) put
\(b=(1-e)(1+a)-1>0\). Keeping the critical contaminants
moves each positive product law within \(Nb\) in TV of the
critical product law. Averaging as above bounds negative
issuance there by \(2Nb\). Each critical atom has mass at least
\(\zeta/38\), so \((4/5)(\zeta/38)^N\le2Nb\).
Hence \(N\gtrsim\log(1/b)/(1+\log(1/\zeta))\) for small \(b\).

\section{Four reporting requirements in the same experiment}\label{supp:contracts}

\paragraph*{Independent verification of a binary label.}
For the comparison in Section 4 of the article, let \(S_{\rm lab}\)
be the minimum split cap with a frozen binary label and no specified
witness. For i.i.d.\ rows and \(0<\alpha<p<1\),
\[
 A\le S_{\rm lab}\le 2bA,\qquad
 b=\left\lceil \frac{2}{(p-\alpha)^2}
       \log\frac{3}{\min(\alpha,1-p)}\right\rceil .
\]
Simulating the split gives the lower bound. For finite \(A\),
use two independent panels of \(b\) blocks of \(A\) rows with
independent randomization. Nominate the unique label issued on
more than a fraction \((p+\alpha)/2\) of the first panel, abstaining
otherwise. Apply the same threshold to that label alone on the second.
Each false label has mean frequency at most \(\alpha\), even conditional
on discovery for the fresh panel. A powered true label has mean at least
\(p\). Hoeffding bounds each error by \(\min(\alpha,1-p)/3\), covering
two discovery decisions and one fresh check.

\paragraph*{Where the rates enter.}
For Theorem 4.1, decode the host in Section~\ref{experiment:boundary},
then use Section~\ref{experiment:four} and the two middle upper bounds in
Section~\ref{experiment:packing}.
\begin{center}\small
\begin{tabularx}{\linewidth}{@{}lYY@{}}
\toprule
Task & Lower bound & Procedure\\ \midrule
\(D\) & Mixture of single sign changes & Scan the two sides of each component\\
\(A\) & Matched moments at the orthant boundary & Estimate positive energy by Hermite polynomials\\
\(n\) & Selecting an actual open arrow & Draw a block pair and one arrow per block\\
\(S\) & A necessary arrow of each frozen filling & Screen a pair or a closed side and test on fresh rows\\
\bottomrule
\end{tabularx}
\end{center}
For Theorem 4.2, Section~\ref{experiment:host} realizes quotas,
Sections~\ref{experiment:tests}--\ref{experiment:priors} treat labels
and Section~\ref{experiment:choice} treats witnesses. Check the box for
each prior and decode every physical report.

\paragraph*{Comparing the four tasks.}
Write \(p=1-\beta>\alpha\). Constants may depend on the fixed risks
and spectral bound. Pad to the cap and choose fixed auxiliary errors
summing within the level and miss budgets. The same midpoint argument
gives \(D\lesssim A\) and, for full power regions, the reverse bound
using the detector gap \(1-\epsilon\). Forgetting names and integrating
conditional level~\cite{supp-fithian} give \(A\le n\le S\).
A universal witness per label gives \(n=A\) and \(S\asymp A\) by
the binary comparison.

\subsection{Realizing all quotas with one optional arrow per field}\label{experiment:host}
\begin{proposition}[Realization and decoding]\label{pr:decoder}
Over \(\Ftwo\) one family of polynomial-size hosts realizes all quotas on \(d\)
fields, one registered line per quota. For quota \(k\), each filling
forces \(k\) specified open fields and each separating cochain forces
\(d-k+1\) specified closed fields. Conversely each sufficient list
admits a physical witness valid throughout its sign box.
\end{proposition}
\begin{proof}
Realize connectivity for terminal pairs \(s\ne t\) in any loopless
undirected multigraph retaining edges with open field labels.
At \(-2\lambda\) include arrows from \(p_0,q_0\) to each vertex
\(u\), writing their sum over \(\Ftwo\) as \(D_u\). Register \(D_s+D_t\).
For field \(i\) give \(g_i=x_i\to y_i\) birth \(-\theta_i\).
All remaining arrows enter in \((-2\lambda,0]\). Give \(i\)
private arms \(P_{ij}:x_i\leftarrow a_{ij}\to b_{ij}\to y_i\),
one per occurrence \(j=e\) and one reference \(j=0\).
For \(e=uv\), join \(x_i,y_i\) to \(p_0,q_0\), respectively, by
private bridges \(B_e,C_e\) oriented \(\leftarrow\,\to\,\leftarrow\,\to\).
Give each circuit
\[
 B_e+C_e+P_{ie}+D_u,\qquad B_e+C_e+P_{i0}+D_v
\]
its own sink, with arrows to it from every circuit vertex. These are
all arrows. Order private sources first, then \(p_0,q_0,x_i,b_{ij}\),
then the remaining base vertices and finally the sinks. Early optional
arrows are isolated and there are no early two-paths.

Every base two-path lacks its shortcut. Only \(a_{ij},y_i\)
admit two intermediates (\(b_{ij},x_i\) when \(g_i\) opens),
giving boundaries \(K_{ij}=P_{ij}+g_i\). For paths to a sink,
outside starts have at most one neighbor pointing to that sink
(outside bridge and arm sources see at most an endpoint, and
\(p_0,q_0\) lie inside). Their forbidden rows force zero coefficients.
Inside starts give triangles on the induced circuit with possible
chord \(g_i\). This exhausts generators by endpoint grouping.
Radial cancellation requires a cycle there, spanned by the circuit
and possible \(K_{ij}\). Thus precisely the displayed circuits and
active \(K_{ij}\) generate base-supported boundaries.
In a filling private bridges force equal coefficients on each edge's
two circuits. The occurrence arm forces zero for closed fields.
Otherwise adding both circuits and \(K_{ie}+K_{i0}\) gives \(D_u+D_v\).
On the independent \(D_u\), summing a path or checking parity in
the component of \(s\) proves the connectivity criterion.

A filling remains valid with just its used optional steps open.
Any normalized separator valid somewhere annihilates fixed triangles
and forces closed each field whose generators it fails to annihilate.
Each variable generator uses only one field, so these closures force
survival even ignoring support constraints. Conversely use a path at
a forcing box's least corner. For separation at its greatest corner
let \(t_u\) indicate membership in the component of \(s\). Assign
\(t_u\) to \(p_0u\), zero to \(q_0u\), reference arms and optional
arrows, total \(t_v\) to \(B_e+C_e\), and \(t_u+t_v\) to \(P_{ie}\).
These values annihilate circuits and active arm cycles, hence are
potential differences in each cone base. Put those potentials on
the radial arrows. This normalized separator has fixed support
throughout the box. For quotas, simultaneous adverse settings on
free fields force the claimed list lengths. Both translations enlarge
domains, also for intersections. Keeping the original instructions
and randomization therefore preserves conditional level, same-sample
feasibility and pointwise verification in either support convention.
Series and parallel composition implement AND and OR, hence any
nonconstant monotone table by its minimal conjunctions. For polynomial
size, pad rank \(k\) by \(d-k\) ones and \(k-1\) zeros to odd majority
on \(u=2d-1\) bits. Start with uniform independent leaves and iterate
ternary majority. Correct probability evolves by \(3v^2-2v^3\), with
initial bias at least \(1/(2u)\) amplified by at least \(11/8\) up to
bias \(1/4\). Subsequently error squares with multiplier at most three.
In \(O(\log u)\) levels error falls below \(2^{-u-1}\) per input, so
one formula works everywhere. Expand by constant-size monotone gates,
simplify constants and take all quotas in disjoint auxiliary components
sharing field labels. The host has linear size in this polynomial list.

\end{proof}

\paragraph*{Statistical experiment.}
For \(d\ge2,\ 1\le k\le d\) and \(\lambda>0\), observe
independent complete rows \(X_i\sim N_d(\theta,\Sigma)\). Label \(j\)
opens at \(\theta_j\ge0\). Our binary target and its two power regions are
\begin{equation}\label{quota:sets}
\begin{split}
 f(\theta)&=\mathbf 1\{\#\{j:\theta_j\ge0\}\ge k\},\\
 \mathcal K_b&=\{\theta:f(\theta)=b,\quad
   \operatorname{dist}_2(\theta,\{\nu:f(\nu)\ne b\})\ge\lambda\}.
\end{split}
\end{equation}
Use \(\mathbb R^d\) or \((-4\lambda,4\lambda)^d\) throughout,
including distances in \eqref{quota:sets}. Take identity covariance
or allow at every mean the full class
\begin{equation}\label{quota:band}
   1\le\Sigma_{jj}\le1+w,\qquad
   0\preceq\Sigma\preceq C_{\Sigma}I_d,\qquad 0\le w\le1,\quad C_{\Sigma}\ge2 ,
\end{equation}
with fixed \(C_\Sigma\) and possibly varying \(w\). Distances still
refer to means. For detection choose positive error allowances of sum
at most \(\epsilon\in(0,1)\). For lower bounds use actual worst errors
\(\eta_0,\eta_1\) with \(\eta_0+\eta_1\le\epsilon\).
For \(A,n,S\) require power \(p\) on both regions and level \(\alpha\)
throughout. For \(V_{\rm lab},V_{\rm wit}\), minimize the fresh cap
at each powered mean before taking the worst mean. The oracle uses
the mean to select a valid label or witness and test, uniformly over
covariances, with level after each randomized selection. The pointwise
lower bounds hold at identity covariance.
By Proposition~\ref{pr:decoder}, reporting a monochromatic box costs
as much as specifying \(k\) open or \(d-k+1\) closed labels.
Let \(a=\min(k,d-k+1),\ \ell_d=\log(ed),\
H=\log(ea),\ J=\log(ed/a)\), so \(H+J=\ell_d+1\).
\begin{theorem}[Four costs on a registered line]\label{quota:four}
Each cap has order \(1+B/\lambda^2\) with the factor below. Put
\(Q=\max\{H^2/\ell_d,H\min(w,\lambda/\sqrt d)\}\), using \(w=0\)
at identity covariance.
\begin{equation}\label{quota:table}
\setlength{\arraycolsep}{9pt}\renewcommand{\arraystretch}{1.20}
\begin{array}{c|cccc}
      &D&A&n&S\\ \hline
   B  &aJ^2/\ell_d&d/(\ell_d J^2)&dQ&dH .
\end{array}
\end{equation}
For \(V_{\rm lab},V_{\rm wit}\) the factors are \(a\log(1+\sqrt d/a)\)
and \(dH\), respectively. Split label confirmation has the \(A\)
order. Constants depend only on the risks and, in \eqref{quota:band},
\(C_\Sigma\), uniformly for either mean space and the full physical menus.
\end{theorem}
Orient the smaller quota \(a\) as favorable, taking \(x=\theta\)
with successes \(x_i\ge0\) if \(k=a\), and \(x=-\theta\) with
successes \(x_i>0\) otherwise. In decreasing order, squared distances
on the respective sides are
\begin{equation}\label{quota:geometry}
        E_+(x)=\sum_{i=a}^d(x_{[i]})_+^2,\qquad
        E_-(x)=\sum_{i=1}^a(-x_{[i]})_+^2 .
\end{equation}
Indeed, for \(v_+=\max(v,0)\), leaving the favorable side retains
at most \(a-1\) successes, and entering it costs least by clearing
deficits among the top \(a\). Both spaces allow strict crossings by
limits at zero. See Section~\ref{experiment:point} for pointwise label
verification.

\subsection{One-sided quota tests}\label{experiment:tests}

For the next theorem let the favorable signed mean be \(\mu\)
and write
\[
   \mathcal Q_r=\{\mu:\#\{i:\mu_i\ge0\}>r\},\qquad
   E_r(\mu)=\sum_{i>r}(\mu_+)_{[i]}^2,\qquad 0\le r<d .
\]
Write \(s=d-r\), \(B_r=\log(ed/\max(1,r))\) and \(B_s'=\log(ed/s)\).
The complement of the weak quota is the strict quota of rank
\(s\) for \(-\mu\).

\begin{theorem}[One-sided quota]\label{quota:oneside}
For issuance of this one fixed assertion, require level \(\alpha\)
at every \(\mu\notin\mathcal Q_r\) and power at least \(p\) for
all \(E_r(\mu)\ge\lambda^2\). The least common cap has order
\(1+\mathcal C(d,r)/\lambda^2\), with
\begin{equation}\label{quota:one-price}
 \mathcal C(d,r)=
 \begin{cases}
     d/(\ell_d B_r^2), &r\le d/2,\\
     s(B_s')^2/\ell_d, &r>d/2 .
 \end{cases}
\end{equation}
The result holds for weak and strict successes, on either stated
mean parameter space, and for any covariance class containing the identity
and satisfying \(\Sigma\preceq C_{\Sigma} I_d\) with fixed \(C_{\Sigma}\ge1\).
\end{theorem}

In the first regime a few positive null contributors may be arbitrarily
large. The second requires nearly all labels positive. We test on the
full space and use two separated priors also for \(D\).

\begin{lemma}[Estimating an entire function]\label{quota:complex}
Let \(N\ge2,\ \nu=\sqrt N\mu\). If the class gives no unit marginal
variance floor, add independent \(N_d(0,I_d)\) noise per row.
The resulting \(Y^{(i)}\) have covariance \(\Sigma'\) with
diagonal at least one and norm at most \(C_\Sigma^+=C_\Sigma+1\).
Put \(Y=N^{-1/2}\sum_iY^{(i)}\), \(Z=(Y^{(1)}-Y^{(2)})/\sqrt2\).
Let \(F\) be entire, real on the real line, with
\(|F(x+iy)|\le C_F\exp(T_F|y|)\) for all real \(x,y\). Then
\begin{align}
   \widehat S_F&=\sum_{j=1}^d\operatorname{Re}F(Y_j+iZ_j),
       \qquad\EE\widehat S_F=\sum_j F(\nu_j),\nonumber\\
   \operatorname{Var}\widehat S_F
          &\le 2C_{\Sigma}^{+}d C_F^2 e^{2C_{\Sigma}^{+}T_F^2} .\label{quota:variance}
\end{align}
\end{lemma}

\begin{proof}
The mean \(Y\) and contrast \(Z\) are independent Gaussian vectors
of covariance \(\Sigma'\). Conditional on radius, the angle of
\(Y_j-\nu_j+iZ_j\) is uniform. Circular averaging of the power series
gives unbiasedness. Each summand has second moment at most
\(C_F^2\EE e^{2T_F|Z_j|}\le2C_F^2 e^{2C_\Sigma^+ T_F^2}\).

For independent standardized Gaussian vectors of common correlation
\(R\preceq C_\Sigma^+I_d\) and square-integrable functions \(f_j\)
of their \(j\)th coordinates,
\begin{equation}\label{quota:hermite}
      \operatorname{Var}\Big(\sum_j f_j\Big)
                       \le C_{\Sigma}^{+}\sum_j\operatorname{Var}(f_j).
\end{equation}
Expand the centered functions in products of orthonormal Hermite
polynomials. Each multi-index \(\beta\ne0\) with coefficient vector
\(b_\beta\) contributes \(b_\beta^\top R^{\circ|\beta|}b_\beta\).
Distinct indices are orthogonal by coefficient comparison in
\(\exp(R_{ij}tu)\) for each vector. Completeness holds since orthogonality
to polynomials annihilates all derivatives at zero of the entire
Gaussian-weighted Laplace transform, hence the function by Fourier
uniqueness. Schur multiplication by \(R\) preserves order and fixes
the identity, giving \(R^{\circ l}\preceq C_\Sigma^+ I_d\) for every
entrywise power \(l\ge1\). Pass to the \(L^2\) limit and apply
\eqref{quota:hermite} to the standardized vectors above, whose
correlation norm is at most \(C_\Sigma^+\) by the variance floor.
\end{proof}

\paragraph*{Test statistics for the upper bound.}
Use \(T=10^{-2}\sqrt{\ell_d/C_{\Sigma}^+}\),
\(\operatorname{sinc}(z)=\sin(z)/z\) continued at zero. Estimate energy
near zero despite the \(r\) unrestricted entries and count exceedances
further out. For \(r\le d/2\) take \(j=\max(1,\lfloor10^{-3} B_r\rfloor)\),
\(h_0=j/T\). With first-kind Chebyshev \(T_j\), set
\(F_0(z)=T_j(1+z/(2h_0))^2\operatorname{sinc}(z/h_0)^{4j}\).
It is nonnegative on \(\mathbb R\), at most one on \([-4h_0,0]\)
by the Chebyshev bound. For \(v=-x/h_0>4\) use
\(|T_j(1-v/2)|\le v^j\) and \(|\operatorname{sinc}(v)|\le1/v\).
On the complex plane,
\begin{equation}\label{quota:complex-bound}
             |F_0(x+iy)|\le144^j e^{4T|y|}.
\end{equation}
Indeed the recurrence gives
\(|T_j(1+z/2)|\le[3(1+|z|)]^j\), and the sine bound and the
integral representation give
\(|\operatorname{sinc}(z)|\le2e^{|\operatorname{Im}z|}/(1+|z|)\).
Consequently the null expectation of \(\widehat S_{F_0}\)
is at most \(d+r144^j\lesssim d\), since \(r/d\le e^{1-B_r}\).
For \(v=x/h_0\in[0,1/16]\),
\(\operatorname{arcosh}(1+v/2)\ge\sqrt v/2\) and
\(\log\operatorname{sinc}(v)\ge-v^2\). These follow from
\(\cosh(t)\le1+t^2\) on \([0,1]\) and
\(\sin v/v\ge1-v^2/6\). Thus
\begin{equation}\label{quota:local-energy}
  F_0(x)\ge\tfrac14\exp(j\sqrt v-4jv^2)
       \ge\tfrac14\exp(j\sqrt v/2)\ge c j^4v^2=c j^2T^2 x^2 ,
\end{equation}
using the degree-four term of the exponential series.

For each \(v>0\), put \(l=\max(1,\lfloor Tv/8\rfloor)\),
\(I_l=\int_{\mathbb R}\operatorname{sinc}(z)^{2l}\,dz\), and
\[
    G_v(z)=\frac12+\frac1{I_l}
         \int_0^{T(z-v/2)/l}\operatorname{sinc}(u)^{2l}\,du .
\]
The integral denotes the analytic primitive. On the real line
\(G_v\) is increasing and belongs to \([0,1]\). Integration over
\([-1/\sqrt l,1/\sqrt l]\) gives \(I_l\ge c/\sqrt l\).
There are numerical \(C_1,c_1>0\) with
\begin{equation}\label{quota:smooth-tail}
   \max\big\{\sup_{x\le0}G_v(x),\
             \sup_{x\ge v}(1-G_v(x))\big\}
                                \le C_1e^{-c_1Tv}.
\end{equation}
For \(Tv\ge8\), the relevant tail starts at \(Tv/(2l)\ge4\)
with \(l\ge Tv/16\), so its integral is at most
\(4^{1-2l}/(2l-1)\). For smaller \(Tv\) increase \(C_1\).
Integrating first on the real line and then vertically gives
\(|G_v(x+iy)|\le1+C\sqrt l\,(T|y|/l)e^{2T|y|} \le C'e^{3T|y|}.\)

\paragraph*{A single rule for each quota.}
Choose \(0<\delta<\min(\alpha,1-p)/4\) and \(b_0\) with
\(\|\nu-Y\|_\infty\le b_0\sqrt{\ell_d}\) except with probability
\(\delta\) by Gaussian tails. Use grid \(v=2^l v_0\le2b_0\sqrt{\ell_d}\),
\(l\ge0\) (possibly empty), starting at \(h_0/16\) for \(r\le d/2\)
and \(C_2 B_s'/T\) otherwise, with \(C_2\) large.
Issue if any of the following holds:
\begin{itemize}
\item More than \(r\) entries of \(Y\) exceed \(b_0\sqrt{\ell_d}\).
\item \(r\le d/2\) and \(\widehat S_{F_0}>d+r144^j+d^{3/4}\).
\item \(\widehat S_{G_v}> r+C_1d e^{-c_1Tv}+d^{3/4}\) at some grid point.
\end{itemize}
The \(O(1+\log\ell_d)\) estimates have variances
\(O_{C_\Sigma^+}(d^{1+1/8})\) by \eqref{quota:variance} and
\eqref{quota:complex-bound}, since \(2j\log144+32C_\Sigma^+T^2\le
2\log144+\ell_d/8\) when \(F_0\) is used. By Chebyshev and union
bounds their simultaneous errors exceed \(d^{3/4}\) with probability
at most \(\delta\) for large \(d\). On both good events the null
passes none of the tests by \eqref{quota:smooth-tail} and the
\(F_0\) bound.

If no test passes, trimming the \(r\) largest positive parts of \(\nu\)
leaves none above \(2b_0\sqrt{\ell_d}\).
By \eqref{quota:smooth-tail},
\(N_v=\#\{i:\nu_i\ge v\}\le\EE\widehat S_{G_v}+C_1d e^{-c_1Tv}
\le r+2C_1d e^{-c_1Tv}+2d^{3/4}\).
Summing \(4v^2(N_v-r)_+\) over dyadic bands bounds the residual
energy above \(v_0\) by
\begin{equation}\label{quota:bands}
    C\frac d{T^2}\sum_{l\ge0}(2^l Tv_0)^2
                   e^{-c_1 2^l Tv_0}+C_{b_0}d^{3/4}\ell_d .
\end{equation}
When \(r\le d/2\), \(Tv_0=j/16\) and
\(u^2e^{-c_1u}\le C/u^2\), so the sum is \(O(j^{-2})\).
Below \(v_0\), \eqref{quota:local-energy} bounds the energy by
\(C d/(T^2j^2)\). Since \(j\asymp B_r\le \ell_d\) and
\(\ell_d^4/d^{1/4}\) is bounded, this gives
\(E_r(\nu)\lesssim d/(\ell_d B_r^2)\).

When \(r>d/2\) and \(s\le d^{7/8}\), the first test alone gives
\(E_r(\nu)\le4 b_0^2s\ell_d\lesssim s(B_s')^2/\ell_d\).
For \(s>d^{7/8}\), at most \(s\) residual entries lie below
\(v_0\). Their energy is at most \(s v_0^2\). In
\eqref{quota:bands} the sum is \(O((B_s')^2e^{-B_s'})\)
for \(c_1C_2\ge2\), and \(e^{-B_s'}=s/(ed)\).
Also \(d^{3/4}\ell_d\lesssim s/\ell_d\). This proves
\(E_r(\nu)\lesssim s(B_s')^2/\ell_d\). Taking
\(N\lambda^2\) larger than the corresponding bound proves
the required power. In bounded dimensions, power forces the
\((r+1)\)-st largest positive part to be at least
\(\lambda/\sqrt d\). Simultaneous one-sided sign tests suffice,
with a larger fixed constant. The cap can always include two rows.

\subsection{Matched priors, detection and confirmation}\label{experiment:priors}

At identity covariance and padded cap \(N\), the standardized
mean has law \(N_d(\nu,I_d)\), \(\nu=\sqrt N\mu\), with independent
ancillary residuals. Each orientation needs a different extrapolation
tolerance.

\begin{lemma}[Two tolerances for polynomial extrapolation]
\label{quota:quadrature}
For \(1\le B\le b\) with \(b\) an integer there are signed
measures \(\gamma\) on \([-1,1]\) reproducing polynomial evaluation
through degree \(b\) as follows, with \(\|\gamma\|_{\rm var}=|\gamma|([-1,1])\).
\begin{enumerate}
\item At \(u=c_0/(Bb)\), for any \(\delta_0\in(0,1/10)\) and
\(c_0>0\) sufficiently small depending only on \(\delta_0\),
\(\|\gamma\|_{\rm var}\le1+\delta_0,\quad|\gamma|((-u,1])\le(1+\delta_0)e^{-B}\).
\item At \(-u\) with \(u=c_3B/b\) for numerical \(c_3>0\),
\(\|\gamma\|_{\rm var}\le e^{B/4},\quad |\gamma|([-1,u))\le e^{-3B/4}\).
\end{enumerate}
\end{lemma}

\begin{proof}
Bound a polynomial \(P\) of degree at most \(b\) by one on
\([-1,-u]\) and \(e^B\) on \([-u,1]\), reflecting both intervals
for part 2. Then \(w^bP((w+w^{-1})/2)\) is bounded by \(e^B\)
on the circle and hence the disk. The disk root of \(w+w^{-1}=2z\)
satisfies \(|1/w|\le|z|+\sqrt{1+|z|^2}\le e^{|z|}\). Thus
\(|P|\le e^{5B/4}\) on \(|z|\le t=B/(4b)\). On the half-radius
disk, Cauchy's bound gives Taylor truncation error
\(E\le e^{5B/4}2^{-j}\) at degree \(j\).

Extrapolating the truncation from \([-t/2,-u]\) to \(u\)
(or reflecting), the evaluation modulus including error is at most
\[
 E+(1+E)T_j(1+4u/(t/2-u))
 \le E+(1+E)\cosh(Cj\sqrt{u/t})
\]
for \(u/t\le1/4\). Indeed, after affine rescaling no polynomial
bounded by one on \([-1,1]\) can beat \(|T_j|\) outside. Rescaling
it to agree there would force \(j\) further intersections between
alternating extrema. In part 1 choose \(j=\lceil C_3B\rceil\) with
\(E\le\delta_0/8\). Since \(u/t=4c_0/B^2\), small \(c_0\) gives
\(1+\delta_0\). In part 2 take \(j=\lceil16B\rceil\), so \(E<0.001\).
With \(u/t=4c_3\) small the bound is at most
\(0.001+1.001\cosh(B/8)\le e^{B/4}\).

For \(v(x)=(1,x,\ldots,x^b)\), form the compact convex hull of
\(\pm v(x)\) on the first interval and \(\pm e^{-B}v(x)\) on the
second. The evaluation vector lies in the hull scaled by the
respective bound, since separation would give a contradicting
polynomial. The finite convex combination gives \(\gamma\), with
the smaller variation bound outside the first interval.
\end{proof}

\begin{lemma}[Gaussian convolution after moment matching]\label{lem:mix}
Let two mixing probabilities on \([-A,A]\) have the same moments
through degree \(b\ge1\). Convolve with \(N(0,\sigma^2)\) to obtain
\(f_0,f_1\), and let \(\phi_\sigma\) denote its density.
If \(A^2/\sigma^2\le b/D\), \(D>e\), then
\begin{equation}\label{quota:moments}
 \int (f_1-f_0)^2/\phi_\sigma
 \le 4\sum_{l>b}(b/D)^l/l!\le C_D(e/D)^b .
\end{equation}
The variation distance of \(P\) independent copies is at most
\(P\sqrt{C_D}(e/D)^{b/2}/2\).
\end{lemma}
\begin{proof}
Write \(\Delta\) for the signed difference of the mixing laws.
Integration of the Gaussian likelihood products gives the left
side as \(\iint\exp(xy/\sigma^2)\,d\Delta(x)d\Delta(y)\).
Indeed the exponential series converges absolutely on the
bounded support and the first \(b+1\) terms cancel.
Use \(\|\Delta\|_1\le2\), the factorial bound \(l!\ge(l/e)^l\)
and a geometric series. Cauchy--Schwarz with weight \(\phi_\sigma\)
and telescoping the product yield the variation bound.
\end{proof}
Use \(\sigma=1,D=100,\ b=\lceil C_4\ell_d\rceil\) with \(C_4\)
large. For standardized means drawn independently on scale
\(\sqrt b/10\), \eqref{quota:moments} makes product variation \(o(1)\)
uniformly in the quota.

\paragraph*{The first regime.}
For \(r\le d/2\) take \(M\) large depending on risks,
\(B=\log(Md/\max(1,r))\asymp B_r\) and \(C_4\) ensuring \(b\ge B\).
In part 1 of Lemma~\ref{quota:quadrature}, normalize the Jordan
parts of \(\delta_u-\gamma\) to laws \(\pi_1,\pi_0\). Their common
unnormalized mass lies between \(1-(1+\delta_0)e^{-B}\) and
\(1+\delta_0/2\), so for small \(\delta_0\) and large \(M\),
\(\pi_1\{u\}\ge0.9,\ \pi_0((-u,1])\le2e^{-B}\).
Under \(\pi_1\), at least \(3d/4\) entries equal \(u\sqrt b/10\)
with high probability, leaving energy at least
\(dbu^2/400\gtrsim d/(\ell_d B_r^2)\) after trimming \(r\).
Under \(\pi_0\) the expected nonnegative count is at most
\(2\max(1,r)/M\), so the null fails with probability at most
\(2/M\), even at \(r=0\). For \(N\lambda^2\) below a small multiple
of this energy, the unconditioned issuance gap must be at least
\(p(1-o(1))-\alpha-2/M>0\), contradicting moment matching.

For \(\epsilon_0d\le s\le(d+1)/2\) with fixed \(\epsilon_0>0\),
choose \(\delta_0,M\) so both \(\pi_1\{u\},\pi_0([-1,-u])\)
exceed \(1-\epsilon_0/8\). With high probability at least
\((1-\epsilon_0/4)d\) coordinates have the respective strong sign.
Trimming \(r\) positives or retaining the \(r+1\) largest values
to count negative deficits thus leaves order \(d\) strong entries
of the required sign. Both energies are \(\gtrsim_{\epsilon_0}
d/\ell_d\), giving the interior lower bound and two separated
power events for detection.

\paragraph*{Few permitted closures.}
Suppose \(s<\epsilon_0d\), where \(\epsilon_0\) will be chosen
in terms of the risks. Put \(B=B_s'\). With the measure of
part 2 of Lemma~\ref{quota:quadrature}, write
\(\Gamma_+-\Gamma_-=\delta_{-u}-\gamma\) for the Jordan
decomposition. Each part has mass \(m_0\le(1+e^{B/4})/2\).
Fix \(M\) large, put \(\omega=Ms/d\), and reduce
\(\epsilon_0\) so that \(\omega m_0\le1\). Use
\[
 \pi_0=\omega\Gamma_++(1-\omega m_0)\delta_u,\qquad
 \pi_1=\omega\Gamma_-+(1-\omega m_0)\delta_u.
\]
These moment-matching probabilities satisfy
\(\pi_0\{-u\}\ge\omega(1-e^{-3B/4}),\
\pi_1([-1,u))\le\omega e^{-3B/4}\). Put \(v=u\sqrt b/10\).
With probability \(1-\delta\) or higher under \(\pi_0\), at least
\(2s\) entries equal \(-v\) by the binomial lower tail (expectation
at least \(Ms/2\), \(M\) large). Hence the \(r+1\) largest contain
at least \(s\) entries at most \(-v\), giving the null and opposite
energy at least \(sv^2\). Under \(\pi_1\), fewer than \(s/2\) entries
lie below \(v\) with probability at least \(1-\delta\), by Markov's
inequality with expectation at most \(Ms e^{-3B/4}\) and sufficiently
small \(\epsilon_0\), even for \(s=1\). The trimmed energy is at least
\(sbu^2/200\gtrsim s(B_s')^2/\ell_d\). The required issuance gap
\(p(1-\delta)-\alpha-\delta>0\) for small \(\delta\) again contradicts
\eqref{quota:moments} at sufficiently small caps.

\paragraph*{Keeping all priors in the original box.}
Pad to \(N_0=\lfloor c\mathcal C(d,r)/\lambda^2\rfloor\) for sufficiently
small fixed \(c\). If the unrounded cap is below two, zero rows
already fail. Otherwise \(N_0\) is at least half the unrounded cap,
so \(\|\mu\|_\infty\le\sqrt b/(10\sqrt{N_0})\).
For \(r\le d/2\) this is \(O(\lambda\ell_d B_r/\sqrt d)=o(\lambda)\).
For \(r>d/2\) it is \(O(\lambda\ell_d/(\sqrt s B_s'))\), which is
\(o(\lambda)\) for \(s>\sqrt d\) and below \(4\lambda\) for
\(s\le\sqrt d\) above a fixed constant since \(B_s'\ge\ell_d/2\).

For bounded \(s\), take \(s-1\) entries at \(-\lambda\) and the
rest at \(+\lambda\). Change one of the positive entries to
\(-\lambda\), mixing uniformly over its location. The initial
mean lies in the positive power region, and every alternative lies in the negative power region. The divergence from the initial \(N\)-row law is
\begin{equation}\label{quota:flip}
                     \frac{e^{4N\lambda^2}-1}{d-s+1}
\end{equation}
by the orthogonality of the distinct shifts. This yields
\(N\gtrsim \ell_d/\lambda^2\) in the bounded-\(s\) range.
The same comparison for bounded \(d\) gives
\(\Omega(\lambda^{-2})\). This completes the proof of
Theorem~\ref{quota:oneside}. The estimates allowed all nonpositive
values in the null bounds, and every strong atom used in the
power comparisons was strictly signed. Thus changing sign
ownership at zero preserves the rates. For the unrestricted
spectral ball \(0\preceq\Sigma\preceq K I_d\), \(K>0\),
rescaling by \(1/\sqrt K\) gives the one-sided order
\(1+K\mathcal C(d,r)/\lambda^2\) with constants independent of \(K\).

\paragraph*{Why detection pays for the cheaper side.}
Apply Theorem~\ref{quota:oneside} to \(-x\) with \(r=d-a\)
and the complementary sign convention in \eqref{quota:geometry}.
Declare the adverse label on passing, the favorable label otherwise,
with size and miss within their allowances. This costs factor
\(aJ^2/\ell_d\), including either midpoint up to constants.

For necessity no behavior between the power sets is prescribed.
Opposite power events of prior probability at least \(1-\delta\)
force a declaration gap at least \(\Delta_0-2\delta\), where
\(\Delta_0=1-\eta_0-\eta_1\ge1-\epsilon\) and
\(\delta<\Delta_0/8\). Use \(s=a\) in the orientation \(-x\).
For \(a<\epsilon_0d\), the two events for few closures respectively
give \(E_+(\sqrt{N_0}x)\ge av^2\) after trimming \(a-1\) of the
\(2a\) strong positives and \(E_-(\sqrt{N_0}x)\ge av^2/2\)
since fewer than \(a/2\) entries exceed \(-v\). Both exceed
\(N_0\lambda^2\) at small \(c\). For larger \(a\), including the
odd midpoint, use both interior events. The preceding support
checks apply, with \eqref{quota:flip} for bounded \(a\).

\paragraph*{Why honest issuance pays for the costlier side.}
Run both tests with small fixed errors, issuing only a unique pass.
A wrong label requires a false pass and failure of correct issuance
requires a false pass or miss. A fresh block checks the nominated
label at the same order. Conversely each full null imposes its
one-sided bound. For \(r=a-1\) the favorable factor is
\(d/(\ell_d J^2)\). The other factor divided by it is
\((a/d)J^4=O(1)\), proving both label columns in Theorem~\ref{quota:four}.
\subsection{Quota proofs for same-sample and independent verification}\label{experiment:choice}

Set \(h=\lambda/\sqrt d\) and orient observations as in
\eqref{quota:geometry}. On the adverse power region the largest
deficit among the first \(a\) entries is at least \(\lambda/\sqrt a\).
Thus at least \(d-a+1\) adverse means reach this gap. Select that many
exceeding half the gap in the signed sample means, abstaining if necessary.
With \(O(1+C_\Sigma a\ell_d/\lambda^2)\) rows, Gaussian tails bound all
errors by a quarter gap with high probability. This controls wrong
selection throughout the parameter space and ensures power, also for
a fresh intersection of one-sided tests at the same cost. Any invalid
nomination fails at least one required sign, giving full-null level.

Both this cost and the independent label pilot cost \(A\) fit within
\(O(1+dH^2/(\ell_d\lambda^2))\) since \((a/d)(\ell_d/H)^2=O(1)\)
and \(HJ\ge\ell_d\). For same-sample issuance, apply the pilot's
chosen rule on independent rows. Both rules retain level even if the
pilot errs. For a split, include the pilot in discovery and verify just
the nomination. A supplied anchor specifies the side. Allocate fixed
errors summing to less than \(\min(1-p,\alpha)\).

\paragraph*{A lower bound after each nomination.}
At the favorable power anchor with all entries \(b=\lambda/\sqrt{d-a+1}\)
and identity noise, decode \(a\) successes from any valid witness. Move
a uniformly chosen one to \(-\epsilon\). Each such change invalidates
the witness, possibly preserving its conclusion. Orthogonality of the
shifts gives, for \(N\) rows, limiting chi-square divergence of this
mixture from the anchor as \(\epsilon\downarrow0\) equal to
\begin{equation}\label{quota:fresh}
               \frac{\exp(Nb^2)-1}{a}.
\end{equation}
For \(N\le c dH/\lambda^2\) this is uniformly small as \(c\downarrow0\).
After any history and randomization nominating a valid witness, full-null
level thus bounds acceptance by \((p+\alpha)/2\) for small \(c\), even
granting the whole cap as fresh rows. Invalid nominations cannot issue
correctly. Integration gives both \(V_{\rm wit}\) and \(S\) lower bounds,
including bounded stopping. Conversely a supplied favorable mean has
\(x_{[a]}\ge h\) by \eqref{quota:geometry}. Intersect fresh marginal tests
of its \(a\) strongest signs and bound misses by a union bound, giving
the factor \(dH\).

\paragraph*{A split rule using just an upper bound on variance.}
Under \(\Sigma\preceq C_\Sigma I_d\), even with zero marginal variances,
take \(N=\lceil CC_\Sigma dH/\lambda^2\rceil\) discovery rows and draw
\(a\) labels without replacement proportionally to \(W_j=(\bar X_j-3h/4)_+^2\),
abstaining if weights run out. Bad labels \(x_j<h/2\) have
\(\mathbb EW_j\le C'h^2e^{-c'CH}\) by Gaussian tails, so their total
weight exceeds \(\delta\lambda^2/a\) with probability at most \(\delta\)
by Markov for large \(C\). Also \(\mathbb E\|\bar X-x\|^2\le\lambda^2/(CH)\),
giving \(\|\bar X-x\|\le\lambda/8\) with high probability.
On the favorable power region after fewer than \(a\) removals the remaining
positive means have norm at least \(\lambda\), hence remaining weight
at least \((\lambda-3h\sqrt d/4-\lambda/8)^2=\lambda^2/64\) on this event.
Together the two events bound the chance of any bad draw by \(64\delta\).
Fresh tests at gap \(h/2\) cost \(O(1+C_\Sigma dH/\lambda^2)\) more rows.
Thus the \(S\) and pointwise upper bounds need only a spectral cap, with
matching lower bounds whenever identity noise is included.

\paragraph*{Why conditioning matters.}
Compare level averaged over nominations at a supplied anchor with
conditional level (Section~\ref{decision:split}). For \(k=1\), identity
noise and a filling power anchor \(x\), nominate label \(j\) with
probability \(\pi_j=(x_j)_+^2/E\), \(E=\|x_+\|^2\ge\lambda^2\).
Accept on two fresh \(N\)-row blocks if
\((\bar X_1-x)^\top(\bar X_2-x)\le\alpha\lambda^2/4\).
At \(x'\), marginal invalid issuance equals acceptance probability times
\(b'=\sum_{j:x'_j<0}\pi_j\), hence is controlled if \(b'\le\alpha\).
Otherwise the statistic has mean \(T=\|x'-x\|^2\ge b'E>\alpha\lambda^2\)
and variance \(d/N^2+2T/N\). At the anchor \(T=0\). Chebyshev gives both
guarantees for \(N=\lceil C\sqrt d/\lambda^2\rceil\). At survival power
states all means are at most \(-\lambda\), so checking all closed costs
\(O(1+\ell_d/\lambda^2)\). The worst pointwise marginal cost is thus
\(O(1+\sqrt d/\lambda^2)\), versus order \(1+d/\lambda^2\) under
\eqref{quota:fresh}.

\paragraph*{The cost of naming the labels.}
Independently assign \(x_j=Bh\) with probability \(\gamma\) and
\(-Bh\) otherwise. For \(a\le\gamma_0d/4\) use
\((\gamma,B)=(\gamma_0,2/\sqrt{\gamma_0})\) with \(\gamma_0\) small
depending on \(p\). Otherwise use \((3/4,4)\). For large \(d\) both
priors lie in the open box. With probability tending to one at least
\(\gamma_0d/2\) or \(5d/8\) signs respectively are favorable, leaving
energy at least \(\lambda^2\) after \(a-1\) deletions, hence favorable power.

Under identity noise \(\sqrt N\bar X_j\le Bh\sqrt N+C_8\sqrt{\ell_d}\)
simultaneously with high probability. If \(Nh^2\le cH^2/\ell_d\), small
\(c\) bounds each log likelihood ratio \(2BhN\bar X_j\) by \(H/2\).
Conditional on all observations and private randomness, even after early
stopping, signs remain independent under the original prior with posterior
odds against success at least \((1-\gamma)/(\gamma\sqrt{ea})\).
Thus any favorable nomination has conditional validity probability at most
\begin{equation}\label{quota:odds}
       \left(1+\frac{1-\gamma}{\gamma\sqrt{ea}}\right)^{-a}
\end{equation}
on this event. By \((1+t)^a\ge1+at\) this is below \(p/2\) for small
\(\gamma_0\) in the first regime, and tends to zero in the second,
contradicting required prior success \(p(1-o(1))\).

For \(a>\gamma_0d/4\), \(H\asymp\ell_d\) suffices. Otherwise if \(w>0\)
put \(\Delta=\min(w,h)\). Independently give successes variance one and
failures \(1+\Delta\), as permitted by \eqref{quota:band}. Maximizing the
single-observation log likelihood ratio gives
\(\tfrac12\log(1+\Delta)+2B^2h^2/\Delta\le C_Bh^2/\Delta\).
Hence \(Nh^2\le cH\Delta\) implies \eqref{quota:odds} deterministically.
For bounded \(d\) use \eqref{quota:flip}. This proves the \(n\) lower
bound for arbitrary physical witnesses.

\begin{lemma}[Selection under a variance band]\label{quota:calibration}
Fix \(0<\delta_0<1/2\). In \eqref{quota:band} there is a rule
using \(O(1+Q/h^2)\) rows that returns \(a\) distinct labels
or abstains. Throughout the parameter space the probability of selecting
any \(x_j<h/4\) is at most \(\delta_0\). When \(E_+(x)\ge\lambda^2\)
the abstention probability is also at most \(\delta_0\).
Constants depend only on \(\delta_0,C_{\Sigma}\).
\end{lemma}

\begin{proof}
Take \(N=2+\lceil C Q/h^2\rceil\), \(z=h\sqrt N\),
\(Z_j=\sqrt N(\bar X_j-h/4)\) and \(y_j=(\mathbb E Z_j)_+\).
First count \(Z_j>T_0=B_0\sqrt{\ell_d}\). For large \(B_0\), with
probability \(1-\delta\) or greater this counts no bad label
(\(x_j<h/4\)) and all \(y_j\ge2T_0\), taking \(\delta\) a small
multiple of \(\delta_0\). If fewer than \(a\) means meet this last
threshold, omit the largest \(a-1\) means in the power calculation.
The remaining positive parts of \(\sqrt N x\) have norm at least
\(\sqrt d z\), hence at least \(3\sqrt d z/4\) after subtracting \(z/4\)
and taking positive parts. Discarding terms below \(z/4\) gives
\begin{equation}\label{quota:moderate}
          \sum_{j:\ z/4\le y_j<2T_0}y_j^2\ge dz^2/2 .
\end{equation}
This deterministic alternative avoids conditioning on observed crossings.

Choose \(A_1\) large before \(C\). If \(\ell_d\le2A_1(H+\log\ell_d)\),
then \(\ell_d\le C_{A_1}H\) and large \(C\) gives \(z^2\ge32T_0^2\),
excluding \eqref{quota:moderate}. Otherwise supplement the first rule
at dyadic \(l=1,2,4,\ldots\le\ell_d\) with
\[
 J_l^*=H+\log l,\qquad
 R_l=\begin{cases}
          d,&w=0,\\
          \min(d,\exp(A_1J_l^*/w)),&0<w<h,\\
          \exp(A_1J_l^*),&w\ge h .
       \end{cases}
\]
Set \(\overline\Phi(t_l)=\delta/(R_l l^2)\) for the standard normal
upper tail. Then \(A_1J_l^*\le\log R_l\le\log d\) and
\(t_l^2\asymp_\delta\log R_l\). Count \(Z_j>\sqrt{1+w}\,t_l\)
with probability \(R_l/d\), using independent coins across labels and
scales. For \(w\ge h\) also count shifted columns
\((X_{ij}-h/4)_{i=1}^N\) whose cosine with the all-ones vector exceeds
the upper spherical quantile \(v\) of probability \(\delta/d\) in dimension
\(N\). This cosine increases with shifted mean and at zero has a
variance-free law. A bad label crosses with probability at most
\(\delta/(dl^2)\) per scale and \(\delta/d\) for the angle. A union
bound including the first rule controls bad selection. Return any \(a\)
distinct counted labels, abstaining if necessary.

Let \(I_j\) indicate any count for \(j\). For each term of
\eqref{quota:moderate} and preassigned large \(M_0\) we claim
\begin{equation}\label{quota:gain}
          \Pr(I_j=1)\ge\frac{M_0a}{d}\cdot\frac{y_j^2}{z^2}.
\end{equation}
Choose dyadic \(l\) with \(lz/4\le y_j<lz/2\), possible since
\(8T_0/z\le\ell_d\) for large \(C\). As \(al^4\le\exp(4J_l^*)\), it
suffices to reach \(\delta\exp(B_1J_l^*)/(dl^2)\) with \(B_1\)
large. Choose \(A_1\) depending on \(B_1,\delta\), then \(C\).

For \(w<h\), \(w^2t_l^2\lesssim_\delta A_1wJ_l^*\), \(z^2\ge CHw\)
and \(l^2H\ge J_l^*\) imply \(y_j\ge2wt_l\). Standardizing a
nonnegative threshold numerator can only reduce it, so the pre-coin
crossing probability is at least
\(\overline\Phi(t_l-\min(y_j/2,t_l/2))\), also valid for a negative
numerator. Integrating the normal hazard, at least its argument on the
positive axis, gains a factor \(\exp(c\min(t_l y_j,t_l^2))\) over
\(\overline\Phi(t_l)\). Here \(t_l y_j\gtrsim_\delta l\sqrt C H\) if
\(R_l=d\) and \(\gtrsim_\delta l\sqrt{C A_1 HJ_l^*}\) otherwise. Since
\(lH\ge J_l^*\) and \(t_l^2\gtrsim_\delta A_1J_l^*\), multiplying by
the coin probability gives the required bound.

When \(w\ge h\) and \(y_j\ge2\sqrt{1+w}\,t_l\), the ordinary
rule including its coin has probability at least \(R_l/(2d)\).
Otherwise \(y_j\lesssim_\delta\sqrt{A_1J_l^*}\). Since
\(z\sqrt N=Nh\ge CH\), this implies
\[
   N\gtrsim_\delta\frac{C^2l^2H^2}{A_1J_l^*},\qquad
   y_j\sqrt N\ge ClH/4,\qquad y_j\sqrt{\ell_d}\ge\sqrt C lH/4 .
\]
Write a standard Gaussian vector as \(RU\) with independent radius
and direction, first axis along the all-ones vector. Then
\(v\sqrt N\gtrsim\sqrt{\ell_d\wedge N}\). Indeed the event that
the first coordinate exceeds \(c_1\sqrt{\ell_d\wedge N}\) and squared
orthogonal norm is at most \(2N\) implies this order for \(U_1\sqrt N\)
and has probability at least
\(\overline\Phi(c_1\sqrt{\ell_d\wedge N})/2>\delta/d\) for small
\(c_1\) and large \(\ell_d\). The first two moments of \(R^2\)
give \(\Pr(R\ge\sqrt N/2)\gtrsim1\).

Reduce the standardized shift to \(u=\min(y_j/\sqrt2,v\sqrt N/2)\)
by monotonicity. On \(\{U_1>v,\ R\ge\sqrt N/2\}\) the likelihood ratio
is at least \(\exp(uv\sqrt N/2-u^2/2)\ge\exp(uv\sqrt N/4)\).
The angular probability is therefore at least
\[
       \frac{c\delta}{d}
         \exp\big\{c\min(y_j\sqrt{\ell_d\wedge N},\ell_d\wedge N)\big\}.
\]
Each term in the minimum can exceed any required multiple
of \(J_l^*\) by the displayed bounds and \(\ell_d>2A_1J_l^*\).
This proves \eqref{quota:gain}.

By \eqref{quota:moderate} and \eqref{quota:gain},
\(\mathbb E\sum_j I_j\ge M_0a/2\). Conditional on the rows the counts
are independent Bernoulli with probabilities \(q_j\). The row correlation
norm is at most \(C_\Sigma\), so \eqref{quota:hermite} gives
\[
    \operatorname{Var}\Big(\sum_j I_j\Big)
    \le\sum_j\mathbb E[q_j(1-q_j)]+C_{\Sigma}\sum_j\operatorname{Var}(q_j)
    \le C_{\Sigma}\sum_j\mathbb E I_j .
\]
Chebyshev now gives power for large \(M_0\).
\end{proof}

Apply Lemma~\ref{quota:calibration} on the favorable side
after the independent pilot, issuing any witness built from
the selected signs. The adverse screen and pilot costs are
absorbed as above. This proves the four columns and the physical
verification assertion of Theorem~\ref{quota:four}. We return to
the separate label-only assertion in Section~\ref{experiment:point}.

\paragraph*{Conclusion for Theorem 4.2 of the article.} Write \(L=\ell_d\). At fixed \(\lambda\), \(Hh=o(H^2/L)\)
and the ratios follow by division. In fact the limiting exponents
\((u,v)\) of \((n/A,S/n)\) relative to \(L\) satisfy \(u=4-2v\)
for \(0<v\le1\) since then \(J\sim L\), or \(2\le u\le4\) for
\(v=0\). Realize the former by \(a=\lfloor e^{L^{1-v}}\rfloor\)
and the latter by \(a=\lfloor d e^{-L^{(u-2)/2}}\rfloor\) for \(u<4\),
using \(\lfloor\sqrt d\rfloor\) for \(u=4\).

\subsection{Complete boundary of the four-layer host}\label{experiment:boundary}

\begin{lemma}[Decoding on the four-layer host]\label{lem:fourdecode}
On the four-layer host of Theorem 4.1, write \(A_C,D_C\) for
the scored sides of middle component \(C\).
A filling exists exactly when one component has an open arrow
on each side. The steps of every filling contain such a pair.
Conversely, any such pair supplies a filling using no other
optional steps. A separating cochain normalized on \(\zeta\)
selects a fully closed side in every component by its evaluation
on the permanent cycle \(\beta_C\) below. Every selection of closed
sides is realized by a separator supported on permanent arrows.
\end{lemma}
\begin{proof}
\emph{Filling equations.}
Use the arrows of Section 4.1 of the article, allowing any middle
support without isolates and with root \((1,1)\). Write \(X,Y\) for
the coefficients on \(u_1a_id_j,a_id_jv_1\), respectively, and
\(r_i,t_j\) for row and column sums of \(Y\). Reading the rows
\(u_1d_j,a_id_j,d_jv_1,d_jv_2,e_i,u_1a_i\) over \(\Ftwo\) gives
in turn zero column sums of \(X\), array \(X+Y+\mathbf1_{11}\)
on \(a_id_jv_2\), common coefficient \(t_j\) on both \(u_2d_jv_l\),
and \(r_i,\mathbf1_{i=1}+\sum_jX_{ij}+r_i\) on \(u_1a_iv_1,u_1a_iv_2\).
Use zero for unavailable terms, forcing \(r_i,t_j\) zero at closed
vertices. The remaining scaffold paths
\(u_1a_0v_1,u_2a_0v_1,u_2bv_2,bd_+v_2\) have coefficient one,
\(u_2bd_+\) zero by its forbidden shortcut. Substitution satisfies
all remaining nonterminal rows and leaves \(1+\sum Y_{ij}\) in each
terminal row. Thus \(X=Y=0\) solves the relaxed system, and \(X=0\)
with \(Y\) a path between opposite open vertices solves the complete
one. Otherwise every component total vanishes by one marginal.
For the path construction only the selected endpoints have odd
marginal sums, so only their optional steps are needed.

\emph{Decoding and constructing separators.}
To check all cochains first omit optional arrows. Eliminate
\(a_id_j,bd_+\) by their triangles ending at \(v_2\). Removing
\(u_1a_i,d_jv_1\) now leaves a tree. The fundamental cycles are
\[
 \alpha_i=u_1a_i+a_iv_2+u_1a_0+u_2a_0+u_2b+bv_2,\qquad
 \beta_j=d_jv_1+d_jv_2+a_0v_1+u_2a_0+u_2b+bv_2 .
\]
At each absent shortcut the differences between available paths span
its zero-sum constraint. At \(u_1v_2\) these identify the \(\alpha_i\)
with \(\xi=[\zeta]\), and \(u_1d_j\) adds nothing. At \(a_iv_1\)
they identify neighboring \(\beta_j\), giving one \(\beta_C\)
per component. Other missing rows have at most one intermediate.
An open \(e_i\) is eliminated as \(a_iv_2+d_jv_2+d_jv_1\) by a triangle,
with choices differing by the preceding relations. Pairing at \(u_1v_1\)
against the path through \(a_0\) gives \(\xi+\beta_C=0\).
Eliminate \(f_j\) as \(u_2b+bv_2+d_jv_2\) by pairing at \(u_2v_2\).
Pairing at \(u_2v_1\) through \(a_0\) gives \(\beta_C=0\).
No path uses two optional arrows, and these reference pairings span
all new constraints. A cochain normalized on \(\xi\) therefore
designates the \(e\)-side closed when its value on \(\beta_C\)
is zero and the \(f\)-side otherwise. Conversely set the value on
\(u_2a_0\) to one, on \(d_jv_1\) to the indicator that the
\(e\)-side of its component is designated closed, and elsewhere to zero.
Indeed every triangle evaluates to zero and for each missing shortcut
all paths have equal evaluation, including \(u_2v_1\).
This works with permanent support. Closing a side per component or
opening one pair gives exactly the two distance infima in the article.

\emph{Decoding an arbitrary filling.}
To apply the existence calculation to a particular chain, delete all
optional arrows that never occur as steps of a path with nonzero
coefficient in that chain. Its ambient boundary is unchanged, and
the prescribed early cycle still belongs to the allowed space.
Consequently the chain is still admissible, even if a deleted arrow
served as a shortcut. The existence criterion in the reduced graph
forces a pair among the steps actually used. A fixed ordering of
arrows makes its extraction deterministic.
\end{proof}

More generally for four layers allowing \(UA,AD,DV,UD,AV\) let \(F\)
be the missing \(UV\) rows, \(N\) all others, and \(T\) the bipartite
graph of terminal pairs reachable in two steps. Omitting \(F\) loses
precisely the subspace \(Z_1(T)/F(\ker N)\) in first homology, intersected
with the image for a restricted reference subspace. Indeed lift a terminal cycle
to \(Fc\) by choosing actual paths, whose other rows \(Nc\) are physical
and cyclic by boundary cancellation. The class of \(Nc\) is independent
of lift and vanishes exactly when \(Fc\in F(\ker N)\) by subtracting
a true filling. Conversely each relaxed boundary that is a physical
cycle has \(Fc\) cyclic. The loss is thus at most one for two sources
and two sinks, attained here without open pairs.

\subsection{Four costs and the orthant problem}\label{experiment:four}
\paragraph*{Corollary to Theorem 4.1 (known covariance).}
Keep the mean box, power regions, reports and risks fixed. For
\(T\in\{D,A,n,S\}\) write \(T(\Sigma)\) for the minimum cap with
i.i.d.\ \(N_d(\theta,\Sigma)\) records of known covariance.
If \(0<cI_d\preceq\Sigma\preceq CI_d\), then
\[
 \frac{T(I_d)}{\lceil 1/c\rceil}\ \le\ T(\Sigma)\
 \le\ \lceil C\rceil T(I_d).
\]
In particular, fixed spectral bounds preserve all four orders.

\begin{proof}
Average \(k=\lceil C\rceil\) successive records and add independent
centered Gaussian noise of covariance \(I_d-\Sigma/k\).
This gives one \(N_d(\theta,I_d)\) record. Conversely, average
\(l=\lceil1/c\rceil\) identity-covariance records and add independent
centered Gaussian noise of covariance \(\Sigma-I_d/l\).
Both noise covariances are positive semidefinite. Simulate each
requested row from a fresh block with fresh randomization.
A bounded stopping rule then stops at a block boundary, multiplying
the cap by at most the block size. Conditional on the entire raw
discovery history, simulated verification rows still have the
required independent law. Thus each simulation preserves both
power and the full-null guarantee. The same comparison applies
to any fixed reporting problem with these Gaussian experiments.
\end{proof}
\paragraph*{Proof of Theorem 4.1.}
Use \(p=1-\beta\). Any upper bound below can use a fixed fraction
of \(\min(\alpha,1-p,\epsilon)\) for each of its finitely many error
events. Give a successful survival scan priority. A wrong fill on
a survival state then requires false positive issuance by the fill
rule. A wrong survival report requires a scan error. On the power
regions these events and the corresponding misses control the total
failure probability.

Use the comparison table at the start of Section~\ref{supp:contracts}.
Only detection compares the power regions directly. The three other
rules control every invalidating state, for \(S\) after each history.
\paragraph*{Detection.}
Write \(d=2m^2,\ P=d/2\). In each component scan for one side with
all estimates below \(-\lambda/(2\sqrt2)\), giving priority to survival.
With \(O(1+\log(ed)/\lambda^2)\) rows, simultaneous errors are within
\(\lambda/(4\sqrt2)\) with high probability. Then any selected side
has this much negative margin, and a survival state in the power region passes since
it has a side below or at \(-\lambda/\sqrt2\) in each component.
Use the complement for binary detection. With right sides fixed as in
the article, the single left flips from all \(-\lambda\) have mixture
chi-square \((e^{4N\lambda^2}-1)/P\), proving necessity even on the
sign cube. There simultaneous recovery with error below \(\lambda/4\)
and verification tests on frozen signs suffice for all tasks,
with a union bound for power. This detection argument works at arbitrary
widths by flipping the wider sides.

\paragraph*{Honest confirmation.}

For confirmation take \(k=\lceil C\log(eP)\rceil,\ M=\sqrt k/10\)
and \(a=M/(8k^2)\). Interpolate evaluation at \(a\) on the \(k+1\) Chebyshev
extrema of \([-M-a,-a]\). The Lagrange weights alternate in sign,
so their absolute sum is \(T_k(1+4a/M)\le\cosh(1)\) by interpolation.
Normalized Jordan parts of the evaluation atom minus these weights
match moments, with strictly negative null support and alternative
atom mass at least \(2/(1+\cosh(1))\). Section~\ref{experiment:priors}
applies with \(100\) replaced by \(64\). For each component
hold one right score at \(+\lambda\) and every other right score at
\(-\lambda\). Use independent standardized draws for the \(P\)
left scores. At \(N=\lfloor Pa^2/(2\lambda^2)\rfloor\) rows,
when the unfloored quantity is at least two, every raw mean is
\(O(\lambda k^2/\sqrt P)<\tau\) for large \(P\). Otherwise the
one-row bound suffices. Under the alternative the count of positive
atoms is at least \(P/2\) except with probability \(o(1)\).
On this event their total squared energy is at least
\(Pa^2/(2N)\ge\lambda^2\). Capping each component at the right
energy \(\lambda^2\) preserves this lower bound for the sum.
The null always has a closed left side in every component. Conditioning
the alternative on the displayed count changes total variation by
\(o(1)\). Equation~\eqref{quota:moments}, applied with the interpolation
scale (denominator 64 in place of 100), gives product variation \(o(1)\)
for sufficiently large \(C\). The required difference \(p-\alpha\)
is therefore impossible.

\paragraph*{Same-sample lower bound.}
With the same right scores, assign independent left signs with
positive probability \(\pi=p/16\) and common magnitude
\(b=\lambda\sqrt{2/(\pi P)}\). For large \(P\) these means are in
the parameter space. At least \(\pi P/2\) positives imply the filling margin
condition by the same capping argument. This event has probability
at least \(3/4\). Work first under the original product prior.
For \(Z_i=\sqrt N\bar X_i\), every posterior probability of a
positive sign is
\[
 \frac{\pi\exp(2b\sqrt N Z_i)}{1-\pi+\pi\exp(2b\sqrt N Z_i)} .
\]
With probability at least \(1-p/8\) all \(Z_i\) are at most
\(b\sqrt N+\sqrt{2\log(8P/p)}\), by the union bound. Thus for
\(N\le c_p P/(\lambda^2\log(eP))\) every multiplier is at most
four and every posterior probability at most \(4\pi\).
Lemma~\ref{lem:fourdecode} extracts one required left sign from
any proposed filling. This also bounds the success of a randomized
choice by conditioning on its auxiliary randomization. Restricting to the
prior on the power region gives mean success at most \((4\pi+p/8)/(3/4)<p\).

\paragraph*{Lower bound for independent verification.}
Set all left scores to \(\lambda/\sqrt P\), keeping the same right
scores. This filling state in the power region has energy \(\lambda^2\). For each
frozen true chain move the extracted left score to \(-\delta\),
\(0<\delta<\tau\). That chain fails. Conditional level applies at
this actual countermean for the test fixed at that history. If
the nomination time is \(\tau(h)\), pad its \(N-\tau(h)\) fresh
rows by unused independent observations. Even providing all \(N\) rows afresh, the
acceptance probability at the anchor is at most
\[
 \alpha+\tfrac12\sqrt{\exp\{N(\lambda/\sqrt P+\delta)^2\}-1}.
\]
For almost-sure constraints, take a common full-measure set over
finitely many extracted arrows and a sequence \(\delta\downarrow0\)
using equivalence of the Gaussian prefix laws. Integrate over all
histories, scoring false nominations as zero. Taking the limit gives
\(N\ge P\lambda^{-2}\log(1+4(p-\alpha)^2)\).

\paragraph*{Attainment for all three reporting tasks.}
For each component use the pair of blocks \(A_C,D_C\) in
Section~\ref{experiment:packing}. A fractional cover must pay at least
\(\min(a_{A_C},a_{D_C})\) since its two coefficients sum to at
least one. In fact, minimizing \(a_{A_C}x+a_{D_C}y\) over
\(x,y\ge0,\ x+y\ge1\) has an integral solution, obtained by
choosing the cheaper side. Since the pairs are disjoint, these
local minimizers concatenate to a global integral cover with the
fractional optimum. This is the step that permits us to apply the
fractional bound on the original Euclidean region.
Consequently \(\Delta_I=\Delta_F=d_F^2\), with
\(d_F\) the article's fill distance. The two aggregation thresholds
there have orders \(d/\log^3(ed)\) and \(d/\log(ed)\) since
\(d=2m^2\) and each block has size \(m\). A selected pair gives
the physical filling of Section~\ref{experiment:boundary}. For bounded
dimensions the scan lower bound and the corresponding fixed-size
procedures absorb all constants.
For split discovery instead use
\(N=\lceil Cd/\lambda^2\rceil\) rows and weights \((Z_i)_+^2\)
for \(Z=\sqrt N\theta+G\). The square root of total smaller weight
is distance to the closure of survival in standardized space, thus
at least \(\sqrt N\lambda-\|G\|\) in the filling power region. Weight with
\(\sqrt N\theta_i\le1\) totals at most \(2d+2\|G\|^2\).
The packing probability bound below and \(\EE\|G\|^2=d\) thus give
a pair with both margins above \(1/\sqrt N\) with high probability.
For survival use the scan. Another \(O(N)\) verification rows suffice to
intersect level tests for the two nominated signs or all required
closures, by their margins and the union bound for misses.

For testing \(\nu\le0\) from \(Y\sim N_d(\nu,I)\) the same priors
without right sides give the radius lower bound
\(\sqrt d/\log^{3/2}(ed)\) up to constants \cite{supp-bcg}.
Apply the next label test with one block to independent
\((Y\pm G)/\sqrt2\) for new standard Gaussian \(G\), obtaining the
matching upper bound on the unrestricted mean space, including zero in
the null by the nonpositive score bound. Scalar shifts handle bounded
dimensions.

It remains to justify the two middle upper bounds. We give the
construction for overlapping witnesses so that the role of the
block geometry is explicit.
\subsection{Overlapping witnesses and fractional packing}\label{experiment:packing}

In independent unit Gaussian coordinates partition \([d]\) into
blocks of sizes \(m_j\). Let a finite nonempty family of nonempty
sets \(W\) specify witnesses, each requiring an open coordinate
per included block. At capacities \(a_j=\sum_{i\in j}(\theta_i)_+^2\)
write \(\Delta_I,\Delta_F\) for minimum hitting costs
\(\sum_j a_j y_j\) with \(\sum_{j\in W}y_j\ge1\) for all \(W\),
using binary or \([0,1]\) variables respectively. On product intervals
containing neighborhoods of zero, \(\Delta_I\) is squared distance
to failure by closing a hitting set. For terminal paths the costs
agree by flow decomposition and max-flow min-cut. Suppose all
\(J\) blocks have capacity \(a_j=1\) and the witnesses are all
\(r\)-subsets of the blocks, \(1\le r\le J\). Then
\(\Delta_I=J-r+1\), since the complement of a hitting set
has size at most \(r-1\), and this bound is attained. Averaging the constraints gives
\(\sum_j y_j\ge J/r\), with equality at \(y_j=1/r\), so
\(\Delta_F=J/r\).

For positive confirmation use two independent panels of \(N\) rows
each, giving standardized means \(X,Y\) with mean \(\nu=\sqrt N\theta\).
Set \(\eta=\min(\alpha,\beta)/2\), \(H=\sqrt{2\log(2d/\eta)}\),
\(M=4H\) and within a block of size \(m\) set
\(l=1\vee\lfloor c_0\log(em)\rfloor,\ u=M^2/l^4\).
Score zero if \(X_i<-2H\), \((X_i-H)^2\) if \(X_i>2H\), otherwise
evaluate \(u T_l(1+2z)^2\) replacing \(z^k\) by
\(M^{-k}\operatorname{He}_k(Y_i)\) with probabilists' Hermite polynomials.
Let \(E=\{\|X-\nu\|_\infty\le H\}\), so \(\Pr(E^c)\le\eta\).
Fix any realization \(X=x\) in \(E\). This fixes all branch choices.
Take the following moments over the independent panel \(Y\).
In the middle branch \(|\nu_i|\le3H\) and the conditional mean
evaluates the polynomial at \(\nu_i/M\), at most \(u\) for
\(\nu_i\le0\) and at least \(4\nu_i^2\) otherwise, since
\(T_l'(x)\ge l^2\) on \(x\ge1\) by the hyperbolic cosine formula.
The strong branch gives at least \(\nu_i^2/9\), the discarded means
are negative. The recurrence bounds the absolute coefficient sum
by \(u7^{2l}\), and Hermite translation with centered norms \(\sqrt{k!}\)
bounds each substituted norm by \(((|\nu_i|+\sqrt k)/M)^k\le2^k\)
for \(k\le2l\). Hence conditional block standard deviation is
\(O(u\sqrt m e^{Cl})=O(mu)\) for small \(c_0\).
The positive part of each block score sum therefore has expected
shortfall below \(cNa_j\) of order at most \(mu\), and expectation
at most \(Cmu\) for a nonpositive block. With these estimated capacities
the minimum integral cost is at least \(cN\Delta_I\) less the sum of
shortfalls, and under failure is bounded by a closed hitting cost.
Put \(L=\log(ed)\sum_j m_j/\log^4(e m_j)\). For each such \(x\),
Markov's inequality applied to the closed hitting cost bounds the
false confirmation probability by \(\eta\) at a sufficiently large
multiple of \(L\). Applied to the sum of shortfalls, it bounds the
miss probability by \(\eta\) at the same threshold when
\(\Delta_I\ge\lambda^2\) and \(N\lambda^2\ge C L\).
Integrating over \(X\) adds at most \(\Pr(E^c)\le\eta\) to each
bound. Both errors are thus at most \(2\eta\) using \(2N\) rows.

For a physical witness use one standardized panel \(Z\) with the same
mean. In block \(j\) of size \(m=m_j\), take the unique \(v\) with
\(\overline\Phi(v)=1/(8m)\) and set \(w_i=m(Z_i-v)_+^2\),
\(U_j=\sum_{i\in j}w_i\). The total weight
\(B=\sum_{i:\theta_i<0}w_i\) of closed arrows has expectation \(O(T)\), \(T=\sum_j m_j/\log(e m_j)\), since
\(v^2\asymp\log(em)\) and integration gives
\(\EE(G-v)_+^2\le2\overline\Phi(v)/v^2\) for standard normal \(G\).
Also \(\EE(cNa_j-U_j)_+\lesssim m/v^2\).
Indeed count hits above \(v+1/v\) at weight \(m/v^2\) for
\(0<\nu_i\le2v\). Up to \(v\) their probability is at least
\(c\overline\Phi(v)e^{v\nu_i/2}\) by density shift and Mills bounds,
hence \(\gtrsim\overline\Phi(v)v^2\nu_i^2\), which continues to
\(2v\) by a constant hit probability. The weighted count has variance
at most \(m/v^2\) times its mean, so expected shortfall below half
its mean is at most \(2m/v^2\) by the squared deviation bound.
Above \(2v\) weight is at least \(\nu_i^2/16\) except for expected
lost energy \(O(\nu_i^2e^{-\nu_i^2/32})=O(v^{-2})\) per entry.

Maximize \(F=\sum_W f_W\) over nonnegative packings with
\(\sum_{W\ni j} f_W\le U_j\). Duality and clipping dual entries at
one give \(F\ge cN\Delta_F-\sum_j(cNa_j-U_j)_+\).
If \(F<C_1T\), abstain from issuing a positive witness. Otherwise
draw \(W\) with probabilities \(f_W/F\). In each of its blocks \(j\)
draw one arrow with probabilities \(w_i/U_j\). A selected block
has \(U_j>0\) almost surely. Conditional on the panel, arrow \(i\)
in block \(j\) with \(U_j>0\) has inclusion probability
\[
 \frac{w_i}{U_j}\sum_{W\ni j}\frac{f_W}{F}\le\frac{w_i}{F}.
\]
An arrow in a zero-weight block is never drawn. Thus the probability
of issuing any invalid positive witness is at most
\(\EE[\mathbf1_{\{F\ge C_1T\}} B/F]\le\EE B/(C_1T)\), taking
the integrand to be zero below threshold. On the power region, the
probability of missing the threshold is bounded by
\[
 \frac{\sum_j\EE(cNa_j-U_j)_+}{cN\Delta_F-C_1T}
 \quad\text{when }cN\Delta_F>C_1T.
\]
The two numerators are \(O(T)\). Choose \(C_1\) and then \(C_2\)
large enough, with \(N\lambda^2\ge C_2T\) and
\(\Delta_F\ge\lambda^2\), to meet the error and power requirements.

\paragraph*{Conclusion of the proof of Theorem 4.1.}
For the \(m\) disjoint component pairs each block has size \(m\),
\(\Delta_I=\Delta_F=d_F^2\), and \(d=2m^2\). The preceding
thresholds reduce to
\[
 L=\frac{d\log(ed)}{\log^4(em)}\asymp\frac{d}{\log^3(ed)},
 \qquad T=\frac{d}{\log(em)}\asymp\frac{d}{\log(ed)}.
\]
Use the first rule for the label, the second for the physical report.
In either case issue the survival answer first if its scan succeeds.
Taking a union bound with the scan errors proves uniform error control
and the required power on both sides. All panels used in constructing scores count towards the cap. Together
with detection and the independent rule of Section~\ref{experiment:four}
this matches all four lower bounds. \hfill\(\square\)

\subsection{Sharp cost for a series of blocks}\label{experiment:series}

Require one open choice in every block, with power when every
\(a_j\ge\lambda_j^2>0\), on \(\mathbb R^d\) or
\([-\tau,\tau]^d,\ \lambda_j\le\tau\). For \(J\) blocks put
\[
 b_j(r)=\frac{m_j\log^2(er)}{\lambda_j^2\log(er m_j)},\qquad
 B=\max_{1\le r\le J} b_{[r]}(r)
\]
in descending order at each rank. Same-sample positive reporting costs
\(\asymp1+B\). Assign ranks from \(J\) down, choosing an unused block
with \(b_j(r)\le B\) among at least \(J-r+1\) eligible blocks.
At standardized threshold \(\overline\Phi(v)=\delta_r/m_j\),
\(\delta_r=\delta/r^2\), each block incurs at most \(\delta_r\) for
closed crossings, and also for missing open ones at power with \(N\ge CB\).
Indeed unless some mean \(\nu_i\) reaches
\(v+\sqrt{2\log(1/\delta_r)}\), all positive means are \(O_\delta(v)\).
Then \(t_i=v\min((\nu_i)_+,v)\) satisfy
\(\sum t_i^2\gtrsim_\delta C m_j\log^2(er)\) since
\(v^2\asymp_\delta\log(er m_j)\).
For \(t_i\ge A\log(er)\) the crossing probability is at least
\(\overline\Phi(v)e^{t_i/2}\ge t_i^2/(m_j\log(er))\)
by the normal hazard and large \(A\). Taking \(C\) large after \(A\)
leaves expected open count at least \(\log(1/\delta_r)\) from these
indices. Independence bounds misses. This also covers admissible paths
through blocks. Rank all \(J\) blocks, issue any path of crossings
and sum false crossings over all blocks but misses only along one
qualifying path, unknown to the rule.

For necessity take \(r\) attaining the maximum and \(s\ge r/2\)
blocks with \(b_j(r)\ge B\), either all singletons or all larger.
Fix other blocks at positive values satisfying the margin. For singletons set means
\(\lambda_j\) and mix a uniform move of one to just below zero.
At \(N\le cB\) the limiting chi-square is at most
\(2((er)^c-1)/r\), uniformly small for small \(c\), contradicting
\(p>\alpha\). Otherwise in each block put \(h_j=\lfloor m_j/2\rfloor\)
independent pairs at opposite signs of \(\lambda_j/\sqrt{h_j}\)
in uniform random order, any extra entry negative of that magnitude.
All draws meet the margin condition. Put \(u_j=\sqrt N\lambda_j/\sqrt{h_j}\).
Simultaneously \(|Z_i|\le u_j+C_\delta\sqrt{\log(er m_j)}\)
except with probability \(\delta\). Absolute posterior log odds of
a pair are \(2u_j|Z_i-Z_{i'}|\le\xi\log(es)\) for arbitrarily small
\(\xi\) by \(N\le cb_j(r)\) and \(m_j/h_j\le3\).
Posterior independence across blocks bounds validity on issuance by
\((1+(es)^{-\xi})^{-s}\le(1+e^{-\xi})^{-1}\) for \(\xi\le1\).
On the good event valid issuance is therefore at most \(e^\xi\)
times invalid issuance in probability. Thus \(p\le e^\xi\alpha+\delta\),
a contradiction for small \(\xi,\delta\).

For a directed realization over \(\Ftwo\), register \(D_0+D_J\)
with early \(D_j=p_0v_j+q_0v_j\), \(0\le j\le J\). Each coordinate
of block \(j\) adds a private late sink with fixed leg from \(v_{j-1}\)
and optional leg from \(v_j\), with no other arrows. At sink \(a\),
missing shortcuts equate coefficients via both intermediates for each
source, and leg cancellation equates them across sources. Thus all four
equal \(x_{ja}\), zero at closure, contributing \(x_{ja}(D_{j-1}+D_j)\).
For \(b_j=\sum_a x_{ja}\), endpoint rows give \(b_1=b_J=1\) and internal
rows \(b_j=b_{j+1}\). Extract each block's first nonzero coefficient.
Closing its leg invalidates the frozen chain. Conversely any open
choice per block fills by summation.
For \(2m\) equal blocks of size \(m\) at common \(\lambda<\tau\)
the maximum occurs at the last rank, giving
\(1+m\log(em)/\lambda^2\) up to constants, compared with
\(1+m^2/(\lambda^2\log(em))\) for the parallel pairs at equal
distance margin. The lower constructions here are then interior.

\subsection{A disjunction with unknown correlations}\label{experiment:corr}

For quota one (Section 4.2), filling requires some \(\theta_i\ge0\).
Take \(R\ge2,\ \lambda>0,\ 0<\alpha<p<1\) with complete i.i.d.\
\(N_R(\theta,\Sigma)\) rows, \(\theta\in(-4\lambda,4\lambda)^R\).
Power requires \(\|\theta_+\|^2\ge\lambda^2\) or \(\max_i\theta_i\le-\lambda\).
For unknown \(\Sigma\) with \(\Sigma_{ii}=1\) and \(aI\preceq\Sigma\preceq bI\), \(0\le a<1\)
fixed and \(1\le b\le R\) known, uniformly
\[
 n\asymp 1+\frac{R}{\lambda^2\log(eR/b)},\qquad
 V\asymp S\asymp1+\frac{R}{\lambda^2}.
\]
At fixed margin \(b\asymp R\) can erase the logarithmic gain from
selecting favorable extremes, leaving verification cost unchanged.
The quota-one identity lower bound in Section~\ref{experiment:choice}
and its split argument extend \(V,S\) to all marginally unit-proxy
sub-Gaussian rows. The latter uses only tails and
\(\EE\|\bar X-\theta\|^2\le R/N\), screening and testing a negative
report by requiring all estimates below \(-\lambda/2\).

Write \(L=\log(eR/b)\).

For same-sample issuance take \(N=\lceil CR/(\lambda^2 L)\rceil\).
The negative screen has both guarantees by \(R/L\gtrsim\log(eR)\).
In random uniform order mark standardized scores above
\(\sqrt{2\log(4j^2/\delta)}\) at position \(j\).
For \(x_i=\sqrt N(\theta_i)_+\), if
\(x_{[j]}^2\ge A_\delta\log(eR/j)\) at any rank, the first
\(\min(R,\lceil(R/j)\log(1/\delta)\rceil)\) positions contain a
top \(j\) entry except with probability \(\delta\), and its crossing
fails with probability at most \(\delta\) for large \(A_\delta\).
Also mark exceedances of \(u\) with \(\overline\Phi(u)=\delta b/R\)
after independent thinning at rate \(1/b\). False marks cost
\(O(\delta)\) by summing tails. Issue any marked coordinate,
abstaining on conflict with the negative screen.

If every rank bound fails, the \(k\) values \(x_i>u\) contribute
at most \(A_\delta k\log(e^2R/k)=O_\delta(R/L)\), since
\(k\le eR e^{-u^2/A_\delta}\) and \(u^2\asymp_\delta L\).
On \(0<x_i\le u\) crossing probability before thinning is at
least \((\delta b/R)e^{ux_i/2}\gtrsim_\delta (b/R)Lx_i^2\).
At power the thinned count here therefore has arbitrarily large
mean for large \(C\). Its variance is at most twice its mean,
one copy by conditional thinning and the other by
Section~\ref{experiment:tests} with norm \(b\) applied before multiplying
by \(1/b\). Chebyshev gives power.

For necessity use \(g=\lceil R/\lfloor b\rfloor\rceil\) balanced
independent groups with covariance \(a'I+(1-a')\mathbf1\mathbf1^\top\),
\(a'=(1+a)/2\). Sizes at most \(\lfloor b\rfloor\) ensure feasibility.
On group-constant means the sufficient group averages have variances
in \([1-a',1]\). For large \(g\) put independent group means at
\(\pm2\lambda/\sqrt{qR}\) with positive probability \(q<p/16\).
They lie in the box and cover at least \(qR/2\) positive coordinates
with probability at least \(3/4\) by variance \(O(q/g)\) of the
fraction. At \(N\lambda^2\le cR/L\) standardized signals are
\(O_{q,a}(\sqrt{c/L})\) and all standardized observations are
at most \(C_p\sqrt L\) in absolute value except with probability \(p/8\)
by Gaussian tails (\(\log(eg)\asymp L\)). Thus small \(c\) makes
every posterior positive odds at most \(2q/(1-q)\), contradicting
average correct positive issuance at least \(3p/4\). For bounded
\(g\) compare constant means \(\pm\lambda/\sqrt R\). Their divergence
is at most \(2Ng\lambda^2/(R(1-a'))\) and honesty requires the
gap \(p-\alpha\). This proves the uniform interpolation.

\subsection{The five perimeters}\label{experiment:ladder}

\paragraph*{Proof of Theorem 4.3.}
Give each square its perimeter \(w_i\) with signs determined by a
common direction of traversal. Shared edges cancel. There are no
early two-paths. At a private sink \(h\), missing black-to-sink
shortcuts force opposite coefficients for paths from a given
black vertex through the two white corners. A closed gate thus
contributes zero. At an open gate only the two black corners
of its square can supply such pairs. The sink edges have to
cancel, so the two pairs have opposite coefficients in the same
white-corner order. Their boundary is a scalar multiple of \(w_i\),
and every scalar is possible.

For \(z=\sum_i a_iw_i\), the private top edge of each square forces
its gate coefficients, oriented as above, to sum to \(a_i\). Thus
\(z\) bounds exactly when each square with \(a_i\ne0\) has an open
gate. On each such square assign \(a_i\) to the first used gate and
drop all other terms. This preserves the boundary and
weakly enlarges validity. Every such choice gives a physical filling.
With all gates closed, any enclosed top-edge coordinate normalized
on the perimeter separates, since late boundaries vanish. Thus
the five lines have the same maximal domains over every field.
Assume abstention and validity at each state are measurable in the
stopped history, including the seed. For each of the finitely many
validity patterns choose a canonical report with a containing domain.
This measurable replacement preserves abstentions, tests and level
without reducing correct issuance, under either support convention.

\paragraph*{The validity tables for \(E,F,C\).}
Apply the reduction of Section~\ref{decision:conflict} separately to each
perimeter. The sole survival state contributes one maximal domain.
For \(E\), the only other domain contains every filling state.
For \(F\), those states partition according to the unique open
gate. Both tables therefore have VC dimension one. For \(C\),
the gate reduction leaves exactly the words
\(b\in\{0,1\}^d\) choosing one gate per square. Each is realized
by the sum of the corresponding square fillings. Its domain
contains precisely the filling states with \(b_j=u\), irrespective
of the switches in \(O\). Distinct words have incomparable domains
since both values of \(u\) occur at each coordinate.

A collection of filling states for \(C\) has no common word exactly
when some coordinate receives opposite requirements. For \(F\),
two different gate indices already preclude a common filling.
A pair with opposite labels always conflicts. Thus every minimal
conflict in each of the three tables has size two. Its weight is
\(2\min(\alpha,1-p)<\min(1,p+\alpha)\).

For \(r\) filling words, each coordinate and its complement
supply two possible incidence columns across the words. The
survival state adds at most the zero column. Shattering requires
\(2^r\le 2d+1\). Conversely, for \(r=1+\lfloor\log_2 d\rfloor\),
place every binary column of length \(r\) starting with zero
in the first \(2^{r-1}\) coordinates of the words. Opposite
requirements realize the complements, giving every column.
The survival report cannot be shattered together with a filling.
This proves the stated dimension. The observation model below
also records \(E,F,O\), so the lower bound must account for their
information about the exceptional gate.

\begin{lemma}[One exceptional Gaussian block]\label{lem:exception}
Observe i.i.d.\ rows of \(2d\) independent Gaussian blocks
with fixed positive definite covariances \(\Sigma_i\).
Alternative \(i\) shifts only block \(i\) by \(\Delta_i\),
where \(\Delta_i^\top\Sigma_i^{-1}\Delta_i=2I>0\).
On \(T\) rows the shifted log likelihood ratio has law \(N(TI,2TI)\)
under that change. Below \((1-\eta)\log d\) in units of \(TI\),
every uniform mixture on at least \(d\) blocks is asymptotically
indistinguishable from the reference, and exact decoding under the
uniform prior on all blocks has success \(o(1)\). Above
\((1+\eta)\log d\) the exceptional block can be recovered uniformly.
Here \(0<\eta<1\) is fixed.
\end{lemma}
\begin{proof}
If \(TI\le(1-\eta)\log d\), truncate each ratio
to zero above log threshold \((1-\eta/2)\log d\), losing expectation
\(o(1)\) under the reference by the shifted tail. For any list of
at least \(d\) changes, the average truncated ratio has variance
at most \(d^{-\eta/2}\) by independence and the truncation bound.
Restoring the tails gives total variation \(o(1)\) uniformly.
Under a uniform index the success of any decoder is also \(o(1)\):
the truncated contribution is at most \(d^{1-\eta/2}/(2d)\)
because conditional naming probabilities sum to at most one.
If \(TI\ge(1+\eta)\log d\), log threshold \((1+\eta/2)\log d\)
identifies the changed block with probability \(1-o(1)\).
Indeed the shifted tail gives detection and unaffected ratios have
mean one, costing at most \(2d^{-\eta/2}\) in total.

\end{proof}
\paragraph*{Application to the five cycles.}
Relative to the article's reference \(Q\), the pairs
\((F_{j,u},C_{j,1-u})\) have \(I=4a^2\) and threshold \(T_d\)
when \(O\) is fully open. Identification uses these pairs alone
so works for every exception in \(O\). At fixed index, changing
one \(O\) gate from the fully open region gives \(I=2a^2\) and
threshold \(2T_d\).

The \(E\) sign gives bounded detection and confirmation and, with
independent repetition, bounded split cost there. Use that sign also
to check all negative nominations. At a constrained square picking
the larger of two scores errs with probability \(\Phi(-a\sqrt{2T})\),
and at most one square per region in \(C,O\) is constrained, proving
bounded same-sample costs there. Given the true positive index \(i\),
checking the single \(F_i\) sign verifies its gate or any compatible
\(C\) word since every invalidator closes that gate. All bounded
costs are positive by the error gaps.

For \(F\) and the outer line every positive chain identifies \(i\),
giving the same-sample converse by uniform decoding with \(O\) fully
open. Above \((1+\eta)T_d\) identify \(i\), use a compatible \(C\)
word, and choose \(O\) by pair comparisons on the same rows, guarding
by the common sign. All errors vanish. For \(F\) append a growing
\(o(T_d)\) independent sign check. For \(C\) apply Lemma~\ref{lem:exception} twice, first uniformly over the frozen word's
\(d\) invalidators and then over all \(2d\) states. After any bounded
discovery stop the independent suffix can be padded to the full cap
for the first comparison. The second uses the original padded stream,
so average issuance is at most \(\alpha+o(1)\) below
\((1-\eta)T_d\). Conversely use \(\lceil\sqrt{\log d}\rceil\)
pilot rows for label and word, then require a positive common sign
and unique compatible index on \(\lceil(1+\eta)T_d\rceil\) verification
rows for a positive nomination.

For \(O\) or the outer line, even knowing a fully open \(O\) truth,
the \(d\) single closures of selected gates invalidate any fixed
true chain. Their mixture gives power at most \(\alpha+o(1)\) below
\((1-\eta)2T_d\), uniformly over choices. Above \((1+\eta)2T_d\)
check a canonical word by rejecting any revealed selected closure
and requiring the common sign. For the outer line additionally
require \(F_i\) open, ensuring the nominated compatible \(C\) word.
These tests have vanishing uniform errors, giving the pointwise
upper bounds. Prepend the small pilot for \(O\), or the same-sample
outer procedure for the outer line.

\paragraph*{Why the two sample sizes add for the outer cycle.}
The two lower bounds alone would only give their maximum. To
obtain their sum we apply both comparisons under a common law.
Take the uniform prior on the changed pair with the outer region
fully open. Use the original record stream up to nomination and
only the independent suffix for the frozen test. Under uniform \(i\) and fully open \(O\), valid outer
nomination by \(\lfloor(1-\eta/2)T_d\rfloor\) has probability
\(o(1)\) by decoding that padded prefix. At cap \((3-\eta)T_d\)
later nominations leave fewer than \((2-\eta/2)T_d\) verification rows.
The closure comparison bounds conditional acceptance of every true
nomination by \(\alpha+o(1)\), and false ones earn no credit.
Explicitly, writing \(A\) for an early correct nomination and
\(L\) for a late one, the prior probability of success is at most
\[
 \Pr(A)+\Pr(L)\{\alpha+o(1)\}\le\alpha+o(1)<p
\]
for all sufficiently large \(d\). Uniformity in the frozen chain
allows integration over the stopped history. This excludes randomized
timing as well. Letting
\(\eta\downarrow0\) gives all first-order equivalents.
\paragraph*{How to divide the budget for \(C\).}
The total cap obeys \(N_{\rm disc}(v)+v\ge S_C\sim T_d\).
To attain the lower bound, use paired scores.
Subtract the sample mean of \(C_{j,1-u}\) from that of \(F_{j,u}\),
add \(2a\) and multiply by \(\sqrt{N/2}\) for \(N\) rows. Under
a filling state these unit-variance Gaussian scores have mean
\(\sqrt{8a^2N}\) at the exceptional pair and zero elsewhere,
irrespective of \(O\). Use a fresh one-sided \(E\) test of level
\(\alpha\) in the nominated direction. For a filling require also
that the fresh maximum over the frozen list of \(m\) pairs exceed
\(\sqrt{2\log(m/\alpha)}\).

For \(0<\epsilon<\gamma<1\) use
\(n=\lceil(1-\gamma+\epsilon)T_d\rceil\) discovery rows. A negative
\(E\) sign nominates the separator with its one-sided check. Otherwise
keep each square's larger standardized score and list the
\(m=\lfloor d^{\gamma-\epsilon/2}\rfloor\) largest winners.
Uniformly at filling states, the exceptional score of mean
\(\sqrt{8a^2 n}\) exceeds \(t=\sqrt{2(1-\gamma+3\epsilon/4)\log d}\)
and its opposite falls below \(t\) with high probability.
Other exceedances have expectation at most
\(2d^{\gamma-3\epsilon/4}=o(m)\), so the true index is listed with
high probability by Markov.

Set \(b_j=u\) for listed \((j,u)\), zero elsewhere. Invalidity at a
filling state excludes the exceptional index from the list. Thus the
union bound gives level \(\alpha\) there. In the survival state the
positive \(E\) test controls level. A negative nomination uses only
the negative \(E\) test. When listed, the true fresh mean exceeds threshold by a
diverging amount since \(\log m/\log d\) stays below \(\gamma\).
Both \(E\) decisions succeed with high probability. Let \(\epsilon\downarrow0\).

For \(\gamma=0\) use \(\lceil(1+\epsilon)T_d\rceil\) discovery
rows and the same \(E\) sign. At a filling state identify the
exceptional index by Lemma~\ref{lem:exception} and use a list of size
one. For any \(p<\rho<1\) a sufficiently large fixed fresh sample
gives joint power at least \(\rho\) for the positive sign and the
listed score, and at least \(\rho\) for the negative sign at survival.
Thus overall power is at least \(\rho(1-o(1))>p\).
For \(\gamma\ge1\) use any fixed fraction below one as the
verification allowance and let that fraction increase to one.
This proves the discovery limit, including the endpoints.

\paragraph*{How many plans does one verification budget buy?}
We prove the second limit of Theorem 4.3. Restrict coverage to
the \(2d\) filling states with \(O\) fully open, leaving every
invalidating state in the null. A filling valid anywhere uses
at least one gate per square. Choose one used gate per square
to obtain a word \(b\). Each of the \(d\) states
\((j,1-b_j)\) invalidates the original filling, including when
both gates are used in some squares. A survival report covers
no filling state.

For \(0\le\gamma<1\) and \(0<\epsilon<1-\gamma\), a test using
\(v_d\) rows therefore has expectation at most \(\alpha+o(1)\)
under \(Q^{\otimes v_d}\) by Lemma~\ref{lem:exception}. The same
lemma's truncation proof applies to every list of size
\(l\ge d^{\gamma+\epsilon}\), with \(\log l\) in place of
\(\log d\), since \(4a^2v_d/\log l\) stays below one by a fixed
margin. Average acceptance on any such list is at most
\(\alpha+o(1)<\rho\), uniformly in the plan. Summing the
coverage constraints now gives
\(M_{\rho,C}^*(v_d)\ge 2d/d^{\gamma+\epsilon}\) for large \(d\).

Conversely for \(0<\xi<\min(\gamma,1)\), partition the indices
of each bit value into lists of size at most \(\lfloor d^\xi\rfloor\).
Use the constant word of that bit and the fresh maximum and sign
test above for each list. These are level-\(\alpha\) plans
with power tending uniformly to one on their lists, for every
permitted configuration of \(O\). The number of plans is at
most \(2\lceil d/\lfloor d^\xi\rfloor\rceil\).
For \(\gamma=0\) use singletons and the stated sufficiently
large lower bound on \(v_d\). Letting \(\epsilon\) decrease to
zero and \(\xi\) increase to \(\min(\gamma,1)\) where applicable,
and using the trivial lower bound one for \(\gamma\ge1\), proves
both limits. Thus on this ladder
\[
 4a^2 N_{\rm disc}(v_d)=\log M_{\rho,C}^*(v_d)+o(\log d).
\]
The two constant words cover all filling states as witnesses.
No one filling can do so, since either gate of any square can close.

\paragraph*{Recovering maximal validity domains from intersection counts.}
Fix a finite named state set \(\Theta\), labels, powered set \(K\),
row laws and risks. Assume the measurable validity and report
availability conditions of Section~\ref{decision:conflict}.
Let \(\mathcal M\) consist of the distinct maximal report domains
meeting \(K\). For \(J\cap K\ne\varnothing\), write
\(c(J)=|\{F\in\mathcal M:J\subseteq F\}|\) and
\(D_*=\max_{x\in K}c(\{x\})\). For \(k\ge2\), counts through
order \(k\) determine \(\mathcal M\) and hence the exact full-null
cap \(S\) whenever \(D_*<2^{k-1}\). At equality the counts can agree
while the caps have different orders, for every fixed \(0<\alpha<p<1\).

\begin{proof}
A nonzero signed measure on distinct binary words annihilating
squarefree monomials of degrees zero through \(j\) needs support
at least \(2^{j+1}\). For \(j=0\) the masses sum to zero. Otherwise
split on a varying bit. Multiplying by the bit or its complement
reduces the degree requirement on each half by one, proving the
claim by induction.

At \(x\in K\) start with \(c(\{x\})\) empty words. Expose other states
successively. For a new state \(y\) recover counts \(z_u\) of extensions
by one for each current word \(u\) by solving
\[
 \sum_u z_u\prod_{i\in J}u_i=c(\{x,y\}\cup J),
 \qquad |J|\le k-2
\]
over exposed subsets. The true table supplies a solution and any
difference between solutions would have support below \(2^{k-1}\).
Split multiplicities accordingly, dropping zeros. Merge duplicates
across powered anchors to obtain \(\mathcal M\). Discard nominations
missing \(K\) and replace others by available representatives of
containing maximal domains, measurably by finite membership bits.
This relaxes the null and preserves correct credit with the original
test and stopping rule, determining feasibility at every cap.

\emph{The graph at equality.}
Put \(s=k+1\). Draw early arrows from poles \(a,a'\) to
\(v_{j,t}\) for \(0\le j\le s,\ t\in\{0,1\}\).
Write \(D_v=[a,v]+[a',v]\) over \(\Ftwo\) and register separately
\(z_b=D_{v_{0,0}}+D_{v_{s,b}}\), \(b=0,1\). At each position
\(j=1,\ldots,s\), for each lane \(t\) and bit \(c\), add a private
late sink with a fixed entrance from \(v_{j-1,t}\) and a switched
one from \(v_{j,t\oplus c}\). These are all arrows.
State \(\bot\) closes all switches. A state
\((j,u,i)\), \(u=0,1,\ 1\le i\le N\), opens all except those
at \(j\) with \(c\ne u\). Every state is powered.

As in Section~\ref{experiment:series}, missing shortcuts and leg
cancellation leave each used sink open and contributing
\(D_{\rm left}+D_{\rm right}\). Only the registered endpoints have
odd auxiliary degree, so an odd number of selected edges cross each
layer cut. Their bitwise exclusive-or \(w_j\) is one selected bit.
Summing lane changes cancels internal incidences, giving
\(\bigoplus_j w_j=b\). Validity at \((j,u,i)\) forces \(u=w_j\).
Conversely following any parity-\(b\) word from lane zero realizes
\(F_w=\{(j,w_j,i):1\le j\le s,\ 1\le i\le N\}\).
These equal-sized domains exhaust maximal fillings. At \(\bot\)
all late two-boundaries vanish and a coordinate of \(z_b\) separates.
Both cycles form early and fill at all positive states, giving
isomorphic two-level image diagrams statewise and sole maximal
survival domain \(\{\bot\}\). Consistent positive queries fixing
\(l\le k\) positions have \(2^{s-l-1}\) extensions for either parity.
Mixed or inconsistent queries have none. Thus \(D_*=2^{k-1}\),
yet prescribing all zeros distinguishes the registers.

\emph{Cost at arbitrary fixed risks.}
Choose \(\delta>0\) with \(2\delta<\min(\alpha,1-p)\).
Assign class numbers \(-1,0,1,2\) respectively to \(\bot\),
all zero-bit states, one-bit states at \(j<s\), and one-bit states
at \(j=s\). Each row gives independent unit normals with means
\(E_\theta Z=L\,\mathrm{class}(\theta)\) and
\(E_\theta X_\gamma=\mu\mathbf1_{\{\theta=\gamma\}}\) for every
positive name \(\gamma\).
Fix \(L,\mu>0\) with \(2e^{-L^2/8}\le\delta\) and
\(k e^{-\mu^2/8}\le\delta\). The switch at \(j\) with bit \(c\)
opens exactly when
\(E Z/L+1/2-(3/\mu)\sum_i E X_{j,1-c,i}>0\).
The parent consists of the listed states. The graph and the
\(2s+1\) profiles stay fixed as the observation dimension grows.

Nearest-class decoding errs with probability at most \(\delta\)
on one row. For even parity every class shares a report. Use the zero
word for class zero and complete partial words for other positive
classes. Nominate and independently confirm the class, giving \(S_0\le2\).
For either register test a known positive state's tag \(X_\gamma>\mu/2\)
or the class at \(\bot\). Every report fails somewhere so \(V=1\).
Any compatible set of up to \(k\) positive states can use its maximum
tag at the same threshold.

For odd parity every filling misses all \(N\) states of some zero-bit
profile. Relative to the all-zero Gaussian \(Q\), zero-bit states shift
distinct tags. By the truncation proof of Lemma~\ref{lem:exception}
with \(I=\mu^2/2\), any uniform mixture over \(M'\to\infty\) such
states is within \(o(1)\) variation of \(Q^{\otimes T}\) if
\(T\mu^2\le(1-\eta)2\log M'\) for fixed \(0<\eta<1\).
First pad each frozen test to \(T\) and use \(M'=N\) invalidators.
Fresh acceptance under \(Q\) is uniformly at most \(\alpha+o(1)\).
Integrate over discovery under \(Q\), then compare filling issuance
on the original stopped stream padded to \(T\) with the mixture over
all \(sN\) zero-bit states. Conditional padding only compares tests,
so the policy still uses at most \(T\) rows. This forces
\(p\le\alpha+o(1)\), proving necessity.

For the upper bound locate the state during discovery. On
\[
 d_N=\left\lceil\mu^{-2}
 \left(\sqrt{2\log(4sN/\delta)}+\sqrt{2\log(2/\delta)}\right)^2
 \right\rceil
\]
rows choose the largest standardized tag sum if above
\(\sqrt{2\log(4sN/\delta)}\), otherwise \(\bot\). A union bound for
null tags and the true tag's lower tail cost at most \(\delta\). Freeze a compatible
report with its one-row test. Every invalidator has zero nominated tag
mean or fails the class requirement, giving size at most \(\delta\)
at every history and power at least \(1-2\delta\).
Thus \(S_1\sim2\log N/\mu^2\).

Finally, if \(1/s<\min(\alpha,1-p)\), reduce \(\delta\) so that
\(1/s+2\delta<\min(\alpha,1-p)\). For odd parity, on decoding
class zero flip one uniformly chosen bit in the zero word.
The other classes admit common reports. This gives \(n=1\)
for both tasks, since zero rows cannot distinguish the labels.
In the odd task one zero-bit state from each position forms a
minimal conflict permitting a lottery. Distinct positive laws are
separated by a fixed positive Hellinger distance, and all \(sN\)
zero-bit laws are equidistant. Thus \(\Delta\) stays bounded away
from zero and \(G\) has order \(\log N\) in
Section~\ref{decision:conflict}. Even this fixed graph with bounded VC dimension needs the logarithm.
\end{proof}

\subsection{Pointwise verification of the quota label}\label{experiment:point}

Suppose the verifier of Section~\ref{experiment:tests} may be designed at a
given mean in the power region, with level still required on the entire null.
The worst pointwise factor in \(1+\text{factor}/\lambda^2\) is
\(\sqrt{r+1}\) for \(r\le d/2\), and
\(s\log(1+\sqrt d/s)\) otherwise. Thus taking the larger reflected
cost gives \(a\log(1+\sqrt d/a)\) for the label, since this dominates
\(\sqrt a\) up to constants.

For necessity use identity covariance. When \(r=0\) compare constant
\(\lambda/\sqrt d\) with a constant just below zero. For \(1\le r\le d/2\)
set \(2r\) entries at \(b=\lambda/\sqrt r\), others at \(-\lambda\).
Replace each consecutive pair of the first entries independently by
\((2b,-\varepsilon)\) or its reverse with equal chances. These nulls
give limiting chi-square \(\cosh(2Nb^2)^r-1\le e^{2N^2\lambda^4/r}-1\)
as \(\varepsilon\downarrow0\) by the Gaussian likelihood product.
For \(r>d/2\) set all entries at \(b=\lambda/\sqrt s\), move a uniform
\(s\)-subset to \(-\varepsilon\) and raise all others by
\((b+\varepsilon)s/r\), still inside the box. With \(Z\) the intersection
size of two independent subsets and \(t=Nb^2(d/r)^2\), limiting
chi-square plus one is
\(\EE e^{t(Z-s^2/d)}\le\exp((s^2/d)(e^t-1-t))\), by expansion using
\(\EE\binom Zj=\binom sj^2/\binom dj\le\binom sj(s/d)^j\).
For \(v=\sqrt d/s,\ N\lambda^2\le cs\log(1+v)\) this exponent is
\(O(c^2)\) since \(t\le4c\log(1+v)\) and
\((1+v)\log^2(1+v)/v^2\) is bounded. Small \(c\) contradicts
the required probability gap in all cases.

At supplied mean \(\mu\), take two independent panels of \(N\) rows
and write \(D_i=\bar X_i-\mu\), with actual displacement \(\Delta\).
For diagonal \(M\ge0\), \(Q=D_1^\top M D_2\) has mean
\(T=\Delta^\top M\Delta\) and variance at most
\(C_{\Sigma}^2\operatorname{tr}(M^2)/N^2+
2C_{\Sigma}\|M\|_{\rm op} T/N\) by independence and the spectral bound.
Order \(x=\mu_+\) decreasingly. For \(r=0\) use
\(x^\top\bar X_1>\|x\|^2/2\). For \(1\le r\le d/2\) with
\(\sum_{r<j\le2r}x_j^2\ge\lambda^2/4\), project on the first \(2r\)
and require \(Q\le\lambda^2/8\), since \(T\ge\lambda^2/4\) under
every null. Otherwise take \(w_j=x_j\mathbf1_{j>2r}\),
\(E=\|w\|^2\ge3\lambda^2/4,\ \max w_j^2\le E/(3r)\).
Require \(w^\top\bar X_1>3E/4\) and \(Q\le E^2/(100r)\)
with \(M=\operatorname{diag}(w_j^2)\). At a null with contrast mean
above \(E/2\), on its at most \(r\) positive indices
\(\sum w_j\Delta_j\ge E/6\), so \(T\ge E^2/(36r)\).
Use \(\operatorname{tr}(M^2)\le E^2/(3r)\) and contrast variance
at most \(C_{\Sigma} E/N\). Chebyshev gives both risks at the claimed cost.

For \(r>d/2\) the \(s\) required nonpositive null entries have
shift energy at least \(\lambda^2\). If \(s\ge\sqrt d\) use \(M=I\)
and threshold \(\lambda^2/2\). Otherwise set
\(t^2=A\log(1+d/s^2)\), \(N=\lceil CC_{\Sigma}s t^2/\lambda^2\rceil\).
In an independent pilot of the same size retain entries \(I\)
whose absolute centered means in units \(\sqrt{C_{\Sigma}/N}\) exceed \(t\).
In these units the shift \(\delta\) on the required entries carries
energy at least \((C-4)st^2\) where \(|\delta_j|\ge2t\).
Each such entry is missed with probability at most \(e^{-t^2/2}\),
and at most \(2de^{-t^2/8}\le2s^2\) entries with \(|\delta_j|<t/2\)
are retained in expectation. By Markov, with high probability
\(E_I=\|\delta_I\|^2\ge(C-4)st^2/2,\ |I|\le C's^2+4E_I/t^2\).
With \(M\) projecting on \(I\), require \(NQ/C_{\Sigma}\le B\sqrt{|I|}\).
Conditional mean and variance bound are \(E_I,|I|+2E_I\), respectively.
Take \(B\) large for the anchor, then \(A,C'\) large and finally \(C\)
large so the threshold is below \(E_I/2\) and conditional Chebyshev
gives the desired level.

Averaging level over witness choices can change the cost. At quota one
and identity noise choose coordinate \(j\) with probability
\(x_j^2/\|x\|^2\) at a positive anchor. Accept when
\(D_1^\top D_2\le\alpha\lambda^2/4\). If the invalid mass is at most
 \(\alpha\) marginal level follows. Otherwise the invalid coordinates
carry a fraction \(b'>\alpha\) of the weight. Moving them to the
wrong side requires \(\|\Delta\|^2\ge b'\|\mu_+\|^2>
\alpha\|\mu_+\|^2\ge\alpha\lambda^2\), with displacement measured
from \(\mu\). The variance bound gives marginal level and
anchor power at \(N=\lceil C\sqrt d/\lambda^2\rceil\). Negative
anchors use simultaneous sign tests. Conditional level instead requires
the order in Section~\ref{experiment:choice}.

This completes the oracle label comparison deferred from
Section~\ref{experiment:choice}, and hence Theorem~\ref{quota:four}.
\subsection{Two additional route representations}\label{experiment:routes}

For a finite directed acyclic graph add private arrows
\(s_v\to v\to t_v\) at each vertex. On formal routes from a private
source to a private sink write \(r(p)\) for the extension of an original
path, including the trivial path \(0_v\). Identify routes under replacing
a two-step segment by a parallel segment or its actual shortcut.
The classes are edges of a bipartite multigraph \(R\), with projection
\(\pi\). Write \(K\) for the span of internal split relations
\(r(p)+r(0_v)-r(p_{\le v})-r(p_{\ge v})\).
Over any field, \(H_1(G)\simeq Z_1(R)/\pi K\) naturally.
Orient classes from private source to private sink. The route-to-edge
sum \(A\) kills \(K\). Modulo splits only trivial and single-edge
routes remain. Their images are independent by inspecting original
then private arrows, hence \(\ker A=K\).

Also \(A(\ker\pi)=B_1(G)\). Elementary replacements give triangle
boundaries or differences of parallel two-path boundaries. Conversely
group by endpoints. Compare each path with the shortcut if present.
Otherwise coefficients sum to zero, so differences from one path span
allowed combinations. Adjoin private arrows to lift these comparisons.
Acyclicity excludes returns and paths using private arrows have unique
forbidden shortcut rows.

Since \(\partial A=\partial_R\pi\) under inclusion of private endpoints,
a lifted cycle of \(R\) gives a cycle in \(G\) (private arrows are
bridges), independent of lift modulo boundaries. Flow conservation
gives every cycle \(z\) as the edge sum of
\(\sum_e z_e(r(e)-r(0_{\operatorname{tail}(e)}))\).
If an edge sum bounds, subtracting a member of \(\ker\pi\) leaves an
element of \(K\), giving kernel \(\pi K\) for the homology map.
Acyclic edge additions on fixed vertices preserve replacements and
commute with edge sums, so compatible inclusions preserve registered
images under this isomorphism.

Alternatively orient a simple undirected auxiliary graph acyclically,
with optional edges and distinct terminals \(\ell,r\). Give every
vertex \(x\) fixed late arrows to two sinks \(u,v\), with sum \(D_x\).
For each terminal \(t\) give a private early source \(p_t\) arrows
to \(t,u,v\). Over \(\Ftwo\) the early cycle formed by the four
source-to-sink arrows is nonzero and late triangles reduce it to
\(D_\ell+D_r\). Each open \(xy\) supplies \(D_x+D_y\) by paired
sink triangles. Conversely for a pure spoke boundary source-starting
coefficients vanish by unique source-to-sink or forbidden rows.
Projecting each \(xu\) onto the unit vector of \(x\) and all other
arrows to zero gives precisely the open incidence span on spoke sums.
Thus filling requires connectivity, even after dropping unused steps.
Any separator \(\varphi\) gives a closed cut by coloring \(x\)
with \(\varphi(D_\ell+D_x)\). Conversely for colors \(b_x\) of a
closed separating cut put \(b_x\) on \(xu\), \(b_t\) on \(p_tu\),
zero elsewhere. Source triangles and all open sink triangles vanish
under evaluation, other source paths are forbidden singly and all
interior paths evaluate to zero. This supplies a permanent separator.
With independent unit scores at \(\pm\lambda\), opening just a simple
path or closing just a minimal cut, each designated flip changes the
label while preserving the margin. Mixing \(k\) such flips gives chi-square
\((e^{4N\lambda^2}-1)/k\) as before.

\subsection{How an extra observation changes the middle two costs}\label{sec:mark}

The four-layer experiment separates the information in a sign from
the information needed to verify a particular sign independently.
Here is an exact comparison in which the host, parameter box and
means in the power region stay fixed. We change only the contents of one row.

\begin{proposition}[A rare mark on a scored arrow]\label{pr:mark}
Use Theorem 4.1 with \(\lambda=1\), \(\tau>1\) and the same two
Euclidean power regions \(d_F\ge1,d_S\ge1\) on their respective sides.
Conditional on \(\theta\), each row consists of a Gaussian vector
\(X\) and a mark vector \(B\) with joint law
\[
 N_d(\theta,I_d)\otimes\bigotimes_{i=1}^d
 \operatorname{Bernoulli}(q(\theta_i)),\qquad
 q(t)=t_+^2(1-t)_+^2 .
\]
Rows remain independent. In the order of Theorem 4.1 the four
optimal caps are
\[
       \log(em),\qquad \sqrt m,\qquad \sqrt m,\qquad m^2
\]
up to constants depending only on the risks.
\end{proposition}

\begin{proof}
\emph{Detection and survival.}
The Gaussian scan in Section~\ref{experiment:four} suffices. On the
single-flip subexperiment at \(\pm1\) all bits vanish. The detection
lower bound there therefore carries over. The scan can also issue
a separating cochain with the required error and power.

\emph{Finding a filling.}
Use a separate Gaussian block of \(C\log(em)\) rows to flag scores
above \(1/4\) by their sample means. With arbitrarily high uniform
probability all estimation errors are below \(1/4\). On this event
all flags are valid and every score above \(1/2\) is flagged.
In addition flag every coordinate with a positive bit among \(N\)
rows. Such a flag is always valid. Once a component has flags on
both sides, use Lemma~\ref{lem:fourdecode} to issue a filling.

Write \(a_C\) for the smaller positive squared energy on the two
sides of component \(C\). On either side the probability of no flag,
conditional on a good Gaussian block, is at most
\(\exp(-Na_C/4)\), since an unflagged side has all its positive
means at most \(1/2\). Conditional on the Gaussian data the bits
are independent. If some \(Na_C\ge K\), the chance of missing
that component is at most \(2e^{-K/4}\). Otherwise the chance of
missing all components is bounded by
\[
 \exp\{-c_K N^2\textstyle\sum_C a_C^2\}
 \le \exp\{-c_K N^2/m\},
\]
using \(1-e^{-x/4}\ge\sqrt{c_K}x\) for \(0\le x\le K\)
and \(\sum_C a_C\ge1\). First choose \(K\), then
\(N=\lceil C_K\sqrt m\rceil\). Allocate the error probabilities
between the scan and the flags as in Section~\ref{experiment:four}.
Dropping the witness gives an honest label rule.

\emph{A lower bound for honest label confirmation.}
Keep one coordinate per side of each component free and set all
others to \(-1\). Put \(x=2/\sqrt m\), for sufficiently large \(m\).
Independently in each component, the null prior chooses
\((x,-x)\) or \((-x,x)\) equally. The other prior chooses
\((x,x)\) or \((-x,-x)\) equally. The null always survives.
At least \(m/4\) positive pairs suffice for the filling margin, an
event of probability tending to one under the second prior.

Let \(P_\pm\) be the \(N\)-row laws of a single free field at
\(\pm x\), \(R=(P_++P_-)/2\), and \(h=d(P_+-P_-)/(2\,dR)\).
The two pair densities relative to \(R^{\otimes2}\) are
\(1\mp h_1h_2\). With \(H^2\) equal to one minus affinity,
\[
 \int h^2\,dR\le 2H^2(P_+,P_-)
 \le C N x^2 .
\]
The first inequality follows from \(1-\sqrt{1-u}\ge u/2\).
The single-row affinity is \(e^{-x^2/2}\sqrt{1-q(x)}\).
The squared Hellinger distance of the two pair mixtures is at
most \((\int h^2\,dR)^2\) by the reverse elementary bound
\(1-\sqrt{1-u}\le u\). Over \(m\) pairs it is at most
\(C N^2/m\). For \(N\le c\sqrt m\) the total variation is thus
smaller than the required power minus size gap, even after
conditioning on membership in the power region, by choosing \(c\) small.
This applies to every honest label rule and hence to every witness-reporting rule.

\emph{An independent panel.}
The Gaussian upper bound still applies. At the truth with all
scores \(1/m\) the filling distance is one. Any frozen filling
uses a scored arrow. Moving just that mean to \(-1/m\)
invalidates the filling. The single-row affinity for this change
is \(e^{-1/(2m^2)}\sqrt{1-q(1/m)}\ge1-C/m^2\).
Conditional on any nomination the maximal increase in acceptance
over level is at most \(C'\sqrt N/m\) by tensorization and
the variation bound. Full-null validation applies even to histories
with marks impossible under the changed mean. Padding a stopped
panel and averaging gives the lower bound.
\end{proof}

The mark law is fixed as the graph grows. The example compares
the same sets of means. Redefining power by a fixed Hellinger
threshold after adding the bit would give a different comparison.

\begin{corollary}[What the discovery history can certify]\label{cor:marks}
In Proposition~\ref{pr:mark}, let \(S_{\rm reach}\) require
conditional level only almost surely at each invalidating state,
and let \(S_{\rm full}\) require it at every instruction for that state.
With the same deterministic total cap convention and \(0<\alpha<p<1\),
\[
 S_{\rm reach}\asymp\sqrt m,\qquad S_{\rm full}\asymp m^2.
\]
If the recorded bits are instead independently flipped with any
probability \(0<\delta_m<1/2\), independently of all other randomness,
both caps are of order \(m^2\), uniformly in \(\delta_m\).
\end{corollary}
\begin{proof}
For exact bits the second bound is Proposition~\ref{pr:mark}.
A one-sample procedure can simulate both stages and integrate the
conditional error bound at each state. Thus \(S_{\rm reach}\ge n
\gtrsim\sqrt m\) by the same proposition.

For the reverse inequality choose \(0<\eta<(1-p)/3\).
On \(C_\eta\log(em)\) discovery rows estimate every Gaussian mean
within \(1/8\), simultaneously with probability at least \(1-\eta\).
First look in each component for a side with every estimate below
\(-1/2\). If all components have such a side, choose one per component
in a fixed order and nominate the corresponding survival cochain.
On the good estimation event these means are below \(-3/8\).
Every survival state in the power region passes this screen, since the formula for
\(d_S\) gives a side with all means at most \(-1/\sqrt2\) in
each component. A filling cannot pass on this event.

Otherwise flag estimates above \(1/4\), and separately flag every
positive bit in a further \(\lceil C_\eta\sqrt m\rceil\) discovery
rows. Choose a component with a flag on each side, abstaining if
none exists. Freeze the filling of Lemma~\ref{lem:fourdecode}
using one flagged arrow on each side. Record which of the two
arrows carry a positive bit, giving this justification priority
over the Gaussian flag. On the good event a positive mean missed by
the Gaussian screen is at most \(3/8\), where \(q(t)\ge t^2/4\)
for \(0<t\le3/8\). The component miss bounds in the preceding
proof therefore apply without change. In the filling power region the
chance of no such pair given the good estimates is at most \(\eta\).

On independent rows check all selected closed signs for survival,
or the selected open signs lacking a bit for filling. Use a one-sided
Gaussian test at level \(\alpha\) per checked sign and require all
to pass. If there are no signs to check, accept. At any fixed
parameter, almost surely each observed positive bit has \(0<t<1\).
Thus on histories with an invalid nomination at least one checked
sign is false almost surely. Its test controls conditional acceptance,
including equality at the threshold. On good histories the open signs checked
have means above \(1/8\). The closed signs have the preceding margin.
A Gaussian union bound over at most \(2m^2\) coordinates gives
conditional power at least \(1-\eta\) with another
\(C_{\alpha,\eta}\log(em)\) verification rows on successful histories.
Combining the three bounds proves the required power.

For any positive flip probability in the stated range, all
finite history laws at a fixed dimension are equivalent. Section
\ref{decision:split} gives equality of the two caps. The full-null
lower bound still holds since independent flips contract the
total variation in the single-arrow comparison. Ignoring the bits
gives the matching Gaussian upper bound. The argument uses exact
conditional control even on histories of arbitrarily small
positive probability.
\end{proof}

\section{The cost of choosing and verifying a witness}\label{sec:price}

In the Gaussian experiments each row contains the full score vector.
We count all pilot
rows and use \(0<\alpha<p<1\). After the full nomination history,
including any randomization and stopping decisions, the verifier must have
level \(\alpha\) on the exact invalidity set of the frozen report.
Success requires issuing a valid report. A deterministic cap allows
randomization and early stopping at either stage.

We first derive a test at a given verification scale.
Section~\ref{verification:menu} then bounds the cost of nomination at that scale.
Section~\ref{verification:cuts} identifies sufficient families of cochains
before we specialize the search to selectors and then to paths
and cuts in a routing network.

\subsection{Attainable failures and the verification bound}\label{verification:walls}

\paragraph*{Proof of Theorem 5.1.}
Use the Gaussian experiment of Theorem~5.1. For inequalities
in the same direction at a common threshold, retain the strict
inequality if present. Remove clauses with empty intersection with
\(\Theta\). An empty list permits immediate acceptance. Otherwise
a test using zero verification records has power at most \(\alpha\)
even conditional on discovery. Each remaining clause has a violated
inequality at a valid mean, possibly with zero gap.

Reject a clause if any of its walls has
\(\sqrt n(s_\ell\bar X_{i(\ell)}-b_\ell^\Theta)>z\).
Under any invalid law some clause is true, so rejection of every clause
has probability at most \(r\alpha/r\) \cite{supp-bergerhsuiut}. To bound
power, group failed walls by coordinate and sign, ordering each group
by increasing attainable gap. From a fractional optimizer at \(u\)
take the first wall in each group where cumulative mass reaches \(1/r\),
if present. Each clause draws its mass from at most \(r\) prefixes,
including entire ties, hence has one such wall whose rejection implies
rejection of that clause. Decreasing costs along the prefixes give
total selected weight at most \(rH_\theta(u)\). For \(n\ge4u\),
\(\Phi(z-\sqrt n h)\le e^{z^2/2-nh^2/4}\)
by \((x-z)_+^2\ge x^2/2-z^2\) for \(x\ge0\).
Summing gives failure at most \(1-p\) whenever \(H_\theta(u)\le\gamma\).
Truncating loads at one gives compactness and continuity in finite
\(u\), so a finite crossing is attained. The test itself uses neither
the optimizer nor \(\theta\).

\begin{lemma}[Reachability of the adverse shifts]\label{lem:endpoint}
At a valid point of a product mean space, fix a feasible failure
clause. On each failed coordinate move to the closest endpoint of
that coordinate's allowed clause values in the closure. These changes
together give a limit of invalidating means. Every bounded test of
finite Gaussian samples with positive definite covariance has level
at the limit if it has level on the actual invalidity set.
\end{lemma}
\begin{proof}
On an axis, combine like inequalities and retain the stricter one
at a tie. A feasible interval can fail on at most one side. Start
at an allowed value of the factor satisfying both inequalities.
If the upper requirement fails, approach its attainable supremum
from feasible values at least as large as the starting value.
These preserve the lower requirement. Reverse the order when the
lower requirement fails. An attained endpoint permits a constant
sequence. All other coordinates stay fixed. Taking products of the
sequences proves simultaneous approach. Gaussian shifts converge
in total variation for each fixed sample size, proving the last claim.
\end{proof}
\paragraph*{Lower bound by a single mixture over whole panels.}
For the converse suppose first \(R=I\) and take \(0<u<u_\theta\),
where \(u_\theta=u_{\theta,p}(o)\). Linear programming duality gives clause masses
\(y_a\ge0\) summing to \(Z=H_\theta(u)>\gamma\) with
\(\sum_{a:\ell\in G_a}y_a\le e^{-u h_\ell^2}\).
For each clause \(a\) move precisely its failed axes by
\(-s_\ell h_\ell\), obtaining \(\theta+\delta_a\).
Lemma~\ref{lem:endpoint} gives level for these shifts,
including when a strict wall is approached from only one side.
Choose one clause for the entire panel with probabilities \(y_a/Z\).
Relative to the law at the power point, the resulting mixture has chi-square
divergence \(\EE[\exp(n\langle\delta_A,\delta_B\rangle)-1]\)
by Gaussian integration for independent clause draws \(A,B\)
\cite{supp-addario-combinatorial}. Drop negative products and apply
convexity with zero padding to \(r\) terms. The bound is the expected
sum of \((e^{nrht}-1)/r\) over matched axes and signs with gaps \(h,t\).
By symmetry take twice the part with \(h\ge t\). Conditionally on
\(B\), each of its at most \(r\) failed walls draws a matching gap
\(h\) from \(A\) with
\(\PP(h\text{ exists},h\ge x)\le e^{-ux^2}/Z\)
by the dual inequality at the next gap at least \(x\).
Replacing \(ht\) by \(h^2\) on this part and integrating the tail bounds
the divergence, for \(nr\le u/2\), by
\[
  \frac{2}{Z}\int_0^\infty 2nr x\,e^{-(u-nr)x^2}\,dx
       =\frac{2nr}{Z(u-nr)}\le\frac{4nr}{Zu}.
\]
Thus \(n\le cu\) with the stated \(c\) gives total variation at most
\((p-\alpha)/\sqrt2\), precluding power \(p\). Let \(u\uparrow u_\theta\),
allowing infinity. Adding independent Gaussian noise of covariance
\(R-\kappa I\) simulates the actual experiment from covariance
\(\kappa I\), whose standardized gaps are \(h/\sqrt\kappa\) and crossing
is \(\kappa u_\theta\). Padding to the cap includes randomized stopping.

\paragraph*{Proof of Corollary 5.2.}
For ordered endpoints \(x,y\), regularization removes the shortcut
if \(x=y\). A present shortcut also imposes no condition. Otherwise
coefficients within the group must sum to zero, so differences from
one fixed path span the kernel. Backtracks, triangles and path differences
use at most two, three and four arrows respectively. Differences remain
admissible when the shortcut is present. Take the union of the presence
clauses of generators on which \(c\) is nonzero, together with single
formation and support failures.

If all support arrows are required at the late level, each of these
generators uses at least one such arrow, since its boundary pairs
nontrivially with \(c\). Omit the support arrows from its clause.
Whenever an omitted arrow is absent a support failure already holds.
An empty reduced clause means failure throughout. In the example of
Corollary 5.2, fixing the supported leg leaves three independent switches.
Any two present switches allow a valid completion with the third off,
proving sharpness.
\paragraph*{When a small set of edges suffices.}
For a general boundary test let \(B_x\) be nested under inclusion
of masks \(x\in\{0,1\}^d\), in common finite-dimensional chain
coordinates over any field and in any fixed degree. Put
\(D_k(x)=\sum_{y\le x,\,|y|\le k}B_y\), with \(|y|\) the number
of present features. The following criterion applies
simultaneously to all ambient functionals \(c\). Every failure of
\(c|_{B_x}=0\) can be certified by at most \(k\) present features
for all such \(c\) if and only if \(D_k(x)=B_x\) at every mask. For tests normalized
by \(c(z)=1\) on a fixed nonzero cycle formed in all masks, the
criterion at each \(x\) becomes
\[
 D_k(x)=B_x\quad\text{or}\quad z\in D_k(x).
\]
Indeed, either condition forces a failing evaluation on some
summand whenever the test fails. Conversely, if the criterion
fails, choose a nonzero image of \(B_x\) modulo \(D_k(x)\).
A functional on the quotient can be nonzero there and, when
required, take value one on the nonzero image of \(z\), whether
the two images are dependent or independent. Its pullback fails
at \(x\) but passes every submask of size at most \(k\). Since all
submasks are admissible, none of these can certify failure.
Formation and prescribed support are separate conditions.

\subsection{Verification costs at nomination}\label{verification:menu}

\paragraph*{Proof of Proposition 5.3.}
For the countable menu, affordability at any fixed state and cap
is a countable union of measurable nomination events. Abstentions
are excluded. Use \(N_{\rm nom}(u,q)\) as in Proposition 5.3.

\emph{Changing the target verification power.}
Writing \(\gamma_s,u_{\theta,s}\) for power \(s\), the prefix rounding
above has cost at most \(r\gamma_s<1\) at a finite crossing.
For \(\alpha<s<t<1\) choose \(a\ge1\) with
\((r\gamma_s)^a\le\gamma_t\). Powering that integral cover gives
\(u_{\theta,s}\le u_{\theta,t}\le a u_{\theta,s}\).
Set \(p_V=(1+p)/2\). The single scan on
\(v=\max(1,\lceil4u\rceil)\) rows has power at least \(p_V\)
wherever \(u_\theta(o)=u_{\theta,p_V}(o)\le u\).
Conversely any level-\(\alpha\) test with power at least \(s>\alpha\)
on \(v\) rows implies validity and \(u_\theta(o)\le C_s v\)
by the pointwise lower bound and the change of power.

\emph{Achieving the target issuance probability.}
Screen \(J\) independent nominations of success \(q_1>0\) on
\(B\) shared \(v\)-row blocks as in Lemma~\ref{lem:screen}.
For \(p<s<p_V\), the empirical winner has power at least \(s\)
if one report is affordable and all errors are at most \((p_V-s)/2\).
Score abstentions zero. Choose \(J,B\) so the failure bound
\((1-q_1)^J+2Je^{-B(p_V-s)^2/2}\le1-q_2\).
The pointwise bound gives comparability of
\(\inf_{u>0}(1+u+N_{\rm nom}(u,q))\) across fixed \(q\in(0,1)\).
For \(q_2s\ge p\) issue on one fresh block.

\emph{Extracting a nomination from any successful procedure.}
In reverse, pad discovery to the cap \(N\). Even for almost-sure level
constraints, equivalent Gaussian history laws with common randomization
and a countable dense subset of each null give one full-measure set of
histories. Finite-panel continuity extends level there to every null
point. At \(v\) remaining rows conditional correct power exceeds
\(p_0=(p+\alpha)/2\) only for \(u_\theta(o)\le C_{p_0}v\).
Thus \(N_{\rm nom}(C_{p_0}N,q_0)\le N\) with
\(q_0=(p-p_0)/(1-p_0)\), and \(N\ge1\) by nonempty nulls.
This proves the lower bound by comparability. Both directions allow
a public family of unknown correlations \(R\succeq\kappa I\),
with fixed \(\kappa>0\) as in Proposition~5.3, available
at every mean, taking uniform guarantees over pairs in the power region and fixing
the actual correlation in each lower comparison.

\paragraph*{Two verification costs.}
If a common report costs at most \(CB_H\), a specified low group at
each mean costs between \(cB_L\) and \(CB_L\), and all others cost at
least \(cB_H\), then \(N_{\rm nom}(CB_H,q)=0\) and \(N_{\rm nom}(CB_L,q)\le d_L(q)\).
Conversely for \(u<cB_H\) finite nomination cost forces
\(u\ge cB_L\) and \(N_{\rm nom}(u,q)\ge d_L(q)\). This gives the two-cost
formula of Section~5.5, including \(d_L(q)=0\) for a common low item.

\subsection{Incidence cuts, shared scores and the pilot}\label{verification:cuts}

\begin{lemma}[Reduction of a physical cochain to a cut]\label{lem:cut}
In the three-layer graph of Lemma~5.4, every normalized
cochain \(c\) induces a cut \(A(c)\) whose canonical cochain satisfies
\(I_{c_{A(c)}}\subseteq I_c\) throughout the parameter space.
For replacement at the same cost, require each comparison
\(c(h)(d_x)=c(h)(d_{v_-})\) to be measurable on the entire
measurable set of stopped histories \(h\) at which a cochain is
nominated. Include discovery randomization in \(h\), regardless of state.
\end{lemma}
\begin{proof}
The early cycle forms with permanent spokes and no early two-paths.
In \([-b,b]\) take cuts \(0,1\), spoke scores \(-1\), permanent entrances
\(1/2\) and variable ones \(1+\mu_i/(2b)\). More generally allow
repeated labels opening at \(\mu_i\le0\), deleting impossible entrances,
fixing unavoidable ones and merging duplicate requirements.

Apply the endpoint decomposition of Corollary 5.2. For each source
\(p_j\) and sink \(w\), path differences give
\([x,w]-[y,w]+[p_j,x]-[p_j,y]\). Cancellation on every entrance leaves
exactly the span of \(d_x-d_y\) over shared sinks. Thus survival is
terminal disconnection. A straddling pair for
\(A(c)=\{x:c(d_x)=c(d_{v_-})\}\) invalidates \(c\) even with late
coefficients, and these pairs are exactly the failures of the canonical
cochain. These comparisons are the membership bits of the finite
cut, so their measurability is equivalent to measurability of the cut
map. Replace \(c\) by its canonical cochain, retaining the seed,
stopping time, verification budget, test and total cap. Invalid-set
inclusion preserves full-null level and every correct issuance. With power required only on survival
states discard filling reports. In Theorem 5.5 the permanent arcs put
each private vertex on the side of \(v_e\) whenever \(c\) is valid
somewhere.
\end{proof}
\paragraph*{A boundary criterion for other graphs.}
Fix a formation event \(F\) and ambient chains \(d_x\) indexed by
a finite set \(W\), with target cycle \(z=d_{v_-}-d_{v_+}\) on \(F\).
In each state in \(F\) draw an undirected graph \(J\) on \(W\).
Suppose every edge \(xy\) of \(J\) gives \(d_x-d_y\in B_t\).
For each terminal cut \(A\) suppose one fixed cochain \(c_A\)
evaluates to \(\mathbf1_A(x)\) on \(d_x\) and satisfies the support
requirements and annihilates \(B_t\) in every state in \(F\) with
no edge crossing \(A\). This last condition can be checked on the
sum of the corresponding boundary spaces, imposing any required
support restrictions simultaneously.

Then \(\mathcal V_{c_A}\) is exactly the part of \(F\) with no
crossing. Indeed a crossing gives a boundary with nonzero evaluation.
For any normalized \(c\), validity forces \(c(d_x)=c(d_y)\) along
every edge. Thus \(A(c)\) from Lemma~5.4 has no crossing wherever
\(c\) is valid. This gives \(I_{c_{A(c)}}\subseteq I_c\) and proves
that minimizing verification cost over the cuts suffices whenever
the same test can be reused on a smaller null.

\paragraph*{Arbitrary arrows among receivers.}
Take two vertices \(p_1,p_2\) with outgoing spokes to every \(x\in W\).
Require all spokes at formation. Allow any directed arrows between
distinct receivers, including opposite pairs, and optionally
\(p_1\to p_2\). These are all the arrows. Over \(\Ftwo\) use
\(d_x=[p_1,x]+[p_2,x]\). In \(J\) forget receiver arrow directions
and add an edge between the terminals if \(p_1\to p_2\) occurs.
For \(x\to y\), the sum of the triangles through \(x,y\) from the
two sources has boundary \(d_x+d_y\). For the added edge use the
sum of \([p_1,p_2,v_-]\) and \([p_1,p_2,v_+]\).
With no crossing, \(p_1\to p_2\) is absent. The spoke cochain of
Lemma~5.4 evaluates to zero on the boundary of each two-path
starting at \(p_1\), since its two spokes have equal values.
Every other two-path contributes zero after extension by zero to
missing arrows. This proves annihilation on the full boundary space.

Assign each arrow a distinct coordinate opening at \(\theta_i\le0\)
in Theorem~5.1. At a surviving state in \(F\), each feasible
failure of a valid cut is a singleton clause. At scale \(u\)
the optimal cover assigns weight one to each such coordinate. The
spoke failures and the optional source arrow give a common cost.
The remaining minimum is a cut on \(W\) with weights
\(\exp(-u h_i^2)\) for currently closed, feasible receiver arrows, using the
standardized attainable gaps of Section~S3.1 and adding opposite
arrow weights. Minimize over valid cuts only. Forbid cutting any
currently open receiver arrow, equivalently assigning infinite
capacity. A unit cost suffices only for comparisons below one.
Permanent receiver arrows force their endpoints
to the same side. The empty-null convention of Theorem~5.1 applies.

\paragraph*{Proof of Theorem 5.5.}

A disconnected all-feasible graph supplies a universal cut for free.
Otherwise simultaneous opening is feasible by the product assumption,
so every null is nonempty. A permanent straddling pair precludes
validity. For a fixed cut, apply the cost bound for the other pairs in Section~\ref{verification:walls}
at width two using each failed original label once, with weight
\(e^{-u h_i^2}\), \(h_i=(\mu_i-a_i)_+/\sigma_i\) as in Theorem~5.5.
Specifically, if \(H_{\mu,A}\) is that fractional optimum, the cap
on any nonempty valid power region \(K_A\) has order
\(1+\sup_{\mu\in K_A}\inf\{u:H_{\mu,A}(u)\le\gamma\}\)
for a nonempty null. We require known positive marginal scales and
a fixed positive correlation floor. Marginal tests permit unknown
correlations when the same covariance is feasible at every repair.
For instance an always open gateway and a private factor
\([\delta,2\delta]\), \(\delta>0\), have no pair null. With factor
\(\{-1\}\cup(0,1]\) the positive gap before standardization is
\(\mu+1\). At unit variance even the infimal positive-mean power
of the seven-row one-sided \(0.05\) test exceeds \(0.84\).

Let \(C_\mu(A,u)\) be the minimum cost to remove closed labels until
no pair straddles, infinite if impossible. Equivalently extend the
cut to sinks and pay once per crossing label, forbidding open and
permanent crossings. Each remaining sink can be placed on its sole
remaining side or arbitrarily if isolated. This integral cover costs
between one and two times the fractional optimum, by retaining loads
at least \(1/2\). Raising the weights to a common power \(a\ge1\)
raises their sum at most to its \(a\)th power, so at threshold
\(\gamma<1/2\) the two crossings agree up to a fixed scale factor.
For costs \(1+\lceil\inf\{u:C_\mu(A,u)\le\gamma\}\rceil\),
a common cut of cost at most an integer \(v\ge2\) on anchors \(J\)
exists exactly when \(\min_A\sup_{\mu\in J}C_\mu(A,v-1)\le\gamma\).
Enumerate middle cuts and optimize extensions separately. A single
sink between terminals with means \((a,0),(0,a)\), \(a>0\), unit
scales and attainable zero illustrates why. The same cut costs
order \(1+a^{-2}\) in both states, but sink placements must differ.

With distinct entrance labels we need only compare costs to
thresholds strictly below one. At these thresholds assigning weight
one to an unavailable removal preserves feasibility. A sink then
costs the lesser total on either side. Indeed if the least load on one nonempty
side is \(x\in[0,1]\), every opposite load is at least \(1-x\).
An entire cheaper side attains the bound, and a missing side costs
zero. Thus for disjoint bundles the fractional and integral threshold
tests agree and the capacities are exactly those in Theorem~5.5.
A single weighted minimum cut suffices \cite{supp-ford-fulkerson}.
The active component of \(v_-\) gives strictly positive separating
margins at any surviving mean. Continuity and finitely many cuts
give attainment. Null inclusion then proves the matching lower bound
over every admissible cochain.

With repeated labels contract undeletable incidences and delete loops.
A connected label support incurs its cost precisely if split. Represent
it by two auxiliary vertices joined by a directed arc of that capacity,
with infinite arcs from every support vertex to the first auxiliary and
from the second to every support vertex. A split forces the priced arc
to cross, and without a split both auxiliaries can follow the support.
For \(b'\) disconnected labels enumerate subsets to pay, delete paid
incidences and contract the unpaid ones, rejecting terminal mergers.
At most \(2^{b'}\) cuts suffice since every guess upper bounds the optimum
and one pays exactly the disconnected labels crossed by an optimum.

For Theorem~5.5 set \(B=\frac14\sqrt{\log(1/\gamma)/U}\).
The discovery budget bounds all standardized errors by \(B\) with
probability at least \(1-\eta\) by normal tails. Thus
\(\underline h_i=((\bar X_i-a_i)/\sigma_i-B)_+\) lies between
\((h_i-2B)_+\) and \(h_i\). Every leg in a cover costing
\(\gamma/2\) or less at \(U\) has \(h_i\ge4B\), so its estimated
cost at \(4U\) is no larger. Round estimated edge capacities upward
within \(\gamma/(2|E|)\) to rationals. Freeze a minimizing cut only
at rounded cost at most \(\gamma\). On this event of simultaneous
accuracy it qualifies and has true cost at most \(\gamma\) at \(4U\).
Verification power is then at least \(p_V\), with level at every history.

\subsection{Selecting one positive coordinate}\label{verification:selector}

\begin{lemma}[A positive selector from complete rows]\label{lem:selector}
In the selector experiment of Theorem~5.6, write \(R=\log(M/k)\),
\(\ell=\log(eM)\), \(\Delta=\min(w,\rho)\) and
\(B_{\rm sel}(w)=\rho^{-2}\max\{R^2/\ell,R\Delta\}\). For fixed
\(0<\gamma_0<q<1\), \(k/M\le\gamma_0\), the least cap for probability
\(q\) of returning a positive index is \(\asymp_{\gamma_0,q}1+B_{\rm sel}(w)\),
uniformly in \(\kappa\), even without an upper mean bound. A lower
bound needs only \(\pm\rho\). Here \(M,k,\rho,w\) are public,
all magnitudes are at least \(\rho\), and at least \(k\) signs are
positive. At every mean allow every covariance between \(\kappa I\)
and \(2I\) with variances in \([1,1+w]\), \(0<\kappa\le1\),
\(0\le w\le1\).
\end{lemma}
\begin{proof}

Apply the Hermite bound of Section~\ref{experiment:tests} to conditional
means of column indicators given the data and add independent private
coin variances. The correlation norm is at most two, so the retained
positive count satisfies \(\operatorname{Var}Z\le2\EE Z\), also
conditionally on any independent family.

Fix \(0<\eta<\min\{(1-q)/3,1/16\}\). With \(m\) candidates of
which at least \(me^{-R}/2\) are positive, seek crossing probabilities
at most \(\eta/m\) for negatives and at least \((\eta/m)e^{KR}\)
for positives. Choose \(K\) so \(\eta e^{(K-1)R}/2\ge2/\eta\)
for \(R\ge\log(1/\gamma_0)\). A union bound and
\(\PP(Z=0)\le2/\EE Z\) allow any crossing, with failure at most
\(2\eta\). Choose \(A\) large after \(K\). If \(\ell<AR\),
all sample signs are correct except with probability \(\eta\) using
\(O_\eta(1+\ell/\rho^2)\) rows, within budget since
\(\ell\le A^2R^2/\ell\).

For \(\ell\ge AR\), \(w\le\rho\), take the random subset and mean
threshold below. Specifically, with \(d\) discovery rows draw
\(m=\min(M,\lceil\exp(AR/w)\rceil)\) columns uniformly without
replacement (all \(M\) if \(w=0\)), independently of the data.
Select any crossing of
\(\sqrt d\bar X_j>\sqrt{1+w}\,\Phi^{-1}(1-\eta/m)\).
For \(m<M\) the hypergeometric positive
count has mean at least \(me^{-R}\ge e^{(A-1)R}\) and variance
at most that mean, so the family requirement fails with probability
at most \(4e^{-(A-1)R}\le\eta\). It holds surely for \(m=M\).
With \(t=\Phi^{-1}(1-\eta/m)\), \(\ell_m=\log(em)\), we have
\(t^2\asymp_\eta\ell_m\), \(\ell_m\ge AR\),
\(w^2\ell_m\lesssim_A Rw\) and
\(R^2/\ell_m\le\max\{R^2/\ell,Rw/A\}\).
Thus \(d=\lceil C_1(1+B_{\rm sel}(w))\rceil\) with large \(C_1\) gives
\(a=\rho\sqrt d\ge2wt\), \(at\ge4KR\).
Negatives satisfy the requisite bound. For positives the standardized
threshold is at most \(t-b\) with \(b=\min(a-wt,t/2)\).
The normal hazard at \(x\ge0\) is at least \(x\), giving log tail
gain at least \(tb/2\ge\min(at,t^2)/4\ge KR\).

For \(w>\rho\) use all columns in dimension \(d\ge2\).
Cross when the cosine with \(\mathbf1\) exceeds the upper \(\eta/M\)
spherical quantile. Crossing increases with axial shift, controlling
negatives. For positives apply the spherical cap estimate of
Lemma~\ref{quota:calibration} with standardized shift at least
\(\rho\sqrt{d/2}\). The probability is at least
\(c(\eta/M)\exp(c'\min\{\rho d,\rho\sqrt{d\ell},\ell\})\)
since \(\rho<1\). Large \(A,C_1\) suffice at the same \(d\).

\paragraph*{Lower bounds under a fixed number of positive signs.} For both lower bounds pad to \(d\) and take a uniform \(k\)-set of
positives with independent columns. At zero rows success is at most
\(k/M\). For column likelihood ratios \(L_i\) of positive to negative
and elementary symmetric polynomials \(e_h\), posterior odds at \(j\)
are \(L_j e_{k-1}(L_{-j})/e_k(L_{-j})\). In \(k e_k(L_{-j})\)
each \((k-1)\)-fold product is multiplied by the sum of the remaining
\(M-k\) entries. Hence odds are at most
\(k\max L_i/[(M-k)\min L_i]\).
At unit variance \(\log L_j=2a\sqrt d\,\bar X_j\).
Outside probability \(\epsilon\), all \(|\sqrt d\,\bar X_j|\)
are at most \(a+C_\epsilon\sqrt\ell\). For
\(d\le cR^2/(\rho^2\ell)\) the log spread is therefore at most
\(C'_\epsilon\sqrt c R\) for \(c\le1\). The largest odds are bounded
by \(\gamma_0^{1-C'_\epsilon\sqrt c}/(1-\gamma_0)\), giving average
success below \(q\) for small \(\epsilon\) then small \(c\).

For \(\Delta>0\) use respective variances \(1,1+\Delta\).
The single-row log likelihood ratio is
\[
 \tfrac12\log(1+\Delta)
 +\frac{(x+\rho)^2}{2(1+\Delta)}-\frac{(x-\rho)^2}2 .
\]
Maximizing this concave quadratic gives
\(\tfrac12\log(1+\Delta)+2\rho^2/\Delta\le5\rho^2/(2\Delta)\)
since \(\Delta\le\rho\),
so at \(d\le cR\Delta/\rho^2\), \(L_j\le B=e^{5cR/2}\).
For nomination probabilities \(h_j\) given the observations, remove
\(j\) from each positive set \(S\ni j\). The average success is at most
\[
 B\binom Mk^{-1}\sum_{|T|=k-1}\EE_T\sum_{j\notin T}h_j
 \le Bk/(M-k+1).
\]
No power is required on \(T\). For \(c\le1/5\) this is below \(q\)
above a fixed \(R_0\). Otherwise \(R\le R_0\) needs a tighter bound.
Under either sign \(\EE(1-L_i)_+\le B-1\), by equality of the two
expected deviations under the negative law and multiplication by
\(L_i\) under the positive law. Except with probability
\((B-1)/[\epsilon(1-\gamma_0)]\) the sum of deficits is at most
\(\epsilon(M-k)\), so all remaining sums in the odds identity are at
least \((1-\epsilon)(M-k)\). The resulting odds bound
\(B\gamma_0/[(1-\epsilon)(1-\gamma_0)]\) suffices for small
\(\epsilon\) then small \(c\). This completes the finite comparison.
\end{proof}

For known selector variances and fixed positive spectral bounds,
standardize for the upper bound with the corresponding smallest
standardized margin and bounded correlation norm. For the lower
bound take diagonal covariance with the declared variances. The same
unit-variance log spread argument uses
\(a_j=\rho\sqrt d/\sigma_j\) bounded by a fixed multiple of \(a\).
Thus \(B_{\rm sel}(0)\) applies even with unknown correlations.

\subsection{Terminal cuts and filling paths}\label{verification:hosts}

\begin{lemma}[Discovery before the verification reserve]\label{lem:reserve}
Fix \(0\le p_0<p\le1\), a total cap \(N\), and a nonempty set of laws
in the power region. At each such law,
classify true nominations as expensive or cheap. Suppose each
expensive nomination has conditional acceptance probability at most
\(p_0\) with fewer than \(b_H\) remaining rows, and each cheap one
has the same bound with fewer than \(b_L\). Take \(b_H,b_L>0\)
uniformly over the set. Assume a fixed decoder on reports
returns a correct answer to an auxiliary selection problem whenever
the nomination is cheap and true. If \(N<b_H\), any split procedure
of power at least \(p\) solves selection with probability at least
\((p-p_0)/(1-p_0)\) within \(\lfloor N-b_L\rfloor\) rows.
\end{lemma}
\begin{proof}
Let \(\tau\) include all data used to freeze the report and the
test. For a fixed truth let \(E\) be the event of a cheap true
nomination by \(N-b_L\). Outside \(E\), false nominations receive
zero credit and every true nomination has conditional success at
most \(p_0\). Thus
\begin{equation}\label{eq:reserve}
     p\le p_0+(1-p_0)\Pr(E).
\end{equation}
In particular \(N\ge b_L\). Simulate discovery up to the indicated
integer time, decode any nominated report and use a fixed default
if the run has yet to stop or decoding fails. This operation never
tests membership in \(E\), which may depend on the unknown law.
It succeeds on \(E\) for every law. Auxiliary randomization can be
included in the simulation, so the argument requires no fixed split.
\end{proof}

\paragraph*{Proof of Theorem 5.6 and its path counterpart.}
For cochain nominations throughout this proof and
Section~\ref{verification:switch}, impose the measurable cut
condition of Lemma~\ref{lem:cut}. The attaining cut procedures use
finite menus of canonical cuts.
In Theorem~5.6 the bundles have distinct private coordinates,
partitioned into selectors, \(E_L,E_H\) and any remaining legs.
Gateways are distinct from one another and from all private legs.
\paragraph*{Step 1. Checking the two cut conditions.}
To check the available cuts contract edges bearing
private legs outside the allowed group, \(E_H\) for the common cut
or \(E_L\cup\{h_j\}\) for selector \(j\). In the latter case force the
ends of its unique edge to opposite terminals in either orientation.
Discard inconsistent contractions. Minimizing the number of crossed
protected legs by edge capacities checks the bounds in at most
\(1+2M\) minimum cuts. Every eligible cut occurs in these searches.
For the universal condition first contract selector edges and minimize
the high count to exclude a violation with no selector. To exclude
simultaneous counts below \(H,L\) enumerate cuts, or certify sufficiency
if the minimum of the high count divided by \(H\) plus the low count
divided by \(L\) exceeds \(2-1/H-1/L\), by integrality.

\paragraph*{Step 2. The companion experiment for filling chains.}
The same proof gives a path version. Use the full box, covariance
band and notation of Theorem~5.6, with \(H\ge L\ge2\),
\(0<\varepsilon\le\lambda<b\), \(0<\delta,\rho<b\).
Each edge has a distinct sink with one permanent and one variable
entrance, scored as in Section~\ref{verification:cuts}, over \(\Ftwo\).
The sole edge incident to \(v_-\) is \(g=v_-u\), \(u\ne v_+\).
Partition downstream edges into selectors, \(E_L,E_H\) and others.
For each \(j\) require a simple \(u\)-to-\(v_+\) path consisting of
\(h_j\) and at most \(C_0L\) low edges. Also require two
edge-disjoint \(u\)-to-\(v_+\) paths consisting solely of high
edges, each of length at most \(C_0H\).
Every downstream terminal path with fewer than \(H\) high edges must
use a selector and at least \(L\) low edges. Check by minimizing high
count after deleting selectors, then minimizing low count with high
count tracked in layers \(0,\ldots,H-1\). A violating walk contains
a violating simple path. Require \(|\mu_g|\ge\delta\), declared low
and high edges open by margins \(\lambda,\varepsilon\) respectively,
and selector magnitudes at least \(\rho\), at least \(k\) negative
when \(g\) opens. On these two power regions the optimal total cap is
\[
       \asymp 1+\delta^{-2}+\min\{B_H,B_L+B_{\rm sel}(w)\}.
\]
Indeed a filling chain of \(d_{v_-}+d_{v_+}\) has equal two-path
coefficients at each used sink for each source by the forbidden
shortcuts, and across sources by late-leg cancellation. The used
edges have incidence boundary \(v_-+v_+\), so contain a deterministically
extractable terminal path. Losing any used edge destroys that filling.

\paragraph*{Step 3. An attaining procedure and its full null.}
For both geometries take the cheaper plan, common or selected.
Use Section~\ref{verification:selector} at success sufficiently near one,
reversing signs for paths. For \(k>\gamma_0 M\) a bounded number of
uniform draws and sign tests cost \(O(1+\rho^{-2})\). Test positivity
of all crossed private means for a cut, or negativity on the path,
on verification rows. Each one-sided test uses a positive critical value
based on variance bound two at size at most \(\alpha\). Invalidity
forces at least one component null, so requiring all passes controls
conditional level even at ties. Gaussian tails and a union bound give
verification cost \(O(1+B_H)\) or \(O(1+B_L)\). For paths discover and
verify the sign of \(g\) separately for \(O(1+\delta^{-2})\) rows.
If closed use the cochain supported on the first-source spoke to
\(v_-\), invalid exactly when \(g\) opens. Allocate total failure
probability below \(1-p\) among the steps.

\paragraph*{Step 4. Lower bound for the full menu.}
Take the selector priors above with independent
unit-variance nuisance columns. Use open gateways, means
\(\lambda,\varepsilon\) on protected cut legs, or means
\(-\delta,-\lambda,-\varepsilon\) on \(g\) and protected path legs.
For any valid witness take \(m\) required coordinates of margin \(a\).
Move one at a time to zero on the cut, or from \(-a\) to \(+a\)
on the path. These are actual invalidators by the induced cut or
support argument. For downstream changes even the label persists
by the complementary available cut or the two disjoint high routes.
On \(v\) verification rows the uniform mixture has chi-square divergence
at most \((e^{4va^2}-1)/m\) by independent shifts of size at most
\(2a\). Thus power cannot exceed \(p_0\) from Section~\ref{verification:menu}
when \(v<c a^{-2}\log(em)\) for small fixed \(c\).
There are only finitely many flips, with equivalent prefix laws.
For prescribed bounded variances adjust \(c\) by the lower bound.

Count high legs on the induced cut or the entire filling. At least
\(H\) require a reserve \(cB_H\), and otherwise the host conditions
force both a selector and \(L\) low legs, requiring \(c'B_L\).

Use Lemma~\ref{lem:reserve} with \(p_0=(p+\alpha)/2\),
\(b_H=c B_H\), \(b_L=c' B_L\). For the latter threshold the
\(L\) protected legs give the logarithmic term and one selector
gives the term \(\rho^{-2}\). Their maximum dominates half their
sum.

\paragraph*{Step 5. Combining nomination and the reserve.}
Take the first selector in the induced cut, or along a path
extracted from the actual support, in a fixed order. Each is correct
on every cheap true nomination at the lower-bound states.
If \(N<c B_H\), the lemma produces a selector with success at least
\(q_0=(p-p_0)/(1-p_0)\) by \(\lfloor N-c' B_L\rfloor\).
The nuisance columns in this subexperiment are independent and
can be simulated without knowing the selector signs.
Choosing \(\gamma_0<q_0\) gives \(N\ge c'B_L+c''B_{\rm sel}(w)\) in the sparse
regime. Otherwise \(B_{\rm sel}(w)=O(\rho^{-2})\) is absorbed. Zero rows cannot
suffice by simultaneous opening. For paths also flip \(g\) alone
between \(\pm\delta\) at identity covariance. Filling issuance differs
by at least \(p-\alpha\), so divergence \(2N\delta^2\) and Pinsker
give \(N\ge(p-\alpha)^2/\delta^2\). Thus either the cap pays for the common witness or it pays
for a valid selection and the reserve together. The compulsory
entrance contributes on both branches of the path problem,
since a maximum and a sum of two nonnegative costs agree up to
a factor of two. This proves Theorem 5.6 and the companion path
rate. \hfill\(\square\)
\subsection{A sharp threshold for selecting a list}\label{verification:list}
In the covariance band of Theorem 5.6 let \(M\to\infty\),
\(1\le r\le k\le\gamma_0 M\) for fixed \(\gamma_0<1\), and
\(\rho\le|\mu_j|\le b_0\), \(0<\rho<b_0\), with at least \(k\)
positive coordinates. Return exactly \(r\) distinct indices or abstain. Success requires \(r\) distinct positives.
Put \(B=1+w\), \(l=\log M\), \(Q=\log(k/r)\), \(\Lambda=l-Q\).
For \(s,u\in[1,B]\), \(v>0\), set
\[
\begin{aligned}
 J(v)&=v-1-\log v,\qquad A(z,v)=(z^2+J(v))/2,\\
 F_{s,u}(z,v)&=\tfrac12\{\log(u/s)+(s/u-1)(z^2+v)\}
                     +(2\rho\sqrt s\,z+2\rho^2)/u,\\
 \Psi(d,Q)&=d\min_s\max_{A\le Q/d} F_{s,B},\qquad
                     \Psi(d_0,Q)=\Lambda .
\end{aligned}
\]
At sample mean \(\rho+\sqrt s\,z\) and residual variance \(sv\)
with divisor \(d\), \(dF_{s,u}\) is the column log likelihood ratio
of \(N(\rho,s)\) to \(N(-\rho,u)\).
Suppose \(d_0\to\infty\) and
\(\log(2+d_0+l)=o(\min(Q,\Lambda))\).
For fixed \(0<\xi<1\), success tends uniformly to one for a rule
on \(\lceil(1+\xi)d_0\rceil\) rows. At
\(\lfloor(1-\xi)d_0\rfloor\) rows a finite prior has expected
maximum posterior success tending to zero. This covers all shorter
prefixes, randomization and bounded stopping, uniformly in \(\kappa\).

\paragraph*{Optimization.}
For \(q>0\), \(A\le q\) is compact and strictly convex in
\((z,m)\), \(m=z^2+v\), by the positive definite Hessian of
\(-\log(m-z^2)\). The contrast is affine there and convex in \(1/u\).
For fixed \(s\) its unique maximizer varies continuously in \(u\)
by compactness. Bounding differences of maxima by differences at
the two maximizers gives the partial derivative at the maximizer.
At \(u=s\) the optimizer is \((z,v)=(\sqrt{2q},1)\) and the
\(u\)-derivative is negative. Thus a minimizing \(u\) lies in
\([s,B]\), and the same one-sided derivative condition minimizes
the contrast with this optimizer held fixed. Consequently
\(\max_{A\le q}\min_u F_{s,u}=\min_{u\ge s}\max_{A\le q}F_{s,u}\).
For \(u\ge s\) restrict to \(z\ge0,v\le1\) by reflection and
truncation. Multiplying both variances by \(B/u\) weakly decreases
the contrast there. Thus the joint minimum uses \(u=B\).
The multiplier equations at the active constraint give
\(v=1-(u-s)z/(2\rho\sqrt s)\), \(z^2+J(v)=2q\), with a unique
positive root by monotonicity. Set \(x=\sqrt{s}\). For fixed feasible
\((z,v)\) the terms of \(F_{x^2,B}\) depending on \(x\) are
\(-\log x+(z^2+v)x^2/(2B)+2\rho zx/B\). Their pointwise
maximum (including the respective constants) is convex in \(x\).

Contracting \((z,1-v)\) by \(t\in(0,1]\) reduces \(A\) to at most
\(t^2A\) by the series for \(J(1-x)\), and preserves at least \(tF\)
by concavity on this ray and \(F(0,1)\ge0\) for \(u\ge s\).
Hence for \(a\ge1\),
\[
 \Psi(ad,Q)\ge\sqrt a\,\Psi(d,Q),\qquad
 \Psi(d,aQ)\le\sqrt a\,\Psi(d,Q).
\]
Evaluation at \((0,1)\) and at \(s=B\) bounds \(\Psi\) between
\(2d\rho^2/B\) and \(2d\rho^2/B+2\rho\sqrt{2dQ/B}\).
Continuity by compactness and radial approximation gives a unique
positive root, also directly for \(Q=0\).

\paragraph*{Upper prefix.}
Take \(d=\lceil(1+\xi)d_0\rceil\) and small \(\delta,\eta>0\)
with \(\sqrt{(1-\delta)(1+\xi)}>1+3\eta\).
By scaling and the saddle calculation, for every \(s\) there is
\(z_s\ge0,\ 0<v_s\le1\) with \(dA\le(1-\delta)Q\) and
\(d\min_u F_{s,u}\ge(1+3\eta)\Lambda\).
Put \(P=2+d+l\), \(a=P^{-4}\). Take an equally spaced grid of
mesh at most \(a\) on \([1,B]\) of size at most \(2+1/a\)
(a singleton if \(B=1\)). For each column independently draw a
uniform grid point \(s\). With \(x_s=\rho+\sqrt s\,z_s\),
\(y_s=sv_s\) require the event
\(E_s=\{\bar X\ge x_s,\ S^2\in[y_s,(1+a)y_s]\}\), using residual
variance \(S^2\). Write \(P_{\mu,u}\) for the \(d\)-row column law
and \(q_s^-=\max_u P_{-\rho,u}(E_s)\). On this event retain with
independent probability \(\min(1,e^{-l-\eta\Lambda}/q_s^-)\).
Return any \(r\) retained indices if possible.

For \(|s'-s|\le a\) we have
\[
 \log P_{\rho,s'}(E_s)\ge-(1-\delta)Q-O(\log P),\qquad
 \log\frac{P_{\rho,s'}(E_s)}{q_s^-}
          \ge(1+3\eta)\Lambda-O(\log P).
\]
Indeed restrict the mean to \([x_s,x_s+a]\). On this rectangle
the positive-to-negative log ratio at statistics \(x,y\) is
\[
 \tfrac d2\{\log(u/s')+((x+\rho)^2+y)/u-((x-\rho)^2+y)/s'\}
       =dF_{s,u}(z_s,v_s)+O(1)
\]
since \(da(1+\rho^2+x_s^2+y_s)=O(1)\) by the root bounds.
The same estimate permits replacing \(s'\) by \(s\) at bounded
log cost. Under the negative law the interval has probability at
least a constant times \(a\sqrt d\exp[-d(x_s+\rho)^2/(2u)]\),
while dropping the prefactor gives a tail upper bound. Independence
of mean and variance proves the ratio claim. Under \(P_{\rho,s}\)
the mean interval similarly contributes at least
\(c a\sqrt d\,e^{-dz_s^2/2}\). The density of \(S^2/s\) is
\(C_d v^{-3/2}e^{-dJ(v)/2}\) with \(C_d\asymp\sqrt d\)
by the \(\chi^2_{d-1}\) density and Stirling. Over the relative
interval \(dJ\) varies by at most \(2da\), giving mass at least
\(c a\sqrt d\,v_s^{-1/2}e^{-dJ(v_s)/2}\), even for tiny \(v_s\).
This proves both bounds.

By mean monotonicity each negative column is retained with probability
at most \(e^{-l-\eta\Lambda}\). A union bound over \(M=e^l\) columns
gives probability at most \(e^{-\eta\Lambda}\) of retaining any negative. For each positive use just the nearest
grid point. Its contribution is at least
\(\exp[-Q+\min(\delta Q,2\eta\Lambda)-O(\log P)]\)
since \(l=Q+\Lambda\). The expected positive count divided by
\(r\) diverges. Section~\ref{verification:selector} bounds its variance by
twice its mean, proving the upper assertion.

\paragraph*{Lower prefix.}
Take \(d=\lfloor(1-\xi)d_0\rfloor\) and
\(\sqrt{(1+\delta)(1-\xi)}<1-3\eta\). Use a uniform \(k\)-set with
independent columns of laws \(P_+=P_{\rho,s}\), \(P_-=P_{-\rho,B}\),
where \(s\) minimizes at \(d,(1+\delta)Q\). For \(L=dP_+/dP_-\),
scaling gives
\[
 P_+(\log L>(1-3\eta)\Lambda)
 \le P_+(dA>(1+\delta)Q)\le e^{-(1+\delta/2)Q}.
\]
Indeed \(\EE_+e^{(d-2)A}=\sqrt{d/2}\,C_d
\int_0^\infty v^{-3/2}e^{-J(v)}\,dv=O(d)\) by independence and
the preceding density, so use Markov and \(\log d=o(Q)\).
The optimal posterior list takes the \(r\) largest ratios. Exchanging
one index for a larger ratio improves all completions except those
containing both, which cancel. Put \(z_0=\min(\delta Q/4,\eta\Lambda)\).
Choose a threshold with \(P_+(\log L\ge t)=e^{-Q-z_0}\), possible
since the nonconstant Gaussian polynomial has no atoms. The chance
of \(r\) positive exceedances is at most \(e^{-z_0}\) by expectation.
At least half this positive tail remains below \((1-3\eta)\Lambda\)
eventually. Changing measure gives expected negative count at least
\((1-\gamma_0)e^{3\eta\Lambda-z_0}/2\), diverging. Conditional
independence gives a negative exceedance with probability tending
to one, proving failure. For \(Q,\Lambda\asymp l\) and fixed \(\rho\)
the bounds give \(d_0\asymp l\), and both conclusions hold even for
\(\xi=l^{-2/3}\), \(\delta=\xi/8,\eta=\xi/32\).
The strict square-root inequalities persist and gains of order
\(l^{1/3}\) absorb \(O(\log l+Q/d)\) losses.

\paragraph*{Variance precision.}
For fixed \(\rho>0\), suppose \(\Lambda/\sqrt l\to\infty\)
and \(\Lambda/l\to0\), so \(Q\sim l\). At \(w=0\) the upper
root bound is exact, giving
\(d_0=(\sqrt l-\sqrt Q)^2/(2\rho^2)\).
For \(w=o(1)\), uniformly across the junction,
\[
 d_0\sim
 \begin{cases}
  (\Lambda+wl)^2/(8\rho^2l),&wl\le\Lambda,\\
  \Lambda w/(2\rho^2),&wl\ge\Lambda.
 \end{cases}
\]
Replace \(l\) by \(Q\) on the right at relative error \(o(1)\)
by continuity and bounded logarithmic slopes. The candidate \(d\)
diverges and is \(o(\Lambda)\). Set
\(U=\max_{0\le z\le\sqrt{2Q/d}}(2\rho z-wz^2/2)\).
Taking \(v=1\) for every \(s\) bounds \(\Psi\) below by \(dU/B\).
Taking \(s=1\) gives upper bound \(dU/B+O(d)\).
Maximization at the endpoint or at \(2\rho/w\), respectively, gives
\(dU=\Lambda\), so scaling proves the equivalence.

For \(w\) bounded away from zero let
\(K(s)=\tfrac12\log(B/s)+2\rho^2/(B-s)\), infinite at \(B\).
This is the unconstrained supremum by sending \(v\downarrow0\)
and maximizing the quadratic. Differentiation gives minimizer
\(s_*=\max\{1,(\sqrt{B+\rho^2}-\rho)^2\}\), interior for \(w>2\rho\).
Then \(d_0\sim\Lambda/K(s_*)\). Indeed at this candidate \(Q/d\to\infty\).
The constrained minimum is at most \(K(s_*)\), and along any
converging subsequence of \(B\) and minimizing variances, every fixed
\((z,v)\) is eventually feasible. Taking their supremum gives the
reverse limit, then apply scaling. All these regimes meet the stated
growth conditions.
\subsection{Sharp comparison with a fixed common cut}\label{verification:switch}
For the series in Section~5.5 allow fixed \(H,L\ge1\) and \(0<\lambda,\rho<b_0\).
Take \(\varepsilon\downarrow0\) and impose the growth conditions
of Section~\ref{verification:list} with \(r=1\).

\paragraph*{The common cut at fixed dimension.}
For \(Y\sim N_H(\theta,I)\) let \(\pi(c)\) be the supremal minimum
power on \(\min_j\theta_j\ge c\) at level \(\alpha\) on
\(\min_j\theta_j\le0\). For \(c\le0\) the hypotheses overlap, so
\(\pi(c)=\alpha\) by constant randomization. For \(c\ge0\), requiring
all coordinates above \(z_\alpha=\Phi^{-1}(1-\alpha)\) and comparing
\(c\mathbf1\) with \((0,c,\ldots,c)\) give
\(\Phi(c-z_\alpha)^H\le\pi(c)\le\Phi(c-z_\alpha)\).
Thus \(\pi(c)\to1\) as \(c\to\infty\). For any real \(c\) and
\(h\ge0\), translating alternatives by \(h\mathbf1\) and using
total variation gives
\(0\le\pi(c+h)-\pi(c)\le2\Phi(\sqrt H h/2)-1\).

\emph{Strict increase.} For \(c>0\) write \(f_i\) for observation
densities mixed over priors on the alternative (\(i=1\)) and null
(\(i=0\)). Then
\[
 \pi(c)=\min_{P_1,P_0,\,0\le b\le1/\alpha}
       \{\alpha b+\int(f_1-bf_0)_+\}.
\]
Each expression upper bounds power by integration. Conversely tests
form a weak-star compact interval in \(L^\infty\) under an everywhere
positive Gaussian reference, with expectations continuous. Any
infeasible power \(v\in(\pi(c),1]\) thus fails on finitely many
constraints. Strictly separate their compact convex expectation set
from the required closed orthant. Its unbounded directions force
nonnegative alternative and nonpositive null weights, with positive
alternative sum by the zero test. Normalize that sum to one. Maximizing
over tests gives the displayed expression below \(v\) with \(b\)
the total absolute null weight, automatically below \(1/\alpha\).
This proves equality for the infimum. Equivalently increasing finite
grids dense in both regions give decreasing optimal powers tending to
\(\pi(c)\) by compactness and total variation continuity.

For attainment compactify means and observations to
\([-\infty,\infty]^H\), preserving infinite coordinates under Gaussian
addition. This kernel is weakly continuous by coupling. Take a weak
limit of a minimizing sequence on the closed extended regions.
Positive mass of a signed measure is lower semicontinuous as the
supremum of integrals of continuous tests by regularity. Now replace
infinite observations at \(+\infty,-\infty\) by independent unit
variance normals of means \(c,-1\), respectively. This common kernel
contracts positive mass and produces ordinary admissible mixtures.
The minimizer therefore exists. It has \(0<b<1/\alpha\) by the
strict power upper bound. The difference \(f_1-bf_0\) is analytic
by Gaussian convolution (the complex kernels are uniformly bounded
on compact sets over real means). It cannot vanish identically by
Gaussian deconvolution and disjoint supports. Its zeros have measure
zero by slicing, induction and the one-variable identity theorem.
Differentiation in \(b\) gives
\(\int_{\{f_1>bf_0\}}f_0=\alpha\), so both signs have positive mass.
For \(0\le c'<c\) send \(Y\) to \(tY+\sqrt{1-t^2}Z\),
\(t=c'/c\), with independent standard normal \(Z\). This makes the
priors admissible at \(c'\) and strictly reduces positive mass by
overlap of the two smoothed parts. Hence \(\pi(c')<\pi(c)\).
The unique root \(\pi(c_H)=p\) lies between
\(z_\alpha+\Phi^{-1}(p)\) and \(z_\alpha+\Phi^{-1}(p^{1/H})\).

\paragraph*{Comparison of the two strategies.}
Use the full box of radius \(b_0\). Each of the first \(M\) stages
has one selector and \(L\) low legs, the last has \(H\) high legs,
and each has its own gateway. Keep the spectral bounds on all columns
and the variance band on selectors only.
Set \(D=d_0\), \(C_H=2c_H^2\). We claim
\(S\sim\min\{D,C_H/\varepsilon^2\}\).
Above the upper discovery prefix use \(t=\lceil\sqrt D\rceil\)
verification rows requiring the \(L+1\) private means estimated on the
selected stage to exceed \(t^{1/4}\sqrt{2/t}\).
Size tends to zero and conditional power on a correct choice to one.

Alternatively take \(t=\lceil(1+\xi)C_H/\varepsilon^2\rceil\) verification
rows. Clip the unbiased high sample covariance to \([0,2I]\)
by spectral projection, obtaining \(\widehat\Sigma\). Add independent
noise to form
\(Y=\sqrt{t/2}\,\bar X_H+(I-\widehat\Sigma/2)^{1/2}Z\).
Given the estimate, Gaussian independence of mean and residuals gives
covariance \(I+(\Sigma_H-\widehat\Sigma)/2\). Writing
\(R=\|\widehat\Sigma-\Sigma_H\|_F\), projection and Gaussian fourth
moments give
\(\EE R^2\le[(\operatorname{tr}\Sigma_H)^2+
\operatorname{tr}(\Sigma_H^2)]/(t-1)\le4(H^2+H)/(t-1)=e_t^2\)
by averaging \(t-1\) independent residual outer products.
At \(R\le1\) the Gaussian entropy formula with \(J(x)\le2(x-1)^2\)
on \([1/2,3/2]\) and Pinsker bound conditional total variation
from identity covariance by \(R\), also trivial for \(R>1\).
Thus apply the optimal test at \(\sqrt{t/2}\,\varepsilon\), retaining
rejection with probability \(\alpha/(\alpha+e_t)\). Invalidity
forces some nonpositive high mean, so size is at most \(\alpha\)
and limiting power exceeds \(p\).

Conversely suppose \(N\le(1-\xi)\min\{D,C_H/\varepsilon^2\}\).
Use the lower selector prior once for the whole panel, independently
appending unit-variance gateways and low legs at zero and \(\lambda\)
respectively, and a high block of covariance \(2I\) with free box
mean. A nomination whose induced cut misses the last stage, if valid,
reveals a positive selector at its first crossing. Padding discovery
to the lower prefix and simulating nonselectors at each high mean
bounds correct issuance of such items by \(o(1)\) uniformly.
All remaining nominations are invalid if any high mean is nonpositive.
Integrate over the prior, nonhigh columns and randomization. Issuing
any remaining item defines a single test on \(N\) high rows with
size at most \(\alpha\) by conditional level at the actual nomination,
and power at least \(p-o(1)\) on the high-cost power region. Bounded \(N\)
fails by moving one high mean from zero to \(\varepsilon\).
Otherwise condition on the sufficient high mean, standardized to
unit covariance. Along a subsequence
\(\sqrt{N/2}\,\varepsilon\to c\le\sqrt{1-\xi}\,c_H\).
A weak-star subsequential limit exists by separability of reference
\(L^1\). The rescaled box exhausts all finite means, so the limit
controls every null and has power \(p\) or higher on \(\min_j\theta_j>c\),
hence also at equality by continuity. This contradicts \(\pi(c)<p\).
Let \(\xi\downarrow0\). Known high covariance \(I\) replaces \(C_H\)
by \(c_H^2\) using \(\sqrt t\,\bar X_H\) and the identity subexperiment.
The argument only needs uniform discovery above the threshold and a
finite prior defeating every decoder below it with this independent
nuisance extension.

For the article's series example \(\Lambda\sim\ell^{3/4}\),
\(Q\sim l\sim\ell\). At \(w=a\ell^{-1/4}\), fixed \(a\ge0\),
Section~\ref{verification:list} gives \(S/\ell^{1/2}\) tending to
\((1+a)^2/(8\rho^2)\) for \(a\le1\), \(a/(2\rho^2)\) otherwise.
At widths \(\ell^{-3/16},c\ell^{-1/8},1\) the search costs are
respectively asymptotic to \(\ell^{9/16}/(2\rho^2)\),
\(c\ell^{5/8}/(2\rho^2)\), and of order \(\ell^{3/4}\).
Comparison with \(C_H\ell^{5/8}\) proves the claimed switch at
\(c=4\rho^2c_H^2\), with either route optimal to first order there.

\subsection{When finding a witness costs no extra order}\label{sec:route}
Theorem 5.6 uses a prescribed set of protected margins and signs.
Here we change both the observation design and the power regions.
The graph can be any finite simple undirected routing network.
Identity noise and a two-sided distance requirement allow us to
find an affordable witness at the worst pointwise verification order.

\paragraph*{Physical reports.}
Use the second construction of Section~\ref{experiment:routes}. Write
\(\mathcal G\) for the auxiliary graph with distinct terminals \(\ell,r\)
connected when all candidate edges are present. Its fixed early cycle is
\(z=[p_\ell,u]+[p_\ell,v]+[p_r,u]+[p_r,v]\).
Each filling yields a path among its used candidate edges.
The coloring \(b_x=\varphi(D_\ell+D_x)\) of any separator reveals
a cut. Opening one crossing edge adds a boundary on which the
separator evaluates to one, so this invalidates the original report.
Both reductions apply to every frozen report. Call an edge relevant if it lies on a simple terminal path. Minimal
cuts use only relevant edges, since restoring any edge of a minimal
cut creates a simple path through it. A separating set of relevant
edges extends to a cut in the full graph by taking the vertices
reachable from \(\ell\) after deletion.

A complete record gives independent \(X_e\sim N(\theta_e,1)\) for
all edges of \(\mathcal G\). Records are independent and the parameter space is
the entire open box \((-\tau,\tau)^{E(\mathcal G)}\). An oriented candidate
opens exactly for \(\theta_e\ge0\), realized for example by arrival
time \(t-(t-s)\theta_e/(2\tau)\). Early arcs arrive at \(s\) and
fixed late arcs at \(t\). All candidates are absent at the early cut.
For inference we may work on the connected subgraph of edges \(E\)
on simple terminal paths. Every inclusion-minimal cut lies there,
and paths and such cuts extend as above. All other scores are
available to every procedure and their means can be held fixed in
a lower bound. Equivalently the optimization below can use all edges.

For \(b=+\) use the simple terminal paths as \(\mathcal W_b\)
and the inclusion-minimal terminal cuts as \(\mathcal T_b\).
For \(b=-\) interchange the families. Each family consists of the
minimal sets meeting every member of the other. Indeed meeting all
paths means disconnecting the terminals by deletion. A set meeting
all cuts must contain a path, since otherwise its complement
disconnects them by deletion. Write \(g_e=(b\theta_e)_+\), where
the sign acts as \(+1\) or \(-1\). For \(0<\lambda<\tau\) power on
side \(b\) is required precisely on
\begin{equation}\label{route:power}
 \min_{T\in\mathcal T_b}\sum_{e\in T}g_e^2\ge\lambda^2 .
\end{equation}
To obtain the opposite label one must realize at least one such
\(T\), and changing only its offending scores to the appropriate
side of zero suffices. Thus the left side is squared Euclidean
distance to the opposite label, with an infimum for strict
closure. With squared Hellinger distance equal to one minus affinity,
the corresponding one-record squared separation is
\(1-\exp(-\lambda^2/8)\) at the threshold.

For \(c(T)=\sum_{e\in T}c_e\), use increasing order statistics
within each witness and take division by zero as infinity. Define
\begin{equation}\label{route:nu}
 \nu_b=\sup_{\substack{c\in[0,1]^E\\ c(T)\ge1\ (T\in\mathcal T_b)}}
          \min_{W\in\mathcal W_b}\max_{1\le j\le |W|}
             \frac{\log(1+j)}{c_{W,(j)}},
 \qquad V_\lambda=\lambda^{-2}\max_b\nu_b .
\end{equation}
Indeed, the cost based on the ordered margins of \(W\) at the true mean is
\(Q(W)=\max_j\log(1+j)/g_{W,(j)}^2\). Truncating
\(c_e=\min(1,g_e^2/\lambda^2)\) preserves feasibility and can only
increase the rescaled cost. Conversely every feasible \(c\)
is realized by \(\theta_e=b\lambda\sqrt{c_e}\) on \(E\).
Positive capacities meet every opposing witness, so there is a
strictly valid witness on the requested side. Thus \(V_\lambda\)
is the supremum over both power regions of the least ordered cost. It is
finite since the edges of capacity at least \(1/|E|\) meet every
opposing witness.

A procedure may abstain or freeze one report after discovery.
On independent new records it may confirm that report or abstain.
Conditional on the discovery history, including the randomization used to
freeze the proposal, confirmation must have probability at most
\(\alpha\) wherever the frozen report is invalid. This includes
parameters giving the same label by a different witness. The power
requirement is unconditional probability at least \(p=1-\beta\)
of a confirmed valid report. We count records under a deterministic
cap over all histories, allowing randomized decisions and bounded
stopping within that cap.

\paragraph*{Computing a nomination at a given budget scale.}
For a two-sided search, Corollary 5.8 supplies \(U_*\) using just
the graph and \(\lambda\). Its proof follows the statistical argument. One can
discard components disjoint from the terminals. Use \(V_\lambda\)
or a supplied upper bound \(U\ge V_\lambda\), and set
\(q=4A_0\lambda^2 U,\ h=C_\eta U,\ x=h\lambda^2\) with the
constants below. With an upper bound the budget guarantee is in
terms of \(U\), since the proof uses only the upper bounds on
\(\nu_\sigma\). Use the following steps.
\begin{enumerate}
\item Average \(\lceil h\rceil\) discovery rows into \(Y\).
Set \(\sigma=+1\) if edges with \(Y_e\ge0\) connect the terminals,
and \(-1\) otherwise. Set
\[
 \widehat c_e=((\sigma Y_e)_+/\lambda)^2,\qquad
 d_e=x^{-1}+\widehat c_e\exp(8q\widehat c_e).
\]
\item Solve the terminal Dirichlet problem at voltages 1 and 0,
using conductances \(d_e\) for \(+1\) and \(1/d_e\) for \(-1\).
Use the resulting effective conductance in the first case and its
reciprocal in the second. Abstain below \(1/(16\delta)\).
\item For \(+1\), start at the source and choose each downhill edge
in proportion to its positive outgoing current until reaching the
sink. Conservation and induction in decreasing voltage order give
the edge probabilities derived in Step 3 of the proof below. For \(-1\), take all edges crossing
a uniform level in \((0,1)\). Voltage rescaling leaves the cut law
unchanged. Translate the path or cut into its fixed physical witness.
\item On fresh rows require every frozen sign to pass its one-sided
level-\(\alpha\) test (Step 4 of the proof below).
\end{enumerate}
After reading the data, computing the weights takes one scalar
evaluation per edge. With exact real arithmetic, dense elimination on
the interior vertices uses \(O(|V(\mathcal G)|^3)\) operations, followed by
\(O(|E(\mathcal G)|+|V(\mathcal G)|)\) work for sampling. This count excludes numerical
precision costs and computing the global scale in \eqref{route:nu}.
A conservative input is \(U=|E(\mathcal G)|\log(1+|E(\mathcal G)|)/\lambda^2\),
by the capacity threshold above. Corollary 5.8 improves the universal input to
\(2|E(\mathcal G)|(\log 2)/\lambda^2\) and gives a sharper graph-specific choice. The fractional packing in the proof need never
be supplied to the algorithm.

\paragraph*{Proof of Theorem 5.7 of the article and a direction-specific bound.}
\begin{theorem}[Discovery and independent verification on every routing network]
\label{route:route-thm}
For the preceding experiment, fix \(0<\alpha<p<1\).
The optimal total cap satisfies
\[
 S\asymp_{\alpha,p}1+V_\lambda .
\]
Even with an arbitrarily large finite discovery budget, the
same lower order is necessary for the verification sample alone.
The constants are independent of \(\mathcal G\), its size, the score bound and
\(\lambda\). For \(0<\eta<1\) and a specified direction in the power region
\(\sigma\), nomination alone can
produce a witness with ordered cost at most \(C_\eta\nu_\sigma/\lambda^2\)
with probability at least \(1-\eta\) using
\(C_\eta(1+\nu_\sigma/\lambda^2)\) records.
\end{theorem}

\begin{proof}
Fix one direction. Write \(\sigma=b\) and let \(\mathcal W\) denote its actual minimal witnesses
and \(\mathcal T\) the opposing ones. They are terminal paths and
inclusion-minimal terminal cuts, in the order dictated by the direction.
Set \(g_e=(\sigma\theta_e)_+\), \(c_e=\min\{1,g_e^2/\lambda^2\}\),
\(M=\max_{T\in\mathcal T}|T|\), and \(\nu=\nu_\sigma\) as in
\eqref{route:nu}. Condition~\eqref{route:power} gives \(c(T)\ge1\) for every \(T\).
Also \(M\log 2\le\nu\). Indeed, assign \(1/M\) to the edges of a longest
opposing witness and one to all other edges. Every other opposing
minimal witness has an outside edge, whereas every desired witness
meets the chosen one.

\emph{Step 1. Packing the inexpensive true witnesses.}
Fix \(\delta=1/4\) and choose \(A_0\) such that
\(\sum_{j\ge1}(1+j)^{-A_0}<\delta/2\). If \(0\le v_e\le1\) and
\(v(W)\ge\delta/2\) for every \(W\), then
\[
 B:=\min_T\sum_{e\in T}-\log v_e\le A_0\nu .
\]
The support of \(v\) meets every \(W\), so contains an opposing witness
and \(B\) is finite. If \(B>0\), the capacities
\(\min(1,-\log(v_e)/B)\) are feasible. The definition of \(\nu\)
provides a \(W\) on which the \(j\)-th smallest such capacity is at
least \(\log(1+j)/\nu\). Thus \(v(W)\le\sum_{j\ge1}(1+j)^{-B/\nu}\).
This proves the bound, with zero coordinates treated by a limit.

Take \(q=4A_0\nu\) for a known direction. One may use the common value \(4A_0\max_\sigma\nu_\sigma\) for the two-sided rule. There are nonnegative weights \(\Pi_W\) of total
mass \(1/2\) on witnesses with \(\sum_{e\in W}e^{-qc_e}\le\delta\),
whose edge loads are at most \(c_e e^{qc_e}\).
To see this, take any fractional hitting vector \(0\le y_e\le1\)
with \(y(W)\ge1\) for those witnesses. Put \(v_e=(e^{-qc_e}+y_e)/2\).
Every witness has \(v(W)\ge\delta/2\). For each edge,
\(-\log v_e\ge qc_e-qc_e e^{qc_e}y_e\). Indeed, the left side is
at least \(qc_e\) for \(y_e\le e^{-qc_e}\), and otherwise the
right side is nonpositive. Thus
\(A_0\nu\ge q(1-\sum_e c_ee^{qc_e}y_e)\).
The minimum of \(\sum_e c_e e^{qc_e}y_e\) over nonnegative hitting
vectors is therefore at least \(3/4\), since truncating \(y\) at
one preserves feasibility. Its linear programming dual maximizes
\(\sum_W\Pi_W\) under the stated load bounds
\(\sum_{W\ni e}\Pi_W\le c_e e^{qc_e}\). Finite duality and scaling
give the claimed packing. The weights are used only in the proof.

\emph{Step 2. Independent scores and two energy comparisons.}
Choose a real precision \(h=C_\eta\nu/\lambda^2\), write
\(x=h\lambda^2\), and take \(n=\lceil h\rceil\) discovery records with
mean \(Y\). Use the weights from the nomination procedure above.
For the analysis retain a packed witness if every one of its edges has
\(\widehat c_e\ge c_e/4\). The Gaussian lower tail on a fixed such
edge costs at most \(\exp(-n\lambda^2 c_e/8)\). Fix an integer
\(k\ge1\) with \(2\delta^k\le\eta/2\). If \(x\ge8kq\),
the lost probability for a fixed packed witness is at most
\(\sum_{e\in W}\exp(-kqc_e)\le\delta^k\). By expectation and Markov,
the retained mass \(B'\) is at least \(1/4\), except with probability
\(2\delta^k\). Write \(b_e\) for its unnormalized loads.
On every retained edge \(d_e\ge(c_e/4)e^{2qc_e}\). Consequently
\[
 \sum_e b_e^2/d_e\le4\sum_e b_e e^{-qc_e}\le4\delta B'.
\]
Only positive-load edges enter the first inequality.

For clarity, with edge conductances \(a_e>0\), minimize
\(\sum_e a_e(\nabla_e\phi)^2\) with terminal potentials \(1,0\),
where \(\nabla_e\) is the signed endpoint difference. The minimizing
current \(a_e\nabla_e\phi\) has zero divergence at interior vertices
by differentiation. Summing by parts shows that its net outflow
from the source is the minimum energy, the effective conductance.
Dividing the current by that outflow gives a unit flow with energy
\(\sum_e I_e^2/a_e\) equal to the reciprocal, the effective resistance.
Any other unit flow differs by a divergence-free flow, whose cross
term with this one vanishes by summation by parts. Thus this unit
flow minimizes energy.

On the path side, send the retained mass along its actual paths,
normalized by \(B'\). This gives a feasible unit flow bounded in
absolute value on edge \(e\) by \(b_e/B'\). For conductances \(d_e\),
its energy bounds effective resistance above by \(4\delta/B'\).
Thus the effective conductance is at least \(1/(16\delta)\).
On the cut side, average the indicators of the source shores of the
retained cuts with the same normalized weights. This is a unit boundary
voltage with edge drops bounded by \(b_e/B'\). With resistances \(d_e\)
the Dirichlet energy bounds effective conductance above by
\(4\delta/B'\), so effective resistance is at least \(1/(16\delta)\).

\emph{Step 3. Sampling a single physical witness.}
On the path side let \(S\) denote the effective conductance and let \(\phi\)
be the unit-voltage potential for conductances \(d\). On \(S\ge
1/(16\delta)\), decompose the current divided by \(S\) into paths
and draw one by its flow weight. Its edge inclusion probability is
\(d_e|\nabla_e\phi|/S\). Edges carrying nonzero current go strictly
downhill, so the decomposition uses simple terminal paths. Indeed,
follow positive current from the source until the sink and subtract
the smallest edge current on the path. Repeat until no current
remains, deleting at least one edge on each step.
On the cut side let \(S\) be effective resistance and \(I\) the unit
current for resistances \(d\). At the same threshold draw a uniform
level between the terminal potentials. Its crossing edges have
inclusion probabilities \(d_e|I_e|/S\).
At almost every level both shores are connected. An isolated
superlevel component away from the source would have strictly
positive total outward current but zero total divergence. The
sublevel argument is identical. Hence the sampled cut is a true
minimal terminal cut. On a failed threshold the rule abstains.

Set \(Z_e=|\nabla_e\phi|\) in the path case and \(Z_e=|I_e|\) in
the cut case. In both cases (i) \(\sum_e Z_e\le M\), and (ii) \(Z_e\)
is nonincreasing in \(d_e\) with all other weights fixed.
For (i), integrate the number of edges of the connected level cuts
over the unit voltage interval in the first case. In the second,
decompose the unit current on its downhill paths and take their
average length. For (ii), compare minimizers before and after increasing
only \(d_e\). Their feasible sets are respectively unit boundary
voltages and unit flows, and in both problems the objective is
\(\sum_j d_j Z_j^2\). Adding the two optimality inequalities gives
\(Z_e(d'_e)^2\le Z_e(d_e)^2\) for \(d'_e>d_e\).

Take the true loss \(\ell_e=\exp(-h g_e^2)\) using the original
untruncated margin. Uniformly in the entire score box,
\(\ell_e\,\mathbb E_\theta d_e\le C/x\) when \(x\ge128q\).
Indeed, write \(z=\sqrt h\,\sigma\theta_e\) and
\(T=z+\sqrt{h/n}\,G\), \(G\) standard normal. Then
\(x d_e=1+T_+^2\exp(8qT_+^2/x)\) and
\(T_+^2\le2z_+^2+2G^2\). After multiplication by \(e^{-z_+^2}\)
the expression is bounded by \(C(1+G^2)e^{G^2/8}\), which is integrable.
Given all other scores, the scalar \(d_e\) has its original marginal
law, and its covariance with the decreasing \(Z_e\) is nonpositive.
Remove the observed threshold indicator using its deterministic
denominator bound before applying this inequality. The expected
loss of the nominated object, counting zero on abstention, is at most
\[
  16\delta\sum_e\ell_e\,\mathbb E_\theta[d_e Z_e]
 \le 16\delta\sum_e\ell_e\,\mathbb E_\theta d_e\,\mathbb E_\theta Z_e
 \le C M/x .
\]
Choosing \(C_\eta\) large makes the threshold failure and the
probability that a returned witness has loss exceeding \(1/2\)
together at most \(\eta\). On success every edge has strictly positive
margin and \(j\exp(-h g_{W,(j)}^2)\le1/2\). This establishes the
prescribed ordered cost even when \(h<1\).

\emph{Step 4. Choosing the direction, validation and converse.}
For the two-sided rule take \(h=C_\eta V_\lambda\) with the common \(q\) above. Use one discovery sample of \(n_{\rm D}=\lceil h\rceil\) records for both direction and nomination. Determine direction
by connectivity of its empirical sign graph. At a point in the power region a
true path or cut has ordered cost at most \(V_\lambda\). The probability
that this panel misses any of its signs is at most
\(\sum_{j\ge1}(1+j)^{-n_{\rm D}/(2V_\lambda)}\).
Use this panel again for nomination, fixing its size to cover both directions. For a fixed true parameter, failure is contained in the union of a sign error and the failure of the electrical construction for its true direction, defined on the entire discovery probability space. The two events need no independence. Freeze the
resulting actual chain or cochain and all its physical predicates.
On independent verification records test each predicate one-sided at level
at most \(\alpha\), and confirm only when all pass. A single false
predicate controls conditional error even when another witness yields
the same global label. On a successful nomination, the ordered margins
give verification power \(1-\eta\) with
\(O_{\alpha,\eta}(1+V_\lambda)\) records. Indeed the signed verification means
times \(\sqrt{n_{\rm val}}\) must exceed the standard normal
\(1-\alpha\) quantile. For \(n_{\rm val}\ge C_{\alpha,\eta}h\)
their means exceed that quantile by at least
\(\tfrac12\sqrt{n_{\rm val}}g_e\), so the sum of the failure
probabilities is bounded by
\(\sum_{j\ge1}(1+j)^{-n_{\rm val}/(8h)}\).
Allocate the three errors
within \(\beta\).

For the converse, take a point in the power region at which the best ordered
cost is at least \(V_\lambda/2\). Every valid frozen physical
object contains a simple path or reveals a cut containing a minimal
cut, as proved above. Denote this witness by \(W\).
Changing any single one of its required signs invalidates that
object. Fix a discovery history and pad verification observations to the
verification cap \(n_{\rm val}\), supplying any unused rows. For the
\(j\) weakest edges of \(W\) mix equally the \(j\) alternatives
moving just that edge to the invalid side. Use a sequence tending
to zero from below for a weakly open edge. The centered Gaussian
likelihood ratios are orthogonal for different edges, so in the
limit the chi-square divergence from the truth is at most
\[
          \frac{\exp(n_{\rm val}g_{W,(j)}^2)-1}{j}.
\]
The finitely many edges and countably many alternatives share a
full-measure set of discovery histories by Gaussian absolute
continuity. Hence conditional level at every alternative bounds
confirmation at the truth by \(\alpha\) plus half the square root
of this display. Choose \(j\) attaining \(Q(W)\).
If \(n_{\rm val}\le c V_\lambda\) and \(2c<1\), the display
is at most \(((1+j)^{2c}-1)/j\le2^{2c}-1\) by concavity.
At a zero margin it vanishes. For sufficiently small \(c\)
the bound is uniformly below \(p\), even after averaging over
discovery, since invalid nominations cannot contribute to success.
The zero-record verification cap is also excluded. This proves both
lower bounds.
\end{proof}

\paragraph*{Proof of Corollary 5.8 of the article.}
Write \(m_E=|E(\mathcal G)|\), \(\mathcal T_b=\mathcal W_{-b}\) and
use all edges in \eqref{route:nu}. For nonnegative lengths \(a\) set
\(d_b(a)=\min_{W\in\mathcal W_b}\sum_{e\in W}a_e\). Thus
\(d_+\) is shortest path length and \(d_-\) is minimum cut capacity.
We prove the directional inequalities
\[
 \nu_b\le(\log 2)H_b\le 3\nu_b,\qquad H_b\le 2m_E.
\]

\emph{A finite integer range.}
Take any integer assignment with \(d_b(2^{-k})\ge1/4\), and put
\(h=d_{-b}(k)\). For \(b=+\), decompose a flow of value \(h\) under
capacities \(k\) into paths after removing circulations. Each path
has dyadic length at least \(1/4\). For \(b=-\), give each vertex
its distance from the source under lengths \(k\), clipped at \(h\)
(including unreachable vertices). Every level strictly between zero
and \(h\) gives a separating cut, of dyadic weight at least \(1/4\).
The length of the interval of levels cutting edge \(e\) is at most
\(k_e\). Summing over the flow or integrating over the levels gives
\[
 h/4\le\sum_e k_e2^{-k_e}\le m_E/2 .
\]
Clipping all integers at \(2m_E\) preserves \(h\) and can only
increase the dyadic weights. Hence the maximum exists.

\emph{From margins to integers and back.}
For feasible \(c\) in \eqref{route:nu}, let \(z>0\) be its minimum
ordered cost. This cost is finite by the capacity threshold following
\eqref{route:nu}. Set \(k_e=\lceil zc_e/\log 2\rceil\). Then
\(d_{-b}(k)\ge z/\log 2\). Each \(W\) has some \(j\) with at least
\(j\) capacities at most \(\log(1+j)/z\), so
\(\sum_{e\in W}2^{-k_e}\ge j/(2(1+j))\ge1/4\).
Taking the supremum proves the first inequality.

Conversely choose an optimizer and put \(h=H_b>0\) (all ones are
admissible). The capacities \(c_e=\min(1,k_e/h)\) meet every
opposing constraint. Some \(W\) has ordered capacities
\(c_{W,(j)}\ge\log(1+j)/\nu_b\) for all \(j\). If
\(h\log 2\ge3\nu_b\), its dyadic sum is at most
\(\sum_{i=2}^\infty i^{-3}<1/8+\int_2^\infty x^{-3}\,dx=1/4\),
a contradiction. Maximizing over signs gives the stated input.

\emph{General graphs.}
A finite formulation uses one binary choice \(y_{ei}\) per edge and
integer \(0\le i\le 2m_E\), with \(\sum_i y_{ei}=1\). The two weights
are \(\sum_i i y_{ei}\) and \(\sum_i2^{-i}y_{ei}\).
Maximize \(h\) subject to \(d_{-b}(k)\ge h\) and
\(d_b(2^{-k})\ge1/4\). For either weight vector \(a\), impose
\(d_+(a)\ge t\) by vertex potentials with terminal difference \(t\)
and absolute edge differences at most \(a_e\) (use clipped distances).
Impose \(d_-(a)\ge t\) by a flow of value \(t\) with capacities \(a\).
These are exact by the path inequality and max-flow min-cut.
Clearing dyadic denominators uses \(O(m_E)\) bits per coefficient.
The numbers of variables and constraints are \(O(m_E^2)\)
after discarding isolated vertices.

\emph{Series--parallel recursion.}
For a two-terminal subnetwork \(G\) and \(0\le t\le 2m_E\) integer, store
\[
 F_G(t)=\max_{k:\ d_{-b}^G(k)\ge t} d_b^G(2^{-k}),
 \qquad 0\le k_e\le 2m_E .
\]
All entries exist, are nonincreasing in \(t\), and equal \(2^{-t}\)
on a single edge. In series, path distances add and cut capacities
take the minimum. In parallel these operations interchange.
If the desired distance adds, both children must meet the same
opposing threshold, giving \(F_G(t)=F_1(t)+F_2(t)\).
Otherwise the opposing distances add, giving
\[
 F_G(t)=\max_{0\le i\le t}\min\{F_1(i),F_2(t-i)\}.
\]
Indeed a feasible pair of opposing distances dominates some integer
split of \(t\), and the two edge sets are disjoint. For the maximum,
check the first index with \(F_1(i)\le F_2(t-i)\) and its predecessor
when present, using \(t\) if there is no crossing. The first index
(with sentinel \(t+1\)) never decreases as \(t\) increases. A single
scan therefore costs \(O(m_E)\) operations per node. Multiply all
entries by \(2^{2m_E}\) to work with integers bounded by
\(m_E2^{2m_E}\). At the root, the largest \(t\) with \(F_G(t)\ge1/4\)
is \(H_b\). The two passes over a binary decomposition tree prove the
operation bound. This computation precedes the electrical solve.

For \(L\) parallel paths of length \(L\), the path-side child table
is \(L2^{-t}\). Splitting a total threshold evenly across paths
gives root value \(L2^{-\lceil t/L\rceil}\).
On the cut side each path gives \(2^{-\lceil t/L\rceil}\), and
these values add. Hence both integer maxima equal
\(L\lfloor\log_2(4L)\rfloor\), giving 96 at \(L=16\).

\paragraph*{Exact scale for parallel routes.}
If the graph consists of \(m\) internally disjoint routes of length
\(L\ge2\) in parallel, a minimal cut selects one edge on each route. Its
minimum capacity sum is the sum of the \(m\) route minima.
On the path side this forces a route with all edges at least
\(1/m\), with equality in the cost bound at constant capacity
\(1/m\). On the cut side every route has total capacity at
least one, so choosing its largest edge gives a cut with all
edges at least \(1/L\), sharp at constant capacity \(1/L\).
Thus \(\nu_+=m\log(1+L)\) and \(\nu_-=L\log(1+m)\).

\Needspace{6\baselineskip}
\subsection{Joint measurements and binary observations}\label{verification:binary}
\paragraph*{The value of joint measurements.}\label{study:rows}
Consider two binary marks \(X_1,X_2\) on one participant.
In a six-vertex digraph, a cycle admits a representative on specified
vertices via filling on allowed support exactly when both means are
at most \(1/2\). Assert this property in one population and its failure
in another. At power fix the first population at \(00\) and in the
second take
\(P_r(11)=r,\ P_r(10)=P_r(01)=(1-r)/2,\ P_r(00)=0\).
The product of \(X_1+X_2\) across participants has expectation at
most one under the second-population null. Under \(P_r\) it doubles
at each \(11\) and otherwise stays constant. A fixed number of
doublings suffices, giving the advantage quantified below.

\paragraph*{Reduction to binary data.}
Allow all i.i.d. laws on \([0,1]^d\) with admissible means and
\(\Sigma\preceq K\operatorname{diag}(\Sigma)\), \(K\ge1\).
If losses, power requirements and invalidity sets depend only on
means, minimax guarantees coincide with the binary subclass at every
cap. Set \(Y_j=\mathbf1\{U_j\le X_j\}\) with independent uniforms.
For covariance diagonal matrices \(D_X,D_Y\), we have \(D_Y\succeq D_X\)
and
\(\operatorname{Cov}(Y)=\operatorname{Cov}(X)+D_Y-D_X\preceq K D_Y\),
including constant coordinates. This kernel preserves means and
fixes binary laws. Online simulation of any randomized binary policy
retains its image-law risk and stopped row count. Even given the full
underlying discovery history, future rows and uniforms generate the
independent binary verification law with the same invalid reports,
transferring conditional level. Restriction gives the reverse comparison,
also without independent verification.

\subsubsection*{Paired versus separate observations}
\begin{proposition}[One participant, two marks]\label{pr:paired}
For the two-population claim above allow all binary pair
laws in each population and independent participants. At the specified
power point the first population is concentrated on \(00\).
For the second population compare \(P_r\) with the product law
having the same marginal means, \(0<r\le1/2\). With fixed
\(0<\alpha<p<1\), the minimum number of second-population participants
for level \(\alpha\) on every failure and power \(p\) has orders
\[
\setlength{\arraycolsep}{7pt}
 \begin{array}{c|cc}
  &\text{both marks}&\text{one chosen before each row}\\ \hline
 P_r &r^{-1}&r^{-2}\\
 \text{product law}&r^{-2}&r^{-2}
 \end{array}
\]
A constant number of first-population participants suffices.
\end{proposition}
\begin{proof}
\emph{Physical null.}
Over \(\Ftwo\) at cuts \(0,1\) use permanent weight-zero arrows from \(p,q\) to
\(b_0,b_1,x\), with optional \(b_1g,xg\) of weights
\(3/4+\EE X_j/2\). Put \(c_u=pu+qu\).
The cycle \(c_{b_0}+c_{b_1}\) survives by evaluation at \(pb_0\).
Its only candidate representative on \(p,q,b_0,x\) is \(c_{b_0}+c_x\).
The difference fills on \(p,q,b_1,x,g\) via all four two-paths iff
both legs enter, since one leaves distinct missing shortcuts.
Thus require \(A=\{\max_j\EE X_j\le1/2\}\) in group one and \(A^c\)
in group two.

\emph{Upper bounds.}
Require both group decisions. In group one require each product of
\(2(1-X_j)\) over \(k=\lceil\log_2(1/\alpha)\rceil\) participants
to reach \(1/\alpha\), using separate participants as needed.
Both pass surely at \(00\), while any failure of \(A\) gives one
product of expectation at most one. In group two with paired \(P_r\)
marks require \(Z=\prod_i(X_{i1}+X_{i2})\ge1/\alpha\).
Under \(A\), \(\EE Z\le1\), and under \(P_r\),
\(\Pr(Z<1/\alpha)\le2^{k-1}\EE(1/Z)=2^{k-1}(1-r/2)^n\).
Elsewhere require \(\bar X_1>1/2+\sqrt{\log(1/\alpha)/(2n)}\).
The mean at power is \((1+r)/2\), giving the budgets by Hoeffding.

\emph{Lower bounds.}
Fix group one. Moving \(r/2\) from \(11\) to \(00\) in \(P_r\)
gives a null with divergence \(r\log2\) per pair, at most \(r^2\)
per marginal by chi-square comparison. For independent marks,
independent fair marks give at most \(2r^2\) per pair.
Pad to the cap. The chain rule sums these bounds under adaptive
coordinate choices, while data processing for issuance requires
total divergence at least the Bernoulli divergence
\(\mathrm{kl}(p,\alpha)>0\).
\end{proof}

\subsection{Shared measurements and the incidence of short fillings}\label{sec:inc}

A field read once per row can switch two arrows. Incidence then
affects cost even with fixed counts of minimal fillings by size.

\begin{proposition}[The cost of leaving long routes intact]\label{pr:inc}
Let \(J\) be a loopless multigraph on \(l\ge2\) vertices of maximum
degree at most \(l-1\) and independence number \(a\).
Assign \(m=l^3\) private fields per vertex, a different one per
incidence. Minimal enabling sets are the \(l\) groups and the pairs
of designated fields at each edge. In the realization below observe
independent \(N(\theta_i,1)\) scores in independent complete rows,
\(\theta\in(-2,2)^{lm}\), presence at \(\theta_i\ge0\).
Require power on both sides at Euclidean distance at least one from
the opposite label. At fixed \(0<\alpha<p<1\), worst oracle verification
and optimal discovery plus independent verification both cost order
\(m\log(ea)\), uniformly in \(J\) for arbitrary physical witnesses
and bounded stopping under a deterministic cap.
\end{proposition}

\begin{proof}
\emph{Physical realization.}
Give each group and pair a separate terminal route with private
interior and links labeled by its fields. At each route vertex \(v\)
let \(P_v\) sum permanent arrows from two sources. Each link \(vw\)
has a private sink with a permanent entrance from \(v\) and a
field-controlled one from \(w\). Register \(P_s+P_t\) over \(\Ftwo\)
before adding sinks. At each sink missing shortcuts force equal path
coefficients per source. Entrance cancellation therefore yields exactly
the span of enabled \(P_v+P_w\) in the source-arrow space.
Filling requires and follows from an intact route, since a chain
with boundary the terminals contains a path. On disconnection,
indicating the source shore on first-source arrows separates.
Every separator differs on \(P_s,P_t\), hence changes across some
link per route. Enabling any such link invalidates that separator.

\emph{Lower bound.}
Give fields in a maximum independent set's groups mean \(-1/\sqrt m\)
and all others \(-1\). This survival state meets the margin since
each pair has an outside field and each long route has negative
squared energy at least one. Given any valid nomination, select one
change per independent-set route. Moving any of these \(a\) distinct
fields to zero invalidates the form. Their uniform mixture on \(N\)
verification rows has chi-square divergence \((e^{N/m}-1)/a\)
by independence. Thus \(N\gtrsim m\log(ea)\) even at known truth.

\emph{Selecting a filling.}
For \(t=1/(8l)\), \(O(l^2\log(el))\) pilot rows estimate every mean
within \(t\) with arbitrarily high fixed probability.
Keep fields estimated above \(2t\), hence with means above \(t\).
If no route remains, closing one discarded field per route costs
at most \(9t^2(l+|E(J)|)<1\) in squared distance up to arbitrarily
small strict perturbation, contradicting the filling margin.

\emph{Selecting a cut.}
At powered survival each pair has a negative field of magnitude
at least \(1/\sqrt2\). Use the pilot to select one estimated below
\(-1/2\) per pair, abstaining if this fails and no positive route
remains. This cuts the corresponding long routes. The remaining
groups form an independent set of size at most \(a\), each with
negative squared energy at least one.

Within each remaining group maximize
\(\sqrt n(-\bar X_i-1/(2\sqrt m))\) on \(n=\lceil C m\log(ea)\rceil\)
new discovery rows, requiring a maximum above
\(z=\bar\Phi^{-1}(\eta/(8ma))\) for standard Gaussian upper tail
\(\bar\Phi\). The chance of any insufficient field passing is at
most \(\eta/(8a)\) per group. For
\(v_i=\sqrt n(-\theta_i-1/(2\sqrt m))_+\), reverse triangle gives
\(\sum_i v_i^2\ge n/4\). A shift above \(2z\) misses with probability
at most \(\bar\Phi(z)\). Otherwise
\(\bar\Phi(z-v)\ge\bar\Phi(z)\exp(zv/4)\) for \(0<v\le2z\),
by tail likelihood ratios up to \(z\) and
\(\bar\Phi(z)e^{z^2/2}\le1/2\) thereafter.
Write \(B=\log(ea)\), so \(z\ge c\sqrt B\).
For \(v\ge K\sqrt B\), large \(K=K(\eta)\) gives
\(\exp(zv/4)\ge e^{B-1}v^2=a v^2\) uniformly.
Discarding smaller shifts loses at most \(m K^2B\) in squared mass,
so hit probabilities sum to at least \(\eta(C/4-K^2)B/8\),
above \(\log(8a/\eta)\) for large \(C\). Use independence for
no hit and a union bound over groups.

\emph{Verification.}
Test all fields of the positive route, or the negatives defining
the reachable shore after deletion. All asserted signs imply validity,
so requiring every one-sided level-\(\alpha\) test to pass controls
every failure. Gaussian tails give simultaneous power arbitrarily near
one on the same fresh rows, with \(O(l^2\log(el))\) rows for strong
negatives or a positive route and \(O(m\log(ea))\) for at most \(a\)
weak negatives. Allocate errors for power \(p\).
\end{proof}

For even \(l\ge4\), compare \(K_l\) with \(l/2\) disjoint pairs,
each carrying \(l-1\) parallel edges. Both designs have the same
counts of minimal supports of each size and the same field
multiplicities. The label determines its minimal enabling sets.
Those of size \(m=l^3\) recover the groups, and those of size two
recover all edges between groups, with multiplicities. Thus even
after relabeling fields the two functions differ, since only the
first multigraph is connected. The independence numbers are
\(1\) and \(l/2\), giving orders \(m\) and \(m\log(el)\)
as \(l\) grows through even integers.

\subsection{Measuring one relationship at a time}\label{sec:active}

Keep the product mean space, feasible clauses, endpoints and
\(G_a(\theta)\) of Theorem 5.1. For a fixed report \(o\) with
nonempty null, a verifier may choose an axis \(i\) using past
readings and draw an independent \(N(\theta_i,1)\) observation
at cost \(c_i>0\). Let \(B_o(K)\) be the least cost cap on every
run for level \(\alpha\) throughout the null and power \(p\)
on nonempty \(K\subseteq\mathcal V_o\). Put
\[
 \tau_o(\theta)=\min_{F}\sum_{\ell\in F}
 c_{i(\ell)}\max\{1,h_\ell^{-2}\},\qquad
 W_o=\sup_{\theta\in K}\tau_o(\theta).
\]
Here \(F\) consists of failed walls and meets every \(G_a(\theta)\).
A zero gap costs infinity. Only the smallest selected gap per
axis and orientation is needed. An empty null costs zero.

\begin{theorem}[Adaptive verification of a fixed report]\label{th:active}
If a minimizing cover at each powered mean uses at most \(s\)
distinct axes, \(1\le s\le d\), then for \(L(s)=1+\log(1+\log s)\),
\[
 W_o\lesssim_{\alpha,p,r} B_o(K)
       \lesssim_{\alpha,p,r} L(s)W_o .
\]
One may take \(s=d\). The factor \(L(s)\) can be dropped when,
for each wall \(\ell\), its positive gaps on \(K\) lie in a known
interval \([a_\ell,2a_\ell]\), \(a_\ell>0\). For \(s=d\) the
factor is necessary in general, even for one prescribed filling.
\end{theorem}

\begin{proof}
\emph{Information required by a clause.}
Write \(n_i=E_\theta N_i\) for the expected number of readings
at a powered state under a finite cap. For one clause move its
failed coordinates to their attainable endpoints as in
Lemma~\ref{lem:endpoint}, by magnitudes \(h_i\).
The level passes to the limit by total variation continuity of
the finite arrays available under the cap. Change first the axes
\(U\) with \(h_i\le1\). Factoring the stopped transcript into
conditional densities gives relative entropy
\(\sum_{i\in U}n_i h_i^2/2=2a^2\) from truth to this intermediate law.
The action kernels agree given the past, and stopping can be padded
with null actions. By Pinsker any probability changes by at most \(a\).
Couple the remaining shifts on axes \(V\) until the first visit
to \(V\), of probability at most \(a+\sum_{i\in V}n_i\) under the
intermediate law. Hence
\(p-\alpha\le2a+\sum_{i\in V}n_i\).
As there are at most \(r\) axes, some failed wall has
\(n_i\ge c\max(1,h_i^{-2})\) for \(c=c_{\alpha,p,r}>0\).
Choose one per clause and keep only the smallest selected gap
in each orientation on each axis. They still cover every clause,
and \(\tau_o(\theta)\le(2/c)\sum_i c_i n_i\).

\emph{Testing on one stream.}
Generate independent streams in advance. For a wall on axis \(i\)
let \(Z_n=s_\ell\sum_{k\le n}X_{ik}-n b_\ell^\Theta\).
For each of \(m\) fixed slopes \(\eta>0\), the process
\(\exp(\eta Z_n-n\eta^2/2)\) is a nonnegative supermartingale of
initial value one whenever that requirement holds. Refute the
wall at the first crossing of \(e^H\) by any process, where
\(H=\log(mr/\alpha)\). The maximal inequality gives error at most
\(\alpha/r\) over all times. Issue only when every clause has a
refuted wall. At an invalid state some clause is true, so this
rule has level \(\alpha\) under any sampling order.

At gap \(h\ge\eta\), for \(n\ge4H/\eta^2\) failure to cross
by \(n\) requires a downward deviation of at least \(n\eta^2/4\)
in a log statistic of variance \(n\eta^2\).
Summing the tail bound \(e^{-n\eta^2/32}\) gives an expected
crossing time at most \(C(1+(H+1)/\eta^2)\).

\emph{Allocating readings without knowing the cover.}
Assume \(0<W_o<\infty\). On axis \(i\) use the same grid for all walls,
\[
 t_{ij}=(W_o/c_i)2^{-j},\qquad
 \eta_{ij}=\min(1,t_{ij}^{-1/2}),\quad
 0\le j\le\lceil\log_2 s\rceil .
\]
Take \(m=1+\lceil\log_2 s\rceil\), counting repeats. At a chosen
optimal wall let \(t=\max(1,h^{-2})\). Since \(c_i t\le W_o\),
the smallest grid time at least \(t\) is at most
\(2\max(t,W_o/(sc_i))\). Its slope is at most \(h\).
The expected cost to refute the wall is thus
\(O_{\alpha,r}(L(s)(c_i t+W_o/s))\).
All same-orientation walls with larger or equal gaps on this
axis cross by then, by the ordering of their endpoints.

Credit each distinct axis of the first uncleared clause at unit
rate. At balance \(c_i\), deduct \(c_i\), buy a reading and update
all tests on \(i\). Resolve ties in fixed order. Keep all balances
and refutations. For analysis assign each clause to an eligible
optimal wall. Its axis earns credit during every assigned interval.
All assigned clauses clear by its stream crossing time, so total
assigned time never exceeds \(c_i\) times that reading count,
even on finite prefixes. At most \(r\) units are credited per
unit time. Summing over at most \(2s\) walls gives almost sure
termination and expected spend at most \(C_{\alpha,r}L(s)W_o\)
at each powered state. Abort before exceeding this bound divided
by \(1-p\). Markov's inequality gives power \(p\).

\emph{Known scales.}
Use one slope \(\min(1,a_\ell)\) per wall, ignoring walls with
no positive gaps on \(K\). A cover wall of gap \(h\) covers
constituents whose slopes lie between \(u=\min(1,h/2)\) and
their own gaps. For \(n\ge4H/u^2\), any such constituent still
uncrossed implies that the same signed centered stream sum is
at most \(-nu/4\). This single event has probability at most
\(e^{-nu^2/32}\), regardless of the number of constituents.
Thus all have crossed in expected \(O_{\alpha,r}(\max(1,h^{-2}))\)
readings. The same allocation and truncation remove \(L(s)\).

\emph{A filling with unknown margins.}
Take \(d\) disjoint early bi-fans with sources \(p_i,q_i\) and
targets \(a_i,b_i\). At the late cut add one intermediary \(w\),
all \(q_i\to w,w\to a_i,w\to b_i\), and \(p_i\to w\) precisely
for \(\theta_i>0\). There are no other edges. Over \(\Ftwo\)
register the sum of the cycles. With all optional edges present,
the four paths through \(w\) per bi-fan give a filling. When
\(p_i\to w\) is missing, the edge \(p_i\to a_i\) occurs in no
two-path boundary, even as a shortcut. Thus every filling
requires all signs positive, and one fixed filling suffices.
Use unit prices, the full parent \(\mathbb R^d\), and
\[
 K=\{\theta\in(0,1]^d:\textstyle\sum_i\theta_i^{-2}\le2d\}.
\]
Here \(W_o=2d\). For counts fixed before sampling, possibly at
random, take \(\theta_i^{-2}=d+1\) and all other means one.
Comparison to mean zero on \(i\) forces
\(E N_i\ge4(p-\alpha)^2(d+1)\) by Pinsker. The counts have the
same law at every mean, giving cost at least of order \(d^2\).
Conversely take \(n=\lceil Cd\rceil\) readings per axis and
require every standardized sample mean to exceed
\(\max(0,\Phi^{-1}(1-\alpha))\). For large \(C\), the total
miss probability is at most \(\sum_i e^{-n\theta_i^2/8}
\le8\sum_i\theta_i^{-2}/n\le16/C\).

\emph{Why adaptation still costs a factor \(L(d)\).}
As in sign identification~\cite{supp-chen-gap}, compare several
signals on one axis. We average the others under a common law.
Let \(J=\lfloor(\log_2 d)/2\rfloor\) for large \(d\).
Independently on each axis set the mean to \(2^{-j/2}\) with
probability \(\varepsilon/(J2^j)\), \(1\le j\le J\), and to
one otherwise. Fixing any one of these levels on axis \(i\)
uses at most \(\sqrt d\) units of inverse squared gap. The expected
excess over one per other axis sums to at most \(\varepsilon d\).
Thus the other axes fit the remaining budget with probability
at least \(1-2\varepsilon\) by Markov. Choose \(\varepsilon\)
so \(g=p(1-2\varepsilon)-\alpha>0\).
After averaging over the other streams, issuance \(F\) has
probability at least \(\alpha+g\) at each such level and at most
\(\alpha\) at mean zero on \(i\), by full-null control.

Write \(x_j=2^{-j}E_j N_i\) for this averaged experiment.
The stopped relative entropy to zero is \(x_j/2\), by including
the other streams and randomization with their common law and
revealing only the requested entries on \(i\). Thus \(x_j\ge4g^2\).
Choose \(a>0\) with \(\sqrt a/2\le g/4\).
The event \(F\cap\{N_i\le a2^j\}\) can be decided using just
\(\lfloor a2^j\rfloor\) such entries and the other streams.
Its probability is at most \(\alpha+g/4\) by Pinsker. Put
\(A_j=F\cap\{a2^j<N_i\le (4/g)x_j2^j\}\).
Markov's inequality and then binary data processing against the
zero-mean law \(P_0\) on \(i\) give
\[
 P_j(A_j)\ge g/2,\qquad
 P_0(A_j)\ge \exp\{-(x_j+2\log 2)/g\}.
\] Put \(x=J^{-1}\sum_j x_j\).
At least \(J/2\) indices satisfy \(x_j\le2x\). Their count windows
overlap at any positive count at most
\(1+\max(0,\log_2(8x/(ag)))\) times.
Summing the lower bounds under the same \(P_0\) gives
\(J\le C_g e^{C_g x}\), hence \(x\gtrsim_g 1+\log J\).
Under the original product mixture the expected count on each
axis is at least \(\varepsilon x\). The cap binds even off \(K\),
so summing over axes proves the lower bound of order \(dL(d)\).
\end{proof}

\section{Finite sampling and population rank in Section 6.1}\label{sec:le}
At each threshold the two reports use the same discovery sample,
graph, level and power point. Write \(d_u=[p,u]+[q,u]\).
Both require formation of \(d_a+d_b\) and \(d_a+d_c\) and survival
of \(z_b=d_a+d_b\). Only the separating cochain changes. Use the younger group of
the MPI-LEMON release~\cite{supp-babayan-lemon,supp-yadav-aging,supp-mondal-node}.
In the order \(p,q,a,b,c\) the parcel suffixes are
\texttt{LH\_Cont\_PFCl\_4}, \texttt{RH\_SalVentAttn\_Med\_2},
\texttt{LH\_Default\_pCunPCC\_4}, \texttt{LH\_DorsAttn\_Post\_4} and \texttt{RH\_Cont\_PFCv\_1}.

\paragraph*{Reconstructing the split.}
Use the 225 matrix records in the
\href{https://github.com/asamallab/NodePersistence_PH_FCM/tree/8fea2d96ec0f8f08dffac6e94facbdadb4f7b867}{processed release at commit \texttt{8fea2d9}}
and its subject table. Within each of the four strata (elderly
female, elderly male, young female, young male), order subjects
by increasing SHA-256 digest of the ASCII string
\texttt{registered-LEMON-RSN-2026-12-04-v1:} followed by the decimal
subject number, retaining input order for ties. Concatenate the first \(22,22,26,65\) entries of
these strata in that order, then their remainders in the same
stratum order. Permute the resulting 225 positions with NumPy's
\texttt{Generator(PCG64(2026120519)).permutation(225)}.
Take the younger participants among the first 75 positions for
discovery and all other younger participants for the residual
population. This gives 52 and 101 records, respectively.

Orient each pair from the earlier to the later vertex in the displayed order. A row marks a
pair at correlation at least \(0.15\). All ten-bit patterns are
feasible in the correlation model. For a loopless symmetric adjacency
matrix \(A\) on five vertices, \(I+0.16 A\) is positive definite by
strict diagonal dominance and realizes exactly its marks. Thus each
completion used in the converse lies in the class of admissible residual populations.

\paragraph*{Why there are two maximal domains.}
The six required spokes form both cycles. A pole edge \(pq\) or
a chord \(ab\) fills \(z_b\) by two triangles. Without these, the
two remaining chords are \(ac,bc\). Both together fill \(z_b\)
by adding the two chord fillings. With either one alone the only
two-paths go from a pole through its tail to \(c\), with shortcuts
already present. Their two triangles span the full boundary.
Consequently \([p,a]^*\) works whenever \(ac\) is absent, and
\([p,b]^*\) whenever \(bc\) is absent. The two triangle sums force
any cochain valid in both single-chord graphs to vanish on \(z_b\).
Every cochain's domain therefore lies inside one of these two.
All single-chord configurations are attainable with the fixed
discovery counts below.
\paragraph*{Rank across population thresholds.}
For the two-dimensional reference space, full rank requires all
six spokes early. With them alone there are no two-paths. A pole
edge fills both cycles and each receiver chord fills a nonzero
combination, by the same triangle identities. Thus all four
chords must be absent late, and these conditions suffice.
For i.i.d.\ participant rows let \(a_*\) denote the smallest of
the six source--target probabilities and \(b_*\) the largest chord
probability. For a fixed \(0<x<1\), the null of rank less than two is
\(a_*<x\) or \(b_*\ge x\). Under the first component at least
one specified count has upper tail bounded by that at \(x\).
Under the second use the absence count at \(1-x\).
With \(U(k,t)=\Pr\{\operatorname{Bin}(153,t)\ge k\}\), the
intersection--union test gives
\[
 p(x)=\max\{U(76,x),U(111,1-x)\}.
\]
For a simultaneous inner region let \(L(k,\gamma)\) solve
\(U(k,L)=\gamma\) for \(k>0\), with \(L(0,\gamma)=0\).
The minimum observed spoke count cannot exceed the count at a
fixed population minimizer. Likewise the minimum absence count
cannot exceed the absence count at a fixed maximizing chord.
Monotonicity of the binomial lower limit therefore gives \(a_*\ge L(76,\gamma)\) and
\(b_*\le 1-L(111,\gamma)\) with joint coverage at least
\(1-2\gamma\), irrespective of dependence within rows.
At \(\gamma=0.025\) these endpoints are about \(0.414988\)
and \(0.352425\). Simultaneously covering all ten favorable
coordinates by Bonferroni at \(\gamma=0.005\) gives
\(0.390835\) and \(0.376837\). The ratio of the two widths
is \(4.47\) before rounding. Rounding the lower endpoint up and the upper endpoint down gives \((0.3525,0.4149]\) in the article. The simultaneous claim concerns cuts on a fixed
panel. The two pointwise values do not correct for selection
of the panel or a search over cuts.
The computation in \texttt{rank.py} uses the ten totals from the
fixed split. For arbitrary ordered cuts within the interval all
six spokes are present early and all chords absent late.

\paragraph*{Dependence on the vertex order.}
All \(2!\,3!=12\) orders placing both poles before the three
receivers give the same two validity domains. The six spokes
retain their directions. For either orientation of a receiver
chord, the two triangles through its endpoints sum to \(d_u+d_v\)
over \(\Ftwo\). For either orientation of \(pq\), the triangles
with third vertices \(a,b\) sum to \(z_b\). With neither \(pq\)
nor \(ab\) and at most one remaining chord, the only two-paths
are the triangles just described, or there are none. The same
cochains therefore impose the same constraints on every set of
marks, so both minima are unchanged at each threshold.
The roles matter. In the order \(p,a,b,q,c\), even with only
the six spokes, \([p,a,q]+[p,b,q]\) fills the reoriented
four-edge cycle by cancellation of the missing shortcut \(pq\).
The ordering encodes the comparison of two poles with common
receivers in a correlation network.
\begin{proposition}[Finite-population bounds for a conjunction]\label{pr:finite}
Recode every observed column so that one is favorable. The probability
of issuance depends only on the multiset of sampled rows (anonymity)
and is nondecreasing in every recoded bit, including columns outside
the conjunction. Here all ten columns are so ordered, with one for
presence on the six spokes and absence on \(pq,ab,ac,bc\).
For each required coordinate \(j\), suppose the released residual
total is \(K_j\) and failure means a total at most \(L_j<K_j\).
Assume arbitrary binary rows, a common population size \(R\), and
uniform sampling of \(n\) distinct rows. Let \(b_j(n)\) be the
optimal marginal power at \(K_j\) of a level-\(\alpha\) upper-tail
test at \(L_j\), with boundary randomization. The optimal joint power
\(B_n\) at the released frame satisfies
\begin{equation}\label{eq:hyper}
  1-\sum_j(1-b_j(n))\ \le B_n\le\min_j b_j(n).
\end{equation}
\end{proposition}
\begin{proof}
Complete every column other than \(j\) favorably. This dominates
the original rule pointwise and leaves a valid null completion at
\(L_j\). Anonymity makes the completed test a function of the
sample count alone. Its mass at total \(K\) is
\[
 H_{K,n}(x)=\binom Kx\binom{R-K}{n-x}/\binom Rn ,
\]
with infeasible counts of mass zero. The likelihood ratio increases
in \(x\) by dividing consecutive masses, with upper support exclusive
to the alternative accepted first. This gives the upper bound.
Conversely require every marginal test to pass. One true failure
bounds the size at every invalid population by stochastic ordering.
The union bound gives the other inequality, even with dependent
marks and a shared uniform randomizer.
\end{proof}

\paragraph*{Reproducing the integer minima.}
Here \(R=101\) and \(\alpha=1/40\). The first two rows below give
the discovery and residual counts of marks. The remaining rows use
a favorable bit of one for presence on spokes and absence on chords.
\[
\setlength{\arraycolsep}{5pt}
\begin{array}{c|rrrrrrrrrr}
 &pb&ab&qb&bc&pa&pq&pc&qa&ac&qc\\\hline
 d&27&2&25&12&29&0&29&31&7&29\\
 k&57&6&54&30&55&10&47&53&15&69\\
 K&57&95&54&71&55&91&47&53&86&69\\
 L&15&60&17&70&13&58&13&11&65&13
\end{array}
\]
Indeed \(L=42-d\) for a spoke and \(L=101-(43-d)\) for an
absence. In the conjunction omit \(bc\) for the first cochain and \(ac\)
for the second. The monotonicity requirement covers both. Sum \(H_{L,n}\) from the top count down until including
the next count \(t\) would reach or exceed \(\alpha\). Then
\[
 b_j(n)=\sum_{x>t} H_{K,n}(x)
   +H_{K,n}(t)\frac{\alpha-\sum_{x>t} H_{L,n}(x)}{H_{L,n}(t)} .
\]
For \(ac\), \(b_{ac}(26)<0.786\). At 27 the lower bound in
\eqref{eq:hyper} exceeds \(0.824\) for the first cochain.
For \(bc\), \(b_{bc}(100)=30/101+(71/101)(101/1240)<0.355\).
The census gives power one. Uniform thinning simulates any smaller
sample without changing anonymity or monotonicity. This proves the
two minimum caps. The bounds depend on released counts and the
sampling design, so no population model for future subjects enters.

\paragraph*{Choosing a reserve from discovery alone.}
Consider a fixed ten-column panel and a uniform pilot of 52 from
153, conditioning on pilot size. For favorable count \(x_j\) in
the pilot set
\[
 \underline K_j=\min\{T:\Pr(\operatorname{Hypergeom}(153,T,52)
                 \ge x_j)>0.005\}-x_j .
\]
Here \(T\) counts favorable rows in the entire frame. By inversion
and a union bound, \(K_j\ge\underline K_j\) simultaneously with
probability at least \(0.95\) over pilot draws. This covers both
reports and both cuts on the fixed panel, regardless of dependence
within rows. Defer if any required \(\underline K_j\le L_j\).
Otherwise \eqref{eq:hyper} at the lower limits guarantees its
lower power bound throughout the region by marginal monotonicity.
Conditional level \(1/40\) holds even if coverage fails.
In table order \texttt{planning.py} gives residual limits
\((30,82,26,56,33,89,33,37,67,33)\).
At \(28\%\) only the report omitting \(bc\) qualifies. Every
required lower limit exceeds its null limit by at least two.
With 100 draws at most one favorable row is missed, so requiring
all observed counts to exceed their null limits gives power one
and level zero. With 99 draws, set the \(ac\) absence total to 67
and all other columns to their most favorable totals. Under the
null use 65 instead. Observing 65 absences requires omitting two absences
under the alternative or two presences under the null. Thus
marginal power is at most
\[
 1-\frac{\binom{67}{2}}{\binom{101}{2}}
   +\frac{\binom{67}{2}}{40\binom{36}{2}}<0.650 .
\]
Thinning proves minimality within the stated test class for
uniform power on this region. At \(40\%\) both reports defer
because the lower limits on \(pb,qb\) are 30 and 26, against
null limits 34 and 36. We next evaluate power at the released counts.

\paragraph*{Why both witnesses cost 50 at \(40\%\).}
Take the roles, cycles and \(20\%,40\%\) thresholds as fixed inputs.
In this retrospective comparison, including the \(28\%\) cut, the
nomination rule chooses the cochain with fewer discovery marks on
its extra forbidden chord. We condition on this choice and on the
52 discovery rows.
For the second threshold replace 43 by 62, hence 42 by 61, in
the formulas for \(L\). The table of marks is unchanged. The
marginal bounds alone leave a gap. We close it using triples from
the same 101 residual rows in binary order:
\[
\setlength{\arraycolsep}{5pt}
\begin{array}{c|rrrrrrrr}
(pc,qb,e)&000&001&010&011&100&101&110&111\\\hline
e=pa &15&10&11&18&14&8&6&19\\
e=\overline{bc}&2&23&7&22&8&14&13&12
\end{array}
\]
Use the first row for \([p,a]^*\) and the second for \([p,b]^*\).
The bar denotes a zero mark. If \(n_u\) is the multiplicity of
pattern \(u\), the joint mass of counts \(X=x\) in \(v\) draws
is the coefficient of \(z^v w^x\) in
\(\prod_u(1+z w^u)^{n_u}\) divided by \(\binom{101}{v}\), where
\(w^u=\prod_jw_j^{u_j}\). Put \(m(t)=\Pr(X\ge t)\) componentwise
and \(c_j(t_j)=\sum_{x\ge t_j}H_{L_j,v}(x)\).

For each of the three requirements replace all other columns
favorably as in Proposition~\ref{pr:finite}. The resulting functions
\(f_j(X_j)\) are nondecreasing and each dominates the original
acceptance probability. Their minimum is a mixture of upper
rectangles, obtained by comparing all three to the same independent
uniform variate. The nonempty rectangles have total mass at most
one, and the average of \(c_j(t_j)\) over them is at most \(1/40\)
for each \(j\). For any nonnegative vector \(y\) we therefore have
\[
 B_v\le\max\{0,\max_{t\in\{0,\ldots,v\}^3}
     (m(t)-\textstyle\sum_j y_j c_j(t_j))\}
       +\tfrac1{40}\sum_j y_j .
\]
At \(v=49\) use \(F=10^{10}\) and take
\[
\begin{aligned}
 F y_a&=(28391384417,12533262976,1117163125),\\
 F y_b&=(28453084823,12531005118,13808297632).
\end{aligned}
\]
The upper bounds are below \(0.793781\) and \(0.777002\).

For \(v=50\) use the following rectangle thresholds and weights:
\[
\setlength{\arraycolsep}{5pt}
\begin{array}{ccc|r@{\qquad}ccc|r}
\multicolumn{4}{c}{[p,a]^*}&\multicolumn{4}{c}{[p,b]^*}\\
t_1&t_2&t_3&w_t&t_1&t_2&t_3&w_t\\\hline
20&23&20&627739949&20&23&30&627739949\\
21&23&21&9000365270&21&23&30&1959413040\\
21&24&21&371894781&21&23&31&7040952230\\
&&&&21&24&31&371894781
\end{array}
\]
For each design set
\(G=\max\{F,\sum_t w_t,40\max_j\sum_t w_tc_j(t_j)\}\).
Assign mass \(w_t/G\) to each rectangle, abstain on the unused
mass, and require all six omitted marginal tests to pass. A
failure among the three selected requirements is controlled by
the corresponding charge. Every other failure is controlled by
its marginal test. Subtracting the sum of the six marginal miss
probabilities from \(\sum_t w_tm(t)/G\) gives lower bounds above
\(0.819410\) and \(0.801631\), respectively. Uniform thinning now
proves both minima. The script \texttt{lemon\_joint\_bounds.py} evaluates
each bound with integer counts and rational arithmetic.
To reproduce the calculations with the separate companion scripts, run
\texttt{python check.py} and \texttt{python lemon\_joint\_bounds.py} from
\texttt{Checks}. These checks start at the reduced counts. The script \texttt{fixed.py} reconstructs the split and residual counts from the processed MPI-LEMON matrices. The
triples specify the power point used to choose the rectangles.
Size follows separately from the marginal constraints for every
invalid residual population.

\section{Comparing the same reference subspace across networks}\label{sec:joint}

\paragraph*{Choosing a direction and verifying its witness.}
The RIH dictionary uses induced patterns in a specified cluster.
The connectome comparison uses the span of 16 cycles. Ranks describe
the observed graphs. For inference after a search, freeze both direction
\(z\) and witness \(w\). With formation domain \(F_z\) and joint
validity \(W_{z,w}\subseteq F_z\), test
\((\Theta\setminus F_z)\cup(F_z\setminus W_{z,w})\) on independent
records. Full-null level controls false issuance given discovery.
Power must include the probability of finding a verifiable pair.

\paragraph*{Common formation and differences between networks.}
Pull early cycles and late boundaries back to a common coefficient space under each chain map, giving \(A_i,B_i\).
On \(C=\cap A_i\) let \(P_i\) be the late class maps.
Against any collection \(J\) of other hosts the largest reference subspace detected injectively by \(P_1\) and vanishing on all of \(J\) has dimension
\[
 \operatorname{rank}\binom{P_J}{P_1}-\operatorname{rank}P_J,
 \qquad P_J=\operatorname{stack}_{j\in J}P_j .
\]
The maximizers for the injectivity problem are complements of the
joint kernel in \(\ker P_J\). For any \(U\subseteq C\), subtracting
\(\operatorname{rank}(P_J|_U)\) from the stacked rank on \(U\) gives
\(\operatorname{rank}(P_1|_{U\cap\ker P_J})\le
\operatorname{rank}(P_1|_{\ker P_J})\). The stacked rank dominates
the first rank, so the same complements maximize the difference.
For two hosts with ranks \(a,b\) and stacked rank \(h\), the gains
are \(h-b,h-a\), the joint nullity is \(\dim C-h\), and the sum of
the kernels has codimension \(a+b-h\) in \(C\).
For any subspace \(K\subseteq\ker P_1\cap\ker P_2\), passing to
\(C/K\) preserves both individual ranks, the stacked rank, both gains
and this codimension. The joint kernel becomes
\((\ker P_1\cap\ker P_2)/K\), of dimension \(\dim C-h-\dim K\).

On one host the nonzero vectors on lines of rank one give \(\mathcal U=A\setminus B\). If nonempty they span \(A\) since \(x+v\in\mathcal U\) for \(x\in\mathcal U,v\in A\cap B\), hence identify \(A\cap B=A\setminus\mathcal U\) and all ranks. An empty profile means only \(A\subseteq B\). For an ambient space \(W\) with \(A_1=W,B_1=0\), taking \(A_2=B_2=0\) or \(W\) gives identical profiles but gains zero or \(\dim W\). Unrestricted rank differences can thus include failure of formation.

For an edge matrix \(Z\) of cycles take \(Z\ker Z_{\rm missing}\), stacking missing early rows. In each late graph form \(D\) with column \(ij+jk+ik\) per two-path \(ijk\) over \(\Ftwo\), omitting \(ik\) only for \(i=k\). Retain absent rows \(D_0\). Then \(\dim B_1=\operatorname{rank}D-\operatorname{rank}D_0\), and reduction modulo \(D\) gives \(P_i\) since a solution for an allowed vector cancels every missing face. Equivalently keep returns, triangles and differences from one base path per absent shortcut, which generate the kernel of each missing row separately. Track pivots of \(P_1|_{\ker P_J}\) back to the reference subspace. Solving for paths in \(J\) and for forms annihilating \(D\ker D_0\) with identity evaluations on the pivots gives simultaneous witnesses in polynomially many field operations.

\subsection{A cycle avoiding RIH whose filling needs RIH}\label{sec:rih}
Use the frontal network of Benson, Gleich and Leskovec~\cite{supp-benson-motifs}
and their 20-neuron cluster (Figure~2 of that paper). On disjoint pairs
of sources and receivers in this list retain a quadruple exactly when
its induced graph consists of the four source-to-receiver arrows.
The 50 resulting cycles span a space \(L\) of dimension 24 over
\(\Ftwo\). Twelve use RIH. Let \(L_0\) be the kernel on \(L\)
of restriction to the edges incident to RIH. Row reduction gives
\(\dim L_0=18\). Write \(G\) for the full frontal network and
\(G_0=G-\mathrm{RIH}\). Reducing bases modulo the complete
boundary spaces as above gives
\[
 \dim\im(L\to H_1(G))=\dim\im(L_0\to H_1(G))=3,\qquad
 \dim\im(L_0\to H_1(G_0))=5.
\]
The first two images are nested and hence equal. Inclusion
\(G_0\hookrightarrow G\) takes the five-dimensional image
onto this common image. The kernel has dimension two.
A cycle representing a nonzero class in the kernel bounds in
\(G\), and every filling uses RIH since otherwise it would
bound in \(G_0\). Of the 38 individual cycles avoiding RIH,
eight reduce to zero in \(G\) and to a nonzero class in \(G_0\).
These eight cycles need not give independent classes. The script
\texttt{rih.py} takes the authors' \texttt{celegans\_data.mat},
reconstructs the cluster by a spectral sweep on the bi-fan
adjacency matrix and checks the ranks and both counts.

For example take sources RMER and RMEV and targets IL2L and IL2VL.
The sum of \([a,\mathrm{RIH},b]\) over these sources \(a\) and
targets \(b\) fills their four-arrow cycle. After deletion,
\[
 [\mathrm{RMER},\mathrm{IL2VL}]^*+
 [\mathrm{RMER},\mathrm{URAVL}]^*
\]
evaluates to one on the cycle and zero on every boundary.
The computation uses the complete endpoint generators of
Section~\ref{verification:walls}.

\paragraph*{The five cycles in Figure~1 of the article.}
The example just given is cycle \(D\). For fixed sources, each pair of targets determines the four-edge
cycle joining both sources to both targets. For RMEL and RMER
take consecutive pairs in the list
\(\mathrm{IL2VL},\mathrm{IL2DL},\mathrm{IL2DR},\mathrm{IL2VR}\)
to obtain \(A,B,C\), in that order. For RMER and RMEV take
consecutive pairs in
\(\mathrm{IL2VL},\mathrm{IL2L},\mathrm{IL2VR}\)
to obtain \(D,E\). All five belong to \(L_0\). For each of \(D,E\),
sum the four paths \([a,\mathrm{RIH},b]\) over its source and
target pairs. The incident edges cancel in pairs and the four
shortcuts give the cycle.

Let \(X=A+B+C\) and \(X'=A+B+C+D+E\) over \(\Ftwo\).
Both have targets IL2VL and IL2VR. Their sources are RMEL and
RMER for \(X\), and RMEL and RMEV for \(X'\). Hence
\(X+X'=D+E\). For each host \(F\), form \(M_F\) with one
column per allowed two-path, retaining all off-diagonal rows
including absent shortcuts. For a list \(J\) of cycles let
\(r_F(J)=\operatorname{rank}[M_F\ J]-\operatorname{rank}M_F\).
The complete boundary identity in Section S1.1 gives
\[
\setlength{\arraycolsep}{4.5pt}
\begin{array}{c|rr|rrrr}
F & \#\text{ columns} & \operatorname{rank} M_F
 & r_F(A,B,C)&r_F(D,E)&r_F(A,B,C,D,E)&r_F(X,X')\\\hline
G   &4359&2978&3&0&3&1\\
G_0 &3913&2685&3&2&5&2
\end{array}
\]
Thus \([X]=[X']\ne0\) in \(G\), while their classes are independent
in \(G_0\). In particular the classes of \(A,B,C,D,E\) form a basis of the image
of \(L_0\) after deletion. Before deletion the first three classes
form a basis, and the other two vanish. The script \texttt{rih.py} checks these reductions both
with all shortcut rows and with the grouped boundaries above.

\subsection{Several witnesses on the same records}\label{sec:jointcost}

For \(D,E\), the two rows of the identity impose separate
constraints on the two separating cochains. Evaluating them on
a bounding combination forces both coefficients to vanish.
Conversely independent classes admit dual functionals by basis
extension. Along with the two fillings, this certifies two
directions in the kernel of inclusion. The ranks in
Section~\ref{sec:rih} show that they exhaust it.

\paragraph*{Proof of Corollary 6.1.}
At each parameter, the set of tuples valid in component \(j\)
is the inverse image of its measurable validity set under the
coordinate projection. Thus projecting a joint report onto \(j\)
gives a measurable validity event, automatically so for finite
discrete menus. Keep the frozen joint test. The component null
lies in the tuple null and joint success implies component success.
This proves the lower bound even for infinite costs.

For the upper bound, always abstain if \(K=\varnothing\), giving zero costs.
Otherwise order the components, menus and
validity sets together in decreasing order of cost. Omit zero-cost
components by fixing universal
reports, since a zero-row test with nonempty null has power
at most \(\alpha\).

\emph{Amplifying a split with a hard cap.}
Pad discovery and verification to separate \(T\)-row blocks,
retaining only the requested prefixes. Independence after bounded
stopping preserves conditional acceptance. Put \(c=(p-\alpha)/2\).
Since conditional correct issuance averages at least \(p\) and is at
most one, a valid test with gap at least \(c\) occurs with probability
at least \(q=c/(1-\alpha-c)\). Apply Lemma~\ref{lem:screen} with
\(a=c,\ s=\alpha,\ \eta=\delta/3\) for \(0<\delta<1/2\). Its three
block counts satisfy
\[
 (1-q)^L\le\eta,\quad 2L e^{-mc^2/32}\le\eta,\quad
 e^{-m'c^2/8}\le\min(\alpha,\eta).
\]
Taking the least positive counts in order costs
\(O_{\alpha,p}(\log(1/\delta))\) blocks with level \(\alpha\)
and power at least \(1-\delta\).

\emph{Sharing the two samples.}
Take \(\delta_j=(1-p)/[j(j+1)]\). Use two independent arrays
of lengths
\[
 \max_j(L_j+m_j)S_{(j)},\qquad \max_j m'_j S_{(j)},
\]
both \(O_{\alpha,p}(\max_j S_{(j)}\log(ej))\).
Component \(j\) takes its discovery and screening blocks
consecutively from the start of the first array with private
coins. Freeze all reports and tests. Given the entire first
array and these coins, each verifier's prefix of the second
array has the required product law. Use fresh test coins.
Acceptance of every component implies acceptance of any
invalid one, giving level \(\alpha\). On \(K\) the chance of
any failure is at most \(\sum_j\delta_j\le1-p\), regardless
of dependence between components.

\paragraph*{Two extremal experiments.}
For the \(k\) bi-fans in Section~\ref{sec:active} report each
filling separately. Cycle \(i\) bounds exactly when edge \(i\)
opens. For \(t_1\ge\cdots\ge t_k\ge1\) put
\(\lambda_i=t_i^{-1/2}\). In both experiments use the full mean space
and require power at zero. With scalar rows \(N(\mu,1)\) open edge \(i\) for
\(\mu<\lambda_i\). Testing zero against \(\lambda_i\) requires order \(t_i\)
rows by Pinsker. A one-sided sample mean test attains this order,
and the smallest threshold suffices for the tuple.

With rows \(N_k(\mu,I)\), instead open edge \(i\) when
\(\mu_i<\lambda_i\). The individual
bounds persist. At every \(\lambda_i e_i\) joint issuance has
probability at most \(\alpha\), regardless of the selected tuple.
Simulate any split on a single array of its total cap \(T\),
using the fresh suffix after discovery. Mixing the first \(j\)
invalidators uniformly gives chi-squared divergence from the
powered law bounded by
\[
 j^{-2}\sum_{i\le j}(e^{T/t_i}-1)
 \le (e^{T/t_j}-1)/j .
\]
It must be at least \(4(p-\alpha)^2\). Thus
\(T\gtrsim_{\alpha,p}\max_j t_j\log(ej)\), as required.
Ordering the individual costs preserves their constant-factor bounds
against the ordered profile.

\section{The six-arrow decision in Section 6.2}\label{sec:neur}
Use the matched groups and paired synapse counts of Berg et al.~\cite{supp-fly}
for FlyWire~\cite{supp-fw-wiring,supp-fw-typing} and MaleCNS. A label identifies a
cross-matched group and may represent different type names in the two
specimens. For the underlying electron microscopy and synapse detection
methods see~\cite{supp-fw-em,supp-fw-synapses}. Section~\ref{sec:data} specifies
the panel and the 16 reference cycles. For distinct groups take omitted
counts to be zero. Between \(I=F_7\cap T_7\) (266 arrows) and
\(U=F_6\cup T_6\) (476), six switches decide the class on all \(2^{210}\)
graphs. Work over \(\Ftwo\), omitting diagonal faces.

Put \(P_i=[i,8]+[i,46]\), \(A(i,j)=[i,j,8]+[i,j,46]\),
\(R=A(22,24)+A(22,43)\). Then \(z=z_7=P_{24}+P_{42}\), \(z_{16}=P_{42}+P_{45}\), and \(R+A(43,45)\) fills their sum on \(I\).
Here are the optional legs and exact fillings of \(z\).
\[
\setlength{\arraycolsep}{3.5pt}
\begin{array}{c|rrrrrr}
 &f&h&g&l&r&s\\\hline
 i&8&42&43&42&28&46\\
 j&42&43&42&28&46&33
\end{array}\qquad
\begin{array}{c|l}
 f&R+A(8,42)+A(8,43)\\
 h&R+A(42,43)\\
 g&R+A(43,42)\\
 lr&A(24,28)+A(42,28)\\
 ls&\sum_{i\in\{24,42\}}([i,28,8]+[i,28,33]+[i,46,33])
\end{array}
\]
Expand using \(\partial A(i,j)=P_i+P_j\) with diagonal zero.
Every remaining graph lies below \(H_1=U\setminus\{f,h,g,l\}\) or \(H_2=U\setminus\{f,h,g,r,s\}\).
The physical cochain taking value one on \(42\to17,42\to46\)
and zero elsewhere separates both cycles. Extend by one on missing \(42\to j\) for \(j=0,1,7,10,20,22,34,47,53\), also target 33 on \(H_1\), zero otherwise. Check \(c_{ij}+c_{jk}=c_{ik}\) on the \(4199,4151\) columns respectively (\(c_{ii}=0\)). The ranks of \(D,D_0\) are \(1744,1335\) and \(1744,1336\). Each arc of \(z\) occurs in a boundary generator in at least one mask, ruling out a common separator supported on one arc. Any filling remains admissible on \(I\) together with the optional edges used as steps in its nonzero paths, since its full boundary is still \(z\). These edges must therefore contain a displayed support. This proves maximality of the five domains, with 59 filling and five surviving patterns, each repeated \(2^{204}\) times. At seven only \(h\) works in the first specimen and none in the second. At six \(f\) is the only common minimal support.

\paragraph*{Why the same decision controls the whole reference subspace.}
The 16 columns have rank 14. Columns \(1,5,6,7,9,16\) form
individually on \(I\) and have rank five. The additional columns are
\(u=z_{11}+z_{12}\), \(v=z_{13}+z_{14}\), \(w=z_3+z_{11}+z_{15}\).
The restriction of the reference subspace to the missing rows of \(I\)
has rank six. These columns together with the individually formed
ones span the eight-dimensional kernel in the reference subspace.
On \(I\) reduce \(z_1,z_5,z_6,z_9,u,v,w,z_7+z_{16}\) in
lexicographic path order with highest edge pivots as in Section~\ref{sec:data}. All reduce to zero, spanning dimension
seven. On every intermediate graph the only possible remaining
generator is \(z_7\), decided by the five supports above. At seven
contacts, the table gives \(h\) in FlyWire and no filling support
in MaleCNS. Lowering the MaleCNS threshold to six adds \(f\).
Only the six switch states need to be evaluated, since
the reduction is uniform on the interval.

\paragraph*{From supports to the conflict criterion.}
Every filling domain lies in one generated by \(f,h,g,lr,ls\),
and the common separating cochain covers all survival states.
With \(l=1\), the other five switches can be set independently.
Thus every subset of the five filling reports is realized.
In a minimal conflict of filling states, deleting each state
must leave some support common to the rest and absent at the
deleted state. These supports are distinct. Five states each
missing a different support attain the bound. Mixed-label minimal
conflicts have size two. With power everywhere, \(\alpha=0.05\)
and \(p=0.80\), the maximum weight is \(5(0.05)=0.25\),
strictly below \(s_*=0.85\). This verifies the criterion in
Theorem 3.3 for the whole interval.

\subsection{Reconstructing the graph interval}\label{sec:data}
Before reading edge weights, retain labels beginning with
\texttt{LHAD}, \texttt{LHAV}, \texttt{LHPD} or \texttt{LHPV},
followed by a digit and then any sequence of ASCII letters, digits,
periods, underscores or hyphens. Require at least two neurons in each
specimen. Within each prefix, order groups by decreasing smaller
specimen count, breaking ties by increasing label. Cycle through
the four prefixes in the order shown, skipping exhausted lists,
until 64 groups have been selected. Sort these labels lexicographically
and number them from 0 to 63. The calculations condition on this
panel, the displayed reference family and the two thresholds.

For each of the 16 columns the quadruple
\((a,b,c,d)\) means all four arrows from \(a,b\) to \(c,d\).
Read across each row. Duplicate coordinates cancel in sums over
\(\Ftwo\).
\[
\setlength{\arraycolsep}{5pt}
\begin{array}{llll}
(4,54,47,60) & (24,29,1,26) & (24,31,1,33) & (24,31,1,46)\\
(24,31,33,46) & (24,37,5,46) & (24,42,8,46) & (24,42,28,46)\\
(24,45,8,46) & (29,41,1,26) & (31,43,1,46) & (31,43,1,57)\\
(33,46,34,47) & (33,54,47,59) & (41,43,1,57) & (42,45,8,46)\\
\end{array}
\]
For example, columns 3 and 4 both require \(31\to1\), absent
from \(I\). Their sum is column 5, all of whose arrows lie in \(I\).
This is the cancellation in Section 2.1 of the article.

Given the two source files identified in the computational supplement,
\texttt{panel.py} checks both file digests and reconstructs the
graphs locally. For each ordered pair of distinct groups with counts
\(x,y\), membership in \(I\) means \(\min(x,y)\ge7\) and membership
in \(U\) means \(\max(x,y)\ge6\). The script checks a digest of both
edge sets and the six pairs of counts, then verifies the ranks, fillings
and separating cochain using the reconstructed graphs.

For a reproducible elimination, order edge rows lexicographically,
loop over directed two-paths and add each column to a binary pivot
table, cancelling its greatest occupied pivot until a new pivot
appears or the column vanishes. Continue inserting the formed cycle columns \(Z_I\), keeping each new pivot.
Their number is \(\operatorname{rank}[D\,Z_I]-\operatorname{rank}D\).
Test the two maximal survival masks separately.

\section{Changing the experiment or the format}\label{sec:x}
\subsection{The cost of a common simulator}
On \(s\) states suppose every restriction to at most \(k\) states (\(2\le k\le s\)) has a Markov kernel simulating \(P_i\) from \(Q_i\) exactly on that restriction. On standard Borel spaces,
\[
 \inf_K\max_i\TV(KQ_i^{\otimes m},P_i)
 \le 4\sqrt{2(1+\log(s/(k-1)))/m}.
\]
For posterior \(x\), put \(a=1/(k-1)\), \(A=\{i:x_i\le a\}\),
\(d_i=\TV(Q_i,\sum x_jQ_j)\). Simulate on \(A^c\) and one least-\(d\) positive-mass member of \(A\), if any. Ties use the first index. By pairwise contraction of TV the error at a light index \(i\) is at most \(2(d_i+d_{\min})\), giving prior average at most \(4\sum_A x_i d_i\). Sum the concave potential \(u(1+\log(a/u))\) up to \(a\), extended constantly above and by zero at zero, over the posterior coordinates. This sum is at most \(1+\log(sa)\). For \(0<x_i\le a\) the tangent deficit at updated mass \(y_i\) is at least \((x_i-y_i)_+^2/(2x_i)\) by curvature to the left. Bayes' formula gives \(E(x_i-y_i)_+=x_id_i\) conditionally and \(Ey_i=x_i\). Thus expected decrease is at least \(\sum_A x_i d_i^2/2\). Apply the simulator to the row following a uniform prefix of length \(0,\ldots,m-1\). Telescoping and Cauchy--Schwarz give the bound for each prior. Separation of the closed convex upper hull of error vectors from the claimed constant vector would give a contradicting prior (weights nonnegative by upward closure). This proves the infimum bound. Applying it to blocks of any size transfers same-sample risks with additive slack \(\epsilon\) at a multiplier \(O(\epsilon^{-2}(1+\log(s/k)))\). Conditional level requires separate verification.

\paragraph*{Sharpness with one four-edge cycle.}
Use \(s\) positive states and one negative state.
For \(2\le k=o(s)\) put \(L=\lceil4k\log_2(es/k)\rceil\).
Choose \(G\in\Ftwo^{s\times L},b\in\Ftwo^s\) so every \(k\) rows are independent, all words \(b+Gx\) have density \(1/2\pm(L/s)^{1/4}\), and for each \(i\) and \(u\le L/2\) at most a fraction \(2^{-L/4}\) of \(u\)-sets containing \(i\) are row dependent. Independent fair entries work since failure probabilities are bounded by \(2^{-L}(es/k)^k,2^{L+1}e^{-2\sqrt{Ls}},sL2^{-L/4}\), respectively, by counting nonzero sums, Hoeffding, and Markov applied to dependence probability at most \(2^{u-L}\).

Make \(L+1\) two-edge undirected circles meeting at one vertex, with incidence squares \(z,\ell_j\). For each walk around the circles indicated by \(u_i=(1+b_i)z+\sum_jG_{ij}\ell_j\) and \(u_0=z\), copy its steps to a separate circle (fresh vertices per visit), join corresponding vertices vertically and give each step a quadrilateral strip. Give each auxiliary edge an incidence node with arrows from both endpoints. For each strip and each upper circle add a sink with arrows from all perimeter vertices and edge nodes. Upper-circle sinks initially retain only one vertex arrow each. State \(i\) restores only sink \(i\) at the late cut. This connected height-two DAG has size \(O(sL)\). All two-paths have shortcuts.
On a polygon, the triangle equations prescribe successive differences
of the values on arrows to its sink. They are consistent exactly
when the sum on the incidence perimeter vanishes. Adding the strip
equations identifies the upper evaluation with the lower walk
evaluation. With \(c(z)=1\) and \(x_j=c(\ell_j)\), activating cap
\(i\) therefore requires \(1+b_i+(Gx)_i=0\).

For the converse fix this same \(x\) on the lower circles and treat
each lifted walk separately. For step values \(a_j\) on a walk of
length \(r\), choose vertical values \(t_1=0\) and
\(t_{j+1}=a_j+t_j\) for \(j<r\), with \(t_{r+1}=t_1\). Use upper
step values \(a_j+t_j+t_{j+1}\), placing each value on one of its
two incidence arrows and zero on the other. Each strip now has
zero sum, so extend to its sink. Only the last upper step can be
nonzero, and its value is the whole walk sum. Give every arrow to
an upper cap value zero. Whenever \((b+Gx)_i=1\), all upper
incidences of walk \(i\) have value zero and the same form satisfies
every triangle at the restored cap. The other caps have no such
triangles. This constructs one physical cochain valid simultaneously
on the ones of the word, with no optional support. State zero fills by summing strip and cap triangles. Every positive state separates since \(G_i\ne0\).

At zero observe \((1,0^s)\), otherwise \((0,W)\) under base \(R\) uniform on the code (\(P\)) or cube (\(Q\)), conditioned on \(W_i=1\). Threshold the respective means at \(3/4\) for cap activation. Marginals coincide, and keeping the restricted bits and resampling the rest from the target base conditionally gives exact simulations both ways on every \(k\)-restriction by linear independence of the selected rows. One \(P\) row gives the separating word. In \(Q\) under the uniform positive prior, the posterior is uniform on the intersection \(U_m\) of ones after \(m\) rows. Given \(i\), this is uniform given size and inclusion of \(i\), of size \(1+\mathrm{Bin}(s-1,2^{-m})\). At \(m=\log_2(s/L)+C\) solve the simultaneous equations on sets of size at most \(L/2\), abstaining if unsolved or larger. Markov and the third code property give power \(p\) for large \(C\). At \(\log_2(s/L)-C\) the size exceeds \(2^{C-1}L\) with high probability. Given size the prior set is uniform, so sampling without replacement and a union bound over \(2^L\) words bound all valid fractions by any fixed \(q\in(1/2,p/(p+\alpha))\) with high probability for large \(C\) (the exponential moment is at most the with-replacement one by expanding in products of bits). Correct mass \(c\le q(c+\alpha)+o(1)\) is impossible. Hence same-sample costs are \(1,\log_2(s/L)+O(1)\), and the simulation bound is sharp for each fixed \(0<\epsilon<1/2\),
with the additive constant allowed to depend on \(\epsilon\).

Detection and honest confirmation each cost one row in either design. In both designs a supplied positive state costs exactly \(\lceil\log_2(p/\alpha)\rceil\) for large \(s\). Require \(t\) positive flags with bit \(i\) present, thinning by \(\min(1,\alpha2^t)\). A negative flag verifies zero. Conversely the mixture on indices \(B\) has density \(2^t|B\cap U_t|/|B|\) against \(R^t\), hence TV at most \(\sqrt{2^t/|B|}/2\) by pairwise independence. At least \(s/3\) positive invalidators of each positive witness bound acceptance under the base by \(\alpha+\sqrt{3\cdot2^t/s}/2\), and at truth by \(2^t\) times this. For total cap \(T\) at discovery stop \(d\), use \(B=U_d,t=T-d\) to bound posterior success by base acceptance plus \(\sqrt{2^t/|U_d|}/2\). Under the base the stopped density \(M=2^d|U_d|/s\) has mean one, so the prior mean of the square root is \(\sqrt{2^T/s}E_R\sqrt M\le\sqrt{2^T/s}\). Thus \(T\ge\log_2s-O(1)\). Conversely the wrong-index union bound \((s-1)2^{-d}\) permits identifying a singleton in \(\log_2s+O(1)\) rows, then using the verification bit test at power one.

\subsection{When a physical witness can be replaced by a list}\label{sec:lists}
Consider finitely many independent Gaussian coordinates of unit
variance with means in a product of open intervals. Orient each
coordinate once. Consider a finite clause system with at most
\(b\) upper comparisons per coordinate with interior thresholds, strict or weak, and a nonconstant monotone binary label. A list conjoins favorable literals (disable for zero) implying the label. Suppose a report is valid exactly when every clause holds,
each clause being a disjunction of at most \(w\) favorable literals.
Their conjunction implies the label. Assume that every sufficient
list admits one physical witness valid throughout its box. At fixed \(0<\alpha<p<1\), pointwise oracle costs agree within factors depending on \(w,\alpha,p\), total costs within factors also depending on \(b\). Only the unit bounds from lists to physical witnesses need the box condition, by inclusion of nulls.

Order literals on the same coordinate by implication. At equal
thresholds a strict inequality implies its weak counterpart.
Within each clause retain the weakest literal per coordinate. For a report tested with gap \(\eta>0\) above level in \(N\) rows put \(x_i=\sqrt N(a_i)_+\) for signed margins \(a_i\). Simultaneously falsify a whole clause by approaching its walls from adverse sides. Pinsker gives \(\sum_{i\in C} x_i^2\ge4\eta^2\) within each clause \(C\). Cover clauses by coordinate bins of squared margins \([u,2u)\), \(u=2^j\eta^2/w,\ j\ge0\), cost \(e^{-4wu}\). Mix full clause shifts with normalized dual packing of mass \(Y>0\). In each Gaussian likelihood product the shared coordinates below the first bin on both sides contribute at most \(\eta^2\) to the exponent. Charge the remaining exponential to the largest shared squared margin on either side, at most \(e^{2wu}\) in its bin. Conditioning on the opposite clause and summing its at most \(w\) coordinates yields
\[
 4\eta^2\le\chi^2\le e^{\eta^2}(1+2w\sum_u e^{-2wu}/Y)-1 .
\]
Thus \(Y=O_\eta(w)\). Round fractional entries at \(1/w\) by duality. The strongest literal per selected bin suffices and \(\sum e^{-4wx_i^2}=O_{w,\eta}(1)\) on this list. With all literals there one obtains a hitting set \(H\) at most \(b\) times as expensive. The margin floor makes the sum of one-sided misses arbitrarily small on a large multiple of \(N\), by \(\bar\Phi(v-z_\alpha)\le e^{(z_\alpha)_+^2/2-v^2/4}\) for \(v\ge0\). Intersecting tests gives level.

With unknown point, obtain a proposal with gap \(\eta=(p-\alpha)/4\) with arbitrarily high fixed probability. Its conditional acceptance (zero on abstention) averages at least \(p\), hence exceeds \(\alpha+3\eta\) with probability at least \(\eta\). Repeat independently a constant number of times and simulate each frozen test on independent padded panels to accuracy \(\eta/2\) simultaneously by Chebyshev. Select above \(\alpha+2\eta\). All costs so far are \(O(N)\).
Use \(b\) new panels of \(M\) rows to separate same-coordinate comparisons. For independent \(Y_i\sim N(\sqrt M a_i,1)\) set \(W_i=e^{-(Y_i)_+^2/8},v_i=e^{-M(a_i)_+^2/4}\). Raise the dual cost of the first uncovered clause until a literal becomes tight at cost \(W_i\), selecting all ties. Given other scores, run with infinite cost for \(i\). Its incident charge \(t\), possibly infinite, is the threshold for selection by identical histories until tightness. Final charge is \(d_i=\min(t,W_i)\). With \(B=E(1/W_i)\), Gaussian integration gives \(v_i B\le\sqrt2\). Selection probability is at most \(\min(1,tB)\), whereas \(Ed_i\ge E[t/(1+t/W_i)]\ge t/(1+tB)\). Hence
\(E\sum_{\rm selected}v_i\le2\sqrt2 E\sum d_i\le2\sqrt2 w\sum_H EW_i\).
Splitting at half the positive mean bounds \(EW_i\le2e^{-M(a_i)_+^2/32}\).
Thus a sufficiently large constant \(M/N\) controls both false selections (unit cost) and misses on one independent final panel. The intersection test has full conditional level for every discovery history.

\subsection{Related observation models and statistical guarantees}\label{sec:related}

Table~\ref{tab:related} compares the information in one
observation, the object selected, matched or tested, and the
guarantee available for that object on a verification sample.
For instance, the alternative witness test of Neykov, Lu and
Liu~\cite{supp-neykov} selects an edge set and tests whether all its
edges are present. Here the choice of a chain or cochain determines
an entire invalidity set. A filling can fail while another still
works, and an added edge can invalidate a separator.
Theorem 3.3 relates the cost of independent verification to
intersections of the corresponding validity domains. Section~\ref{decision:physical}
tests those intersections directly from the boundary.
\begin{table}[!ht]
\centering\small
\caption{Observed information, inferential output, and guarantee in related problems.}
\label{tab:related}
\begin{tabularx}{\linewidth}{@{}Q{.21\linewidth}Y Y@{}}
\toprule
Problem & Input and output & Statistical guarantee or purpose\\
\midrule
Composite testing~\cite{supp-testability}
 & Two families of observation laws
 & Existence of a test with a uniform power gap over its size\\
Graph property testing~\cite{supp-neykov}
 & Gaussian graphical-model rows and a specified graph property
 & Structural tests and minimax detectability in the precision model\\
Graph feature selection~\cite{supp-v06khan}
 & Graphical-model rows and selected clique-cycle features
 & Uniform asymptotic false discovery rate under the model assumptions\\
Cycle registration~\cite{supp-v06reani}
 & Filtrations with comparison maps and matched classes
 & Class correspondence and bootstrap prevalence\\
Marked persistence~\cite{supp-marked}
 & Prescribed cycles in fixed coordinates
 & Kernel filtrations and relations among the marked cycles\\
Topological summaries~\cite{supp-vishwanath}
 & I.i.d.\ points and persistent Betti summaries in a sampling regime
 & Limits of distinguishing laws from those summaries\\
Multiple-answer selection~\cite{supp-degenne-koolen}
 & Adaptive arm samples and any correct answer
 & Fixed-confidence identification via answer-specific incorrect models\\
This work
 & Complete records or chosen measurements and a frozen report
 & Uniform control of false issuance and independent full-null verification, with matching rates in stated experiments\\
\bottomrule
\end{tabularx}
\end{table}

\FloatBarrier

\renewcommand{\refname}{Supplementary references}
\pdfbookmark[1]{Supplementary references}{suppreferences}

\end{document}